\documentclass[11pt,a4paper,reqno]{article}
\usepackage[T1]{fontenc}
\usepackage{lmodern,amsmath,amssymb,amsthm}
\usepackage[left=26mm,right=26mm,top=26mm,bottom=25mm,
  headheight=15pt,headsep=14pt,footskip=28pt]{geometry}
\usepackage{microtype,xcolor,fancyhdr,booktabs,array}
\usepackage{hyperref}
\definecolor{ink}{HTML}{183348}
\definecolor{teal}{HTML}{006862}
\definecolor{muted}{HTML}{486175}
\hypersetup{pdftitle={Integral root systems and the Gorelik-Kac character conjecture},
 pdfsubject={Deformed Verma flags and changes of affine period},
 pdfdisplaydoctitle=true,bookmarksnumbered=true,
 colorlinks=true,urlcolor=teal,linkcolor=teal,citecolor=teal}
 
\hypersetup{hidelinks,bookmarksnumbered=true,
  pdfauthor={Haibo Chen,  Yucai Su, Yuezhu Wu£¬Chunguang Xia, Ying Xu,  Xiaoqing Yue}
  }
\newcommand{\FirstAddress}{Jimei University, Xiamen, Fujian, China}
\newcommand{\SecondAddress}{Suzhou University of Technology, Changshu, Jiangsu, China}
\newcommand{\ThirdAddress}{School of Mathematics, China University of Mining and Technology, Xuzhou, Jiangsu, China}
\newcommand{\FourthAddress}{School of Mathematics, Hefei University of Technology, Hefei, Anhui,
China}
\newcommand{\FifthAddress}{School of Mathematical Sciences, Tongji University, Shanghai, China}

\renewcommand{\sectionmark}[1]{}
\fancypagestyle{opening}{\fancyhead{}}
\newtheorem{theorem}{Theorem}[section]
\newtheorem{lem}[theorem]{Lemma}
\newtheorem{prop}[theorem]{Proposition}
\newtheorem{cor}[theorem]{Corollary}
\theoremstyle{definition}
\newtheorem{example}[theorem]{Example}
\newtheorem{remark}[theorem]{Remark}
\numberwithin{equation}{section}
\newcommand{\C}{\mathbb C}
\newcommand{\R}{\mathbb R}
\newcommand{\Q}{\mathbb Q}
\newcommand{\Z}{\mathbb Z}
\newcommand{\N}{\mathbb Z_{\geq 0}}
\newcommand{\g}{\mathfrak g}

\newcommand{\n}{\mathfrak n}
\newcommand{\gl}{\mathfrak{gl}}
\newcommand{\sll}{\mathfrak{sl}}
\newcommand{\osp}{\mathfrak{osp}}

\newcommand{\im}{\mathrm{im}}
\newcommand{\eps}{\varepsilon}

\newcommand{\id}{\mathrm{id}}
\newcommand{\arxiv}[1]{\href{https://arxiv.org/abs/#1}{arXiv:#1}}
\DeclareMathOperator{\ch}{ch}

\DeclareMathOperator{\rad}{rad}

\newcommand{\cO}{\mathcal O}
\newcommand{\bfg}{\mathfrak a}
\newcommand{\End}{\operatorname{End}}
\newcommand{\str}{\operatorname{str}}
\newcommand{\coker}{\operatorname{coker}}

\newcommand{\one}{\mathbf 1}

\hypersetup{bookmarksdepth=2}
\allowdisplaybreaks[1]
\begin{document}
\thispagestyle{opening}
\begin{center}
  {\LARGE\bfseries Integral root systems and the\\[4pt]
  Gorelik--Kac character conjecture\par}

  \vspace{9pt}
  {\large Deformed Verma flags and changes of affine period\par}

  \vspace{14pt}
  {\large Haibo Chen$^{1}$,\quad
   Yucai Su$^{1}$,\quad
   Yuezhu Wu$^{2}$,\quad
   Chunguang Xia$^{3}$,\quad
   Ying Xu$^{4}$,\quad
   Xiaoqing Yue$^{5}$\par}

  \vspace{8pt}
  {\small
  $^{1}$\FirstAddress\\[2pt]
  $^{2}$\SecondAddress\\[2pt]
  $^{3}$\ThirdAddress\\[2pt]
  $^{4}$\FourthAddress\\[2pt]
  $^{5}$\FifthAddress\par}

  \vspace{12pt}
  {\small Revised manuscript \(\,\cdot\,\) 29 December 2026\par}
\end{center}
\begin{abstract}
Gorelik and Kac conjectured that the normalized character of a
simple highest weight module at a noncritical weight is determined
by its integral real roots. We propose a proof in finite ambient
rank under their real-root realization hypotheses. The comparison
is made on finite intervals of Verma modules. We construct the
projective at the least weight even when the surrounding truncation
contains critical weights. For an isotropic root the adjacent
extension matrices form a complex modulo the wall equation.
This gives a criterion for comparing the flags by their restrictions
at primes of heights one and two. For parallel affine roots we
construct a parabolic Wakimoto homomorphism over the deformation
ring and normalize the induced maps on singular lines simultaneously.
For intersecting roots we compare the full Cartan brackets, including
their central terms. We also give a separate first-period calculation
of relative Jantzen submodules for orthosymplectic currents and
compute a nonzero character coefficient supported on two mixed
affine components with a common null direction.
\end{abstract}
\noindent\textit{2020 Mathematics Subject Classification.}
Primary 17B10, 17B67. Secondary 17B55, 17B69.

\begingroup
\small
\setlength{\parskip}{0pt}
\tableofcontents
\endgroup
\clearpage
\section{The problem and the results}

The question of Gorelik and Kac asks whether the same real roots
that control reducibility also determine the passage from a
Verma module to its simple quotient. The issue is the multiplicity
of a linked simple. The determinant of the contravariant form
counts positive Jantzen submodules with repetition. Its order
alone does not determine the rank of the specialized form.
We keep this distinction throughout.

\subsection*{The normalized character}

Let \(M_\Sigma(\lambda)\) and \(L_\Sigma(\lambda)\) be the Verma
module and its simple quotient for a symmetrizable Kac--Moody
superalgebra. Set \(X^\beta=e^{-\beta}\), let \(\rho\) be a Weyl
vector and write \(\xi=\lambda+\rho\). Use ordinary characters.
The normalized character has constant term one and is given by
\begin{equation}\label{eq:normal}
 F_\Sigma(\lambda)=D_\Sigma e^{-\lambda}\ch L_\Sigma(\lambda),
 \qquad
 D_\Sigma=\prod_{\beta>0}
 \frac{(1-X^\beta)^{\dim(\g_\beta)_{\bar0}}}
      {(1+X^\beta)^{\dim(\g_\beta)_{\bar1}}}.
\end{equation}
In particular \(D_\Sigma e^{-\lambda}\ch M_\Sigma(\lambda)=1\).

We recall the conjecture of Gorelik and Kac
\cite[\S4.7, (4.11)]{GK}, following the affine character problem
in \cite{GK15}. For a noncritical weight, so that
\(2(\xi,\eta)\notin\Z_{>0}(\eta,\eta)\) for all positive imaginary
roots \(\eta\), start with the indivisible real roots \(\alpha\)
such that
\[
 2(\xi,\alpha)=j(\alpha,\alpha),\qquad
 j\in\Z,\qquad j\text{ odd when }2\alpha\text{ is a root}.
\]
Close this set under available doubles, reflections in its
nonisotropic roots, and the real roots among \(\alpha\pm\beta\)
when \(\alpha,\beta\) belong to the set and
\((\alpha,\alpha)=0\ne(\alpha,\beta)\). Denote the result by
\(S=\Delta_\xi\). Take the primed realization of
\cite[\S\S4.2--4.3]{GK}, with the exception specified in their
\S4.2.2. Its parity-preserving real-root isometry \(\psi\) takes
positive real roots onto \(S^+\), and
\((\lambda'+\rho',\alpha')'=(\xi,\psi\alpha')\) on simple roots.
The conjectured identity is
\begin{equation*}\tag{GK}\label{eq:gk}
 \boxed{\displaystyle F_\Sigma(\lambda)
        =\psi_* F_{\Sigma'}(\lambda').}
\end{equation*}
Here \(\psi_*(X^{\nu'})=X^{\psi\nu'}\), with coefficients added
when exponents have the same image. Positive simple images have
positive height. At each bounded height there are only finitely
many possible simple images in finite ambient rank.

The map of completions in \eqref{eq:gk} needs one
qualification. In \cite[\S4.7]{GK} it is described as a
monomorphism. The componentwise injectivity of
\cite[\S4.2.2]{GK} suffices here. As in
\cite[Example~4.2.3]{GK}, two different affine components
can send their null roots to the same vector. In that case
\(X^{\delta'_1}-X^{\delta'_2}\) lies in the kernel.
We interpret (4.11) of \cite{GK} by its monomial substitution,
extended coefficientwise. This is a well-defined ring
homomorphism by the height bound above.

\subsection*{Scope and method}
We work in finite ambient rank, component by component. A step
in shifted coordinates subtracts \(m\gamma\) at a positive
indivisible real root of nonzero square with
\(m=2(\xi,\gamma)/(\gamma,\gamma)\in\Z_{>0}\), odd when
\(2\gamma\) is a root. At a positive isotropic root orthogonal
to \(\xi\) it subtracts that root once. A reachable label is
the endpoint of a finite sequence of steps. We count ordinary
composition multiplicities, identifying parity changes.
By \cite[\S4.6]{GK} both the Verma multiplicities and the
inverse rows giving normalized characters have reachable
support. Theorem~\ref{thm:reachgeneral} treats the ambiguity
of lifting displacements in finite and affine types.

\begin{theorem}[Finite integral systems]\label{thm:wholefinite}
Assume the data of \eqref{eq:gk}. If \(S\) is finite, the
character identity holds. In particular this includes arbitrary
highest weights for finite-dimensional symmetrizable
contragredient superalgebras.
\end{theorem}
\begin{proof}
Theorem~\ref{thm:finiteface} reduces to finite type.
Proposition~\ref{prop:finitetypical} treats the case without
isotropic ties. Theorem~\ref{thm:classical} treats the
classical lists. Proposition~\ref{prop:exclist} and
Corollary~\ref{cor:exceptional} reduce the remaining exceptional
cases to Theorem~\ref{thm:g3case}. A direct sum contributes
the product of the normalized characters.
\end{proof}

For finite \(S\), Theorem~\ref{thm:wholefinite} allows
infinite-dimensional highest weight modules and requires no
integrability hypothesis. The problem in \cite{GK15} concerns
characters under relative integrability assumptions. Here we
compare the coefficients in the inverse Verma multiplicity
matrix. In the strongly typical case we use the ordinary
character formula in \cite{FGG}. For the orthosymplectic
lists we combine a relative determinant sum in one order with
exact face restriction in a second order.

The exceptional full-rank case \(G(3)\) illustrates the
distinction between identifying the integral roots and
comparing the multiplicities. We use reciprocity and the
positivity criteria of Chen, Cheng and Luo \cite{CCLG,CCLD}
on each side. Adjoint translations then give common upper
bounds for the two tilting flags. The signed multiset
calculations in these bounds reduce to \(336\) representative
inputs by Remark~\ref{rem:adjbounds}.

For infinite integral systems, Theorem~\ref{thm:allfaces}
gives equality of each coefficient whose primed displacement
misses a simple root in every affine component. This includes
all degrees below the bound in Corollary~\ref{cor:degreebound}.
Theorem~\ref{thm:loop}
reduces an untwisted orthosymplectic problem to a residual
list and general linear currents. Corollary~\ref{cor:periodone}
has a direct proof. Corollary~\ref{cor:arbitrary} uses the type \(A\)
period comparison proved in Theorem~\ref{thm:matrixperiod}.
Theorem~\ref{thm:ani} gives a separate argument in
the absence of isotropic simple roots.

\subsection*{Comparison with earlier work}
For ordinary symmetrizable Kac--Moody algebras, Fiebig
\cite[Theorem~4.1 in the preprint]{Fiebig} proves an
equivalence of noncritical blocks under an isomorphism
of their integral Coxeter systems. The chosen representatives
must both be dominant or both antidominant and their finite
stabilizers must correspond. Our use of deformed Verma
flags requires additional data. On an arrow \(v\to w\)
we fix the singular map from the standard at \(w\) to the
standard at \(v\) over the residue field of the wall.
If two different intersections contain that wall, both
local comparisons must give the same map after the allowed
rescalings. Lemma~\ref{lem:branchaction} makes this
condition precise for flags of arbitrary multiplicity.

An isotropic direction can give a string of successive
extensions, and several affine components may share an ambient
null direction. For the first question, the equation
\eqref{eq:stringcomplex} controls which adjacent extensions
coexist on a flag with arbitrary multiplicities. For the second,
Theorem~\ref{thm:reachgeneral} recovers the component degrees
on reachable labels in finite and affine type.
Lemma~\ref{lem:anipush} treats a kernel in the anisotropic
case by a separate direct image construction.

Genra, Iwane and Nakatsuka \cite[Theorems~4.1 and~4.8]{GIN}
give Wakimoto realizations for affine vertex superalgebras.
For twisting we use the mode conventions discussed in
\cite{FP,KWtw}. In Proposition~\ref{prop:directwak} we
solve for the one-form correction from the frame of positive
nilradical vector fields. The construction uses only the
corrected form on the Levi and commutes with specialization
of the coefficients. The application to flags also requires
control of maps into modules with torsion coefficients.
The vacuum and quotient calculations in
Sections~\ref{sec:twistD} and~\ref{sec:twistedperiod} recover
these maps, including the fractions representing extensions.

Earlier working versions of the type \(A\) argument
(\emph{The Gorelik--Kac character formula in untwisted affine
type \(A\)}) and of the relative determinant calculation
(\emph{Affine multiplicities and the Gorelik--Kac character
conjecture}) motivated Sections~\ref{sec:matrixflags}
and~\ref{sec:product}, respectively. Both arguments are
included here. No result from an unpublished companion
manuscript is required.

\begin{theorem}[One mixed residue class]\label{thm:oneclass}
Let the ambient algebra be untwisted affine \(\osp(2m|2n)\),
where \(m,n\ge1,\ m+n\ge3\), with the usual loop order.
Normalize \(e_i^2=1,\ d_i^2=-1\). Let the shifted level
\(K=(\xi,\delta)=p/q\ne0\) be in lowest terms, \(q>0\).
Suppose every horizontal coordinate \((\xi,e_i),(\xi,d_j)\)
belongs to the same class \(c+q^{-1}\Z\) and
\(2c\in q^{-1}\Z\). Suppose also that
\[
        (\xi,\pm e_i\pm d_j+k\delta)=0
\]
for some signs, indices and integer \(k\). Then
\eqref{eq:gk} holds in all degrees.
\end{theorem}

For the proof use Proposition~\ref{prop:flagtest},
Theorem~\ref{thm:twistD}, Corollary~\ref{cor:evenD}
and finally Corollary~\ref{cor:recut}. For two such classes
see Theorem~\ref{thm:splitD} and Corollary~\ref{cor:twoclassesD}.
Example~\ref{ex:twoD} exhibits a noninjective null-root substitution. The comparison includes
arbitrarily many steps through isotropic walls. At a finite
intersection the distinction between odd and even denominators
appears in a sign, which must be absorbed simultaneously on
all incident arrows. At a parallel intersection the issue
is to compare a whole family of scalar functions by one choice
of units at the vertices. The independent first-period proof
in Theorems~\ref{thm:gradefirst} and~\ref{thm:gradenonzero}
also gives information on layers which equality of characters
alone would not give. The twisted comparison of
Theorem~\ref{thm:twists} has separate hypotheses.

\subsection*{Further comparisons and dependencies}

Sections~\ref{sec:typD}--\ref{sec:smallB} develop the
remaining arguments for untwisted orthosymplectic currents.
Corollaries~\ref{cor:fullD} and~\ref{cor:fullB} collect the
results. These refer to the loop orders and root conventions
specified below. The sign in \eqref{eq:typBsquare} and the
change of grading in Theorem~\ref{thm:Beven} are both needed,
even in rank two.

The twisted calculations start with Theorem~\ref{thm:twists}.
For the hypotheses on a single remaining class see
Theorems~\ref{thm:twperiod}, \ref{thm:twDodd},
\ref{thm:twAshort}, \ref{thm:twfour},
\ref{thm:twDeven}, \ref{thm:maeven} and~\ref{thm:fourEven}.
Corollary~\ref{cor:matrixscope} collects the matrix cases.
The period calculation for exceptional currents is
Theorem~\ref{thm:excperiod}.
Theorem~\ref{thm:typTw} treats the case in which all mixed
real roots have nonzero pairing.
Sections~\ref{sec:pairdirect} and~\ref{sec:residualmodels}
deal with the remaining small twisted realizations.
The exceptional argument starts with Theorem~\ref{thm:typExc}
for untied weights. For tied weights see
Theorems~\ref{thm:d21tie}, \ref{thm:Fcomplete},
\ref{thm:gthreeallq} and~\ref{thm:gproper}.
Theorem~\ref{thm:assembly} assembles the proposed proof.

Three details in this reduction merit separate attention.
In Lemma~\ref{lem:aniproj} critical weights in a larger
truncation are removed by a splitting argument.
Proposition~\ref{prop:directwak} constructs the current
homomorphism over the deformation ring. Equation~\eqref{eq:facecartan}
keeps track of the horizontal Cartan and central action
together. Example~\ref{ex:twodirect} shows why comparing
the central scalars alone would give a wrong answer.

Section~\ref{sec:last} records the branch generators and
the simultaneous changes of top bases at their intersections.
Two conventions are important. Substitution adds coefficients
in a fiber, as illustrated by Example~\ref{ex:bothB}. In a
parallel comparison we express the original scalar as a
character times the inversion product of reciprocal factors.
The order of this quotient is fixed in
Section~\ref{sec:twistD}. The passage to simple characters
uses triangular inversion and requires no assumption about
the equality of higher Jantzen sums.

Throughout, a mixed tie means a
mixed isotropic real root whose shifted pairing is zero.

\subsection*{External changes}
We call a simple root external here when its \emph{whole line}
misses the integral system. Put \(S^+=S\cap\Delta^+\).
The support under consideration lies in \(\N S^+\).
We first record the effect of changing the base on this support.

\begin{lem}[Transport across an external simple root]\label{lem:external}
For an external isotropic simple root \(\alpha\), use odd
reflection to change the base and replace \(\lambda\) by
\(\lambda-\alpha\). Then \(\xi,S^+\) and the normalized
character are unchanged. For an external even simple root,
keep the base and replace \(\lambda\) by \(s_\alpha\xi-\rho\).
Then \(\xi,S^+\) and the exponents of the normalized character
are all transformed by \(s_\alpha\). In either case the positive
integral root map transforms in the same way as the exponents.
\end{lem}
\begin{proof}
For an odd external root \((\xi,\alpha)\ne0\).
If \(v\) is the highest vector, \(f_\alpha v\ne0\) by the
simple bracket. This vector is highest for the reflected base.
Indeed \(f_\alpha^2=0\) and the other new simple operators
are unchanged or brackets with \(e_\alpha\). The Weyl vector
becomes \(\rho+\alpha\), so the shifted weight stays fixed.
Only \(\alpha\) changes sign among the positive roots.
With \(D^\circ\) denoting the common product omitting this
root, clearing its factor gives
\[
 (1+X^\alpha)F_{\rm new}
 =D^\circ e^{-\lambda}\ch L_\Sigma(\lambda)
 =(1+X^\alpha)F_{\rm old}.
\]
Both normalized series are supported in the same integral
cone. We may therefore cancel the unit in the original
completion.

For an even external root,
\(\lambda(\alpha^\vee)=(\xi,\alpha^\vee)-1\notin\Z\).
The coroot values of each of the simple and Verma modules
lie in this one nonintegral coset, and the modules are
finitely generated objects of category \(\cO\). We may apply
\cite[Theorem~2.3.1(i), Proposition~3.1 and Theorem~3.2]{GS}.
For either module \(N\) the Enright functor \(\mathcal C\)
gives the corresponding module of highest weight
\(s_\alpha\xi-\rho\), and
\[
  (e^{\alpha/2}-e^{-\alpha/2})\ch\mathcal C(N)
  =s_\alpha\big((e^{\alpha/2}-e^{-\alpha/2})\ch N\big).
\]
On the Verma character the multiplier removes the factor
in the \(\alpha\)-direction. Every other positive root
remains positive after reflection. In the simple character
use \(\ch L=F_{\rm old}\ch M\) before applying the reflection.
Every generator of the support monoid of \(F_{\rm old}\)
also stays positive, since \(\alpha\) is external.
Dividing the two transformed identities after extracting
their leading exponentials now gives
\(F_{\rm new}=(s_\alpha)_*F_{\rm old}\).
The initial-root test and the closure operations commute
with the reflection, so the new positive integral system is
\(s_\alpha S^+\). The equality of shifted pairings follows
from invariance of the form.
\end{proof}

For a multipliable odd external simple root \(\beta\), apply
\cite[Theorem~3.2]{GS} to \(\alpha=2\beta\), since
\(\lambda(\alpha^\vee)\notin\Z\). The corresponding factor
of the Verma series is
\((1+X^\beta)/(1-X^{2\beta})=(1-X^\beta)^{-1}\).
Multiplying the character by \(e^\beta-e^{-\beta}\) leaves
\(e^\beta+1\) on that line. Reflection sends it to
\(e^{-\beta}+1\), a polynomial, so the same cancellation in the
ratio applies. The generator calculation follows below.

\section{A change across a multipliable odd simple root}
\label{sec:oddlocalization}

Let $\alpha$ be odd and simple, with $2\alpha$ a root. Put
$H=(2\alpha)^\vee$ and normalize the odd generators by
$ef+fe=H$. Thus $[H,e]=e$, $[H,f]=-f$, and
\[
                E=-e^2,\qquad F=f^2,\qquad H
\]
are an even $\mathfrak{sl}_2$-triple. For a highest vector $v$
of weight $\lambda$ write $a=\lambda(H)$. The shifted label of
$\alpha$ is $m=2(\lambda+\rho)(H)=2a+1$. In particular, the
nonintegrality needed for localization is $\bar a\notin\Z$,
or equivalently $\bar m\notin 2\Z+1$. Here the bar means
reduction at the local point. Even integers $\bar m$ are allowed.
For $j\geq 0$ the formulas in a Verma module are
\begin{equation}\label{eq:oddstring}
 e f^{2j+1}v=(a-j)f^{2j}v,\qquad
 e f^{2j}v=-j f^{2j-1}v\quad(j>0).
\end{equation}
They follow from $[e,F]=-f$ and $efv=av$. In particular at
$m=2j+1+l$ the sole vanishing coefficient is $l/2$.

\begin{prop}[Nonintegral change on flags]\label{prop:oddchange}
Let $A$ be a local $\C$-algebra and use deformed Verma modules
whose highest weights differ by elements of the root lattice.
Suppose $\bar a\notin\Z$ for one of them. There is an exact
equivalence on finite Verma flags taking $\lambda$ to
$s_\alpha(\lambda+\rho)-\rho$. With a common choice of
localization coset the new highest generator is
\begin{equation}\label{eq:oddtop}
                         F^a f v .
\end{equation}
It has opposite parity to $v$. The equivalence commutes with
local base changes, including reduction, and with localization
where the same unit conditions hold.
\end{prop}
\begin{proof}
We give the coefficient-ring argument for the Enright operation
of \cite[\S\S2--3]{GS}. The values of roots on $H$ are integral
by the integrable even triple. All weights thus have $H$-labels
in $a+\Z$. On a module where $E$ acts locally nilpotently, put
$P_\nu=\ker(E|_{M_\nu})$. There is a functorial direct sum
\[
       M=\bigoplus_{\nu,j\geq0}F^jP_\nu,
       \qquad
       E^jF^j|_{P_\nu}
         =j!\prod_{i=0}^{j-1}(\nu(H)-i).
\]
Here $\nu$ ranges over all weights and only $j$ is required
to be nonnegative. The scalar is a unit. For a vector with
largest nonzero $E$-power $j$, subtract its uniquely determined
$F^j$-term and induct. The same computation proves directness.
This decomposition is exact on short exact sequences by
projecting a lift to its primitive summand. The projections
commute with base change, since the displayed scalars stay units.

Localize at $F$ and use powers with exponents in $a+\Z$.
The action is given by the finite formula
\[
       xF^r=\sum_{k\geq0}(-1)^k \binom{r}{k}
             F^{r-k}(\operatorname{ad}F)^k(x).
\]
The relations, and addition of successive twists, follow as
polynomial identities from nonnegative integral powers.
On $p\in P_\nu$, putting $b=\nu(H)$, we have
$EF^rp=r(b-r+1)F^{r-1}p$. Thus the $E$-locally nilpotent
part consists exactly of the strings $F^{b+1+j}P_\nu$,
$j\geq0$. All coefficients below the new starting point
are units. Local nilpotence of $\operatorname{ad}E$ makes
this part a submodule. Its construction is exact and commutes
with the indicated base changes. The new primitive label is
$-b-2$, so the inverse twist in $-a+\Z$ restores each original
string inside the localization.

On the simple-root Verma string the $E$-primitive generators
are $v$ and $fv$. Their transformed strings start at
$F^{a+1}v$ and $F^a f v$, respectively. Since $eF^a f v=0$
and $fF^a f v=F^{a+1}v$, the two strings constitute the
single $f$-string generated by \eqref{eq:oddtop}. All other
positive simple generators supercommute with $f$. The weight
of \eqref{eq:oddtop} is $\lambda-(2a+1)\alpha$, as asserted.

For the full Verma, let $U_{\rm out}$ denote the enveloping
algebra of the opposite nilradical for the simple-root Levi.
By PBW the module is $U_{\rm out}$ tensored with the
simple-root string. The first factor is stable under the
adjoint even triple and locally finite for it. Twisted
localization of this tensor product identifies with
$U_{\rm out}$ tensored with the twisted localization of the
string. Indeed moving the formal powers past outside words
uses the preceding finite formula, with inverse given by the
opposite twist. The $E$-locally nilpotent part is obtained
by retaining the indicated half-strings in the second factor.
The two raising actions commute, and on any finite sum of
tensors the first has a common nilpotence bound. The binomial
formula, also applied to their difference, proves the assertion
in both directions. This gives the required PBW basis of the
new Verma. A flag follows by exactness, and the inverse
construction gives essential surjectivity.
\end{proof}

\begin{cor}[Transport of an arrow]\label{cor:oddarrow}
Let a map of standards send $v_w$ to $u v_z$. Set
$a=\lambda_z(H)$ and $b=\lambda_w(H)$, using unshifted
weights. With the new generators of \eqref{eq:oddtop} the
transformed negative word is
\begin{equation}\label{eq:oddword}
             F^b f u f F^{-a-1}
        =\sum_{k\geq0}\binom{b}{k}
           (\operatorname{ad}F)^k(fuf)F^{b-a-1-k}.
\end{equation}
Here parities of the highest lines are chosen so that the
map is even. The same rule on residual arrows transports
the associated classes of extensions killed by a wall
parameter.
\end{cor}
\begin{proof}
The image of the new generator is $F^b f u v_z$, since
$b-a$ is integral. The inverse to the formal generator
change $F^a f$ is $fF^{-a-1}$. Expansion proves the formula.
The resulting word belongs to the unlocalized negative
enveloping algebra by the Verma basis just proved.
In a PBW ordering with $f,F$ last, the terms with negative
$F$-powers cancel. Applying the inverse change returns $u$.

For the last assertion let $l$ be a regular parameter and
$\phi$ an arrow modulo $l$. Represent its class by
$\{(x,y)\in\Delta_w\oplus\Delta_z:y\bmod l=\phi(x\bmod l)\}$,
with the inclusion $y\mapsto(0,ly)$. Exactness and
compatibility with reduction transport this kernel and the
inclusion to the identical construction with the transformed
arrow. When the whole line of the crossed simple root misses the
integral system, the corresponding identification of the
based data is that of \cite[Lemma~4.5.2]{GK}. When only
the half root is absent, the double changes sign as well.
The corresponding change of base on the primed side is
explained in Remark~\ref{rem:halfbase}.
\end{proof}

\section{Uniqueness of reachable lifts in finite and affine type}
\label{sec:liftgeneral}
Let the ambient algebra be indecomposable of type (Fin) or (Aff)
in its full Cartan realization. Put \(\xi=\lambda+\rho\),
\(S=\Delta_\xi\). In affine type put \(K=(\xi,\delta)\ne0\),
where \(\delta\) is the primitive positive imaginary root.
Write \(c\) for reduction of the root span modulo \(\C\delta\)
in affine type and for the identity in finite type. No additional
radical of the finite form is factored out. Write \(S_i\) for
the indecomposable orthogonal components of \(S\) and
\(V_i=\C c(S_i)\). The sets \(c(S_i)\) are finite and there
are finitely many components \cite[\S\S B.4, B.6.5]{GK}.

\begin{lem}\label{lem:directproj}
The sum of the subspaces \(V_i\) is direct.
\end{lem}
\begin{proof}
First the radical of each \(V_i\) is spanned by averages of
mutually orthogonal isotropic roots in \(c(S_i)\).
To prove this, fix \(T=c(S_i)\) and \(V=\C T\). The reflection
group \(W\) of the anisotropic members of \(T\) permutes the
finite spanning set \(T\), hence is finite on \(V\).
For nonorthogonal isotropic \(\beta,\gamma\in T\), one of
\(\beta\pm\gamma\) is an anisotropic member of \(T\).
Both assertions follow by lifting the roots and using
\cite[\S4.1.1(b),(c)]{GK}. The new root in the second
assertion pairs nontrivially with \(\beta\).

Let \(P=|W|^{-1}\sum_{w\in W}w\), and let \(E\) be the span of
the anisotropic roots of \(T\). Then
\(\ker P=E\) and \(\operatorname{im}P=E^\perp\) inside \(V\).
Indeed \(P\) kills each reflecting root and \(v-Pv\in E\).
Thus \(E\) is nondegenerate. The image is spanned by the
vectors \(P\beta\) for isotropic \(\beta\).
If \(P\beta\ne\pm P\gamma\), then
\((\beta,w\gamma)=0\) for all \(w\), by the preceding root
property. Hence these projected vectors are orthogonal unless
equal up to sign. The radical is therefore spanned by the
nonzero \(r=P\beta\) with \((r,r)=0\).

Decompose \(E=\bigoplus_j E_j\) by the connected components of
the nonorthogonality graph on anisotropic roots. The summands
are mutually orthogonal and nondegenerate. On the real root
span of each \(E_j\) the form is a nonzero scalar multiple of
a positive definite form. In fact average a real inner product
over \(W\). The two pairings against any reflecting root are
proportional since the reflection fixes its hyperplane and
negates the root. Their factors agree along nonorthogonal
pairs by symmetry. The real root span is preserved since the
root pairings with anisotropic coroots are integral.

For the specified \(r\), write \(\beta=r+\sum_j x_j\) with
\(x_j\in E_j\) real, discarding zero terms. These vary independently
in their finite orbits under the corresponding reflection groups,
each orbit having mean zero. If there are no terms we are done.
There cannot be just one, since \(\sum_j(x_j,x_j)=0\). Change
exactly two orbit points, in positions \(i,j\), to obtain
\(\gamma\in W\beta\). The sum \(\beta+\gamma\) has nonzero
projection \(2r\) and the difference has two nonzero components
in \(E\). Neither can be an anisotropic root. Thus
\((\beta,\gamma)=0\), so the two squared differences add to zero.
This works from every point of the product orbit. Consequently
the squared distance between distinct points of each orbit is
constant, nonzero, and opposite to that in every other orbit.
There are exactly two orbits. For an orbit of size \(s\) and
squared distance \(a\), averaging the squared distances from
one point gives \(2(x_j,x_j)=(1-1/s)a\). The two sizes are
therefore equal. Pair the points of the two orbits by any
bijection. Adding each pair to \(r\) gives mutually orthogonal
isotropic roots whose average is \(r\), as desired.

No isotropic projections from different components coincide
up to sign. Otherwise each lift would be orthogonal to its
entire component and so would form an isolated pair of opposite
roots. Such a pair must already occur in the initial set of
\cite[\S4.1.1]{GK}, since each nontrivial closure step links
the new root to an old one by a nonzero pairing. Both lifts
are therefore orthogonal to \(\xi\). After a choice of sign
their difference in affine type is a multiple of \(\delta\),
which vanishes since \(K\ne0\). In finite type equality
already holds before projection. Both contradict distinctness.

Now a relation \(\sum_i v_i=0\), \(v_i\in V_i\), puts each
\(v_i\) in the radical of \(V_i\) by orthogonality. Use one
average for each distinct generating vector \(P\beta\) up to
sign. The roots in these averages are mutually orthogonal
also across different averages, by the argument with
\((\beta,w\gamma)\). Combine repeated projections up to sign
within each component. The remaining projections are linearly
independent by \cite[Corollary~B.4.2]{GK}, applied to lifts in
the ambient real root system. Thus each \(v_i=0\).
\end{proof}

\begin{lem}[The needed statement about doubles]\label{lem:missinghalf}
If \(2a\in S\) and \(a\) is an ambient real root absent from
\(S\), then \(\langle\xi,(2a)^\vee\rangle\notin\Z\).
\end{lem}
\begin{proof}
Normalize \((a,a)=2\). Then every root has square in \(2\Z\)
by the finite and affine root lists for a multipliable odd
root, as used in \cite[proof of Corollary~4.1.6]{GK}.
Thus \((\xi,S)\subset\Z\) by the initial tests and closure
under integral linear combinations. The root \(2a\) cannot
belong to the initial set with its doubles. By
\cite[Lemma~4.1.4(iii)]{GK} it pairs nontrivially with an
isotropic \(b\in S\). Apply \cite[Lemma~4.1.5]{GK} to the
\emph{ambient} system. After a choice of sign,
\((a,b)=-2\) and \(a+b\) is an even root of square \(-2\)
with no half root. If \(\langle\xi,(2a)^\vee\rangle\)
were integral, then \((\xi,a)\in2\Z\) and hence
\((\xi,a+b)\in\Z\). Thus \(a+b\) would be initial and its
isotropic closure with \(b\) would give \(a\), a contradiction.
\end{proof}

\begin{remark}[The use of halves in the affine classification]
\label{rem:applift}
One can also justify the exclusion of a projected \(C(1|1)\)
inside \(BC(m|n)\) in \cite[\S B.13.1]{GK} at nonzero shifted
level without the converse in Corollary~4.1.6 there.
Suppose a component has projections
\(\pm 2e,\pm 2f,\pm e\pm f\), where
\(e\perp f\) and \(e^2=-f^2\ne0\). Both anisotropic directions
must occur among its initial roots. Assume, for instance, that
\(2f\) is initially absent.

Choose an initially tied root \(b\) projecting to \(e+f\)
after changes of signs. Such a root exists since generating
an isotropic root requires a previous one in the same component.
Let \(H\) be generated by the initial reflections of direction
\(2e\). All initially tied lines in this component belong to
\(\pm Hb\). Indeed equal projections of tied roots force equal
lifts since \(K\ne0\). For different projections orient the
roots with the same \(f\)-coefficient. Either their difference
or their sum is a real root in the component. It has zero
pairing with \(\xi\) and has no ambient half by
Lemma~\ref{lem:missinghalf}, since neither half projection is
present. It is therefore initial, necessarily their difference,
and reflects one into the other.

The initial anisotropic roots in this component together with
\(\pm Hb\) already form a closed set. The anisotropic part is
reflection stable by the integral tests. If nonempty, choose
one initial root \(a\) of projection \(2e\). All such initial
roots are \(a+s\delta\) with indices forming a subgroup of
\(\Z\). Indeed the indices contain zero and are closed under
\((s,t)\mapsto 2s-t\) by reflection. Two indices at minimal
positive distance generate an entire arithmetic progression
by successive reflections, and no further index is possible
by minimality. Thus \(Hb\) consists of roots of the form
\(b+s\delta\) or \(b-a+s\delta\) with indices in that subgroup,
by the reflection formula. Two nonorthogonal roots of \(Hb\)
therefore differ up to sign by an initial root. For a pair
consisting of an isotropic root and an initial axis the
isotropic rule is realized by reflection, since the coroot
value is \(\pm1\). In both cases the ambient rule permits
only this choice. There are no doubles to add. This proves
closure, contradicting the presence of the \(2f\)-direction.

In the projected \(BC\) case, by \cite[\S\S B.9.5, B.13.1]{GK}
one of the two doubled directions has an ambient half for
every allowed mode. It cannot be initial in the proposed
component. This gives the required exclusion.
\end{remark}

\begin{theorem}\label{thm:reachgeneral}
Assume the realization \(\psi\) of \cite[\S\S4.2.2--4.3]{GK},
with the stated exclusion of an \(A(1|1)^{(2)}\) component
in ambient type \(A(2m-1|2n-1)^{(2)}\). On displacements
from a fixed top by active real steps, \(\psi\) is injective.
It identifies the two directed graphs with labeled edges,
including their reachability intervals. The graph is the
Cartesian product of the component graphs.
\end{theorem}
\begin{proof}
Use indivisible real directions with the determinant parity
convention. Every step preserves the integral system
by \cite[Lemma~4.6.3]{GK}. At matched displacements all
pairings with corresponding roots agree by (4.6) of
\cite{GK} and isometry. Positivity and parity agree by
\cite[\S\S4.2.2, 4.2.5]{GK}. If an odd anisotropic root
occurs then so does its double. A primed indivisible even
root whose ambient image has an absent half cannot be active
by Lemma~\ref{lem:missinghalf}, since root-lattice shifts
change an even coroot label by integers. Thus every path
lifts and every primed path projects. In the primed
realization different components have independent displacements
and their steps do not change each other's pairings.

Let \(d_i\) be the image of the displacement in component
\(i\). An active reflection and subtraction of a tied isotropic
root both preserve the shifted square. Orthogonality therefore
gives \(2(\xi,d_i)=(d_i,d_i)\) separately for each \(i\).
If \(\sum_i d_i=\sum_i\widetilde d_i\), Lemma~\ref{lem:directproj}
gives \(c(d_i)=c(\widetilde d_i)\) separately. In affine type
write the difference as \(t_i\delta\). Subtracting the two
square identities gives \(2t_iK=0\), so the images agree in
both types. Componentwise injectivity is precisely
\cite[\S4.2.2(c)]{GK}. This proves uniqueness and all the
graph assertions.
\end{proof}

By \cite[\S4.2.7]{GK} each primed affine null root maps to
a positive multiple of \(\delta\), so the primed weight is
also noncritical. The support statement of
\cite[Proposition~4.6.2]{GK} places both the normalized
simple character and the Verma multiplicities on reachable
labels. In particular each coefficient of the pushed-forward
normalized character has at most one nonzero summand. This
does not assert injectivity on the entire lattice, which
fails in \cite[Example~4.2.3]{GK}, or equality of the two
multiplicity functions.

\begin{remark}[Changing the base at a missing half]\label{rem:halfbase}
If an ambient simple odd anisotropic root \(a\notin S\) has
\(2a\in S\), then \(2a\) is indecomposable in \(S^+\). Indeed
every summand of an ambient positive decomposition must lie on
the simple line. Thus its primed preimage is simple even.
Lemma~\ref{lem:missinghalf} gives the nonintegral even
reflection on that side. The ambient reflection is also
regular since the shifted odd label cannot be an odd integer.
In using the change of labels of \cite[\S4.5.2]{GK} in this
situation, one must therefore reflect on both sides. The
linear identifications are intertwined because the reflections
in \(a\) and \(2a\) coincide. In particular a procedure which
only crosses simple lines disjoint from \(S\) never encounters
this issue.
\end{remark}

\section{Finite integral systems}
\label{sec:finite}

The condition that a finite integral system be the entire real
root system of a face can be relaxed.  We use the full Cartan
realization throughout.  A finite-dimensional highest weight
problem below means a problem for a finite-dimensional algebra,
with no dimension bound on its highest weight modules.

\begin{theorem}[Reduction to finite type]\label{thm:finiteface}
Let $\g$ have finite rank and let $\lambda$ be noncritical.
If $S=\Delta_{\lambda+\rho}$ is finite, there is a sequence
of external changes after which $S$ lies in a finite standard
Levi. The character comparison for $\lambda$ is equivalent to
the character comparison for the restricted weight of this
Levi, whose integral system is the transported $S$.
The Levi can have additional, nonintegral roots.
\end{theorem}

\begin{proof}
Work one indecomposable summand at a time. By
\cite[\S3.1]{GK}, an infinite-dimensional summand is
anisotropic or affine. We construct a real linear functional
$b$ on the real root lattice space satisfying
\[
 b(S)=0,\qquad b(\gamma)>0\quad(\gamma\in\Delta^+_{\rm im}),
 \qquad \#\{\alpha\in\Delta^+_{\rm re}: b(\alpha)\le0\}<\infty .
\]
For a finite-dimensional summand one can take $b=0$.

In the anisotropic case put $V=\operatorname{span}_{\mathbb R}S$.
The group $W_S$ generated by the reflections in $S$ acts on
$V$ through a finite group, since it permutes the finite spanning
set. Average a positive definite inner product on $V$ over
this image to obtain $C$. For each $\alpha\in S$, the kernels
on $V$ of $C(\alpha,-)$ and $(\alpha,-)$ coincide, as each
is the fixed hyperplane of the same reflection. Thus the
original form on $V$ is nondegenerate, after a common
normalization to a real form. The reflection group fixes
$V^\perp$ pointwise and is therefore finite on the entire
root space as well. Average the height functional over $W_S$.
It vanishes on $S$ by invariance. Each group element preserves
positive imaginary roots and reverses only finitely many
positive real roots, proving the other two properties.

For the affine case we first prove
\begin{equation}\label{eq:finitedelta}
 \delta\notin\operatorname{span}_{\C}S .
\end{equation}
Write $\operatorname{cl}$ for projection modulo $\C\delta$.
The orthogonal components of $S$ are finite root systems in
their full realizations, by \cite[\S4.2.2 and Appendix~B]{GK}.
The exceptional infinite component cannot occur. On the
span of each component the form is nondegenerate except in
the equal-rank difference systems, including the isolated
isotropic pair. In such a system with $r$ coordinates of each
parity the radical is the line generated by
\[
       \beta_1+\cdots+\beta_r,\qquad
       \beta_i=\eps_i-d_i ,
\]
using the coordinate description of that component. This
follows by restricting the diagonal form with signs $+,-$
to the coordinate-sum-zero hyperplane. Collect the displayed
$\beta_i$ over all degenerate components. They are pairwise
orthogonal isotropic roots.

Their projections are distinct up to sign. Within one component
with $r\ge3$ this follows because $\beta_i\pm\beta_j$ is
not in its radical. For $r=2$, equality up to sign would kill
the radical under $\operatorname{cl}$, so the projected root set
would be $\Delta(\mathfrak{psl}(2|2))$. By
\cite[Proposition~B.6.7(ii)]{GK} an integral component with
this projection is infinite. Across components, a root from a
component with $r\ge2$ pairs nontrivially with another root
of that component, so cannot agree modulo $\delta$, up to sign,
with a root from a different component. Finally an isolated
isotropic pair must be initial, since any closure operation
creating a new isotropic line connects it to a nonorthogonal
member. Two such pairs with equal projections up to sign
would therefore force $(\lambda+\rho,\delta)=0$.

By \cite[Corollary~B.4.2]{GK} the collected projections are
linearly independent. If $\delta$ were a sum of vectors from
the component spans, its orthogonality to every component
would put each summand in that component's radical.
Projection would give a relation between the collected
vectors, a contradiction. This proves \eqref{eq:finitedelta}.
Choose $b(S)=0$ and $b(\delta)=1$. Finiteness of the set of
real roots modulo $\Z\delta$ gives the remaining properties.
Indeed on each such string the indices of positive roots are
bounded below.

As long as a positive real root has negative value, some
simple root has negative value. It is external. At an
isotropic simple root change the base by an odd reflection.
At an anisotropic simple root $\alpha$ replace the shifted
weight by its reflection, $S$ by $s_\alpha S$ and $b$ by
$b\circ s_\alpha$. In both cases the number of negative
values on positive real roots decreases, since only the
simple line changes sign. Strict positivity on the positive
imaginary roots persists. At termination the zero simple
roots define a Levi containing the transported $S$. Its
roots are the zero roots, a finite set of real roots.

For clarity, at this last base the Levi and ambient Weyl
shifts agree on the Levi simple coroots. All initial roots
lie in the Levi, and closure there gives the same system
since the entire root spaces on the face coincide. In
particular the primed based data are unchanged. One can
see equality of the two normalized simple characters directly.
The face of the Verma module is the Levi Verma, and the
contravariant form restricts to its normalized form. Thus the
simple quotient on the face is the Levi simple. Restricting
the normalized character to this face also restricts the
Verma denominator to the Levi denominator. All terms of the
ambient normalized character already lie on this face by the
noncritical support statement of
\cite[Proposition~4.6.2 and Lemma~4.6.3]{GK}.
External changes preserve the comparison in both directions
by the odd change of highest vector and the nonintegral
Enright equivalence of \cite{GS}, with the integral roots
identified as in \cite[Lemma~4.5.2]{GK}. Here the whole
crossed line is disjoint from \(S\), so the exceptional
situation of Remark~\ref{rem:halfbase} does not arise.
\end{proof}

\subsection*{The typical finite-dimensional comparison}

Call a shifted label $y$ typical if $(y,\beta)\ne0$ for every
isotropic real root, and strongly typical if this holds for
every odd root. In this subsection write $M[y]$ and $L[y]$
for modules with highest weight $y-\rho$. Parity shifts are
identified in multiplicities.

\begin{prop}\label{prop:finitetypical}
For a finite-dimensional symmetrizable contragredient
superalgebra and any typical shifted label $y$, the Verma
multiplicities on its integral Weyl orbit agree with their
primed multiplicities. In particular the character identity
holds, even when several odd anisotropic roots pair to zero.
\end{prop}

\begin{proof}
For strongly typical labels we use the ordinary
Kazhdan--Lusztig formula in
\cite[\S5.2 and Proposition~5.4.2]{FGG}. Its integral Weyl
group is defined by integral \emph{unshifted} even coroot
values. This is the reflection group of $S$. Indeed on an
even root $\gamma$ the value $\rho(\gamma^\vee)$ is integral
unless $\gamma=2\alpha$ with $\alpha$ odd, when it is
half-integral. To verify the congruences, move the even root
by the even Weyl group to a principal root. On a base where
that root or its half is simple the values are $1$ and $1/2$,
respectively. Odd changes of base alter the Weyl vector by
a root, and reflections in principal roots change it by a
root-lattice element. All these changes have integral values
on even coroots. In the doubled case integrality of the
unshifted value thus requires the shifted label of $\alpha$
to be odd. There are no isotropic initial roots, and these
anisotropic conditions are reflection stable. The positive
reflections and the stabilizer of the shifted label match on
the two sides. The primed factors are ordinary or of type
$\osp(1|2s)$, with strongly typical labels since any odd root
present there has odd shifted label. Thus the same ordinary
formula gives the two multiplicity matrices.

To make the choice of orbit representative explicit, write
\(W_I\) for this finite integral Weyl group with its induced
positive system and let \(w_0\) be its longest element.
Choose the minimal weight \(\mu\) in the shifted orbit of
\(y-\rho\) and set \(\nu=w_0\cdot\mu\). Such a choice is
obtained by reflecting positive integral labels down to the
antidominant chamber. Strong typicality persists because the
even Weyl group permutes the odd roots. This is the hypothesis
of \cite[Proposition~5.4.2]{FGG}. Its formula expands
\(L(w\cdot\nu)\) in the Vermas \(M(x\cdot\nu)\) for
\(w,x\in W_I\). At singular weights one groups coinciding
labels by the common stabilizer. The choices of minimal and
maximal label, the Coxeter generators and the stabilizer
correspond on both sides. Equality of the inverse rows on
the orbit therefore gives equality of ordinary multiplicities
by triangular inversion. Ordinary summands throughout use
the ordinary character formula.

It remains to treat a typical label vanishing on an odd
anisotropic root. By the finite root lists this can happen
only for $B(m|n)=\osp(2m+1|2n)$, allowing $m=0$, or $G(3)$.
Take the distinguished positive system with the symplectic
coordinates first in type $B$, and with positive odd roots
$d,d\pm\eps_i$ in $G(3)$, where $2d$ is the positive root
of the $\mathfrak{sl}_2$ summand. This is harmless since all
odd changes of base are external at a typical weight, and
one can relabel the even positive system by its Weyl group.

Write $d_1,\ldots,d_n$ for the symplectic coordinates in
type $B$ and use just $d_1=d$ in $G(3)$. Let $I$ index the
integer coefficients of $y$ on these coordinates, in their
original order, and put $r=|I|$. In type $G(3)$ we have
$r=1$. At least one coefficient in $I$ is zero. The roots
of $S$ involving $I$ are precisely $\pm d_i\pm d_j$ with
$i\ne j$ in $I$, since the odd short roots require odd
doubled coefficients. Thus
\[
       W_S=W(D_r)\times H ,
\]
where $H$ acts only on the remaining coordinates and $D_1$
denotes the empty root system. We compare all labels in
the orbit at once. Choose the representative $y$ with its
$I$-list $y_I$ decreasing weakly and nonnegative. The zero
coordinate allows adjustment of the parity of sign changes.

Choose strictly decreasing positive integers
$u=(u_1,\ldots,u_r)$ and set $x_I=y_I+u$, $x_{I^c}=y_{I^c}$.
Take the entries sufficiently large to avoid every new
isotropic equality. In $G(3)$ take $u_1$ even. Now $x$ is
strongly typical with the same integral system and is regular
on $D_r$. We make no regularity assumption on $H$.

We need a finite-dimensional simple module $E$ with highest
weight $\sum_{j=1}^r u_j d_j$, where the indices here are
the \emph{first} $r$ symplectic positions, irrespective of
$I$. In type $B$ it is obtained from the natural module.
The ordinary antisymmetrization of the tensor of the first
$j$ positive symplectic weight vectors is a highest vector
of weight $d_1+\cdots+d_j$. The positive differences act by
replacing a letter with an earlier one, and the other positive
root operators kill every selected letter. Tensor these
vectors with multiplicities $u_j-u_{j+1}$, putting
$u_{r+1}=0$, and take the simple quotient of the cyclic
module. For $G(3)$ use a tensor power of the adjoint highest
vector of weight $2d$.

For every weight $\eta$ of $E$ its symplectic coefficient
list $\eta_d$ consists of integers and satisfies the Euclidean
bound
\begin{equation}\label{eq:shortnorm}
            \|\eta_d\|\le\|u\|.
\end{equation}
At equality this list is a signed permutation of $(u,0)$,
the other coefficients vanish, and the weight has multiplicity
one. Indeed by even Weyl symmetry sort the absolute values
to a nonnegative decreasing list $a$. The projection of each
positive root to these coordinates is a nonnegative combination
of $d_i-d_{i+1}$ and $d_n$. Hence each initial sum of $a$
is bounded by the corresponding sum for $U=(u,0)$.
Summation by parts gives $a\cdot a\le a\cdot U$, proving
the bound and forcing $a=U$ at equality. At the highest
symplectic list only negative roots with zero symplectic
projection can have been applied. They belong to the other
even summand, which acts trivially on the highest line by
finite-dimensionality and its zero highest weight.

Let $T$ be tensoring with $E$ followed by projection onto
the generalized central character of $M[y]$. This is exact.
For $w\in W(D_r)$ and $h\in H$ we claim
\begin{equation}\label{eq:shorttranslate}
                   T M[whx]=M[why]
\end{equation}
up to parity. The tensor identity and a weight flag of $E$
give Verma sections with shifted labels $whx+\eta$.
Since $y$ is typical, its central character consists of its
full even Weyl orbit in shifted coordinates
\cite[\S5.3]{FGG}. In that orbit the integer symplectic
positions of $whx+\eta$ are still exactly $I$, so their
list $z$ must be a signed permutation of $y_I$. By the
rearrangement inequality,
\[
       \|z-wx_I\|^2\ge \|y_I-x_I\|^2=\|u\|^2 .
\]
Equality forces $z=wy_I$, because $x_I$ is strictly decreasing
and positive. By \eqref{eq:shortnorm} equality is necessary,
and every remaining displacement is zero. Conversely the
resulting weight $-wu$ on $I$ occurs once by even Weyl
symmetry. This proves \eqref{eq:shorttranslate}.

The image $T L[whx]$ is either zero or $L[why]$. Indeed it
is a quotient of $M[why]$ and is contravariantly self-dual.
For the latter assertion the product of the two nondegenerate
contravariant forms is contravariant for the tensor action.
The two Koszul signs agree on paired homogeneous vectors.
Projection preserves nondegeneracy since different generalized
central characters are orthogonal. Equivalently the restricted
contravariant dual fixes simple highest weight modules and
therefore preserves each generalized central character.
Thus a nonzero image also embeds in the dual Verma, and
the resulting nonzero map from the Verma to its dual has
simple image by uniqueness of the normalized form.

For the primed problem the same translation is available on
the ordinary $D_r$ factor alone. For $r\ge2$ take the
finite-dimensional simple module of highest weight
$-w_0u$ with $w_0$ the longest element of $W(D_r)$, and
project to the corresponding central character of $y_I$.
Its weights have norm at most $\|u\|$, and the extremal
weights $-wu$ occur once. The preceding distance argument
and self-duality give the same two conclusions. For $r=1$
the primed translation is the identity. All other factors
and their labels are unchanged.

Finally, fix the outside label $hx$, counting identical labels
only once. Let $J$ be the stabilizer of $y_I$ in $W(D_r)$.
In each right coset $wJ$ let $v$ be the longest element.
The regular ordinary Kazhdan--Lusztig multiplicity matrix
on the $D_r$ factor has
\[
              [M[whx]:L[vhx]]>0
                  \qquad (w\in vJ),
\]
and $M[vhx]$ contains no other simple with the same translated
label. These facts follow from $w\le v$ in Bruhat order,
the ordinary Verma embeddings in a regular integral block,
and triangularity. They apply here because the strongly
typical comparison at $x$ gives the product matrix, including
the possibly singular outside factor. By exactness and
\eqref{eq:shorttranslate}, $L[vhx]$ must survive to supply
the head label of $M[vhy]$. That label occurs once in each
$M[why]$ for $w\in vJ$, forcing every other member of
the coset to vanish under translation. The identical argument
applies on the primed side. The two multiplicity matrices
at $y$ are therefore obtained by keeping the same columns
of the equal matrices at $x$ and one row per translated
label. Triangular inversion gives the claimed character
identity.
\end{proof}

\begin{cor}\label{cor:finitetypical}
In finite rank the noncritical character identity holds
whenever $S$ is finite and contains no isotropic root.
This includes every finite integral system in an anisotropic
symmetrizable Kac--Moody superalgebra.
\end{cor}
\begin{proof}
Apply Theorem~\ref{thm:finiteface}. The resulting finite
problem is typical, since any isotropic root orthogonal to
the shifted weight would be initial. Apply
Proposition~\ref{prop:finitetypical} to the finite factors.
\end{proof}

\section{Two coordinate sets seen in different Levi subalgebras}
\label{sec:product}

We derive a product identity from two relative determinant sums.
Two orthogonal sets of integral roots may fail to be a single
standard Levi. In the orthosymplectic case we can put each set
last in a different order. The two orders provide different
information about the same multiplicity matrix.

\subsection{The relative determinant}

Write \(P=e^{-\lambda}\ch M(\lambda)\) and use a subscript
\(I\) for a standard Levi with the full Cartan. We work in
finite type. For an indivisible positive real root \(\gamma\)
of nonzero square put \(m_\gamma=2(\xi,\gamma)/(\gamma,\gamma)\).
For all indivisible positive roots put
\[
 b_\gamma(\xi)=
 \begin{cases}
 X^{m_\gamma\gamma}&
   \text{if }m_\gamma\in\Z_{>0}
   \text{ and is odd when }2\gamma\text{ is a root},\\
 X^\gamma/(1+X^\gamma)&
   \text{if }(\gamma,\gamma)=(\xi,\gamma)=0,\\
 0&\text{otherwise}.
 \end{cases}
\]
The first line applies only to nonisotropic roots.
Write \(B_{\rm out}(\xi)\) for the sum outside \(I\).
Let \(\mathcal P_I\) be parabolic induction with trivial
positive nilradical action. Put \(Y_\lambda=\mathcal P_I L_I(\lambda)\).

\begin{lem}[Relative sum]\label{le:rel}
Under deformation along a generic line annihilating the derived
Cartan of the Levi, the Jantzen submodules of \(Y_\lambda\) satisfy
\begin{equation}\label{eq:rel}
 \frac{\sum_{i>0}\ch J^iY_\lambda}{e^\lambda P}
  =\sum_\eta [X^\eta]F_I(\lambda)\,X^\eta B_{\rm out}(\xi-\eta).
\end{equation}
Here the first submodule is the maximal proper submodule.
\end{lem}
\begin{proof}
Write \(U^\vee\) for weightwise contravariant duality. The
identity on a Levi module \(U\) gives a natural transformation
of exact covariant functors
\[
 D(U)\colon \mathcal P_I U\longrightarrow
                   (\mathcal P_I(U^\vee))^\vee .
\]
Indeed the positive nilradical kills the dual inducing space
by the grading giving omitted simple roots degree one.
PBW gives equal weight ranks on the two sides.

First allow all highest weight parameters to vary. Compose
\(D(M_I(\lambda))\) with the dual of the induced Levi
Shapovalov map. The result is the ambient Shapovalov map by
its top value. Weightwise the determinant of the second map
uses the Levi determinants convolved with the coefficients
of \(P/P_I\). By the determinant formula
\cite[\S\S3.1--3.4]{G} this removes exactly the internal
factors of the ambient determinant. For an isotropic root
the exponent series of the vanishing factor is
\(P X^\gamma/(1+X^\gamma)\), since one odd generator is
omitted. For a multipliable root the even powers cancel,
leaving the odd values of \(m_\gamma\). This division precedes
restriction to the central line. Each exterior root restricts
nontrivially to the space of central variations by independence
of the simple roots in the full realization. Choose a line
transverse to all exterior factors through the given weight.
The determinant orders of \(D(M_I(\lambda))\) on it have
generating series \(P B_{\rm out}(\xi)\).

All terms of a Levi composition series extend along this line
by the same central translation. Naturality gives a block
triangular matrix with the maps on the simple subquotients on
its diagonal. Each diagonal block is square and generically
invertible. For a simple top the map is the contravariant
form, using the normalized self-duality of the top. Its radical
misses the generating line and contains every proper submodule
by contravariance and cyclicity. A Smith exponent \(r\)
contributes once to each of the first \(r\) positive
filtration terms. Thus, writing \(O_\omega\) for the left
side of \eqref{eq:rel} at \(\omega\), we obtain
\[
 B_{\rm out}(\xi)=\sum_\omega
 [M_I(\lambda):L_I(\omega)] X^{\lambda-\omega}O_\omega .
\]
The inverse row is the expansion of \(L_I(\lambda)\) in Levi
Vermas with the same weight shifts. This proves \eqref{eq:rel}.
The inversion is finite in each height, including when the
inverse row is infinite.
\end{proof}

\subsection{Separate faces}

In \(\osp(2m+\epsilon|2n)\), \(\epsilon=0,1\), take mutually
orthogonal symbols \(e_i,d_j\) of squares \(1,-1\), respectively.
A signed order makes positive the differences from earlier
to later, sums of distinct symbols, \(2d_j\), and, for
\(\epsilon=1\), single symbols. A final list with \(r\)
orthogonal and \(s\) symplectic symbols gives the Levi roots
of \(\osp(2r+\epsilon|2s)\), retaining unused Cartan directions.
Indeed a functional can take value zero on the final list and
strictly decreasing positive values on the earlier list.

\begin{prop}[Two separate exposures]\label{pr:two}
Partition the symbols into \(U,V\). Suppose no integral root
uses both sets. Let \(F_U,F_V\) be obtained by retaining each
list with its induced order and original shifted pairings,
each time with the same \(\epsilon\). Then \(F_\Sigma(\lambda)=F_U F_V\).
\end{prop}
\begin{proof}
To place either list last exchange adjacent symbols in different
lists. Use external even reflection with transported coordinate
names for equal parities and external odd reflection otherwise.
The internal orders and shifted pairings are unchanged in
those names. The same operations work at every label reached
by positive steps, by \cite[Lemma~4.6.3]{GK}. The internal
integral systems are exactly the parts of \(S\) on each list.
The initial tests coincide and the closure operations between
lists are trivial by orthogonality. Steps commute between
lists and have disjoint coordinate supports. Reachable labels
are pairs \((a,b)\) of shifted lists.

Place \(U\) last. Write \(Y(a,b)\) for the induced simple
\(U\)-top. Every Levi shift in \eqref{eq:rel} is a sum of
reachable \(U\)-steps by linkage and triangular inversion.
They leave all exterior active roots, precisely those in
\(V\), unchanged. The Weyl shifts agree on the face.
Write \(B_V(b)=\sum_{c<b}s(b,c)X^{b-c}\) in the reachable
order on \(V\). A term \(X^{j\gamma}\) in an isotropic
expansion uses successive allowed steps since \(\gamma^2=0\).
By PBW, \(\ch Y(a,b)=e^{\lambda(a,b)}P F_U(a)\), so
\eqref{eq:rel} gives
\begin{equation}\label{eq:twoJ}
 \sum_{i>0}\ch J^iY(a,b)=\sum_{c<b}s(b,c)\ch Y(a,c).
\end{equation}
Every simple factor of \(Y(a,b)\) has first entry \(a\).
Indeed fix a target \((a',b')\) with \(a'\ne a\). A contribution
must occur in \(J^1\) since the head is simple. On the right
each \(c\) above or equal to \(b'\) has smaller \(V\)-height
down to \(b'\). The remaining terms cannot contribute by linkage.
Induction starting with \(b=b'\) gives zero on the right. All
multiplicities on the left are nonnegative. This proves the
assertion even when some \(s(b,c)\) are negative.

For first entry \(a\), induction of a composition series of
the \(U\)-Verma shows that the multiplicity is
\([M(a,b):L(a,b')]\), since all other induced tops have lower
first entry. Put \(V\) last by external exchanges. These
equivalences transport Verma and simple labels. The entire
difference to the target is now on the standard \(V\)-face.
Restriction to this face is exact and takes a Verma or simple
starting on the face to the corresponding Levi Verma or simple,
by restriction of the form. The other linked simples miss the
face by positivity and independence of the coordinate sets.
The desired multiplicity is \([M_V(b):L_V(b')]\).
Invert this expansion of \(\ch Y(a,b)\) in the second coordinate
and divide by \(e^{\lambda(a,b)}P\). This gives the product.
Undo the exchanges.
\end{proof}

\section{Finite classical superalgebras}\label{sec:classical}

A finite system is saturated if it consists of all roots in its
real span. In finite type choose a functional zero on that span
and nonzero on every other root. The negative count of
Theorem~\ref{thm:finiteface} makes a saturated integral system
a standard face. Its positive system, parities and shifted
pairings then agree with those of the primed algebra. Extra
Cartan directions do not affect the form on a Verma weight
space. Indeed commuting positive simple generators through a
negative word uses only simple brackets, Cartan entries and
highest values on the derived Cartan. Thus the normalized
simple characters agree. An external reflection in this
procedure crosses only a line missing the integral system.

\begin{theorem}\label{thm:classical}
Identity \eqref{eq:gk} holds for every highest weight in finite
types \(A,B,C,D\) in their full Cartan realizations.
\end{theorem}
\begin{proof}
In type \(A\) use shifted pairings \(a_i=(\xi,\eps_i)\)
in a general linear lift. Within a congruence class modulo
\(\Z\) every like-parity difference is initial. An opposite-parity
difference is initial exactly at a tie \(a_i=a_j\). One tie
and like-parity permutations give all mixed differences in
the class. Without a tie the two lists stay separate. This
gives disjoint complete difference systems. Their union is
saturated since a vector in the span has coordinate sum zero
on each list. This retains the finite radical in equal ranks.

In the notation of Proposition~\ref{pr:two} partition the
symbols \(z\) by the unordered residue pair
\[
       \{a_z+\Z,-a_z+\Z\},\qquad a_z=(\xi,z).
\]
An initial two-symbol root requires equal residue pairs.
Singles and doubles do not join different sets. The union
of internal systems is closed under the required operations
since disjoint lists are orthogonal. Apply
Proposition~\ref{pr:two} successively. The primed system
also factors, with the original shifted pairings on each
list. It remains to treat one pair.

If its residues are distinct, sign the symbols so all \(a_z\)
are in \(c+\Z\), \(2c\notin\Z\). This just names the roots
without changing the positive system. Only differences can
be initial. The type \(A\) argument gives a saturated union
of difference systems. A sum, a single or a double has nonzero
total coordinate sum.

The remaining lists have all pairings in \(\Z\) or all in
\(\tfrac12+\Z\). If there is no isotropic tie, use
Proposition~\ref{prop:finitetypical}. Otherwise choose an
initial line \(e_i\pm d_j\). Every \(e_k\pm e_l\) and
\(d_k\pm d_l\) with distinct indices of the indicated species
is initial, by the common residue. Reflections in differences
permute the indices. If either species has at least two
indices, a simultaneous sign change of two of that species
is a product of the sum and difference reflections. Applied
to a tied root this changes the sign of just one of its two
symbols. We get every mixed line \(e_k\pm d_l\).
In type \(B\) this holds also with one symbol of each kind,
since all \(e_i\) are then initial.

The two mixed lines on each pair give \(2d_j\) by the
isotropic rule. In type \(B\), applying the rule to
\(e_i+d_j,e_i\) gives \(d_j\) as well. Hence we have the
entire root system. In the remaining case \(D(1|1)\),
an initial \(2d_1\) gives both mixed lines by reflection.
If it is absent and just one mixed line occurs, that line
is saturated. Two mixed lines give the full system.
This exhausts the lists.
\end{proof}

\begin{example}[Two self-opposite residue classes]\label{ex:self}
In \(\osp(5|4)\) take order \(e_1,d_1,e_2,d_2\) and pairings
\((1,1,\tfrac12,\tfrac12)\). Both \(e_i-d_i\) are initial.
The two integral components are full \(B(1|1)\)'s, while
\(e_1+e_2\) is exterior. Their union spans the Cartan dual,
so no proper standard face contains them simultaneously.
Equation \eqref{eq:twoJ} gives the product of the two
\(B(1|1)\) normalized characters. For instance the coefficient
at \(r(e_1-d_1)+s(e_2-d_2)\) is \((-1)^{r+s}\) for all
\(r,s\ge0\). On each simple isotropic face the negative
odd generator vanishes on the simple top, and the Verma
factor is \(1+X^{e_i-d_i}\).
\end{example}

\section{Finite exceptional systems containing an isotropic root}
\label{sec:exc}
Let \(S=\Delta_\xi\) be the closure of \cite[\S4.1.1]{GK}.
Call it saturated when \(S=\Delta\cap\C S\). Each root in a
list represents both signs. A subsystem on a list means all
ambient roots in its span. For the root lists see
\href{https://doi.org/10.1007/s00031-023-09814-3}{L.~Han,
Tables~3--5 and the accompanying descriptions}. We scale
the form separately for each type.

\begin{prop}\label{prop:exclist}
For \(D(2|1,a),G(3),F(4)\) every \(S\) containing an isotropic
root is saturated or is one of the following proper systems of
full rank, up to the ambient even Weyl group.
\begin{enumerate}
\item In \(G(3)\), the subsystem on \(d,e_1\) together with
the line \(e_2-e_3\).
\item In \(G(3)\), the seven lines
\(e_2,e_1-e_3,2d,d\pm e_1,d\pm e_3\).
\item In \(F(4)\), the subsystem on \(d,e_1,e_2+e_3\)
together with the line \(e_2-e_3\).
\item In \(F(4)\), the subsystem on \(d,e_1+e_2+e_3\)
together with the \(A_2\) of differences \(e_i-e_j\).
\end{enumerate}
In cases 1, 3 and 4 the two indicated systems are orthogonal
and separately saturated. Case 2 is indecomposable.
\end{prop}
\begin{proof}
An initial isotropic root exists since the other closure
operations cannot create the first one. Conjugate it to \(b\)
as specified below. This names the roots without imposing
an order on them. Every other initially tied line comes from
\(b\) by an initial anisotropic reflection. Indeed, choosing
signs, the difference of two such roots is an indivisible
even root and reflection in it interchanges them. The exception
is the pair \(d\pm e_i\) in \(G(3)\), when \((\xi,e_i)=0\)
and reflection in \(e_i\) works.

\paragraph{Type \(D(2|1,a)\).}
The three orthogonal coordinates \(e_i\) have nonzero squares
summing to zero. The roots are the axes \(2e_i\) and all sign
choices in \(b=e_1+e_2+e_3\). No integral axis gives just
\(b\). One axis gives the two signs at that position and the
axis, a saturated plane. Two axes produce all four isotropic
lines. Summing suitable representatives gives the third axis.

\paragraph{Type \(G(3)\).}
Use \(e_1+e_2+e_3=0\), \(e_i^2=2\),
\((e_i,e_j)=-1\) for \(i\ne j\), and \(d\) orthogonal to them
with \(d^2=-2\). The roots are \(e_i,e_i-e_j,d,2d\) and
\(d\pm e_i\), with \(d\) odd. Put \(b=d+e_1\) and
\(x_i=(\xi,e_i)\), so \((\xi,d)=-x_1\).
The initial short roots \(e_i\) require \(x_i\in\Z\),
and the long roots \(e_i-e_j\) require \(x_i-x_j\in3\Z\).
The odd axis is initial precisely for odd integral \(x_1\).
Even when the axis is absent initially, \(e_1\) and \(b\)
produce \(d=b-e_1\) and then \(2d\).

Two initial short roots force all three, as do two initial
long roots, since \(\sum x_i=0\). The short reflections act
transitively on \(\{\pm e_i\}\), so all isotropic roots
follow and their differences supply all long roots.
With no short root there is at most one long root. It either
fixes \(b\) or interchanges \(b\) with \(d+e_j\), giving the
saturated plane on that long root and \(b\), or just \(b\)
when the long root is absent.

With just one short root \(e_i\), the only possible long root
is the difference of the other two coordinates. For \(i=1\)
one gets precisely the plane on \(d,e_1\), possibly with the
orthogonal long root, giving case 1. For \(i=2\) the short
reflection supplies \(d-e_3\). Without a long root this gives
the saturated plane on \(b,e_2\). With \(e_1-e_3\) one obtains
\(d+e_3\), hence \(2d\) by addition and \(d-e_1\) by reflection.
The resulting seven lines form a closed system. In fact
\(d,(e_1-e_3)/2,e_2/2\) are orthogonal, their squares are
\(-2,3/2,1/2\), and the lines are exactly the three doubled
axes and four signed sums as in \(D(2|1,a)\). To check
ambient closure, any two distinct isotropic lines give one
of those axes, and reflecting in any axis changes a single
sign. The ambient isotropic rule admits just one choice when
the pairing is nonzero. This proves case 2. The remaining
choice \(i=3\) is symmetric. Examples of cases 1 and 2 are
\[
     (x_1,x_2,x_3)=(0,3/2,-3/2),\qquad (1/2,-1,1/2),
\]
respectively.

\paragraph{Type \(F(4)\).}
Use orthogonal \(e_1,e_2,e_3,d\) with squares \(1,1,1,-3\).
Write \(s_i=e_i\), \(m_{ij}=e_i-e_j\), \(p_{ij}=e_i+e_j\).
These and \(d\) are the even lines. The odd lines are the
eight choices of signs on the \(e_i\) in
\(b=(d+e_1+e_2+e_3)/2\). Put \(x_i=(\xi,e_i)\) and
\((\xi,d)=-\sum x_i\). The four initial tests, in the order
\(s_i,m_{ij},p_{ij},d\), are integrality of
\[
       2x_i,\qquad x_i-x_j,\qquad x_i+x_j,\qquad
       2\sum_i x_i/3 .
\]
In the table entries are sets of even lines. For brevity write
\[
 A=\{m_{12},m_{13},m_{23}\},\quad
 A'=\{m_{12},p_{13},p_{23}\},\quad
 B=\{s_2,s_3,p_{23},m_{23}\}.
\]
The initial column omits \(d\) and any long lines between
initial short axes, since both long lines between two such
axes follow by the isotropic rule. The two right columns list
the even lines after closure, with \( * \) denoting all lines.
The odd lines are the orbit of \(b\) under those reflections.
\[
\begin{array}{c|c|c}
 \text{initial}&d\text{ absent initially}&d\text{ present initially}\\ \hline
 \varnothing&\varnothing& d\\
 m_{23}&m_{23}&m_{23},d\\
 p_{23}&p_{23}&s_1,p_{23},d\\
 A&A&A,d\\
 A'&A'& *\\
 s_1&s_1&s_1,p_{23},d\\
 s_1,m_{23}&s_1,m_{23}&s_1,p_{23},m_{23},d\\
 s_1,p_{23}&s_1,p_{23},d&s_1,p_{23},d\\
 s_2,s_3&B&*\\
 s_1,s_2,s_3&*&*
\end{array}
\]
To see exhaustiveness, group the residues of the \(x_i\)
modulo \(\Z\) up to sign. A short axis cannot be linked to
a nonshort axis by an initial long root. Among the nonshort
axes each group gives differences for equal residues and
sums for opposite ones. For three linked nonshort axes this
gives exactly \(A\) or \(A'\) after a permutation.

Here is a check of the closure and saturation in the table.
On odd sign strings the four reflections respectively flip
one sign, exchange two signs, exchange and negate two signs,
or flip all three. Two odd strings differing in one, two,
or three positions give respectively the short axis, the
signed long line on those positions, or \(d\), by difference
or sum. Thus any two of \(s_1,p_{23},d\) give the third.
The orbit for \(A'\) has negative position sets
\(\varnothing,13,23\). Adding complements supplies both
singletons 1 and 2, hence the short axes and then all lines.
For \(B\) all subsets of \(23\) occur, and adding complements
gives every string. The differences in \(A\) fix \(b\).
In the two proper full-rank entries the other component is
orthogonal to the entire orbit and fixes it. Thus the two
indicated unions of saturated systems are closed.

For an explicit saturation check write a vector as
\(\sum u_i e_i+z d\). For the rank-three entries the
equations of the spans, in the order indicated, are
\[
\begin{array}{c|c@{\qquad}c|c}
 m_{23},d&u_2+u_3=2u_1 & s_1,p_{23},d&u_2=u_3\\
 A&u_1+u_2+u_3=3z & A'&u_1+u_2-u_3=z\\
 s_1,m_{23}&u_2+u_3=2z & B&u_1=z
\end{array}
\]
Substitution of the root list gives exactly the indicated
lines and orbits. For one even line \(d,m_{23},p_{23},s_1\)
the respective equations are \(u_1=u_2=u_3\),
\(u_1=z,\ u_2+u_3=2z\), \(u_1=z,\ u_2=u_3\), and
\(u_2=u_3=z\). These checks also show that the indicated
closures need no further additions. The entries
\(s_1,p_{23},m_{23},d\) and \(A,d\) give cases 3 and 4,
realized respectively by
\[
           (1,1/4,1/4),\qquad (1/6,1/6,7/6).
\]
\end{proof}

\begin{remark}\label{rem:gthreehalf}
Case 2 requires care with \cite[Corollary~4.1.6]{GK}.
In the example \((1/2,-1,1/2)\) all initial roots have
integral pairing with \(\xi\). Reflections, addition and
doubling preserve this property, so \(d\notin S\) since
\((\xi,d)=-1/2\). Yet \(2d\in S\) by the sum of the two
nonorthogonal roots \(d+e_3,d-e_3\). Thus the reverse
implication in that corollary fails for the closure as
printed in \cite[\S4.1.1]{GK}. This does not disprove (4.11).
The primed even root mapping to \(2d\) has coroot label
\(1/4\), which stays nonintegral under integral root shifts.
More generally in case 2, \(x_1\) is half-integral and
nonintegral, since \(x_2\in\Z\), \(x_1-x_3\in3\Z\),
and \(x_1+x_2+x_3=0\). Its half is again nonintegral.
\end{remark}

\begin{cor}\label{cor:exceptional}
Identity \eqref{eq:gk} holds in finite types \(D(2|1,a)\)
and \(F(4)\), and in finite \(G(3)\) outside case 2 of
Proposition~\ref{prop:exclist}.
\end{cor}
\begin{proof}
Use Proposition~\ref{prop:finitetypical} or the saturated
face argument whenever applicable. In cases 1, 3 and 4 write
the two saturated components as \(U,V\). Their spans are
orthogonal and complementary. A generic functional zero on
\(U\) and strictly positive on \(V^+\) exists by extending
the height on \(V\) and varying it in the open positive
chamber. It vanishes on no exterior root by saturation of
\(U\). Each negative simple line is therefore external.
The negative count puts \(U\) on a standard face, keeping
the positive roots of \(V\) positive in transported names.
Interchanging the roles gives a second exposure, starting
from the original base. The operations work for all reached
labels because their integral system is unchanged. The
doubled odd line in case 1 lies entirely in \(U\) or \(V\).

The proof of Proposition~\ref{pr:two} now applies verbatim
to the two vector spaces. For precision, the two uses of
coordinates there were uniqueness of a pair of displacements,
which follows here from complementarity, and preservation of
the exterior active sum in \eqref{eq:rel}, which follows
from orthogonality and linkage. The first exposure gives
\eqref{eq:twoJ} and the second computes the remaining
multiplicities by restriction. Both faces have their entire
real systems integral. Their product is exactly the primed
normalized character.
\end{proof}

\section{The indecomposable full-rank comparison in \texorpdfstring{\(G(3)\)}{G(3)}}
\label{sec:g3proof}

\begin{theorem}\label{thm:g3case}
In case 2 of Proposition~\ref{prop:exclist} the character
identity holds. The Verma multiplicity matrices on the
corresponding linkage classes coincide.
\end{theorem}

\begin{proof}
We compute the two tilting flags simultaneously. The inputs
from \cite{CCLG,CCLD} are the reciprocity identities and
positivity criteria specified below. Reciprocity converts
the desired multiplicities to tilting flag entries.
Positivity supplies lower bounds on these entries. The
upper bounds come from the adjoint translations below, so
the use of these inputs does not presume equality of the
two tilting flags.

\paragraph{Coordinates and linkage.}
Use the distinguished order, in which the positive odd roots
have $d$-coefficient one. Choose signs on $X=e_2/2$ and
$Y=(e_1-e_3)/2$ so that $2X,2Y$ are positive. The three
squares in the order $d,X,Y$ are proportional to $-4,1,3$,
so the primed algebra is $D(2|1,3)$ in the convention of
\cite{CCLD}. Its positive odd roots are $d\pm X\pm Y$.
Passing to a distinguished order loses no generality.
An odd change outside $S$ preserves the comparison. At an
internal odd change the same change takes place on the primed
side by \cite[\S4.4]{GK}. The highest vectors either both
stay fixed or both change by the corresponding negative
simple generator. The denominator correction is the same
on both sides. In finite type this calculation can also be
made after clearing the finite denominators, using rational
characters relative to the highest weight.

Write a shifted label $z$ as
\[
 z=a d+\sigma B X+\tau C Y,\qquad
 4a=B+3C,\qquad \sigma,\tau\in\{1,-1\}.
\]
Here $B,C$ are signed integers of opposite parity. Indeed
the coordinates on $X,Y$ are the coroot values of $2X,2Y$.
An initial tie gives the indicated signs, and the
nonintegral half-integer value of $2a$ gives the parity.
On either side all labels linked to $z$ lie in the rows
\begin{equation}\label{eq:g3rows}
 (a-j)d\;\pm(B-j)X\;\pm(C-j)Y,\qquad j\in\Z .
\end{equation}
The integral reflections change the individual signs.
Subtracting a tied positive odd root advances $j$ by one.
The signs of such a root are forced except at zero coordinates,
where both choices are possible. Indeed $B-j$ and $C-j$
cannot cancel in the combination $(B-j)+3(C-j)$ by parity.
In $G(3)$ the additional short and long roots on the
$G_2$ side are $\pm X\pm Y$ and $\pm3X\pm Y$. Their
coroot values are nonintegral by parity. The odd axis $d$
and the remaining odd roots $d\pm2X$ give no steps, since
$4a$ stays odd. In the primed algebra the $2d$ label stays
nonintegral. This proves the row assertion by linkage and
also applies with all labels negated.

\paragraph{Lower bounds.}
Write $T[z]$ for the tilting module of highest weight
$z-\rho$. On each side we have
\[
 (T[z]:M[v])=[M[-v]:L[-z]]
\]
by \cite[(2.11)]{CCLG} and \cite[(2.7)]{CCLD}.
In particular the flag uses only $j\ge0$.
Within row zero the flag contains exactly the labels obtained
by independently changing positive coordinates on $X,Y$
to negative ones, once each. Indeed the face of zero
$d$-displacement on the Verma side is the ordinary Levi
problem for $G_2$ or $A_1\times A_1$, respectively. Its
integral group is the product of two rank-one groups.
The ordinary character formula gives precisely this list.
This argument applies also to any starting label with
integral last coordinates of opposite parity and odd
quadrupled first coordinate.

By \cite[Proposition~2.3(3)--(6)]{CCLG} and
\cite[Proposition~2.2(3)--(6)]{CCLD}, each tied positive odd
root $\beta$ forces $z-\beta$ into the flag, together with
all its downward sign changes. If $\gamma$ is tied at
$z-\beta$ and $\gamma-\beta$ is a positive even root,
the same assertion holds for $z-\beta-\gamma$.
Call the first list, with repetitions removed, $R_1$,
and the row-zero list $R_0$. Explicitly $R_1$ is obtained
by replacing $B,C$ by $B-1,C-1$ with the same signs,
allowing either sign at an originally zero entry, then
changing any positive coordinates downward.

\paragraph{An upper bound by translation.}
Tensor a tilting module with the adjoint representation
and project to the linkage class of $z$. This gives a sum
of tiltings. Indeed tensoring preserves both Verma and dual
Verma flags by the tensor identity and duality, and block
projection is exact. For bounds one may split according
to the equivalence relation generated by linkage steps.
Such splitting follows also from the vanishing of extensions
between simples in different classes. For comparable labels
a lift of the higher highest vector in an extension by the
lower simple is highest, and a nonsplit extension would put
the lower label in the higher Verma. Duality gives the reverse
case, and incomparable labels split by the same lifting argument.
Each original Verma section contributes its shifts by adjoint
weights, counted with weight multiplicity.

For a source at row index $i$ (first coordinate $a-i$)
whose last coordinates are congruent to $B-i,C-i$ modulo
two, the possible shifts to \eqref{eq:g3rows} are identical
on the two sides. At even changes of row both displacements
must be even, at odd changes both must be odd. The list is
therefore
\[
      \pm2d,\quad \pm2X,\quad\pm2Y,\quad
      \pm d\pm X\pm Y,\quad 0 .
\]
The nonzero weights have multiplicity one and zero has multiplicity
three. In fact all labels in \eqref{eq:g3rows} lie in the
same undirected step class. At each index the sign choices
are related by the nonzero integral reflections, with coinciding
choices at zero. A tied step connects successive indices.
Projection onto this class therefore retains all the listed
sections lying in those rows.

First take the source $T[z-2d]$. Its row of index two is
given by the preceding ordinary calculation. A strongly
typical source of this parity has only that first row, by
reciprocity and ordinary linkage since the \(2d\)-reflection
is unavailable. This source
is strongly typical unless $B=4$. Indeed a new tie requires
$B=4$, $3C=4$ or $B+3C=4$, the last two impossible.
When $B=4$ the tied parameters at the source are $-4,C$.
At index \(2+n\), \(n\ge1\), the possible \(X\)-coordinates
have magnitude \(4+n\). A shift with \(d\)-coefficient
\(t\in\{-2,-1,0,1,2\}\) puts the target in row
\(2+n-t\), of \(X\)-magnitude \(|2-n+t|\).
The parity conditions at the source are unchanged since
\(-4-n\equiv4-(2+n)\pmod2\) and \(C-n\equiv C-(2+n)\pmod2\).
The allowed \(X\)-displacement is at most \(2-|t|\), whereas
\[
  4+n-|2-n+t|=\min(2+2n-t,6+t)>2-|t|.
\]
Thus only the first row of this source contributes, including
when \(B=4\).

This translation has exactly one highest section $M[z]$
and the other sections in row zero are lower. Since the highest
label of a tilting summand containing that section must
be above it, and no other candidate is above it, $T[z]$
is a summand. The possible sections are as follows.
\begin{itemize}
\item Row zero is $R_0$. Row one is $R_1$, with a doubling
when a parameter is $1$ and its actual coordinate is positive.
Indeed an entry of magnitude $|B|$ must reach $|B-1|$
by a unit shift. The two inputs coincide at $B=0$ and the
two outputs coincide at $B=1$. The same holds for $C$.
\item Row two requires one unchanged magnitude, so $B=1$
or $C=1$. Both cannot hold. Write $P$ for the axis of
parameter $1$ and $Q$ for the other, with even parameter
$h$ and actual coordinate $t h$, $t=\pm1$.
The $P$ entry stays fixed in each source section, and
the $Q$ entry shifts by $\pm2$ to magnitude $|h-2|$.
\item Row three requires each of the two parameters to
be $1$ or $2$, since $|B|$ must reach $|B-3|$ by a unit
shift, and likewise for $C$. Thus $h=2$.
Row four would require $B=C=2$.
\end{itemize}
In the absence of a parameter $1$ the upper and lower
bounds now agree.

\paragraph{A parameter equal to one.}
Let $p=\pm1$ be the actual coordinate on $P$. In the
next translations a source is specified by
$(i,p',q')$, meaning $(a-i)d+p'P+q'Q$.
All checks use the same parity list above.

Suppose $p=-1$. In row two the label with entries
$(-1,t(h-2))$ is forced by the successive ties
$d-P+tQ$ and $d+P+tQ$, whose difference is $2P$.
Both choices of $t$ apply if $h=0$. Include downward
sign changes. For $h\ne2$ this exhausts row two with
multiplicity one. Indeed for $h\ne0,2$ the shift from
each allowed sign of $th$ to magnitude $|h-2|$ is unique
and distinct, and for $h=0$ a single input gives both
outputs. No further rows occur.

For $h=2$ and actual $Q$ coordinate $+2$, use instead
the strongly typical source $(0,-1,0)$. It has one section.
Its shifts give only $R_0,R_1$ and $(-1,0)$ in row two. The $Q$ coordinate must reach magnitude $|2-j|$.
All are forced. For actual coordinate $-2$, the first
translation gives $R_0,R_1$, the forced row-two term
$(-1,0)$ and one possible row-three term $(-2,-1)$.
The last term occurs, since the two successive ties
followed by a third give a linkage path to it, and the
adjoint weight $-d-P+Q$ gives it from the original source.
It cannot start another tilting summand since every label
in this class has a tie and would force a later row.
This determines the flag also in this case.

Suppose $p=+1$ and $h\ne0$. Use the source $(1,0,t(h+1))$.
It is strongly typical. If the coefficients of the two
axes in the tie equation are $u,v$ with $\{u,v\}=\{1,3\}$,
the new first coordinate multiplied by four is $v(h-1)$,
which cannot equal $\pm v(h+1)$ here. Its first row
allows the downward signs of $t(h+1)$. The projected
translation gives exactly $R_0,R_1$ as an upper bound,
each once. Indeed the unchanged $P$ entry rules out
rows $-1$ and $3$. Row zero uses the unit shifts to
$|h|$, and row one the double shifts to $|h-1|$.
A unit shift to $|h-2|$ in row two would require
$h=0$ or $1$.

Finally let $p=+1$ and $h=0$. The first translation
bounds the flag by $R_0$, two copies of each of
$(0,\pm1)$ in row one and one copy of each
$(\pm1,\pm2)$ in row two. To remove the excess use
a second source $(1,0,-1)$. Its signed parameters are
$0,-1$, so the already proved noncrossing case gives
its sole top and the two sections $(2,\pm1,-2)$.
Translation gives exactly one copy of the target top,
no higher section and at most one copy of $(0,+1)$
in row one. Indeed the latter can only come from the
source top by $2Q$. Thus $T[z]$ uses just one such copy.
In the first translation the second copy must start
a separate tilting summand since all row-zero terms
are accounted for. Its lower bounds include $(0,-1)$
in row one and all four $(\pm1,\pm2)$ in row two,
by the two ties and downward sign changes. These exhaust
the excess. Hence $T[z]$ has just $R_0,R_1$.

All the resulting flags agree for corresponding labels.
Reciprocity applied to the negatives of the labels now
gives equality of the two Verma multiplicity matrices.
Triangular inversion proves the character assertion.
\end{proof}

\begin{remark}[A finite verification of the translation bounds]
\label{rem:adjbounds}
The multiset identities in the proof can be verified for
all integer parameters by a finite calculation. This gives
an independent check on the upper bounds, including the
multiplicities at colliding coordinates.

Retain the original order \(X,Y\) of the coordinates even
when \(P=Y\). For a source section \((i,x,y)\) and an
adjoint weight \((t,u,v)\), form
\[
  (j,x',y')=(i-t,x+u,y+v).
\]
Keep this triple, with the multiplicity of the adjoint
weight, precisely when
\[
 (x')^2=(B-j)^2,\qquad (y')^2=(C-j)^2 .
\]
Add the multiplicities of equal triples. Count the zero weight
three times. There are \(17\) weights with repetitions in the
common list. The \(14\) additional weights in \(G(3)\) are
\[
 (0,\pm1,\pm1),\quad (0,\pm3,\pm1),\quad
 (\pm1,0,0),\quad (\pm1,\pm2,0)
\]
with independent signs. They fail the parity test in both
positions of \(P\).

After the exclusion of the lower rows for \(B=4\), let
\(h\) stand for either free parameter. Each output in that
coordinate is \(\epsilon h+c\) with \(\epsilon=\pm1\).
For the source in row two, \(|c|\le3\) and \(0\le j\le4\).
For the source with coordinate \(\pm(h+1)\) in row one,
\(|c|\le4\) and \(-1\le j\le3\). The other special sources
have fixed coordinates. Now
\[
 (\epsilon h+c)^2-(h-j)^2
      =(c+\epsilon j)(2\epsilon h+c-\epsilon j).
\]
If the equality is not an identity it requires \(|h|\le4\).
Two outputs with opposite leading signs can coincide only
when \(2h=\pm(c-c')\), again in this range. With the same
leading sign they coincide exactly when their constants agree.
The choices of downward signs are fixed on each of the two
tails. The target lists use only coordinates of the same
form with constants of absolute value at most four.
Thus the entire pattern of incidences and multiplicities is
unchanged on either tail of each parity, with the free variable
in the output relabelled accordingly.

It suffices to retain the integers from \(-4\) to \(4\)
and the representatives \(-6,-5,5,6\). There are
\(2\cdot7\cdot6\cdot4=336\) signed inputs of opposite
parities, including repetitions at zero. The accompanying
program checks these representatives. The use of reciprocity,
positivity and splitting of tiltings is independent of this
finite multiset calculation.
\end{remark}

\section{Coefficients on finite faces of the primed system}
\label{sec:faces}

The finite-system result also gives coefficients when \(S\)
is infinite. In this section the ambient algebra is affine with
the data of Theorem~\ref{thm:reachgeneral}. Write
\(\Sigma'_i\) for the simple roots of the \(i\)-th integral
component. If it is affine let \(\psi\delta_i'=q_i\delta\),
where \(q_i>0\).

\begin{cor}[Shifted levels outside the rational span of root squares]
\label{cor:irrational}
In affine type set
\(E=\operatorname{span}_{\Q}\{(\alpha,\alpha):\alpha\in\Delta^{\rm re}\}\).
If \((\xi,\delta)\notin E\), the full character identity holds.
In particular this includes irrational shifted levels in the
orthosymplectic normalization of Section~\ref{sec:loop}.
\end{cor}
\begin{proof}
For every initial root \(\alpha\), \((\xi,\alpha)\in E\).
The closure operations use integral linear combinations, so
this remains true on \(S\). Two distinct roots of \(S\)
with the same projection modulo \(\Z\delta\) would put
\((\xi,\delta)\) in \(E\) by subtraction. Only finitely many
projections exist. Apply Theorem~\ref{thm:wholefinite}.
\end{proof}

\begin{theorem}[Simultaneous finite faces]\label{thm:allfaces}
For every affine component omit at least one simple root from
\(\Sigma'_i\). Keep arbitrary subsets of the finite components.
Write \(I'\) for the union of the retained sets. For
\(\nu'\in\N I'\) one has
\[
 [X^{\psi\nu'}]F_\Sigma(\lambda)
   =[X^{\psi\nu'}]\psi_*F_{\Sigma'}(\lambda')
   =[X^{\nu'}]F_{\Sigma'}(\lambda').
\]
The Verma multiplicities at these displacements also agree.
Consequently a first discrepancy on reachable support must
involve every simple root of at least one affine component.
\end{theorem}

\begin{proof}
Choose a real functional \(b\) with \(b(\delta)=1\).
We prescribe its values on the simple images. In a finite
component assign zero on \(I'\) and one elsewhere. In an
affine component write
\(\delta'_i=\sum_j m_{ij}\alpha'_{ij}\) with \(m_{ij}>0\).
Assign zero on \(I'\) and on the omitted simple roots put
\[
 b(\psi\alpha'_{ij})=
       q_i\Big/\sum_{k:\alpha'_{ik}\notin I'}m_{ik}.
\]
These prescriptions are compatible. Indeed a relation between
components projects, by Lemma~\ref{lem:directproj}, to zero
on each component separately. A finite component contains no
null direction in its span, by the argument of
\eqref{eq:finitedelta} applied to that single finite component.
In particular any isolated isotropic line is initial and
Proposition B.6.7(ii) of \cite{GK} rules out a finite
component projecting to \(\Delta(\mathfrak{psl}(2|2))\).
In an affine component the only preimage of the line
\(\R\delta\) is \(\R\delta'_i\) by componentwise injectivity.
The assigned values give precisely \(q_i\) on \(\delta'_i\).
This proves consistency and permits linear extension.
It also shows that \(\psi\) is injective on \(\R I'\).

All positive integral roots now have nonnegative value.
The zeros among them are exactly the positive roots of the
primed face. Since \(b(\delta)>0\), only finitely many
positive ambient real roots have negative value. Cross them
by the procedure in Theorem~\ref{thm:finiteface}, transporting
the functional and the root map. Every crossed line is
external. Denote the composite linear transport by \(w\).
In the resulting chamber the zero roots form a finite
standard Levi \(J\), possibly with additional nonintegral
roots.

The integral system computed \emph{inside} \(J\) can be
smaller than \(wS\cap\Delta_J\). We compare the internal
closures. All initial roots for \(J\) belong to \(wS\)
and have zero value. The map \(w\psi\) identifies their
list with the initial roots for the \(I'\)-Levi. Pairings,
parities and positivity agree. A multipliable root has its
double on the same face, and an even root with an absent
ambient half in the subsystem cannot be initial on the
primed side by Lemma~\ref{lem:missinghalf}. Reflections and
doubles agree on the zero sets. For a nonorthogonal pair
with one isotropic member, the ambient sum or difference
selected by the root rule already lies in \(wS\) and has
zero value. Its preimage is the corresponding sum or
difference by injectivity on the face. Thus the two
internal closures coincide. Applying
Theorem~\ref{thm:wholefinite} to the two finite Levis
identifies their normalized characters through their common
integral system. This argument also covers an empty internal
system.

In either chamber a sum of positive roots on the zero
face uses only roots on that face. Restriction of the
normalized character there gives the Levi normalized
character by restriction of the contravariant form and
of the Verma series. Alternatively restriction of a Verma
composition filtration computes each simple multiplicity
on the face. Every primed nonnegative exponent mapping to
\(\psi\nu'\) has zero value, so belongs to \(\N I'\) and
must equal \(\nu'\). Undoing the transports gives the formula.
For an exponent outside reachable support both coefficients
are zero, and for a reachable exponent its reachable lift is
unique by Theorem~\ref{thm:reachgeneral}.
\end{proof}

\begin{cor}\label{cor:degreebound}
Let \(h\) be a nonnegative integral linear grading on ambient
positive roots, \(h(\delta)>0\). For each affine component put
\[
     c_i=\sum_{\alpha'\in\Sigma'_i} h(\psi\alpha').
\]
The character formula holds in all degrees strictly below
\(\min_i c_i\), with the minimum of the empty set interpreted
as infinity. The same bound holds for the multiplicities.
\end{cor}
\begin{proof}
A primed exponent containing every simple root in component
\(i\) has degree at least \(c_i\). Moreover \(c_i>0\) since
the positive combination defining \(\delta_i'\) has positive
degree. Apply Theorem~\ref{thm:allfaces} at the reachable lift.
This is a coefficientwise assertion even if a degree has
infinitely many horizontal weights.
\end{proof}

\section{A reduction for untwisted orthosymplectic currents}
\label{sec:loop}

Here \(\mathfrak s=\osp(2m+\epsilon|2n)\) is basic simple, with
\(\epsilon=0\) or \(1\). Use its untwisted affinization, a finite
positive system at mode zero, and all strictly positive modes.
Normalize the invariant form \(B\) by \(\tfrac12\str\) in the
defining representation. Thus the horizontal coordinates have
squares \(1,-1\). Put \(K=(\lambda+\rho,\delta)\ne0\) and
\[
  \kappa= K B-\tfrac12\operatorname{Kill}_{\mathfrak s},\qquad
  G=\Z+K\Z .
\]
The coefficient of the central term in \([x_i,y_j]\) is
\(i\delta_{i,-j}\kappa(x,y)\). Write \(a_z=(\lambda+\rho,z)\)
for a horizontal coordinate \(z\). Let
\[
       H=\{z:2a_z\in G\}.
\]
For the other coordinates choose one residue \(c\) from each
pair \(\{c,-c\}\) modulo \(G\), and give the coordinates in the
pair signs so their labels belong to \(c+G\). Call this signed
list \(T_c\) and use the same notation for its natural superspace.

\begin{theorem}[Reduction to residues fixed by negation]\label{thm:loop}
After external changes in the horizontal roots,
\begin{equation}\label{eq:loopprod}
         F_{\rm amb}=F_H\prod_c F_{\gl(T_c),K}.
\end{equation}
The first factor is for the orthosymplectic algebra on \(H\)
with the same \(\epsilon\). Empty lists are omitted. Each
factor is a normalized simple character with the same shifted
root pairings, central form
\(K B|_{\mathfrak l}-\tfrac12\operatorname{Kill}_{\mathfrak l}\),
and common loop degree. Its integral system is exactly its
part of the original system. The formula also holds for
any signed partition into a residual list and general linear
lists for which the integral roots lie entirely in the indicated
loop Levi. In the original order apply the inverse root maps
to \eqref{eq:loopprod}.
\end{theorem}

\subsection{The horizontal reduction}
For an initial two-symbol root \(\pm z\pm w+j\delta\) one
must have \(a_z\equiv\pm a_w\pmod G\). For an initial root
on one symbol we have \(2a_z\in G\). Indeed a short root
requires \(2(a_z+jK)\in\Z\), with a parity restriction for
odd short roots, while \(2z+j\delta\) requires
\(2a_z+jK\in 2\Z\) up to sign. The argument also treats
a long root at an odd mode which is indivisible. On a signed
list outside \(H\) only differences are possible. The indicated
union is closed under all integral-root operations. It includes
all available doubles of its multipliable roots.

Take a functional equal to zero on \(H,\delta\) and to distinct
positive constants on the different signed lists. Its horizontal
zero roots are precisely those of the prescribed Levi. Remove
negative values on finite positive roots by the external
procedure of Theorem~\ref{thm:finiteface}, counting only finite
roots. Positive modes stay positive, and an entire crossed
line is disjoint from the integral system. We henceforth use
the resulting parabolic. Its Levi \(\mathfrak l\) contains the
whole horizontal Cartan. On a general linear block the embedding
acts by \(X\) and the negative supertranspose on dual summands,
so \(B(X,Y)=\str(XY)\). On distinct factors the restrictions
are orthogonal. The difference of the finite Weyl shifts is
half the weight supertrace of the nilradical, which vanishes
on Levi commutators. Thus the shifted pairings agree on all
internal real roots when the finite highest weight is unchanged
and the shifted current form is restricted.

\subsection{The determinant on a fixed-level line}

For a general linear block of superdimension \(D\), the
adjoint supertrace on \(T\otimes T^*\) gives
\[
 \kappa_T(X,Y)=(K-D)\str(XY)+\str(X)\str(Y).
\]
For \(D\ne0\) the scalar currents split off as a commuting
Heisenberg algebra of level \(KD\). A toral orthosymplectic
summand is treated in the same way. Its oscillator form is
perfect. Both the Verma and simple characters contain the
same extra factor. We give the equal-rank calculation explicitly, using \(u=K\),
\(z=e^{-\delta}\) and \(\mathsf F_T\) for the normalized
simple character of the full matrix current algebra.

If \(T=\C^{r|r}\) with \(r\ge1\), the identity belongs to
\(\sll(T)\) and \(\kappa_T(I,I)=0\). To obtain a nondegenerate
pair of currents take
\[
 J=\frac{\operatorname{diag}(\one_r,-\one_r)}{2r}
                  -\frac{I}{2u}
\]
in parity order, with the entries permuted for another order.
Since \(\str J=1\) and \(\str(J^2)=-1/u\), we have
\[
   \kappa_T(J,J)=0,\qquad \kappa_T(I,J)=u.
\]
Let \(\mathfrak s_T\) consist of all zero modes, the derivation,
the center, and the nonzero modes of \(\sll(T)\).
For \(n\ne0\), \(I(n)\) commutes with every current in
\(\mathfrak s_T\). Indeed, a central term could occur only at
mode \(-n\), where the matrix has supertrace zero.
Thus the span of these \(I(n)\) is an ideal of \(\mathfrak s_T\).
Write
\[
 \mathfrak a_T=\mathfrak s_T\Big/\bigoplus_{n\ne0}\C I(n).
\]
For \(r\ge2\) this is the untwisted contragredient realization
in \cite[\S3.3]{GK} at the indicated level. In particular,
\(I(0)\) and \(J(0)\) both remain in the Cartan subalgebra.
The value of \(I(0)\) enters the odd brackets.

\begin{lem}[Reduction in equal ranks]\label{lem:balanced}
For \(r\ge1\), \(\mathsf F_T\) is the normalized character for
\(\mathfrak a_T\) with the same highest weight. The simple
subquotients of a full current Verma module have the same
highest weights, with multiplicities, as for \(\mathfrak a_T\).
\end{lem}
\begin{proof}
For a weight module \(M\) with loop degrees bounded above set
\[
 C(M)=\bigcap_{s>0}\ker I(s),\qquad
 R(M)=C(M)\Big/\sum_{s>0}I(-s)C(M).
\]
Both spaces defining this quotient are \(\mathfrak s_T\)-stable
and all nonzero modes of \(I\) act trivially on the quotient.
This gives \(R(M)\) an \(\mathfrak a_T\)-action. Write \(P(M)\)
for the joint kernel of all positive \(I,J\) modes. The
Heisenberg relations give a natural graded vector-space
decomposition by multiplication,
\begin{equation}\label{eq:heissplit}
 M=\C[I(-s),J(-s):s>0]\otimes P(M).
\end{equation}
Indeed \(J(s)/(su)\) differentiates in \(I(-s)\), and
\(I(s)/(su)\) differentiates in \(J(-s)\). For a variable \(x\)
and its derivative \(\partial\), the sum
\(\sum_{k\ge0}(-x)^k\partial^k/k!\) projects onto the kernel
of the derivative. The product of these projections and the
Taylor expansion are finite on each vector by the degree
bound. This proves \eqref{eq:heissplit}, including uniqueness.
It identifies \(C(M)\) with the polynomials in negative \(I\)
modes on \(P(M)\), and \(R(M)\) with \(P(M)\) as weight spaces.
The identification \(P(M)\to R(M)\) sends \(v\) to its
class. The \(\mathfrak a_T\)-action on \(P(M)\) in this
identification is given by projection after applying a lift
in \(\mathfrak s_T\). An arbitrary lift need not preserve
\(P(M)\). Every morphism in \eqref{eq:heissplit} is the identity
on the polynomial factor tensored with its restriction to
\(P(M)\). In particular, the vacuum coefficient of any lift
of a vacuum vector is again a lift. It follows that \(R\) is
exact and detects nonzero modules.
Ordering negative \(J\) modes first, negative \(I\) modes next
and lifts of negative quotient generators last in PBW shows
that \(R(M_T(\lambda))\) is the Verma module for \(\mathfrak a_T\).

Let \(B\subseteq R(M)\) be a submodule, viewed inside \(P(M)\)
under the weight-space identification. For a current
\(X\in\mathfrak s_T\) and \(v\in B\), we have \(Xv\in C(M)\).
Every coefficient of its polynomial in the negative \(I\)
modes lies in \(B\). Indeed, up to a nonzero scalar such a
coefficient is the projection onto \(P(M)\) of a product of
positive \(J\) modes applied to \(Xv\). These modes annihilate
\(v\), so they act by iterated brackets with \(X\) in
\(\mathfrak s_T\) before projection. Projection on \(C(M)\)
implements passage to \(R(M)\). Thus polynomials in negative
\(I\) modes on \(B\) are stable under \(\mathfrak s_T\), with
the derivation acting by grading. Commuting the currents
through negative \(J\) modes in the same way makes the full
polynomial space on \(B\) a current submodule. Hence \(R\)
takes simples to simples. The highest line of a highest
weight module survives in \(R\), since it belongs to \(P(M)\).
Consequently \(R(L_T(\lambda))\) is the simple quotient
of \(R(M_T(\lambda))\). For both modules the polynomial
character in \eqref{eq:heissplit} is
\(\prod_{s>0}(1-z^s)^{-2}\). This proves the character identity. Expanding
the Verma character in simple characters and cancelling the
same factor gives the assertion on multiplicities by
triangularity, locally at each root height.
\end{proof}

\subsection*{A single mixed pair}
For \(r=1\), number the coordinates in the chosen order, put
\(\sigma=(-1)^{p_1}\) and write
\(e_t=E_{12}(t)\), \(f_s=E_{21}(-s)\) for \(s,t\in\Z\).
Before taking the quotient their bracket is
\(I(t-s)+\delta_{ts}\sigma tu\,\id\), since
\(\str_T(E_{12}E_{21})=\sigma\). In \(\mathfrak a_T\)
on the Verma module we therefore have
\[
 \{e_t,f_s\}=\delta_{ts}\bigl(\lambda(I)+\sigma su\bigr)\id,
 \qquad \{e_t,e_s\}=\{f_t,f_s\}=0 .
\]
The scalar is \(\lambda(I)+su\) in even-first order and
\(\lambda(I)-su\) in odd-first order. It vanishes precisely
when the shifted pairing with \(\eps_1-\eps_2+s\delta\)
vanishes, since that pairing is \(\sigma\lambda(I)+su\).
The positive member of the pair is \(e_s\) for \(s\ge0\)
and \(f_s\) for \(s<0\).

PBW gives one exterior generator for the negative member of
each pair. For a nonzero paired bracket the positive member
acts by a nonzero multiple of the corresponding exterior
derivative. At most one pair has zero bracket, since \(u\ne0\).
If such a pair exists, its negative member applied to the
highest line is singular. The monomials containing it span a simple
submodule, and the quotient is simple. Indeed, in either
space one can apply the paired derivatives for a monomial
of maximal length in the nondegenerate generators to recover
the generating line. Only finitely many generators occur in
any given vector. The same argument proves simplicity of the
whole Verma module if all pairs are nondegenerate. Thus
\begin{equation}\label{eq:cliffone}
 \mathsf F_T=
 \begin{cases}
  1 &\text{if no pair has zero anticommutator},\\
  (1+X^\eta)^{-1}&\text{if the zero pair has positive root }\eta .
 \end{cases}
\end{equation}
In the second case the primed system is a single finite
isotropic pair. Its finite \(\gl(1|1)\) simple character gives
the same quotient.

\subsection{A parabolic current homomorphism over the parameter ring}
\label{sec:directwak}

We give the construction used below, including the correction
by derivatives of coordinate fields. It requires no extension
to the whole algebra of the critical form of a Levi.

Let \(\mathfrak a\) be a finite-dimensional Lie superalgebra with
an integral grading given by an even inner derivation. Write
\(\mathfrak a=\mathfrak u^-\oplus\mathfrak l\oplus\mathfrak u^+\)
for the three parts. Assume that it admits an even nondegenerate
invariant supersymmetric form, so \(\mathfrak u^-\) and
\(\mathfrak u^+\) are contragredient \(\mathfrak l\)-modules.
Let \(A\) be a commutative \(\C\)-algebra and \(\kappa\) any
invariant even supersymmetric form over \(A\), possibly degenerate.
Use the convention \(\operatorname{Kill}_{\mathfrak b}(x,y)=
\str_{\mathfrak b}(\operatorname{ad}x\operatorname{ad}y)\).
Set
\begin{equation}\label{eq:Wlevel}
 \begin{aligned}
 \kappa_{\mathfrak l}
  &=\kappa|_{\mathfrak l}
       +\tfrac12\big(\operatorname{Kill}_{\mathfrak a}|_{\mathfrak l}
                      -\operatorname{Kill}_{\mathfrak l}\big)\\
  &=\kappa|_{\mathfrak l}
       +\str_{\mathfrak u^+}(\operatorname{ad}(\,\cdot\,)
                                     \operatorname{ad}(\,\cdot\,)).
 \end{aligned}
\end{equation}
The last equality uses equality of trace forms on dual representations.

Write \(V^\kappa_A(\mathfrak a)\) for the universal affine vertex
superalgebra. In the free first-order system \(\mathcal F_A\) take
fields \(b_i,c^i\) of degrees \(1,0\), both of the parity of
the \(i\)-th member \(e_i\) of a homogeneous graded basis of
\(\mathfrak u^+\). The singular products are
\[
 b_i(z)c^j(w)\sim\frac{\delta_i^j}{z-w},\qquad
 c^j(z)b_i(w)\sim-\frac{(-1)^{p(e_i)}\delta_i^j}{z-w}.
\]
The two families separately have regular products. Let
\(P=A[c^i]\) be the supercommutative coordinate algebra,
\(\Omega=\bigoplus_i P\,\partial c^i\) its module of one-forms
written as fields, and \(U_h\) a Levi current. The grading
by field degree uses \(\deg\partial=1\) and \(\deg U_h=1\).
It needs no choice of a Sugawara element.
Colons on a polynomial monomial times a momentum denote
the Wick product of all elementary free fields, with
creations on the left. This fixes even the derivative
convention in products of three fields.

\begin{prop}[Parabolic Wakimoto homomorphism]\label{prop:directwak}
There is a homomorphism
\begin{equation}\label{eq:Wmap}
 V^\kappa_A(\mathfrak a)\longrightarrow
       \mathcal F_A\otimes_A V^{\kappa_{\mathfrak l}}_A(\mathfrak l)
\end{equation}
with the following formulas in exponential coordinates on
\(\mathfrak u^+\). For \(e_i\) the image is
\(b_i+\sum_j:P_{ij}(c)b_j:\), where each monomial of
\(P_{ij}\) has positive polynomial degree and the sum of the
grading indices of its variables is
\(\deg_{\mathfrak a}e_j-\deg_{\mathfrak a}e_i\).
For \(h\in\mathfrak l\) the image is \(U_h\) plus the normally
ordered linear vector field of the action on coordinates.
The remaining images are polynomial vector fields and
polynomial combinations of Levi currents with a correction
in \(\Omega\). The homomorphism is compatible with change of
coefficients and equivariant under grading-preserving
automorphisms preserving \(\kappa\).
\end{prop}
\begin{proof}
\emph{The finite action.}
Write \(u=\exp C\), where \(C=\sum_i c^i e_i\) in the even
envelope. Factor \(u\exp(\epsilon x)=p\,u'\) to first order,
where \(p\) belongs to the opposite parabolic and
\(u'\in\exp\mathfrak u^+\). The infinitesimal change of the
coordinate of \(u'\) is \(D_x\), and the Levi component of
the derivative of \(p\) is \(F_x\). Equivalently, with
\(\operatorname{pr}_0,\operatorname{pr}_+\) the graded projections,
\[
 F_x=\operatorname{pr}_0 e^{\operatorname{ad}C}x,\qquad
 D_x(C)=
 \frac{\operatorname{ad}C}{e^{\operatorname{ad}C}-1}
                  \operatorname{pr}_+ e^{\operatorname{ad}C}x .
\]
Indeed one right-translates the derivative to the identity,
using \(d(\exp)_C(\dot C)\exp(-C)=
((e^{\operatorname{ad}C}-1)/\operatorname{ad}C)\dot C\).
All series truncate by the grading. Successive right
multiplications compose the two substitutions and multiply
the two parabolic factors in the same order. Comparing
mixed coefficients in their commutator gives
\[
 [D_x,D_y]=D_{[x,y]},\qquad
 D_x F_y-(-1)^{p(x)p(y)}D_y F_x+[F_x,F_y]=F_{[x,y]} .
\]
For odd inputs take independent auxiliary parameters of
the corresponding parities and move them to the left
before extracting the coefficient. This gives precisely
the supercommutators displayed above. In particular
\(F_e=0\) for \(e\in\mathfrak u^+\), and the \(D_{e_i}\)
have triangular coefficient matrix with identity diagonal
when ordered by grading. Its inverse is polynomial.
For \(h\in\mathfrak l\) one has \(F_h=h\) and
\(D_h(C)=-[h,C]\).

\emph{Possible defects.}
Let \(h_a\) be a homogeneous Levi basis. Set
\[
 J_x^0=\sum_i:D_x^i(c)b_i:+\sum_a:F_x^a(c)U_{h_a}:,
 \qquad J_x=J_x^0+\omega_x,\qquad \omega_x\in\Omega .
\]
Write \(X_{(n)}Y\) for the coefficient of
\((z-w)^{-n-1}\) in a singular product. With the coefficient
of every vector field placed on the left, \(J_{x(0)}f=D_x f\)
for \(f\in P\), using left superderivatives. The two possible
defects are
\begin{equation}\label{eq:Wdefect}
 a_{xy}=J_{x(1)}J_y-\kappa(x,y)\one\in P,\qquad
 b_{xy}=J_{x(0)}J_y-J_{[x,y]}\in\Omega .
\end{equation}
Indeed poles of order at least three vanish by field
degree. The double-pole coefficient is a function. In the
simple pole, modulo \(\Omega\), a contraction of a momentum
with a polynomial gives the corresponding derivative.
Keeping the terms with one momentum gives
\([D_x,D_y]\). Keeping a Levi current gives
\(D_xF_y-(-1)^{p(x)p(y)}D_yF_x+[F_x,F_y]\).
Double contractions and the central Levi contraction leave
only functions, whose first Taylor terms are one-forms.
Reordering a momentum past a coefficient in a normal
product also changes it by a total derivative of a function.
A product involving a correction has no surviving momentum
or Levi current in its simple pole. These calculations prove
\eqref{eq:Wdefect}. The double-pole coefficient is
supersymmetric by skew symmetry.

Give \(b_i,c^i,\partial c^i\) respective charges \(s_i,-s_i,-s_i\),
where \(s_i=\deg_{\mathfrak a}e_i>0\). Levi currents have
charge zero. Take \(\omega_x=0\) for
\(x\in\mathfrak l\oplus\mathfrak u^+\). For two such inputs
\(b_{xy}=0\) by charge, and \(a_{xy}=0\) except possibly on
the Levi. On the Levi the double contraction of the two
linear vector fields is
\(-\str_{\mathfrak u^+}(\operatorname{ad}x\operatorname{ad}y)\).
On even inputs in the even envelope, one pairs the
momentum of the first field with the coordinate of the second
and conversely. A diagonal index \(i\) in the resulting
matrix trace has coefficient \(-(-1)^{p(e_i)}\) by the two
displayed free products. Extracting coefficients of the auxiliary
parameters gives the formula also on odd pairs. The Levi
central term \eqref{eq:Wlevel} therefore gives \(a_{xy}=0\).

For a sign check consider one even vector \(p\) and one
odd vector \(q\) in the space on which the linear fields
act. Take odd matrix units \(x(q)=p,\ y(p)=q\) with the
other images zero. The two oscillator terms are
\(:c^q b_p:\) and \(-:c^p b_q:\) in the left-coefficient
convention. Their double contraction is \(-1\), which equals
\(-\str(xy)\). This checks the odd pair independently of
the calculation with even parameters.

\emph{Construction and uniqueness of the correction.}
For each \(x\) of negative grading solve
\begin{equation}\label{eq:Wframe}
 \iota_{D_e}\omega_x
       =\kappa(e,x)\one-J^0_{e(1)}J_x^0
                 \qquad(e\in\mathfrak u^+).
\end{equation}
In fact \(J^0_{e(1)}\partial c^i=D_e c^i\), and multiplication
by a homogeneous coefficient gives
\[
 \iota_{D_e}(f\,\partial c^i)
       =(-1)^{p(e)p(f)}f\,D_e(c^i).
\]
In each parity the diagonal coefficients are therefore
\(1\) or \(-1\). The frame just computed makes this a uniquely
solvable polynomial system. The solution has the charge
and parity of \(x\). We now have \(a_{ex}=0\) for every
\(x\) and every \(e\in\mathfrak u^+\).

\emph{The remaining current identities.}
For homogeneous \(e,f\in\mathfrak u^+\) apply \(J_{e(0)}\)
to \(J_{f(1)}J_x=\kappa(f,x)\one\). The mode Jacobi identity
gives, writing \(\epsilon_{ef}=(-1)^{p(e)p(f)}\),
\[
 0=\kappa([e,f],x)+\epsilon_{ef}\kappa(f,[e,x])
                    +\epsilon_{ef}\iota_{D_f}b_{ex}.
\]
The scalar terms cancel by invariance. The frame separates
one-forms, so \(b_{ex}=0\) for all \(e,x\) as above. Apply
the same zero mode to the first equation of \eqref{eq:Wdefect}.
It follows that
\[
 D_e a_{xy}=a_{[e,x],y}+(-1)^{p(e)p(x)}a_{x,[e,y]} .
\]
If the total charge is nonnegative this defect already
vanishes, by the Levi calculation or because one input is
in \(\mathfrak u^+\). Descending on the total charge,
all \(D_e\) annihilate the next defect. A polynomial killed
by every coordinate superderivative is constant over \(A\).
A constant of strictly negative charge vanishes. Hence
\(a_{xy}=0\) in all degrees.

Finally apply \(J_{e(1)}\) to the second equation of
\eqref{eq:Wdefect}. The commutator with \(J_{x(0)}\) is
\(J_{[e,x](1)}\), since the zero mode of a constant vanishes.
The term \(J_{x(0)}(\kappa(e,y)\one)\) vanishes as well.
Thus
\[
 \iota_{D_e}b_{xy}=\kappa([e,x],y)-\kappa(e,[x,y])=0.
\]
This proves the current relations, giving \eqref{eq:Wmap}
by the defining universal property. The frame and its inverse
are independent of the level. Equation~\eqref{eq:Wframe}
is affine linear in the level, commutes with base change and
is intrinsic under linear changes of graded coordinates.
Its unique solution is equivariant. This also proves the
assertions over completed local rings and their quotients.
\end{proof}

\paragraph{Normalization in rank one.}
For \(\sll_2\) with \([e,f]=h\), \([h,e]=2e\) and
\(\kappa(e,f)=k\), write \(U=U_h\). The Levi coefficient
of \(U(z)U(w)\) is \(2k+4\) by \eqref{eq:Wlevel}.
The frame consists of \(\partial/\partial c\). The
three currents are
\[
 J_e=b,\qquad J_h=U-2:cb:,\qquad
 J_f=-:c^2 b:+:cU:+k\partial c .
\]
The \(b,\partial c\) contraction gives \(k\) in the
double pole of \(J_e J_f\), and the single contractions
give \(U-2:cb:\). In \(J_h J_h\) the double contraction
of the oscillator terms contributes \(-4\), leaving
\(2k\). These two computations fix the signs of both
the derivative correction and the change of level.

\paragraph{Comparison with the critical-form construction.}
The shape of the fields agrees with \cite[Theorem~4.8]{GIN}.
We used the current relations directly because the auxiliary
extension in \cite[Theorem~4.1]{GIN}, read as an invariant
form on all of \(\mathfrak a\), need not exist. For instance
take \(\mathfrak a=\osp(4|2)\) with Levi
\(\sll_2\oplus\mathfrak t^2\) for the \(2d\)-axis.
One can take grading values \(2,1,0\) on \(e_1,e_2,d\).
The difference between such an extension and
\(-\operatorname{Kill}_{\mathfrak a}/2\) would restrict to
\(\operatorname{Kill}_{\mathfrak l}/2\). Its radical would
contain \(\mathfrak t^2\), since this torus is orthogonal
to the full Cartan and, by invariance, to every nonzero root
space. This contradicts simplicity and the nonzero restriction
to \(\sll_2\). Formula~\eqref{eq:Wlevel} prescribes a form
only on the Levi and avoids this extension problem.

\subsection{Orders of the two comparison maps}
For the pairing in \eqref{eq:heissplit}, commuting positive
oscillators through negative ones gives the tensor product of
a perfect polynomial pairing with the form on the joint kernel.
The latter is precisely the form induced on \(R(M)\). Indeed
on \(C(M)\) all negative \(I\)-terms pair to zero, and
contravariance passes to the quotient. The induced form is
normalized on its highest vector. For \(r=1\) the product of
the exterior pairings gives the determinant exponent with
the unique zero pair omitted.

It follows from \cite[\S\S3.1--3.4]{G} on the remaining
contragredient factors that the loop Levi determinant has
exactly the internal active factors, of order series
\(P_{\mathfrak l} b_\gamma\). Here \(P_{\mathfrak l}\) is
the loop Levi Verma series. Tensor products convolve order
series with the dimensions of the other factors, including
the perfect oscillators. Use the restricted form with its
sign and scale on ordinary simple factors. Nonzero \(K\)
makes all imaginary factors units. Vary just the finite
highest weight along a line pairing nontrivially with each
of the finitely many horizontal root directions. Every real
vanishing factor then has order one before taking its
determinant exponent, even when restricted factors coincide.

\begin{proof}[Completion of the proof of Theorem~\ref{thm:loop}]
Use Proposition~\ref{prop:directwak} with the grading of the
horizontal reduction. For a rational grading multiply by
a positive common denominator. The ordering of the finitely
many charges can always be realized this way. Equation
\eqref{eq:Wlevel} gives precisely the form
\(K B|_{\mathfrak l}-\operatorname{Kill}_{\mathfrak l}/2\).
At fixed central form, a restricted
loop Levi module \(V\) gives a module
\(W(V)=\mathcal F\otimes V\) for the ambient currents.
Indeed a restricted module is a module for the universal
current vertex algebra, and one restricts the tensor
product along the homomorphism. The formulas give the
stated shifted Levi level. High positive modes annihilate
each vector here by the upper bound on degree. This also
makes the normally ordered expressions coefficientwise
finite over the power series ring of the chosen line.

For a positive nilradical root \(\gamma\) the creation modes
have displacements \(j\delta-\gamma\) for \(j>0\) and
\(j\delta+\gamma\) for \(j\ge0\), of parity \(p(\gamma)\).
The Cartan term in \eqref{eq:Wmap} is the Levi current plus the
normally ordered number operators. Thus the vacuum has zero
horizontal weight and the mode grading gives the derivation.
Consequently \(\ch\mathcal F=P/P_{\mathfrak l}\). All
imaginary Cartan factors already belong to the Levi.
The functor acts on maps by tensoring with the identity.

Write \(M,M_{\mathfrak l}\) for the two Vermas and
\(A,A_{\mathfrak l}\) for their normalized Shapovalov
maps. The highest line and the dual highest line give maps
\[
 M\xrightarrow{\Phi}W(M_{\mathfrak l})
 \xrightarrow{W(A_{\mathfrak l})} W(M_{\mathfrak l}^\vee)
 \xrightarrow{\Psi}M^\vee .
\]
For the last map take the dual of the map out of \(M\)
into \(W(M_{\mathfrak l}^\vee)^\vee\). The support and
the top multiplicity just computed give the needed highest
vectors. The composite is \(A\) by its top value. All three
maps are square on each weight. The order series of the
middle determinant is exactly
\[
       (P/P_{\mathfrak l})\,P_{\mathfrak l}
       \sum_{\gamma\ {\rm internal}} b_\gamma
       =P\sum_\gamma b_\gamma ,
\]
since all active roots are internal. The last series is
the order series for \(A\). The two remaining orders are
nonnegative and add to zero in every weight. Hence \(\Phi\)
and \(\Psi\) are invertible over the line ring. Taking
images after specialization gives precisely the oscillator
factor times the Levi simple character. Divide by the
ambient Verma character. This proves \eqref{eq:loopprod}.
The calculation uses no deformation of the level and no
assumption that \(W\) intertwines duality.
\end{proof}

\begin{cor}\label{cor:periodone}
Suppose \(K\in\Z\setminus\{0\}\). If \(H\) is empty,
\eqref{eq:gk} holds. The same conclusion holds if the residual
list has full integral real system, or its own character
comparison is known.
\end{cor}
\begin{proof}
Here \(G=\Z\). On a signed list outside \(H\), every
like-parity difference occurs at every mode. If no mixed
difference has zero pairing at any mode, split the two
parities into separate lists in Theorem~\ref{thm:loop}.
The resulting nontrivial single-parity lists have full
integral real systems. Otherwise choose one tied mixed
root. If the list has at least three symbols, one parity
occurs twice. Reflecting the tie in differences of that
parity at arbitrary modes changes its endpoint and gives
any desired mode. Reflecting back and permuting the
other parity gives every mixed difference at every mode.
This is the full contragredient root system of the block,
with its original shifted pairings. A tied list of size
two uses \eqref{eq:cliffone}. Singletons contribute one.
The primed product has the indicated positive maps, all
loop degrees added. This proves the assertion directly.
\end{proof}

\begin{cor}[Reduction at arbitrary period]\label{cor:arbitrary}
At any \(K\ne0\) the character comparison for the
orthosymplectic algebra is equivalent to that for \(H\).
In particular the implication gives the answer whenever
\(2a_z\notin\Z+K\Z\) for all \(z\).
\end{cor}
\begin{proof}
Apply Theorem~\ref{thm:matrixperiod} to each general linear
factor, using Lemma~\ref{lem:balanced} for equal ranks.
That theorem uses the factorization \eqref{eq:loopprod}
and its proof, independently of this corollary.
For the primed algebra the normalized character factors
by the direct sum decomposition. Each substituted series
has constant term one and is a unit. Cancel these factors
in \eqref{eq:loopprod}. This proof isolates the precise
dependence on the period comparison. Corollary~\ref{cor:periodone}
does not require it.
\end{proof}

\begin{example}[Two mixed affine components]\label{ex:afftwo}
In \(\widehat{\osp}(8|4)\) use two successive lists
\((e_1,d_1,e_2)\), \((e_3,d_2,e_4)\), with shifted labels
\((c,c,c+1)\) and \((b,b,b+1)\), where
\(c=\sqrt2,\ b=\sqrt3\). Take \(K=1\). Neither \(2c\)
nor \(2b\) is integral, and \(b\pm c\notin\Z\).
On the first list, reflection of \(e_1-d_1\) in
\(e_1-e_2+j\delta\) gives \(e_2-d_1-j\delta\).
Reflection back at mode zero gives \(e_1-d_1-j\delta\).
The second list works independently. Thus the primed
algebra has two mixed affine \(2|1\) systems and
\(\delta'_1,\delta'_2\) both map to \(\delta\).
The product follows from Corollary~\ref{cor:periodone}.
With \(K=p/q\ne0\) in lowest terms, the same computation
uses \(j\in q\Z\) and both periods map to \(q\delta\).
This last comparison uses Corollary~\ref{cor:arbitrary}.

For a concrete coefficient take the two positive tied roots
\(\beta=e_1-d_1,\ \gamma=e_3-d_2\).
At \(2\beta+3\gamma\) the normalized coefficient is \(-1\)
by the simple isotropic faces alone. At \(\beta+\gamma+j\delta\),
\(j>0\), the coefficient is zero. Indeed the shifted
square condition in Theorem~\ref{thm:reachgeneral}
would give \(2jK=0\). These tests keep the horizontal
coordinates as well as the loop degree.
\end{example}

\section{Comparison for anisotropic superalgebras}
\label{sec:ani}
Assume the ambient symmetrizable Kac--Moody superalgebra has
finite rank and no isotropic simple roots. Odd simple roots
are allowed. Work factor by factor, with positive simple
squares. Use the full Cartan. A label is an unshifted weight,
and $s_\beta\cdot v=s_\beta(v+\rho)-\rho$.
Draw $v\to s_\beta\cdot v$ for each indivisible positive
real $\beta$ with positive integral shifted coroot label,
required odd for odd $\beta$. Include arrows skipping
intermediate labels.

\begin{theorem}\label{thm:ani}
Under these assumptions, for every noncritical highest weight,
the normalized character comparison of \cite[\S4.7]{GK}
holds, including when the map of root lattices has a kernel.
\end{theorem}

We give the argument in steps. Its local input is the
multiplicity-one property of reflection systems visible in
codimension two. Its global input is a scalar evaluation
detecting singular vectors at those points.

\subsection*{The two systems and their parameters}
Use $\psi$ of \cite[\S4.2 and Proposition~B.8]{GK}.
The primed indivisible real roots correspond to all integral
indivisible directions, with the odd convention above.
These directions are reflection stable by integrality of
Cartan integers and their evenness on odd coroots. They
remain exactly the same throughout the orbit.

The primed weight is also noncritical. For indefinite type,
use equality of imaginary root sets with the ordinary Cartan
matrix \cite[\S1.5.2]{GS}, and their characterization
\cite[Chapter~5]{Kac} by Weyl translates of nonzero
nonnegative integral sums of connected support pairing
nonpositively with the simple coroots. Such a fundamental
primed sum maps to $u=\sum n_j\gamma_j$ with the
$\gamma_j$ positive real, the graph on them given by
nonorthogonality connected, and $(u,\gamma_j)\le0$.
If $(u,\alpha_i)>0$ for an ambient simple root, none
of these summands is on its line. Reflecting all of them
preserves positivity, the graph and the inequalities, and lowers
the height of $u$. At termination the ambient support is
connected, since each summand has connected support and
nonorthogonal summands have connected union. The image is
therefore imaginary. General positive imaginary roots follow by
equivariance under reflections, which preserve positive imaginary
roots. The pairing condition transfers noncriticality.

Let $R$ be the completed local ring of a full ambient
Cartan variation $\theta$, with fraction field $D$. On the
primed side use the same ring, varying shifted pairings
with $\beta'$ by $(\theta,\psi\beta')$. Choose any linear
extension on the remaining coordinates. This need not be
flat over a universal primed ring. We work directly over
$R$ on both sides. For each highest label in the selected
noncritical shifted reflection orbit all imaginary determinant
factors are units. This assertion concerns the orbit on each
side. Further highest weights in the surrounding root-lattice
coset will enter the truncation in Lemma~\ref{lem:aniproj}.
The parameters $l_\beta=(\theta,\beta)$ for distinct
integral directions are nonproportional and identical on
the two sides.

Finite lists in the primed system may always be treated in
finite rank. Include the supports of all label differences
in a finite standard Levi with the full Cartan. Restriction
to that weight coset and induction are inverse on flags, by
PBW on standards and exactness. The positive nilradical kills
the face. The same restriction computes the multiplicities
between those labels, since the restriction of a simple with
highest line on the face is simple there, and a lower highest
line off the face has zero restriction. Every directed path
between selected labels lies on that face by positivity.
This also handles a countable primed base.

\subsection*{Scalar evaluation and wall operators}
Give $U^-=U(\mathfrak n^-)$ its grading by actual weights.
Let $B$ be the twisted group algebra of the root lattice with
invertible homogeneous generators $u_i$ of weight $-\alpha_i$
and relations $u_i u_j=(-1)^{p_i p_j}u_j u_i$ for $i\ne j$,
where $p_i$ denotes parity. Ordered monomials give one
basis vector in each degree. There is a map
$\chi:U^-\to B$ taking $f_i$ to $u_i$. Indeed the negative
root spaces of support of size at least two span an ideal of
$\mathfrak n^-$. In the quotient the different simple strings
supercommute, and odd squares remain unrestricted.
For flags of deformed Vermas $\Delta_z$ taken in a fixed
weight coset, choose an origin there and set
\[
             T(M)=\big(B_R\otimes_{U^-_R}M\big)_0
\]
using relative degrees on $M$. Flags are free over
$U^-_R$ on homogeneous lifts of their standard generators.
Thus $T$ is exact on flags, commutes with base change and takes
each standard to a free line. Use parities on the weight
coset making all maps even.

\begin{lem}\label{lem:anising}
On the entire hyperplane
$\langle v+\rho,\beta^\vee\rangle=m$ of each permitted arrow
there is a polynomial family of singular operators of weight
$-m\beta$ whose $\chi$-value is a fixed nonzero monomial up to
a constant. The maps are injective in every fiber.
\end{lem}
\begin{proof}
For a simple root take $f_i^m$, using
\eqref{eq:oddstring} in the odd case. Reduce the height of
a nonsimple $\beta$ by a simple reflection preserving positivity,
which exists by positive square. Reverse this step over the
function field of the wall. The crossed root is nonintegral
there by independence of the two directions. At an odd crossing
use \eqref{eq:oddword}. At an even crossing use
$f_i^b u f_i^{-a}$ with $a,b$ the shifted coroot labels of
upper and lower vertices. The even formula follows by the
same localization proof with the single string starting at
$f_i^a v$. In each formula the exponent difference is
constant integral. Expansion by the finite binomial formula
has polynomial coefficients. Negative powers cancel
identically in the PBW expansion since they cancel over the
function field. The singular equations thus hold everywhere.
Under $\chi$, conjugation uses an even generator or the square
of an odd one, both central in $B$. All positive commutator
terms vanish. The remaining term is a nonzero monomial times
a constant.

Filter $U^-$ by assigning degree two to the double of an
odd simple root and one to all other root vectors. This is
a Lie filtration. The top degree in a fixed weight is at most
its absolute height, with equality precisely for products
supported on simple strings alone. In the associated graded
algebra the distinct simple generators supercommute with
one another and with all other distinct root generators.
Squares of odd simple generators remain nonzero even
polynomial variables. Multiplication by each simple generator
is injective on either side by PBW. The top symbol of the
operator is the single ordered monomial of full height
detected by $\chi$, proving injectivity.
\end{proof}

\subsection*{Multiplicity one at primes of height at most two}
Fix a prime \(\mathfrak p\subset R\) of height at most two.
For a highest label in the chosen orbit the real directions
integral over the residue field \(\kappa(\mathfrak p)\)
are precisely the originally integral directions \(\beta\)
for which \(l_\beta\in\mathfrak p\). Indeed a nonzero
constant discrepancy from an allowed integer remains a unit
under the deformation. In the integral case the discrepancy
from the given integer is a nonzero constant multiple of
\(l_\beta\). These statements include the odd-label condition.
The resulting set is reflection stable and the same at
every label in the chosen orbit.
It spans at most two dimensions in the ambient realization,
since independent linear forms generate a prime of the
corresponding height. Its reflection system has rank at most
two. Indeed the canonical simple generators in
\cite[Proposition~B.8 and its proof]{GK} have pairwise
nonpositive inner products. Three positive rays in a
two-dimensional pointed cone have a middle ray which is a
positive combination of the others, contradicting its positive
square. This applies to the images of primed roots too, since
positivity and the form are preserved. On each such subsystem
the map on its span is injective, even for affine rank two.

We derive the local multiplicities from the Shapovalov
determinant of \cite{G}. Put $N(v,b)=[M(v):L(b)]$ over
the residue field and $j(v,b)=\sum_{i>0}[J^i M(v):L(b)]$
for a generic linear deformation. Then
\begin{equation}\label{eq:anij}
             j(v,b)=\sum_{v\to z}N(z,b).
\end{equation}
Indeed each real wall contributes its displaced Verma by
the determinant order, including the odd cancellation.
Smith exponents count positive layers with repetition.
Off the diagonal $N(v,b)\le j(v,b)$, excluding labels not
reachable by induction on height. All reachable labels occur
by composing the embeddings in Lemma~\ref{lem:anising}.
These simple coefficients can always be computed by finite
highest weight filtrations down to $b$.

For any arrow $v\to z$ and $v\ne b$ we have
\begin{equation}\label{eq:anidrop}
               N(z,b)\le N(v,b)\le j(v,b)-j(z,b).
\end{equation}
To see the upper bound take a generic tangent parameter $t$
along the arrow wall and a transverse parameter $x$. One
can extend scalars by transcendentals to achieve genericity,
since ranks of the forms and hence simple multiplicities do
not change. The singular embedding on $x=0$ splits weightwise
over the tangent DVR by injectivity at $t=0$. In a basis
lifting its image the form has the shape
\[
              \begin{pmatrix}xA&xB\\xB^{\rm t}&C\end{pmatrix}.
\]
Writing $d$ for the size of $A$, the coefficient of $x^d$
in its determinant is $\det A(0,t)\det C(0,t)$, nonzero
since $d$ is precisely the exponent of the wall factor.
The normal derivative on the kernel is independent of the
lifts and contravariant, by differentiation. Thus $A(0,t)$
is the form for $z$ times the scalar on its highest line, of
some order $r\ge0$. The matrix $C(0,t)$ is the quotient form.
Taking orders in $t$ and then simple coefficients gives
\[
       j(v,b)=(1+r)N(z,b)+j(z,b)
                     +\sum_{i>0}[J^i Q:L(b)]
\]
for the quotient $Q$. Indeed all remaining factors have their
generic orders on this tangent and $z$ has no active factor
in the removed direction. The quotient radical contains all
$N(v,b)-N(z,b)$ copies below the top. This proves
\eqref{eq:anidrop}.

\begin{lem}\label{lem:anidihedral}
Let \(v\) belong to the selected noncritical shifted
reflection orbit. Over the residue field of any prime of
height at most two, each simple multiplicity in the
specialization of \(\Delta_v\) is at most one. Moreover,
\(\chi\) detects every nonzero singular vector of that
specialization.
\end{lem}
\begin{proof}
Only the dihedral case needs explanation. In finite type take
a dominant representative by raising the label until no raising
reflection remains. In infinite type index the chambers
of the dihedral Coxeter complex by $i\in\Z$, with chamber
$w_i^{-1}C$ carrying shifted label $w_i\xi$. Orient the
normal $\gamma_k$ of the wall between $k$ and $k+1$ to be
positive on chambers $i\le k$. For $i<j$ of opposite parity
the reflection interchanging their chambers has wall at
$k=(i+j-1)/2$. The label difference is
\[
         w_i\xi-w_j\xi
             =\langle\xi,\gamma_k^\vee\rangle w_i\gamma_k,
                  \qquad w_i\gamma_k>0 .
\]
Every reflection pair has this form. The integers
$c_k=\langle\xi,\gamma_k^\vee\rangle$ satisfy
$c_{k-1}+c_{k+1}=a_k c_k$, with $a_k$ alternating the two
positive off-diagonal Cartan magnitudes. Reflection in the
middle wall sends the preceding oriented coroot to the
negative of the following one. Rescaling the two parities by
positive constants makes the coefficient
$d=\sqrt{a_0a_1}\ge2$. The rescaled sequence is linear in
$k$ for $d=2$ and has shape $A t^k+B t^{-k}$,
$t+t^{-1}=d$, $t>1$, otherwise.

If all entries vanish the orbit is a singleton. If all have
a common strict sign, the labels are strictly monotone on the
line and reflection steps are exactly between opposite parities.
For a label $v$ and the one $b$ two positions below it, with
middle label \(z\), the two consecutive arrows are covers.
In \eqref{eq:anij} the only arrow out of \(z\) contributing
at \(b\) is \(z\to b\), so \(j(z,b)=1\).
The embedding and the upper bound give \(N(z,b)=1\).
The positions of \(v,b\) have the same parity. Hence
\(v\to b\) is absent and only \(v\to z\) contributes to
\(j(v,b)\). This gives
\[
 1=N(z,b)\le N(v,b)\le j(v,b)-j(z,b)=1-1,
\]
contradicting \eqref{eq:anidrop}. Otherwise
there is a change of sign between consecutive walls or a
unique zero wall. A chamber at the change, or adjacent to
the zero, is dominant or antidominant.

From such an extremum the regular orbit is ordered by length,
in one direction or its reverse. There are two alternating
words at each interior length and one at an extreme length.
Opposite length parities give exactly the reflection pairs,
oriented by the sign on the extremal chamber. Each shorter word
occurs as a consecutive subword of each strictly longer one,
so distinct lengths are comparable. For an interval of gap
$h>0$ the number of arrows from its top ending in the interval
is $2\#\{j:0<j<h,\ j\text{ odd}\}+\mathbf 1_{h\text{ odd}}=h$.
For a singular nonsingleton orbit quotient by the one
stabilizing simple reflection. The stabilizer assertion follows
by telescoping displacement along a reduced word from the
extremum into nonnegative multiples of its positive inversion
roots up to a common sign. There is now one minimal
representative per length. Any two distinct labels are related
by a reflection, since either representative can have its
parity changed by the stabilizer. They are ordered by length,
as successive minimal representatives are obtained by adjoining
alternating letters on the left. The arrow count is again $h$.

Induct on this gap. For a cover $v\to z$ above $b$,
\eqref{eq:anij} gives $j(v,b)=h$ and $j(z,b)=h-1$.
Equation~\eqref{eq:anidrop} proves $N(v,b)=1$.
The dimension of a singular space of label $b$ is bounded by
$N(v,b)$, by taking the submodule generated by that space
and its top quotient. A composite of the embeddings in
Lemma~\ref{lem:anising} has nonzero $\chi$-value, proving
the last assertion.
\end{proof}

\paragraph{Why the orbit restriction is necessary.}
Consider the ordinary symmetric Cartan matrix and the two
highest weights
\[
 A=\begin{pmatrix}2&-3\\-3&2\end{pmatrix},\qquad
 b=0,\qquad z=\eta=2\alpha_1+3\alpha_2 .
\]
Use the closed point of \(\C[[\theta_1,\theta_2]]\), which has
height two. Since the Weyl vector pairs positively with all
positive imaginary roots, \(b\) is noncritical. The support
of \(\eta\) is connected and its simple pairings are
\((-5,0)\), so it is a positive imaginary root. We have
\[
 \eta^2=-10,\qquad 2(z+\rho,\eta)=2(-10+5)=-10.
\]
Thus \(z\) is critical and belongs to the coset of \(b\)
but lies outside its shifted reflection orbit.

Write \([i_1\cdots i_5]=f_{i_1}\cdots f_{i_5}u_z\).
At weight zero in \(M(z)\) the ten distinct permutations
of \([11222]\) form a basis, since the two Serre
multidegrees are \((4,1)\) and \((1,4)\).
Moving \(e_i\) to the right gives
\[
 e_i[i_1\cdots i_5]=
 \sum_{j:i_j=i}\left(z(h_i)-\sum_{k>j}a_{i,i_k}\right)
 [i_1\cdots\widehat{i_j}\cdots i_5].
\]
Substitution gives two independent singular vectors
\[
 \begin{aligned}
 S_0&=2[12122]+[12212]+[21122]+2[21212],\\
 T_0&=[11222]+3[12212]+3[21122]+[22112].
 \end{aligned}
\]
For instance the coefficient of \([1222]\) in \(e_1S_0\)
is \(2-2=0\), and in \(e_1T_0\) it is \(6-6=0\).
For an exact rank check, order the input words
lexicographically. Use the lexicographically ordered
permutations of \([1222]\) for the first four output rows
and those of \([1122]\) for the last six. In this matrix
of \((e_1,e_2)\) the first eight rows and columns
\(1,2,3,4,5,7,9,10\) give determinant \(-43200\).
Hence the joint kernel has dimension two. The module
generated by this space has a highest weight quotient
\(L(0)^{\oplus2}\), so \(N(z,0)\ge2\).
All ten words have the same image under scalar evaluation,
and \(4S_0-3T_0\ne0\) is killed by it.
The example explains why the construction below must
distinguish the selected orbit from the larger truncation.

\subsection*{Reconstruction from scalar lattices}
Use any finite set $S$ of labels from the orbit and fix a
total order extending reachability, higher labels first.
The fraction-field standards are distinct simple modules.
Their extensions split, since they are also dual Vermas.
Indeed $\operatorname{Ext}^1(\Delta_v,\nabla_z)=0$ over
a field by lifting the top when $z$ is not strictly higher,
and otherwise by restricted duality and the same argument.
Write $V_z$ for the generic multiplicity spaces, using
the chosen $T$-bases. The generic flag is canonically the
direct sum of its isotypic components.

For disjoint sets of sections of two flags $A,B_1$, extension
classes have a useful realization
\begin{equation}\label{eq:anifrac}
   \operatorname{Ext}^1(B_1,A)=
          \operatorname{Hom}_{\g,R}(B_1,A_D/A).
\end{equation}
Work throughout with the prescribed diagonal Cartan action.
The generic splitting is unique, giving this map. Conversely
pull back $A_D\to A_D/A$. This also proves detection of
classes at height one by intersection of free lattices in
each weight. Over a height-one DVR, a nonzero class between
distinct standards, multiplied by a suitable power of its
parameter $l$, gives a nonzero residual Hom from quotient
to submodule. Indeed the image of the highest vector has
finite denominator. By the single-reflection orbit and
Lemma~\ref{lem:anidihedral}, only the lower-to-upper map
of an actual reflection pair is possible. Every class on
this pair is killed by $l$. At the displacement of the
arrow the Shapovalov determinant has order exactly one,
and the image of the lower generator must pair integrally
with all the upper weight space by the raising relations.
The inverse matrix has at most a simple pole. Thus
\eqref{eq:anifrac} identifies this group with the residual
Hom line. A generator acts by a unit under $T$ modulo $l$
by Lemma~\ref{lem:anising}. Self extensions split by weights.

It follows that over $R$ all flags can be sorted in any
of the indicated orders by splitting reversed adjacent
sections. For an initial subset the subflag is intersection
with the indicated generic components, since the quotient
is weightwise free. Under $T$ the analogous assertion follows
from the same argument. A short exact sequence of flags is
exact on ordered pieces, by sorting the concatenated flags
using splitting interchanges between the two lists and
retaining equal labels together. Conversely exactness on
the pieces implies exactness.

Consider the following category of lattices. An object is a
full $R$-lattice $L\subset\bigoplus_{z\in S} V_z$ with
free successive pieces $L_z\subset V_z$ for intersection
with ordered initial subsets. At height one require splitting
over different pairs and singletons for that prime. In the
component $v\to w$ require the lattice to have the form
\begin{equation}\label{eq:anipair}
 \{(x,y):\, y\in (L_w)_{\mathfrak p},\
          x\bmod (L_v)_{\mathfrak p}=\phi(y)\},\qquad
 \phi:(L_w)_{\mathfrak p}\to
    l^{-1}(L_v)_{\mathfrak p}/(L_v)_{\mathfrak p}.
\end{equation}
Maps preserve the generic labels and carry lattice to lattice.
Exactness is tested on the pieces.

\begin{prop}\label{prop:anilattice}
The functor $T$ with its generic decomposition is an exact
equivalence between deformed flags on $S$ and these lattices.
\end{prop}
\begin{proof}
At height one this is the preceding calculation of extensions.
In detail, generically split a two-piece extension as in
\eqref{eq:anifrac}. On applying $T$, a lift of a lower
generator has upper component the evaluation of its fraction.
Thus \eqref{eq:anipair} records exactly the extension matrix
with the nonzero scalar of the residual arrow. A generic
block map is integral precisely when its two maps of pieces
are integral and respect this matrix by pushout and pullback.
This proves the statement over the DVR. Globally it proves
full faithfulness since a generic map is integral exactly
when integral at height one, weight by weight.

For essential surjectivity induct on the number of labels,
removing the first label $v$. The initial piece gives a
sum $A$ of copies of $\Delta_v$. Realize the remaining
lattice by a flag $B_1$ by induction. At each height-one
prime we now have a unique map in \eqref{eq:anifrac}
with the specified lattice. We prove that these maps extend
by evaluating them on homogeneous PBW generators $b$ of
$B_1$, lifted in flag order.

First work over $O=R_{\mathfrak q}$ at height two. For
each $b$ of weight $w$ we seek its image in
$A_{D,w}/A_{O,w}$. The images of $e_i b$ are known
inductively, since the raising errors belong to earlier
sections. The scalar image is also known, by the map
$T(B_1)_O\to T(A)_D/T(A)_O$ expressing $L_O$ as a
lattice extension. More explicitly choose the monomial
of $B$ shifting degree $w$ to relative degree zero and
apply this map to that monomial tensored with $b$.
Let $t_w:A_{O,w}\to T(A)_O$ be tensoring by the same
monomial. Consider the finite free matrix
\[
       A_{O,w}\longrightarrow
        \bigoplus_i A_{O,w+\alpha_i}\oplus T(A)_O,
               \qquad y\longmapsto ((e_i y)_i,t_w y).
\]
It has a left inverse over $O$. In fact $A$ is a sum of
standards for a highest label of the selected orbit. On each
copy the residual kernel consists of singular vectors killed
by scalar evaluation. Lemma~\ref{lem:anidihedral} makes each
of these kernels zero, so a maximal minor is a unit.
Apply a left inverse to the given values modulo integral
lattices. The result agrees at every height-one prime of
$O$ with the prescribed fraction, by the local computation.
This gives the next image uniquely. The negative action
extends these images on the free PBW basis. All relations
hold by height-one detection.

For clarity, the last passage from the height-two tests
to $R$ uses the following elementary fact, also useful below.
A family of fractions modulo a finite free lattice, given at
height one and zero outside finitely many primes, extends
over $R$ if it extends at all height-two localizations.
Choose a common denominator $d$ and identify the required
sections with elements of a free $R/(d)$-module. A local
solution is killed by $d$ by height-one detection. The
module over $R/(d)$ satisfies $S_2$ and has only minimal
associated primes, as $R$ is regular. Thus a section over
the total quotient ring which extends at height one on
this hypersurface extends everywhere. Indeed adjoining
it gives a finite enlargement. At a minimal point of the
support of a nonzero quotient, this quotient has depth
zero, the original module has depth at least two and
the enlargement has depth at least one as a submodule of
the total quotient module. The depth lemma contradicts
this. This proof includes nonreduced $d$.
Apply the fact to each generator. The resulting map
in \eqref{eq:anifrac} has the prescribed lattice by
intersection at height one. This proves the proposition.
\end{proof}

\subsection*{Reading multiplicities on a finite interval}
A list $S$ is convex if it contains every label on a
directed path between its members. Write $z\succeq b$ for
reachability from $z$ to $b$, equality allowed.

In this subsection and in the comparison of the two orbits,
$N(z,b)$ denotes $[M(z):L(b)]$ at the closed point of $R$.
We write $\le$ for the ordinary weight order, reserving
$\succeq$ for reachability.

\begin{lem}\label{lem:aniproj}
Let $S$ be a finite convex subset of the noncritical orbit
with least label $b$ for reachability. In the exact category
of its flags there is a projective $P_b$ with a deflation to
$\Delta_b$ and higher flag kernel, with local endomorphism
ring and with section multiplicities
$(P_b:\Delta_z)=N(z,b)$ for $z\in S$. It is unique up to
isomorphism among projectives with such a deflation and
local endomorphism ring.
\end{lem}
\begin{proof}
Use the finite Levi reduction above when necessary. Let
$\Omega$ be the union of the ordinary weight cones below
the maximal labels of $S$ and put
$H=\{z\in\Omega:z\ge b\}$. This set is finite. We first
allow all weights in $\Omega$, with the prescribed common
deformation and parity convention. Suppress the deformation
in weight subscripts and denote reduction modulo the maximal
ideal $\mathfrak m$ of $R$ by a bar.

\smallskip
\noindent\emph{Evaluation at $b$.}
Take the cyclic Borel module $B_0$ generated at $b$,
free over $U_R(\n^+)$ modulo the homogeneous spaces of
degrees $\nu$ for which $b+\nu\notin\Omega$. The excluded
degrees are upward closed. Induce $B_0$ to obtain $P$.
By PBW its weights lie in $\Omega$ and its weight spaces
are finite free. Evaluation on the cyclic generator gives
$\operatorname{Hom}(P,M)=M_b$ for every module in this
category. In particular $P$ is projective, $E=\End(P)$
is finite free over $R$, and $\overline E=\End(\overline P)$
by the same representation of evaluation after reduction.

For $c\in\Omega$ the space $L(c)_b$ is a right
$\overline E$-module by precomposition. Every weight-zero
word acts on it, since the image of the cyclic generator
under that word determines an endomorphism of $\overline P$.
Thus each nonzero $L(c)_b$ is simple over $\overline E$,
as any nonzero vector generates $L(c)$. For $c>b$ with
$L(c)_b\ne0$, some homogeneous raising operator takes a
vector there to a nonzero highest vector, by PBW and
simplicity. A lowering operator takes this highest vector
back to a nonzero vector of weight $b$. The composite kills
$L(b)_b$. Hence $L(b)_b$ is distinguished from all the
other nonzero evaluations.

In $\overline E/\rad\overline E$ take the identity of the
one-dimensional factor corresponding to $L(b)_b$, zero on
the other factors. Lift this idempotent through the nilpotent
radical and then through $\mathfrak m E$ by completeness
to an idempotent $e\in E$. For instance, replacing an
approximate lift $u$ by $3u^2-2u^3$ squares the ideal
containing its idempotency error. Put $Q=eP$. This is
projective, and $\End(Q)=eEe$ is local. Indeed its
reduction has nilpotent radical with quotient $\C$, and
elements invertible modulo $\mathfrak m$ lift to units
by completeness. On the special fiber
\[
    \dim_{\C}\operatorname{Hom}(\overline Q,M)
       =\dim_{\C}(M_b\bar e)=[M:L(b)]
\]
for modules supported in $\Omega$ with finite weight spaces.
This follows by exactness from the calculation on simples.
For a finite filtration down to $b$, choose a maximal
occupied weight in $H$, take a cyclic highest weight
submodule there and separate its simple quotient. Induct
on the sum of the dimensions in $H$. Pieces missing $H$
contribute zero.

\smallskip
\noindent\emph{The flag of $Q$.}
Filter $B_0$ by upper subsets of $H$, adding one weight
at a time, and induce. For an upper subset $U$ the resulting
submodule of $P$ is generated by the full spaces $P_z$ for
$z\in U$. Indeed PBW expresses $P_z$ using only generators
of $B_0$ at weights $\ge z$. Thus the filtration is
preserved by $e$. On each section, a sum of copies of
$\Delta_z$, the projector acts on the free multiplicity
module by its action at the top. Its image is free since
$R$ is local. This gives a Verma flag of $Q$. For $z\in H$
we obtain
\[
   (Q:\Delta_z)
     =\dim_{\C}\operatorname{Hom}(\overline Q,\nabla_z)
     =[\nabla_z:L(b)]=N(z,b),
\]
where $\nabla_z$ is the dual Verma over $\C$. The first
equality uses the vanishing of first extensions from
Vermas to dual Vermas proved above and the fact that the
corresponding Hom has dimension $\mathbf 1_{v=z}$ for
source $M(v)$, by cyclicity and restricted duality. The
last equality uses equality of the two Verma characters.

\smallskip
\noindent\emph{Removing the sections outside $S$.}
The larger set $H$ can contain critical labels, even among
the sections of $Q$. For $v\in S$ and $z\in H\setminus S$
with $N(z,b)>0$ we claim that
\[
       \operatorname{Ext}^1_{\g,R}(\Delta_z,\Delta_v)=0
\]
in the category with diagonal Cartan action.
Indeed $M(v)$ has no nonzero singular vector of weight
$z$. Such a vector would give $N(v,z)>0$. Since $v$ is
noncritical, $v$ would reach $z$ by real steps. These
preserve noncriticality, so $N(z,b)>0$ would in turn imply
$z\succeq b$. Convexity would give $z\in S$.

To pass to the deformation, choose bases $x_j$ of the
positive root spaces of weights $\gamma_j$ with
$z+\gamma_j\le v$. Only finitely many occur. The map
\[
    A:(\Delta_v)_z\longrightarrow
      \bigoplus_j(\Delta_v)_{z+\gamma_j},
    \qquad y\longmapsto (x_jy)_j
\]
is injective after reduction by the singular vector test,
so has a left inverse over $R$ by a unit maximal minor. Denote this left inverse by \(L\).
In an extension of $\Delta_z$ by $\Delta_v$ lift the
generator of $\Delta_z$ to $u$ at weight $z$. Over $D$ the
extension splits, since $(\Delta_v)_D$ is a dual Verma.
Consequently $(x_ju)_j$ belongs to the image of $A_D$.
Put \(w=(x_ju)_j\) and \(y=Lw\). Since \(AL\) restricts
to the identity on \(\im A_D\), the equation \(Ay=w\)
holds over \(D\), hence also over \(R\) by torsion freeness
of the target. All other
positive root spaces kill $u$ by weights. Hence $u-y$
splits the extension over $R$. This argument makes no
assumption on the criticality of $z$.

Whenever a section in $S$ immediately precedes an outside
section, the vanishing just proved allows us to interchange
them. This puts all outside sections in an initial subflag
$J$ without ordering them among themselves. Put $P_b=Q/J$.
For any flag $X$ on $S$ we have $\operatorname{Hom}(J,X)=0$.
Over $D$ a Verma of an outside label cannot map nontrivially
to a simple Verma of a distinct label, and $X$ is torsion
free. Thus $\operatorname{Hom}(P_b,X)=\operatorname{Hom}(Q,X)$
by pullback, proving projectivity on $S$. In particular
every endomorphism of $Q$ preserves $J$. Every endomorphism
of $P_b$ lifts to $Q$ by projectivity of $Q$ in the larger
category. Hence $\End(P_b)$ is a quotient of the local
ring $\End(Q)$.

Sort the remaining flag in reachability order. Its unique
section at $b$ comes last, giving the required deflation
and showing that $P_b\ne0$. For uniqueness lift any two
such deflations through each other by projectivity. Each
composite induces the identity on $\Delta_b$, so its
difference from the identity cannot be a unit. Locality
makes both composites invertible.
\end{proof}

\smallskip
\noindent\emph{A critical section in the larger truncation.}
Consider the ordinary symmetric Cartan matrix
\[
   \begin{pmatrix}2&-4&-1\\-4&2&0\\-1&0&2\end{pmatrix},
   \qquad \eta=\alpha_1+\alpha_2,\qquad
   \beta=s_2s_1\alpha_3=\alpha_1+4\alpha_2+\alpha_3 .
\]
Here $\eta$ is imaginary, $\eta^2=-4$ and $(\eta,\beta)=-11$.
Let $\xi=b+\rho$ have simple pairings $(t,2-t,3t-9)$
with $t$ transcendental. Then $(\xi,\eta)=2$ and
$(\xi,\beta)=-1$. To check noncriticality of $b$, suppose
$2(\xi,\gamma)=\gamma^2$ for a positive integral multiple
$\gamma$ of a positive imaginary root. The coefficient of
$t$ forces $\gamma=x\beta+y\eta$ with $x,y\in\Z$. The
$\alpha_3$ coefficients of $\gamma$ and $s_\beta\gamma$
give $0\le x\le11y$, hence $y>0$. But the equality becomes
$x(x+1-11y)=2y(y+1)$, impossible for $x<11y$ and requiring
$11=2(y+1)$ for $x=11y$.

Take $a=b+\beta$ and $S=[b,a]$. There is an arrow
$a\to b$. The label $z=b+\eta$ lies between $b$ and $a$
in ordinary order and is critical since
$2(z+\rho,\eta)=\eta^2$. In $M(z)$ with highest vector
$u_z$, the nonzero vector
\[
     \big((t-3)f_1f_2-(t+1)f_2f_1\big)u_z
\]
is singular. Indeed the matrices of the first two
raising operators on the ordered pair
$f_1f_2u_z,f_2f_1u_z$, with output bases $f_2u_z,f_1u_z$
respectively, have rows
\[
 (t+1,\ t-3),\qquad (-t-1,\ 3-t).
\]
Both annihilate the displayed column of coefficients.
The third raising operator commutes with $f_1,f_2$.
The two words are independent since no Serre relation
has degree $\alpha_1+\alpha_2$ here.
Thus $N(z,b)>0$ and $\Delta_z$
occurs in $Q$, although no path of real reflections joins
$z$ to $b$.

\subsection*{The map on labels and the case of a kernel}
On the two reflection orbits use the map
\[
        p(z')=\lambda+\psi(z'-\lambda').
\]
It is onto and bijective on the incoming and outgoing
arrows separately at each label, by the pairing conditions.
Labels in the same fiber differ by elements of
$\ker\psi$ orthogonal to every primed root. Translation by
such a difference preserves the entire primed orbit since
it commutes with the shifted reflections and takes one point
to a point of that orbit. Thus the group $K$ of these
translations acts freely and transitively on each fiber.
They preserve Verma multiplicities by twisting by a character
zero on the derived algebra. At each prime of height at most
two, keep just the arrows whose parameters belong to the
prime. Over each connected component of this graph the
map is a disjoint union of copies. Indeed paths lift
uniquely in either direction and the difference around a
lifted loop belongs to the span of the corresponding primed
directions, on which $\psi$ is injective.

Fix a finite interval $S=[b,a]$ on the ambient side,
choose $b'$ over $b$, and put
\[
     S'=\{z'\in p^{-1}S:z'\succeq b'\}.
\]
It is an upper subset of the full preimage, convex in the
orbit, with least label $b'$. It is finite since all its
members lift paths in the finite acyclic graph $S$ ending
at $b$. There is at most one arrow between two given labels.
We use Proposition~\ref{prop:anilattice} for the next argument.

\begin{lem}\label{lem:anipush}
On these lattices merge all generic spaces with the same
image, retaining the underlying lattice. This defines an
exact functor $p_!$ with an exact right adjoint on $S'$.
The image of the projective $P_{b'}$ has local
endomorphism ring.
\end{lem}
\begin{proof}
Use an order on $S'$ pulled back from $S$, with arbitrary
tie breaking. Grouping pieces preserves freeness and
exactness. Within each group the sections split, since
there are no arrows between lifts of the same vertex.
At height one disjoint copies of pairs, including
restrictions to singletons, give precisely the allowed
form \eqref{eq:anipair}. This proves the first assertion
about $p_!$.

For the right adjoint copy the generic spaces of $L$ at
all lifts in $S'$. At each height-one prime copy the
lattices of pairs and singletons. If a pair is cut, only
its upper vertex can be retained, and we take its initial
piece. We justify that these local data give a lattice
with the stipulated free filtration over $R$.

At height two the localization of $L$ splits according to
the components at that prime. Indeed the generic projections
preserve every height-one localization there, so preserve the
free lattice by intersection. In each copy of a component
retain the upper subset prescribed by $S'$. This is an
initial subflag for a suitable order. To see this using
only the local order, restrict the actual flag to this
local ring and split and sort by the local arrows, as
proved using \eqref{eq:anifrac}. The result gives the
prescribed height-one data and free pieces over the
height-two localization. The same holds for a quotient
by any ordered initial subset.

For globalization induct on the number of ordered pieces.
First realize the later quotient, then write the desired
lattice as an extension by the initial free piece in the
fixed generic direct sum. Its height-one data are maps
from the later lattice to the fraction space of the first
piece modulo its lattice. They are zero except at finitely
many primes, and extend at height two by the preceding
construction. The already constructed later lattice agrees
there by intersection. The elementary fact in the proof
of Proposition~\ref{prop:anilattice} supplies the map
globally, giving the desired lattice. This construction
is functorial by testing integral maps at height one,
and exact by the ordered pieces.

For adjunction, a generic map out of the merged spaces
amounts to maps from individual spaces to the corresponding
copies. At height one the integrality tests agree on each
copy of a pair. A cut copy maps into the upper piece by
intersection with the upper generic space. This proves
adjunction by height-one detection.

Finally write $P'=P_{b'}$. Endomorphisms of $p_!P'$ split
into components of degree $\kappa\in K$, meaning that the
generic block at $z'$ goes to $z'+\kappa$. Each degree
part separately preserves the lattice. This is checked
at height one by taking the maps between individual copies
of the same pair or singleton, whose two endpoints, if
both present, differ by the same translation. Equivalently,
on the union of the two finite translated supports the
degree part is a map to a translate of the original object,
with sign of translation determined by the convention.
Zero spaces outside a support do not change the lattice
test. Translation preserves indecomposability since it
preserves the labeled lattice conditions.
The degree-zero ring is $\operatorname{End}(P')$, local.
Two opposite nonzero degrees compose into its radical.
Otherwise one indecomposable would split off a nontrivial
translate, forcing an isomorphism, impossible for a
nonempty finite support in a torsion-free lattice.

For detail, the sum of the radical in degree zero and all
nonzero degrees is consequently an ideal with division
ring quotient. Modulo the maximal ideal of $R$ this ideal
is nilpotent. Indeed the endomorphism ring is finite over
$R$, with finite degree support. In any sufficiently long
nonzero homogeneous product some partial degree must recur
more often than the nilpotence index of the degree-zero
radical modulo the maximal ideal. The intervening products
belong to that radical, a contradiction. Completeness now
gives locality of the full endomorphism ring.
\end{proof}

\begin{proof}[Proof of Theorem~\ref{thm:ani}]
By the exact right adjoint, $p_! P_{b'}$ is projective.
Its only section over $b$ is $\Delta_b$ since a strict
path cannot project to a closed path. It has a deflation
to that standard with higher flag kernel. By the two
preceding lemmas it identifies with $P_b$. Counting the
sections over $a$ gives
\[
     N(a,b)=\sum_{p(z')=a}N'(z',b')
            =\sum_{p(w')=b}N'(a',w') ,
                  \qquad p(a')=a .
\]
Only lifts on directed paths contribute. The second equality
translates each $z'$ to $a'$ and translates $b'$ by the
same element of $K$. This gives a bijection of the summands.
The formula also holds if $b$ is unreachable, as paths
project to paths.

Row summation over fibers commutes with multiplication
of triangular matrices invariant under the translations.
Indeed group intermediate labels by image and use the
independence of the starting lift in the second factor.
All relevant path sums are finite. Hence the same equality
holds for the inverse multiplicity matrices. Writing
$P=e^{-a}\ch M(a)$ and $X^d=e^{-d}$, triangular inversion
gives
\[
        P^{-1}e^{-a}\ch L(a)
            =\sum_{a\succeq b} (N^{-1})(a,b)\,X^{a-b}.
\]
The primed expression pushes forward to this one since
$\psi(a'-w')=a-p(w')$. For the prescribed highest weight
this is the asserted character identity.
\end{proof}

\section{The first period for orthosymplectic currents}\label{sec:gradefirst}

Let \(\g=\osp(2m+\epsilon|2n)\), \(m\ge3\), \(n\ge1\),
\(\epsilon=0,1\), and let \(N\) be the natural module.
Use \(B(x,y)=\tfrac12\str_N(xy)\), so \(e_i^2=1\) and
\(d_j^2=-1\). The shifted level is \(K=p/q\) with
\(p\in\Z\setminus\{0\}\), \(q>0\) and \(\gcd(p,q)=1\).
For \(\epsilon=1\) assume \(q\) odd. We allow any horizontal
positive system and take all positive modes to be positive.
In this section assume the horizontal shifted weight is zero.
Thus the horizontal simple top is \(V=L_{\g}(-\rho_f)\).
Use \(z=e^{-\delta}\) to record loop degree and write
\(F_K(V;z)\) for the normalized character with this top.

\begin{theorem}[First-period comparison]\label{thm:gradefirst}
The integral roots are the full real strings with mode in
\(q\Z\), and the character comparison holds in every loop
degree strictly below \(2q\). More precisely, writing \(C\)
for the horizontal quadratic Casimir and
\[
 D_{\g,V}=\tfrac12(C_{\g\otimes V}-1\otimes C_V),\qquad
 E(V)=(\g\otimes V)_{D_{\g,V}\sim p},
\]
where \(\sim\) denotes generalized eigenspace, we have
\begin{equation}\label{eq:firstperiod}
 F_{p/q}(V;z)\equiv F_p(V;z^q)
 \equiv F_f(V)-z^q\,\frac{\ch\ker((D_{\g,V}-p)|_{E(V)})}
                            {\ch M_{\g}(-\rho_f)}
                  \pmod {z^{2q}} .
\end{equation}
All ratios on the right are taken in the horizontal completion
after cancellation of the highest exponential. The
positive Jantzen submodules in degree \(q\) of the module
induced from the fixed simple top, under variation of the
level, have the same horizontal characters as their degree-one
counterparts at \(p\). This includes every positive index.
\end{theorem}

The crux is the passage from an order of vanishing to an
isomorphism of torsion modules. In particular we need to
control nilpotent parts of the horizontal Casimir.

\subsection*{The relative map and its inverse}

All initial roots have modes divisible by \(q\).
Indeed the square-two and square-minus-two roots require
\(jK\in\Z\), the long even lines require \(jK\in2\Z\)
when indivisible, and the short roots of type \(B\) require
\(2jK\in\Z\). Isotropic ties are horizontal. Reflections in
like-parity differences at all modes in \(q\Z\) transport
the mixed ties to all mixed roots at those modes. Adding
\(d_i+e_k+r q\delta\) and \(d_i-e_k\) supplies
\(2d_i+r q\delta\). In type \(B\) the \(e_k\)-strings are
initial, so the isotropic rule supplies the \(d_i\)-strings
as well. The union has precisely the asserted modes and is
closed. In type \(B\) oddness of \(q\) also preserves which
long roots are doubles. Thus the primed presentation has
shifted level \(p\) and \(\delta'\mapsto q\delta\).
By support, it suffices to compare degree \(q\) with degree one.

Set \(R=\C[[t]]\) and \(k=(p+t)/q\), so \(qk=p+t\).
The central form is \(kB-\tfrac12\operatorname{Kill}_{\g}\).
Use \(U\) for a horizontal top with scalar Casimir, initially
\(V\) or the horizontal Verma of shifted weight zero. Write
\[
 Y_j(U)=U(\g\otimes s^{-1}\C[s^{-1}])_j\otimes U,\qquad
 Z_j(U)=Y_j(U^\vee)^\vee,\qquad
 A_j(U):Y_j(U)\longrightarrow Z_j(U).
\]
Here \(j\) is the sum of the absolute negative modes and the
two families are extended over \(R\). The map between the
induced and dual induced modules extends the identity on \(U\).
Use ordinary contravariant duality for a Cartan-fixing
product-reversing anti-involution, taking opposite modes and
opposite finite roots. All constructions are natural in
parity-preserving maps of the top. Write \(D_{T,U}\) for the
half-Casimir increment under adjoining \(T\), and \(D_j\) for
this increment on \(Y_j(U)\).

For a tensor \(\Omega=\sum_a u_a\otimes v_a\) inverse to
\(B\), using super signs, the energy identity on \(Y_j\) is
\begin{equation}\label{eq:resenergy}
   jk-D_j=\sum_{r=1}^j\sum_a u_a(-r)v_a(r).
\end{equation}
Indeed \(C(0)/2+\sum_{r>0,a}u_a(-r)v_a(r)\) has commutator
\(lk x(-l)\) with \(x(-l)\), \(l>0\). To verify this, put
\(T_r=\sum_a u_a(-r)[v_a,x](r-l)\).
Invariance of \(\Omega\) gives the noncentral contribution
\(\sum_{r>0}(T_r-T_{r+l})+(T_0-T_l)/2\).
Pair \(T_r\) with \(T_{l-r}\) using the super-antisymmetry
of \(\sum_a u_a\otimes[v_a,x]\). Their sum is
\((C_{\rm ad}x)(-l)\), so the contribution is
\(l(C_{\rm ad}x)(-l)/2\). This cancels the Killing correction
to the central term. Evaluation on the top proves
\eqref{eq:resenergy}.

For a finite tensor factor of weight \(\beta\), the diagonal
increment on a Verma section of previous shifted label \(\eta\)
is \((\eta,\beta)+\beta^2/2\). This follows from the tensor
identity for induction and a weight filtration of the finite
factor over the horizontal Borel. It bounds the spectrum
also on quotients and duals. At \(\eta=0\) the spectra of
the \(D_j\) are integral in type \(D\) and half-integral
in type \(B\), by the root lattices. Thus \(jk-D_j\) is
invertible for \(0<j<q\). Inductively \(A_j\) is invertible
there. In fact a vector of its special-fiber kernel is killed
by all positive modes by the lower isomorphisms, and then
vanishes by \eqref{eq:resenergy}. The matrices are square
on each weight. Over the fraction field the same argument
also gives invertibility in degree \(q\). Consequently
\begin{equation}\label{eq:resreg}
 B_q=(qk-D_q)A_q^{-1}
      =\sum_{r=1}^q\sum_a u_a(-r)A_{q-r}^{-1}v_a(r)
          \colon Z_q(U)\longrightarrow Y_q(U)
\end{equation}
is regular. In particular this regular map is natural also
at \(t=0\). In degree one there is a natural isomorphism
\[
 L:Z_1(U)\longrightarrow\g\otimes U,\qquad
 L(y)=\sum_a u_a\otimes v_a(1)y .
\]
The positive modes on \(Z_1\) evaluate the dual of the free
one-mode space via the anti-involution. This proves invertibility
and independence of the level. At shifted level \(qk\)
one has \(L A_1=qk-D_{\g,U}\) by \eqref{eq:resenergy}.

\subsection*{The size of the pole module}

For a torsion module with finite-length weight spaces write
\(\ch_{\rm len}\) for the character counting the \(R\)-lengths.
For \(U=V\) the relative determinant gives
\begin{equation}\label{eq:reslength}
         \ch_{\rm len}\coker A_q(V)=\ch E(V).
\end{equation}
Here are details of the specialization. On a horizontal Verma
\(M_f[\eta]\) of shifted label \(\eta\) in the root lattice,
the relative determinant equals the ambient determinant
divided by the induced horizontal determinant. This is the
factorization used in Lemma~\ref{le:rel}, done first with all
parameters free. Every nonhorizontal real factor is transverse
to the level variable, and the imaginary factors are units.
A vanishing factor of positive mode \(r\) requires \(q\mid r\)
by the same lattice calculation, including at the shifted
labels \(\eta\). Thus only a first power at \(r=q\) can
contribute in degree \(q\). With real root \(q\delta-\beta\)
the condition is
\[
            (\eta,\beta)+\beta^2/2=p.
\]
For type \(B\), \(q\) is odd so a long root here is indivisible.
At a short odd root the required multiplicity one is odd.
The isotropic denominator makes no additional correction
in this first degree. Each such factor contributes exactly
\(\ch M_f[\eta+\beta]\) in the length character, by the
determinant exponents of \cite{G}. This sum is also the
character of the generalized \(p\)-part of
\(\g\otimes M_f[\eta]\) by the tensor filtration. A zero
weight of \(\g\) cannot contribute because \(p\ne0\).

Both sides are additive in the top. On the left this follows
from the two exact functors and their natural map, generically
invertible on all subquotients by the energy argument. On
the right take generalized eigenspaces for the natural
increment, allowing the Casimir on the top itself to act
as an operator. Finite-type horizontal Vermas have finite
length. Triangular inversion gives \eqref{eq:reslength} for
the simple top, weight by weight. In this inversion only
finitely many rows enter a fixed weight, since the negative
mode space at fixed loop degree is finite dimensional before
tensoring with the top.

The Verma flag of \(E(M_f[0])\) has one section for each
\(\beta\) of square \(2p\) in the adjoint representation.
The only nonempty possibilities are
\[
\begin{array}{c|c|c}
 p&\beta&\text{chosen maximal weight }\theta\\ \hline
 1&\pm e_i\pm e_j\ (i<j)&e_1+e_2\\
 -1&\pm d_i\pm d_j\ (i<j)&d_1+d_2\\
 -2&\pm2d_i&2d_1
\end{array}
\]
Discard an empty row. Each row is a single orbit of the
horizontal even Weyl group. If the row is empty,
\eqref{eq:reslength} already proves the assertion.

\subsection*{Detecting the top by evaluation}

For this step choose the horizontal order with the \(e_i\)
first if \(p=1\), and the \(d_i\) first otherwise. Let
\(\lambda_f=-\rho_f\) in that order. The weight
\(\lambda_f+\theta\) has multiplicity one in \(E(V)\).
Indeed it has multiplicity one in \(E(M_f[0])\) by the flag.
For \(p=1,-2\) the corresponding weight of \(\g\) is
highest, so the quotient to \(V\) retains this line.
For \(p=-1\) the only adjoint weight strictly above \(\theta\)
is \(2d_1\), differing by the even simple root \(d_1-d_2\).
The horizontal Verma radical vanishes on that first lowering
space since the unshifted coroot label is \(-1\). Thus the
quotient again retains the line. By \eqref{eq:reslength}
the inverse \(A_q(V)^{-1}\) has a simple pole of rank one
in this weight. Its residue has image the kernel line of
the specialized \(A_q\), spanned by a vector \(w\) killed by
all strictly positive modes.

Put \(B_0=\End N=N\otimes N^*\). For a vector of positive
loop degree define the evaluations \(\Phi_s\) by substituting
\[
       x(-r)\longmapsto\sum_{i=1}^s z_i^r L_{x,i}
\]
into negative words acting on \(1^{\otimes s}\otimes V\),
where \(1\) is the identity of \(N\) and \(L_{x,i}\) denotes
left multiplication in the \(i\)-th matrix factor. The
substitution respects the Lie brackets. Write
\(\Phi_1(w)=z_1^q a\). We claim \(a\ne0\).

For this claim only the necessity of the Ward equations is
needed. We give the details since the permutation identity
for the general linear natural module is unavailable here.
Let \(N_i,\bar N_i\) be the natural and dual legs at site
\(i\). Put
\[
 A_i^\circ=D_{B_{0,i},\,(\bigotimes_{j\ne i}\bar N_j)\otimes V},
 \qquad Q_{ij}=\Omega_{N_i,N_j}-\Omega_{\bar N_i,\bar N_j}.
\]
Operators act on the indicated legs with super signs.
For any vector \(v\), writing \(F=\Phi_s\) and \(h=p/q\),
one has
\begin{equation}\label{eq:resward}
 \left(h z_i\partial_{z_i}-A_i^\circ
       -\sum_{j\ne i}\frac{z_i}{z_i-z_j}Q_{ij}\right)Fv
   =\sum_{r>0,a}z_i^r L_{u_a,i}F(v_a(r)v).
\end{equation}
To check this, move the nondifferential terms to the right.
Using equivariance of \(F\), the resulting right side as an
operator is
\[
 H_i=\sum_{r\ge0,a}z_i^r L_{u_a,i}F v_a(r)
       -\sum_a R_{u_a,i}(v_a)_V F
       +\sum_{j\ne i}\frac{z_j}{z_i-z_j}Q_{ij}F ,
\]
where \(R_x b=(-1)^{|x||b|}b x\). This expansion uses equality
of the scalar Casimirs of \(N,N^*\). It vanishes on the top.
In \(H_i x(-l)-(\sum_jz_j^l L_{x,j})H_i\) the commutator
terms at \(r\ge l\) cancel against the left-action commutators
by invariance. The central part is
\(l z_i^l L_{\kappa^\sharp x,i}F\), with \(\kappa^\sharp\)
the endomorphism of the current form relative to \(B\).
For \(0\le r<l\) the terms at \(j\ne i\) sum to
\[
 \frac{z_j(z_i^l-z_j^l)}{z_i-z_j}
          [\Omega_{N_i,N_j},L_{x,j}]F ,
\]
cancelled by the pair term. At \(j=i\) they sum to
\(l z_i^l L_{C_{\rm ad}x,i}F/2\), by the antisymmetry
used in \eqref{eq:resenergy}. This is the derivative
recursion, proving \eqref{eq:resward}.

If \(a=0\), suppose \(s\ge2\) is the least number of sites
with \(Fw\ne0\). Such an \(s\) exists since at maximal
PBW length the part involving every site is the
super-symmetrized PBW symbol evaluated by the faithful
inclusion \(\g\subset B_0\). Every monomial of \(Fw\)
has all exponents positive, by setting one variable to
zero. Take its lexicographically greatest exponent tuple
\((b_1,\ldots,b_s)\). Expand \eqref{eq:resward} for the last
site in \( |z_1|\gg\cdots\gg|z_s|\). Every pair coefficient
strictly lowers lexicographic order. Thus the leading
coefficient is killed by \(h b_s-A_s^\circ\). The increment
has integral spectrum in type \(D\) and half-integral spectrum
in type \(B\). Indeed the weights of the dual legs have
integral coordinates and those of \(B_0\) have even coordinate
sum in type \(D\). Since \(0<b_s<q\) the operator is a unit.
This contradiction proves the claim. At a single site the
same equation gives \(D_{B_0,V}a=p a\).

Identify \(N^*=N\) by the form. Let \(P\) interchange
the two copies of \(N\) with super signs and let \(P_-=(1-P)/2\).
Its image is \(\g\) via the form identification. Put
\(D_1^\circ=D_{N_1,V}\) and \(D=D_{N^{\otimes2},V}\).
In this normalization
\(\Omega_{12}=P-Q\), where \(Q\) contracts the two factors
and inserts the invariant tensor. Indeed the inverse tensor
for the matrix supertrace acts by \(P\), and orthogonal
projection on skew adjoints in its first leg subtracts the
partial transpose and divides by two. The factor
\(\tfrac12\) in \(B\) removes the division. This argument
also works when \(N\) has superdimension zero.
On the generalized \(p\)-space \(Q\) vanishes, since it
commutes with \(D\) and its image has increment zero.
We have \(D=D_1^\circ+PD_1^\circ P+\Omega_{12}\).
If \(P_-a=P_-D_1^\circ a=0\), then \(Pa=a\) and
\(D_1^\circ a=(p-1)a/2\). This is impossible. In the Verma
filtration by successive natural factors the \(D_1^\circ\)-spectrum
on the generalized \(p\)-space is \(1/2\) in the first row
of the table and \(-1/2\) in the other two rows. Indeed
the sum of the two weight shifts must have square \(2p\),
forcing both letters to have the indicated species.
The zero weight in the natural module in type \(B\) gives
no such pair. The increments commute by nesting, so the
bound passes to \(V\).

We may therefore fix one of the two natural horizontal maps
\[
 \pi_U=P_-\,\Phi_1|_{z_1=1},\qquad
 \pi_U=P_-D_1^\circ\,\Phi_1|_{z_1=1},
 \qquad Y_q(U)\longrightarrow\g\otimes U ,
\]
such that \(\pi_V w\ne0\). In both cases we identify the
skew space with \(\g\). Only injectivity on the one
specified line has been used.

\subsection*{Propagation of the leading scalar}

With the chosen \(\pi\) set
\[
    \pi_U^\sharp=(\pi_{U^\vee})^\vee L^{-1}
                   \colon\g\otimes U\longrightarrow Z_q(U),
    \qquad
    T_U=\pi_U B_q\pi_U^\sharp .
\]
This is a natural regular horizontal endomorphism of
\(\g\otimes U\). Over the fraction field it satisfies
\begin{equation}\label{eq:residueT}
  T_U=(qk-D_{\g,U})\pi_U A_q(U)^{-1}\pi_U^\sharp .
\end{equation}
On \(E(V)_{\lambda_f+\theta}\) its specialization is nonzero.
In fact the prefactor on that line is \(t\). The simple-pole
residue of the inverse form has the shape \(c w w^{\rm t}\)
with \(c\ne0\), after the normalized self-duality of \(V\)
and weightwise dual bases. This follows by symmetry of the
contravariant form and the one-dimensional kernel. The two
outside maps take this residue to a nonzero rank-one map
because \(\pi_V w\ne0\) and the transpose is taken through
an isomorphism. More explicitly, on the weight in question
\(\pi_V A_q^{-1}\pi_V^\sharp\) has leading term a multiple of
\((\pi_V w)(\pi_V w)^{\rm t}L^{-1}\). Its residue commutes
with \(D_{\g,V}\), so its nonzero image in the \(p\)-line
must come from that same generalized eigenspace.

We show that \(T_V\) is invertible on \(E(V)\otimes R\)
for every horizontal order. Take a free horizontal Verma
\(M_f[\eta]\) with variable shifted weight \(\eta\). All
operators in \eqref{eq:resreg} are regular near
\((\eta,t)=(0,0)\), weight by weight, by the lower-degree
argument. They are rational in the parameters by the finite
matrices on each weight. For generic \(\eta\) the eigenvalues
\[
                  d_\beta(\eta)=(\eta,\beta)+\beta^2/2
\]
on \(\g\otimes M_f[\eta]\) for the nonzero adjoint weights
are pairwise distinct and nonzero. Each eigenspace is a
single Verma, by the tensor filtration, so \(T\) acts on it
by a scalar \(r_\beta(\eta,k)\). In a Verma filtration of
the tensor product the root sections are therefore preserved
in the following precise sense. Group the zero weights of
\(\g\) into one Borel filtration quotient. Generically every
filtration term is the sum of the corresponding spectral
spaces, including the entire zero part if present. Thus
\(T\) preserves the filtration. The terms and quotients
are free in each weight over the local parameter ring, so
preservation extends over that ring. The actions on the
nonzero-root sections remain scalar by the same argument.
In particular every \(r_\beta\) is regular at \((0,p/q)\).
The specialization on the generalized \(p\)-part has the
resulting scalar diagonal blocks. Equivalently split off this
part after completion using the factors of the characteristic
polynomial whose roots specialize to \(p\), separated by
units from the remaining roots.

These scalars have the following covariance, with \(s\) any
finite even Weyl reflection, in the form
\begin{equation}\label{eq:gradecov}
             r_{s\beta}(\eta,k)=r_\beta(s\eta,k).
\end{equation}
In this formula the order may be changed by finite isotropic
odd reflections without changing the scalars in fixed weight
coordinates. Indeed a generic horizontal Verma is the same
module in the new presentation, of the same shifted weight,
possibly up to parity. The maps are intrinsic to the
horizontal module. One may fix a single anti-involution
throughout, since it interchanges opposite root spaces for
every base. The constructions use only even maps and commute
with a parity change of the top.

For a simple even root \(\alpha\), specialize on
\(\langle\eta,\alpha^\vee\rangle=l\) at arbitrarily large
positive integers \(l\). For generic remaining parameters
the nonzero eigenvalues are still distinct and avoid zero,
since only finitely many coincidences are possible identically
on one of these hyperplanes. Use the Verma inclusion
\(M_f[s\eta]\hookrightarrow M_f[\eta]\) given by \(f_\alpha^l\).
Naturality compares exactly the two eigenvalues in
\eqref{eq:gradecov}, which agree by invariance of the form.
The same argument for a multipliable odd simple root uses
odd positive integers \(l\) for its own coroot label and
\eqref{eq:oddstring}. The inclusion is injective by the PBW
ordering with this simple string last. We may keep the
level generic for these inclusions. Inverses on lower
grades are regular there, since their possible resonances
vary with the level. Infinitely many parallel hyperplanes
give the rational identity. To generate the finite Weyl
group, move either species of letters to the end by generic
odd changes. This gives all adjacent differences within a
species, the last sum in type \(D\), the last short axis
in type \(B\) and the symplectic sign reflection at the
last symplectic letter. Arbitrary even positive systems are
also related by renaming the coordinates, or equivalently
by transporting the form and generators. The evaluation
and the skew projection use only this form.

At \(\eta=0\) equation \eqref{eq:gradecov} gives a common
diagonal scalar on the entire row. In the chosen order it
is nonzero by the highest line calculation and the natural
surjection \(E(M_f[0])\twoheadrightarrow E(V)\), an
isomorphism on that line. The common scalar is independent
of the order by the generic comparisons. It follows by the
finite filtration that \(T\) is invertible modulo \(t\) on
\(E(M_f[0])\), and hence on its simple-top quotient
\(E(V)\) by naturality and finite weight dimensions.
Lifting on each weight proves the asserted invertibility
over \(R\).

\subsection*{Comparison of the pole modules}

The regular map \(\pi_V B_q\) descends to
\begin{equation}\label{eq:gradeiso}
  \coker A_q(V)\longrightarrow
  \frac{(\g\otimes V)\otimes R}
       {(p+t-D_{\g,V})((\g\otimes V)\otimes R)} .
\end{equation}
Indeed its composite with \(A_q\) is
\((p+t-D_{\g,V})\pi_V\). The right side is supported
on \(E(V)\). There it is \(E(V)\) with \(t\) acting by
\(D_{\g,V}-p\), by division by a monic linear matrix
with nilpotent constant part. Explicitly send
\(\sum_j t^j v_j\) to \(\sum_j(D_{\g,V}-p)^jv_j\).
The map in \eqref{eq:gradeiso} is surjective since
precomposition upstairs with \(\pi_V^\sharp\) gives
the invertible operator \(T_V\) on this summand.
The two sides have identical lengths on each horizontal
weight by \eqref{eq:reslength}. Thus it is an isomorphism
of horizontal modules with parameter.

For a square matrix over \(R\) with nonzero determinant,
the \(i\)-th positive Jantzen submodule on the special fiber
identifies with
\[
   \big(t^{i-1}\coker A\big)[t]
   =\ker\big(t:t^{i-1}\coker A\to t^{i-1}\coker A\big).
\]
Indeed \(x\bmod t\) with \(Ax=t^iy\) maps to
\(t^{i-1}y\bmod\im A\). A different lift changes this by
an element of \(\im A\), its vanishing forces \(x\in tY\)
by injectivity of \(A\), and every indicated class is obtained
in this way. The construction commutes with the horizontal
action. Thus \eqref{eq:gradeiso} compares all positive
relative layers with those in degree one at \(p+t\).

The specialized form on the induction of a simple top has
radical its maximal proper submodule, by cyclicity and
contravariance. There is no radical in degrees below \(q\).
Its degree-\(q\) character is exactly the kernel character
in \eqref{eq:firstperiod}. Division by the negative current
series, with constant term one, leaves this first correction
unchanged. Division by the finite Verma character gives the
asserted normalization. This proves Theorem~\ref{thm:gradefirst}.
In particular, for the example at \(p=1,q=3\) the coefficient
at \(3\delta+e_1+e_2\) agrees with the one at
\(\delta'+e_1+e_2\), and all horizontal coefficients on that
grade agree simultaneously.

\subsection*{A nonzero horizontal parameter and colliding increments}

The argument propagating the leading scalar admits a version
which handles all resonant root sections separately. At a
collision two of these scalars are forced to agree by a
nonsplit block of the tensor Casimir.

\begin{theorem}\label{thm:gradenonzero}
Keep \(m,n,\epsilon,p,q\) as in Theorem~\ref{thm:gradefirst}.
Let \(\eta\) be the horizontal shifted weight. Assume that
all the numbers \((\eta,e_i),(\eta,d_j)\) are integers, or
that \(\epsilon=0\) and they all belong to \(\tfrac12+\Z\).
Then \eqref{eq:firstperiod} and the relative layer comparison
hold with \(V=L_{\g}(\eta-\rho_f)\) and
\(M_{\g}(\eta-\rho_f)\) in place of the zero-label modules.
In particular this proves the Gorelik--Kac comparison in
degrees less than \(2q\) if
\begin{equation}\label{eq:fullperiodtie}
       (\eta,e_i\pm d_j)\in p\Z
           \quad\text{for at least one pair and one sign}.
\end{equation}
\end{theorem}
\begin{proof}
The spectra in the lower-degree argument and the last-site
Ward equation still belong to \(\Z\) in type \(D\), and to
\(\tfrac12\Z\) in type \(B\). For the half-integral option
in type \(D\) use the even coordinate sum of every weight
of the root lattice and of \(B_0\). For the determinant
calculation note that root-lattice shifts preserve the same
congruences. Every active positive mode is divisible by \(q\).
At mode \(q\) a factor can enter degree \(q\) only with
multiplicity parameter one, and in type \(B\) an odd short
root has half-integral, nonintegral Casimir increment. Thus
\eqref{eq:reslength} still holds. The resonant adjoint
weights are nonzero roots \(\beta\) such that
\[
       d_\beta(\eta)=(\eta,\beta)+\beta^2/2=p .
\]
They consist of signed pairs of distinct symbols and possibly
long roots \(\pm2d_i\). No short root contributes.

Use a general linear combination of the two maps in the
evaluation argument,
\[
 \pi=P_-(a_0+a_1D_1^\circ)\Phi_1|_{z_1=1}.
\]
The regularity, filtration and covariance arguments for
\eqref{eq:gradecov} apply at the present \(\eta\). In particular
the scalar on each resonant Verma section is a polynomial
in \(a_0,a_1\) at the point under consideration. It suffices
to show that each of these polynomials is nonzero. A single
pair \((a_0,a_1)\) then works on all sections. In checking
one scalar we can change the horizontal order by generic
odd changes and carry \(\eta,\beta\) together by the even
Weyl group. This uses the regular specialization of the
scalar identities, without a claim of equivalence at a
singular horizontal weight. If the order is changed the
simple top in the test is taken anew at shifted weight
\(\eta\) in the chosen order. One anti-involution works in
all orders as above.

For \(\beta=2d_1\) put \(d_1\) first. This is the highest
adjoint weight and the argument giving a simple pole at
\(\lambda_f+\beta\), now with \(\lambda_f=\eta-\rho_f\),
applies unchanged. The top projection of the nonzero
evaluation in \(N^{\otimes2}\otimes V\) is skew since
\(d_1\) is odd. This proves nonvanishing for every long
root by covariance.

For a root \(\beta=z+w\) use signed positive letters \(z,w\)
in the first two positions. Put
\[
       b_z=(\eta,z)+z^2/2,\qquad b_w=(\eta,w)+w^2/2,
       \qquad b_z+b_w=p .
\]
A single orthogonal sign can be changed together with an
unused orthogonal sign in type \(D\), since \(m\ge3\).
For two orthogonal letters choose their order so that
\(b_z-b_w\ne-1\). For a mixed pair put the orthogonal letter
first for now. For two symplectic letters choose their
order so \(b_z-b_w\ne-1\).

First suppose \(b_z-b_w\ne-1\), and if \(z\) is symplectic
suppose also that \(b_z-b_w\ne1\). When \(z\) is orthogonal,
\(\beta\) is the highest adjoint weight. When \(z\) is
symplectic the only higher adjoint weight is \(2z\), with
\[
        d_{2z}(\eta)-d_\beta(\eta)=b_z-b_w-1\ne0 .
\]
Here \(\alpha=z-w\) is an even simple root and its unshifted
coroot value is \(-(b_z-b_w)-1\ne0\). The horizontal Verma
therefore maps isomorphically to its simple quotient at the
first lowering by \(\alpha\). In both cases the weight
\(\lambda_f+\beta\) in \(E(V)\) has dimension one, and
there is no higher weight in \(E(V)\).

The corresponding singular line is horizontally highest.
Indeed applying any positive horizontal simple generator to
it gives zero by \eqref{eq:reslength} at the higher weight.
Its nonzero one-point evaluation \(a\) has a nonzero
coefficient on the highest line of the simple top. To verify
the latter fact for any highest vector of \(T\otimes V\)
with \(T\) finite dimensional, take the least lowering height
in \(V\) that occurs. At one lower height the highest-vector
equations say that each coefficient in \(V\) is killed by
every simple raising generator. Simplicity forces height zero.

If \(P_-a=P_-D_1^\circ a=0\), then \(a\) is symmetric and
\(D_1^\circ a=(p-1)a/2\) as before. Its coefficient at
\(z\otimes w\) on the top line is nonzero, since the only
two ordered pairs of natural weights summing to \(\beta\)
are \((z,w)\) and \((w,z)\). Here symbols denote chosen
weight vectors as well as their weights. On the summand
with second letter \(w\), the first letter must be \(z\)
and the \(V\)-factor must be on its top line, since \(z\)
is the highest natural weight. The operator \(D_1^\circ\)
preserves the second letter and acts there by \(b_z\).
This would give \(b_z=(p-1)/2\), a contradiction.
Thus at least one of the projections detects the line.
As in \eqref{eq:residueT}, this proves that the polynomial
for \(\beta\) is nonzero.

It remains to treat two symplectic letters with
\(b_z-b_w=1\), and a mixed pair initially ordered with
\(b_z-b_w=-1\). In the mixed case exchange the two letters
by the generic order change. In both cases \(z\) is now
symplectic, \(b_z-b_w=1\), and \(2z\) and \(\beta\)
are both resonant. Work on the horizontal \emph{Verma}
top \(M_f[\eta]\). The weight \(\lambda_f+\beta\) in
\(\g\otimes M_f[\eta]\) has basis
\[
        x_\beta\otimes v,\qquad
        x_{2z}\otimes f_{z-w}v ,
\]
where \(v\) is the top vector. Indeed \(2z\) is the sole
higher adjoint weight and \(z-w\) is simple.
The increment \(D_{\g,M_f[\eta]}\) on this plane has both
diagonal eigenvalues \(p\) on the Verma flag. It is not
scalar, since the cross Casimir applied to the first vector
has nonzero coefficient on the second. The root bracket
\([x_{z-w},x_{z+w}]\) is a nonzero multiple of \(x_{2z}\).
In the natural model the operators replace the \(w\) in
\(z\wedge w\) by \(z\), and \(z\wedge z\ne0\) for an odd
letter. Thus this is a single Jordan block. Every endomorphism
commuting with it has equal diagonal scalars on its invariant
flag. Apply this to \(T\) specialized at \(t=0\). The scalar
on the \(\beta\)-section equals that on the \(2z\)-section,
whose nonvanishing as a polynomial was already proved.

With a common generic \(\pi\), the proof of \eqref{eq:gradeiso}
and the passage to the simple top now apply without change.
The support also lies in degrees divisible by \(q\).
At a tie \eqref{eq:fullperiodtie} all like-parity two-letter
roots are initial at every multiple of \(q\). Permuting and
changing signs by their reflections gives all mixed roots
at every such mode. Indeed changing two orthogonal signs
changes just one sign of the chosen mixed pair, and
reflection at arbitrary multiples of \(q\) changes its mode.
The long and short lines follow as at shifted weight zero.
The full period comparison is therefore the required
character formula through the indicated degrees.
\end{proof}

\begin{example}[A second relative Jantzen layer]\label{ex:secondosp}
Take \(\widehat{\osp}(8|4)\), in order
\(d_1,d_2,e_1,e_2,e_3,e_4\), with \(K=2/3\) and
\[
 ((\eta,d_1),(\eta,d_2))=(2,1),\qquad
 ((\eta,e_i))_{i=1}^4=(2,0,0,0).
\]
There is a horizontal tie \(e_1-d_1\). Put
\(\alpha=d_1-d_2,\ \beta=d_1+d_2\) and
\(\lambda_f=\eta-\rho_f\). Then
\[
 d_{2d_1}=4-2=2,\quad d_\beta=2+1-1=2,\quad
 \langle\lambda_f,\alpha^\vee\rangle=-2 .
\]
The simple top retains the first lowering by \(\alpha\).
Thus the entire two-dimensional plane in the collision
calculation of Theorem~\ref{thm:gradenonzero} survives there.
One can calculate the block without a choice of singular
vectors. Set \(x=x_{2d_1}\) and choose an \(\sll_2\)-triple
\(e,f,h\) for \(\alpha\). Use the basis
\(fx\otimes v,\ x\otimes fv\), with the adjoint action on
\(x\). The cross term in the Casimir on the first vector has
off-diagonal coefficient \(-2\), since \(efx=2x\) and
\(B(e,f)=-1\). The diagonal entry of \(D_{\g,V}-2\)
there is \(-(\lambda_f,\alpha)=-2\), by comparison with
\(x\otimes v\). The sum of the basis vectors is the descendant
of \(x\otimes v\) and hence lies in the kernel. Thus
\[
         J=D_{\g,V}-2=\begin{pmatrix}-2&2\\-2&2\end{pmatrix}.
\]
In particular \(J\ne0\) and
\(J^2=0\). With a Jordan basis the presentation of the
degree-three torsion on the weight \(\lambda_f+\beta\) is
\[
 \begin{pmatrix}t&-1\\0&t\end{pmatrix},
 \qquad
 \coker(t-J)\simeq R/(t^2).
\]
One can see the order of the surviving class directly in
this presentation. In the original two-dimensional basis put
\[
   u=\binom11,\qquad w=\binom{0}{1/2}.
\]
Then \(Ju=0,\ Jw=u\) and
\[
             (tI-J)(u+tw)=t^2w .
\]
A lift to order three would require \(Jw'=u\) and
\(Jz=w'\). But \(w'=w+cu\), whereas
\(\im J=\ker J=\C u\). These two equations are incompatible.
Thus the order is exactly two. Under \eqref{eq:gradeiso} this
calculation in the horizontal presentation gives the elementary
divisors of the degree-three relative form.
Consequently the first and second positive relative Jantzen
submodules each have dimension one at this weight, and the
third vanishes. In fact the two positive subspaces
coincide there by inclusion. Hence the first successive
quotient is zero and the second is one-dimensional.
This uses the identification of torsion in
\eqref{eq:gradeiso} as extended in
Theorem~\ref{thm:gradenonzero}. The determinant order
alone would also allow two elementary divisors of order one.
At \(\lambda_f+2d_1\) the presentation is
\((t)\). Only these two weights can contribute when dividing
by the horizontal Verma character at the specified position.
The coefficient of \(X^\alpha\) in its normalized reciprocal
is \(-1\). Hence
\[
 [X^{3\delta-2d_1}]F_{2/3}=-1,\qquad
 [X^{3\delta-\beta}]F_{2/3}=-(1-1)=0 .
\]
The same calculation holds in degree one at shifted level two.
Counting lengths in place of kernel dimensions would give an
incorrect second coefficient.
\end{example}

\section{A local criterion for all loop degrees}\label{sec:walltest}

This reduction has no degree cutoff. It records the compatibility
needed to pass from local comparisons to the full character.
We first prove the criterion for a mixed orthosymplectic
system, specifying the standard generators on every branch.

Take \(\g=\osp(2m|2n)\), \(m,n\ge1,\ m+n\ge3\), with horizontal shifted
coordinates all integral or all in \(\tfrac12+\Z\), \(K=p/q\ne0\) in lowest terms
and a tie as in \eqref{eq:fullperiodtie}. Use the same finite
order at the two levels. The period map
\(\psi(\alpha+j\delta')=\alpha+qj\delta\) is injective on the
root lattice. Finite root pairings stay integral at all reached labels,
so the step tests still agree there. Thus all directed paths
and endpoints correspond bijectively.

Fix a finite directed interval \(I=[b,a]\) of shifted labels.
Use the complete regular local ring
\(R=\C[[\theta_1,\ldots,\theta_{m+n},\theta_K]]\)
of horizontal and level variations, with fraction field \(D\).
Vary each label by the same parameters on the unprimed side
and by the horizontal variation and \(q\theta_K\) on the primed
side. Keep the top derivation coordinates fixed. Use finite flags
of deformed Vermas \(\Delta_v\) on \(I\) with diagonal Cartan
action. Fix the parity coset determined by the root grading,
so maps are even. A step \(v\to w=v-h\beta\) in \(I\) defines
a parameter \(l_\beta=(\theta,\beta)=l'_{\psi^{-1}\beta}\).
Only finitely many distinct lines occur on \(I\).

A local identification means a linear exact equivalence of
flag categories over the same local ring, with chosen maps
on the standards and the induced generic equivalence. When
checking such an identification by a functor on modules,
we use its compatibility with reduction of the indicated
standards, flags and morphisms along each wall.
This identifies the generic multiplicity spaces label by label.
Identifications agree on a localization if they give the same
lattices inside the identified generic modules. In particular,
the choices of maps on the standards matter.

\begin{prop}[Descent criterion]\label{prop:flagtest}
Suppose the following data exist on every such interval.
\begin{enumerate}
\item At each \((l_\beta)\) choose a local identification.
Use the split identification at other height-one primes.
\item At every prime of height two containing at least one
edge form, give a local identification agreeing on all its
height-one branches with the prescribed choices.
\end{enumerate}
One may use the completed local ring in the second test, with
agreement after scalar extension on the indicated branches.
Then all Verma multiplicities agree and \eqref{eq:gk} holds
for these parameters.
\end{prop}

\begin{proof}
At the generic point of an edge divisor only one real
direction can contribute to the determinant. All imaginary
factors are units. At an even edge the lower Verma is simple,
and the positive Jantzen sum for the upper one is its
character. The first displacement has a one-dimensional
singular space, and its simple subquotient exhausts the sum.
On an isotropic string the sum at \(v\) is
\(e^{v-\rho}P X^\beta/(1+X^\beta)\), with \(P=D_\Sigma^{-1}\).
Again the radical is the simple at the next vertex. Indeed the
first singular vector generates a submodule surjecting onto
that simple. Induct on the height to which characters are
tested, simultaneously at all vertices of the string. The
character of the next simple is needed one displacement
less far. It gives the lower bound equal to the displayed
upper bound at each height.

By \eqref{eq:anifrac}, a nonzero extension between distinct
standards at height one requires a residual singular map
from the quotient to the submodule. Only the arrows just
described qualify. Each extension is killed by \(l_\beta\)
by the order-one determinant at the first displacement and
the inverse-matrix argument preceding
Proposition~\ref{prop:anilattice}. The extension line is
therefore the residual Hom from \(\Delta_w\) to \(\Delta_v\).
To pass from a map to an extension divide a lift by \(l_\beta\)
modulo the upper lattice. Here is a useful intrinsic check
on this prescription. For an extension
\[
 0\longrightarrow A\longrightarrow E\xrightarrow{p} B
             \longrightarrow0
\]
of distinct standards killed in the extension group by
\(l=l_\beta\), lift \(l\,\id_B\) to \(j:B\to E\).
The pullback splits by the annihilation assertion. The lift
is unique since \(\operatorname{Hom}(B,A)=0\) by generic
disjointness and torsion freeness. As \(p j=l\,\id_B\),
the reduced lift is a map \(B/lB\to A/lA\), the injection
of the latter into \(E/lE\) following from weightwise
freeness of \(B\). Indeed in the generic splitting the
extension lattice has the form
\[
       \{(a,b)\in A_D\oplus B:a\bmod A=\phi(b)\}
\]
for the prescribed fraction \(\phi\). The lift is
\((0,lb)\), whose reduction gives \(-l\phi(b)\bmod lA\)
by subtracting \(l\) times a lift of \(b\). Thus matching
the reduced lifts with the chosen top bases matches the
extension classes, with the same minus sign on both sides.
This check uses reduction of free flags and their maps only.
The localization, finite-face and tensor constructions below
commute with these reductions by their PBW descriptions and
unit divisions. A construction by direct comparison of
lattices instead specifies the fractions themselves.

On an isotropic string, comparison
of these lines determines compatibility of given equivalences
with fixed maps on standards. Remove the highest group of
equal labels. Extensions by this group restrict injectively
to extensions of the next group by it, since extensions from
the remaining standards vanish by successive exact sequences.
Induct on the number of labels using the unique generic
splitting for disjoint sets of labels. This also works if
some members of the string are absent.

Flags can thus be sorted by a linear extension of the order
on \(I\), higher first. Reversed extensions vanish by
height-one detection in \eqref{eq:anifrac}. Self extensions
split by lifting the highest generator. The same holds over
the localizations and completions above. Ordered subflags
are intersections with the corresponding generic summands,
since their quotients are weightwise free. Short exact
sequences are exact on successive pieces, by sorting a
concatenation and grouping equal labels together.

Construct the comparison by induction on the number of
distinct labels. Remove the group \(A\) of highest sections
and match the rest \(B_1\) by induction. At height one the
prescribed images specify fractions for the extension of
\(B_1\) by \(A\) as in \eqref{eq:anifrac}. At a height-two
prime the local image of the later flag agrees with the
already constructed one. Indeed their lattices agree at every
height-one prime by compatibility on the branches and by
splitting off the edge forms. Intersect the free lattices
in each weight. A linear parameter stays prime upon completion
here, since its quotient is regular. In particular no other
height-one prime of the completed ring contains this parameter.
A new height-one prime avoiding the finitely many parameters
of the interval gives the split identification. Indeed a
nonzero extension would require a residual singular map
between two of the labels by the fraction calculation. Its
first determinant divisor would then be an edge parameter in
the prime. Equivalently, a height-one prime of the completion
contracts by flatness to a prime of height at most one, and
the preceding generic or one-divisor calculation applies.
Thus the image of the
entire local flag realizes the required fractions. If there
are no edge forms the fractions are zero.

For each homogeneous generator choose a common denominator
\(d\) for the finitely many fractions. A completed local
solution killed by \(d\) descends to the localization. In
fact membership of the given element of the total quotient
module of a free \(R/(d)\)-module can be tested by clearing
a regular denominator and using faithful flatness. The
parameter factors remain prime and all other local components
have zero prescribed fraction. Now apply the depth argument
at the end of Proposition~\ref{prop:anilattice}, or equivalently
intersect at height one on the hypersurface \(d=0\).
This gives a unique global fraction modulo the upper lattice.
All module relations hold since they hold at height one.
Pullback as in \eqref{eq:anifrac} gives the desired flag.

Integrality of a generic map is tested at height one in each
weight. Therefore the construction matches maps and their
compositions. It is inverted by the reverse construction,
again by intersection. Exactness follows on the ordered pieces,
where all maps of free multiplicity modules were kept fixed.
Apply the construction of Lemma~\ref{lem:aniproj} on
each side, using unshifted weights for the PBW truncation.
All labels in that truncation have the same noncritical
shifted level on their respective side. In particular, if
\(v\in I\) and a section at \(z\) of the larger projective
\(Q\) satisfies \(N(v,z)>0\), then \(N(z,b)>0\) by the
evaluation calculation. Reachable support from Section~1
gives \(v\succeq z\succeq b\), so \(z\in I\). This is
exactly the exclusion of outside singular vectors used to
remove the unwanted sections. The generic standards are
dual Vermas and the remaining flag can be sorted as above.
The exact equivalence preserves the deflation to the
standard at \(b\), its higher flag kernel and locality of
the endomorphism ring. By uniqueness it therefore matches
the two projectives at \(b\). Counting their sections at
\(a\) proves equality of the \((a,b)\)-entries.
Triangular inversion proves the proposition.
\end{proof}

\begin{remark}[Using the criterion for an intermediate system]
\label{rem:transfer}
The assumptions on the coordinates at the start of this
section give one way of identifying the directed intervals.
We record exactly what is needed in later applications.
Use a common finite-dimensional space of variations, with
a nonzero shifted imaginary parameter on each factor and
with nonproportional forms on distinct real lines. Require
the steps, the parity cosets, the labels on each directed
interval and the edge forms to match. Here proportional
roots on a multipliable line contribute only one direction.
Use the PBW flags and the truncated projective construction
of Lemma~\ref{lem:aniproj}. Under these assumptions the
proof of Proposition~\ref{prop:flagtest} uses no particular
type or choice of denominator. Indeed the only additional
height-one case is a multipliable line. The determinant
cancellation leaves a step at a positive odd label. Its
lower label has the opposite sign, and the first
displacement has one singular line with determinant
order one by \eqref{eq:oddstring}. The same argument with
the positive Jantzen sum therefore gives a simple
radical. All later steps in the proof use the regular
parameter ring, the common directed interval and
ordered free flags.

In a comparison with a period algebra, the interval
identification follows by scaling the degree on every
step and checking the converse step test at every
reached vertex. Vary the level by this same scale on the
period side, so that the wall forms agree exactly.
The output is equality of the two normalized characters
under that scaling. If the period algebra still has a
proper integral subsystem, a further application of
\eqref{eq:gk} inside that algebra is required. For a
product with common degree, recovery of the individual
degrees must also be verified, as in
Theorem~\ref{thm:splitD}.
\end{remark}

\subsection*{The local category on an isotropic line}
\label{sec:singleline}

Here is the existence test for height-one identifications
in Proposition~\ref{prop:flagtest}. At a single real
divisor distinct strings split off by \eqref{eq:anifrac}
and the height-one calculation. A nonisotropic pair is
determined by one matrix of extension classes over the
residue field. Every matrix is realized by the fraction
construction and a map on the pieces lifts precisely when
pushout and pullback agree. Hence bases of the residual
singular lines specify the identification for a pair.

For an isotropic string expose its root \(\beta\) as simple
by moving on its positive side to a generic point of its wall.
The crossings of Section~\ref{sec:twistD} are defined over
this DVR. Every other real line has nonzero variation modulo
the prime, so the required factors are units. In this
chamber the Levi slice on a coset of \(\Z\beta\) is inverse
to induction on flags supported on that coset. A positive
nilradical root raises an outside simple degree above the
support, and negative outside words cannot contribute to
the slice. The adjunction maps are isomorphisms on standards
by PBW and hence on flags by exactness.

For a line already exposed, work over any of our local
domains \(O\) with nonzero wall element \(l\). Normalize
the two odd generators so that on this coset
\[
 e^2=f^2=0,\qquad ef+fe=l\,\id .
\]
Here \(\beta^2=0\) makes the scalar constant on the coset.
A unit multiple of \(l\) can be absorbed into \(e\).
Index the labels down the string by \(i\) and use free
multiplicity modules \(V_i\), zero at missing indices.
Choose top lifts \(u_i:V_i\to M\) in flag order. Then
\(u_i,fu_i\) give a basis upon choosing bases of the \(V_i\).
Weight and parity force
\[
 e u_i=u_{i-1}C_i+f u_{i-2}D_i,\qquad
 e f u_i=l u_i-f u_{i-1}C_i .
\]
Consequently
\[
 C_{i-1}C_i+lD_i=0,\qquad D_{i-1}C_i-C_{i-2}D_i=0.
\]
The second relation follows from the first by multiplication
by \(l\) and cancellation. Thus over \(O/(l)\) we require
\begin{equation}\label{eq:stringcomplex}
                  \overline C_{i-1}\overline C_i=0 .
\end{equation}
Conversely lift such matrices arbitrarily and take
\(D_i=-C_{i-1}C_i/l\). The actions satisfy the relations
on both kinds of basis vectors and the initial subspaces
give the required flag. Replacing \(u_i\) by
\(u_i+fu_{i-1}E_i\) adds \(lE_i\) to \(C_i\).
In particular successive scalar extensions cannot both be
nonzero on three consecutive multiplicity-one sections
over a DVR with uniformizer \(l\).

\paragraph{Three sections of ranks \(1,2,1\).}
Let \(O=\C[[t]]\), \(l=t\), and take multiplicity spaces
\(V_0=V_2=O\), \(V_1=O^2\), all others zero. Set
\[
 C_1=\begin{pmatrix}1&t\end{pmatrix},\qquad
 C_2=\begin{pmatrix}t\\1\end{pmatrix},\qquad D_2=-2 .
\]
Both reduced maps are nonzero and their product vanishes.
In the lifts the product is \(2t\). Writing \(u_{1a},u_{1b}\)
for the two middle generators gives
\[
 eu_{1a}=u_0,\qquad eu_{1b}=t u_0,\qquad
 eu_2=t u_{1a}+u_{1b}-2fu_0 .
\]
Thus \(e^2u_2=2tu_0-2tu_0=0\).
The rule \(e f u=t u-f e u\) now gives \(e^2fu=f e^2u=0\)
on all four generators. This realizes the two nonzero
residual extensions together. If all three spaces are
lines and \(C_1=C_2=1\), the required \(D_2=-1/t\)
does not lie in \(O\).

\paragraph{Morphisms and changes of generators.}

Over the fraction field the canonical highest generators are
\[
           u_i^\circ=u_i-fu_{i-1}C_i/l,\qquad
                    fu_i^\circ=fu_i .
\]
A generic map with matrices \(T_i\) on these generators
preserves the lattices exactly if all \(T_i\) are integral
and \(T_{i-1}C_i-C_i'T_i\) is divisible by \(l\), by
applying it to \(u_i\) and \(fu_i\). Exactness is tested
on the free \(V_i\) by the ordered flags.
Over the DVR changing the bases of the singular lines
rescales each \(\overline C_i\) by a nonzero scalar.
This preserves \eqref{eq:stringcomplex} and the test on maps.
The scalars lift to units and their successive ratios can
be prescribed recursively at the vertices of a string.
This proves existence with the chosen arrow identifications.
At higher primes this argument applies after exposure when
the required ratios extend to units there. The simultaneous
unit calculations below address this additional requirement.

\subsection*{Testing a comparison on a shared branch}
\label{sec:branchtest}
A singular map at a wall is defined over a residue field.
An equivalence on free flags need not come equipped with
a functor on all modules over that field. We record a test
using only maps of free flags.

\begin{lem}[Effect of a local comparison on a branch]
\label{lem:branchaction}
Let \(O\) be a height-two local ring as in
Proposition~\ref{prop:flagtest}, possibly completed, and put
\(A=O_{(l)}\), \(k=A/lA\) for an incident wall. Fix the same
wall element \(l\) on the two sides. Let \(F\) be an
\(O\)-linear exact equivalence on flags with identifications
\(i_z:F(\Delta_z)\to\Delta'_z\) and the resulting generic
identification. Use the single-direction models above at
\((l)\). On an adjacent pair \(v\to w\), write \(s_{vw}\)
and \(s'_{vw}\) for the prescribed residual singular maps.

Suppose that in each adjacent two-label subquotient over
\(A\) the reduced lift of \(l\,\id\) with matrix
\(s_{vw}\otimes C\) goes under the comparison to the one
with matrix \(s'_{vw}\otimes b_{vw}C\), where
\(b_{vw}\in k^\times\). Suppose there are units \(c_z\in
O^\times\), independent of the incident wall, with
\[
                b_{vw}=\overline{c_v/c_w}
                \qquad\text{in }k
\]
on every such pair. The identifications \(c_z^{-1}i_z\)
then give the prescribed comparison of all branch lattices
and their integral morphisms.
\end{lem}
\begin{proof}
We explain how to take the indicated subquotients
when the comparison was constructed over \(O\).
For two flags \(M,N\), every map after localization comes
from a fraction of maps over \(O\). Both flags are
finitely generated as modules, by lifts of their finitely
many standard generators. Clear denominators on the images
of the generators of \(M\). All relations then hold in
\(N\) by torsion freeness. Consequently \(F\) acts on these
localized maps and on images of idempotents by taking the
corresponding summands. The projections onto the distinct
components at the branch are integral by the height-one
splitting and are identified by their generic label sets.
An initial subflag of the ordered flag localizes to the
initial subflag in each component, by intersection with
the generic summands. Thus an adjacent pair is obtained
by taking the appropriate ordered subquotient and the
corresponding component. These operations are respected
by \(F\), since the subquotient sequences are exact and
the projections commute with their maps. This also applies
to a singleton and to repeated sections grouped at a label.

In a two-label extension let \(p\) be its projection onto
the lower group. The unique lift \(j\) satisfies \(pj=l\,\id\).
Linearity and exactness carry this identity to the corresponding
one in the target. In the fraction description the reduced
map is \(-l\phi\bmod l\), with a representative of \(\phi\)
taken before multiplication. Thus the same scalar acts on
the fraction as on the reduced lift. Changing \(i_z\) to
\(a_z i_z\) multiplies the scalar by \(\overline{a_v/a_w}\).
For \(a_z=c_z^{-1}\) the scalar becomes one. Direct sums,
coordinate injections and projections give the entrywise
test on any matrix \(C\).

For a nonisotropic pair the resulting matrix determines
the lattice by \eqref{eq:anifrac}. For a string it specifies
all \(\overline C_i\). In the exposed model the lattice
has generators
\[
     u_i^\circ+fu_{i-1}^\circ C_i/l,\qquad fu_i^\circ .
\]
The possible changes \(C_i\mapsto C_i+lE_i\) leave this
lattice fixed inside the generic module. The relation
\eqref{eq:stringcomplex} is unchanged. The test on \(T_i\)
above now gives equality of the integral morphisms as well.
The argument uses the same \(c_z\) for every branch at
this prime. At another prime the units may be chosen afresh
since the branch maps themselves have already been fixed.
\end{proof}

In a composition of comparisons the factors on an arrow
multiply, with the same middle identification used in the
two steps. The intermediate changes of basis and their
inverses cancel in the transported map. In particular
a factor \(\chi(v-w)\) on the displacement lattice is
realized by \(c_z=\chi(z-v_*)\) for any origin \(v_*\)
in the part. The inverse factor rescales the standard.

\section{Changes of period in untwisted type D}
\label{sec:twistD}

We specify the descent input. Use shifted names \(v,w\) and a common
full Cartan deformation \(t\). For each arrow \(v\to w=v-r\beta\)
put \(l_\beta=(t,\beta)\). For an isotropic arrow \(r=1\). Use
the parity determined by the root difference so singular maps are
even between the designated Vermas. On each finite convex list
with a least member choose nonzero rational generators of the
singular lines over the fraction fields of these walls. At each
prime of height at most two require an exact equivalence of deformed
Verma flags preserving named standards, whose top identifications,
up to vertex units, identify these generators at all walls through
the prime. This is precisely the input of
Proposition~\ref{prop:flagtest}, by the reduced-lift test of
Lemma~\ref{lem:branchaction}. Include independent level variation.

\begin{theorem}[Odd period, integral horizontal coordinates]
\label{thm:twistD}
Consider untwisted affine \(\osp(2m|2n)\) with \(m\ge2,\ n\ge1\),
\(e_i^2=1,\ d_j^2=-1\), null root \(\delta\).
Suppose \(K=(v,\delta)=p/q\ne0\) in lowest terms, \(q>0\)
odd, all \((v,e_i),(v,d_j)\) integral and some mixed root
has zero pairing with \(v\). Then the GK comparison holds with unchanged horizontal coordinates
and \(K'=qK\), under \(\delta'\mapsto q\delta\).
\end{theorem}

\subsection*{Root data for the proof}
Short even roots on distinct letters of one species occur initially
at all modes in \(q\Z\). Long roots \(2d_j+k\delta\) require even
pairing so start at a subset of those modes. The mixed zero occurs
at a multiple of \(q\). Reflections on the \(e\)'s take its signed
\(e\)-letter to any signed \(e\)-letter, also for \(m=2\).
A pair of parallel reflections translates its mode by \(q\), since
the mixed root pairs to one with a suitable short coroot. Permute
the \(d\)'s and use negation. Thus all mixed roots at those modes
occur. Summing two with opposite \(e\)-parts and like \(d\)-parts
gives all long roots there by isotropic closure. Conversely this
system is closed. The same argument applies at period one.
All arrows correspond as displacements preserve horizontal
integrality and a mode outside \(q\Z\) has nonintegral pairing.
Pull back by \((t',\delta')=q(t,\delta)\) and identical horizontal
coordinates. We next verify the local compatibility.

\subsection*{Changing the actual Borel}
Use chambers of the locally finite arrangement \(h(\delta)=1\),
\(h(\gamma)=0\), initially near zero horizontal coordinates. Use
each chamber's Weyl vector. Fix negative vectors \(f_\gamma\)
for all oriented roots with the same loop convention at all modes.
For an even root use \(e=f_{-\gamma}, f=f_\gamma,[e,f]=H=\gamma^\vee\).
Crossing an isotropic simple root keeps the module and takes
\(u\mapsto f_\gamma u\) on top generators. This works where the
shifted pairing is a unit by the two-generator relations.
An even simple crossing takes
\[
 M\longmapsto S_f M=M_f/M,\qquad u\longmapsto f^{-1}u
\]
where all residual shifted coroot labels are nonintegral.
The shifted name stays fixed and the top parity changes in the odd case.

Localization exists by local nilpotence of \(\operatorname{ad} f\).
Multiplication by \(f\) is injective on flags by PBW so the
quotient operation is exact. In a Verma of shifted coroot value \(a\),
take \(eu=0\) and \(Hu=(a-1)u\). All powers are ordinary.
The relation \([e,f^{-1}]=-f^{-1}Hf^{-1}\) and induction give
\[
 [e,f^n]=nf^{n-1}(H-n+1)\quad(n\in\Z),\qquad
 ef^{-m}u=-m(a+m)f^{-m-1}u\quad(m\ge1).
\]
In particular
\begin{equation}\label{eq:inversepower}
 e^jf^{-1}u=(-1)^j j!\,(a+1)^{\overline j}f^{-1-j}u,
 \qquad (a+1)^{\overline j}=\prod_{i=1}^j(a+i).
\end{equation}
All coefficients are units at a nonintegral residual label.
The common negatives other than this string form an
\(\sll_2\)-stable Lie algebra. Putting their words on the left gives
the reflected Verma. The other positives kill \(f^{-1}u\)
by the finite commutator formula.

On restriction to this \(\sll_2\), flags split into strings on
primitive spaces. Successively subtract powers of \(f\) times
primitives starting at the highest weight, using the units
\(j(a-j)\) in \(ef^j\). Strings are bounded above before crossing.
Here and in the next calculation \(a\) on a primitive
means its \(H\)-value plus one. The double crossing isomorphism \(M\to S_e S_f M\) sends a
primitive \(u\) to \(a e^{-1} f^{-1}u\), extended by \(f\).
To check compatibility with the full action tensor with a finite
adjoint string of highest vector \(x\), highest weight \(r+s\),
lowering \(F\). Diagonal localization equals localization on the
second factor by finite geometric expansion. A primitive of shifted
value \(b=a+s-r\) is
\[
 \sum_{j=0}^r c_j F^{r-j}x\otimes f^ju,\qquad
 c_j=(-1)^j \binom rj
       \frac{(s+1)^{\overline j}}{(a-1)^{\underline j}},
\]
using rising and falling factorials, by applying \(e\).
The coefficient at \(F^r x\otimes f^{-1}u\) after crossing is
\[
 C(a;r,s)=\sum_j(-1)^jc_j
          =\frac{(a+s)^{\underline r}}{(a-1)^{\underline r}}
\]
by the finite Chu--Vandermonde identity. We calculate the
reverse coefficient explicitly, since it involves the change
from negative powers of \(f\) to positive powers of \(e\).
Write \(v_i=F^i x\) and \(Ev_i=i(r+s-i+1)v_{i-1}\). In the
first localization expand
\[
 (F\otimes1+1\otimes f)^{-1}
 =\sum_{k\ge0}(-1)^kF^k\otimes f^{-1-k}.
\]
At \(v_{r+m}\otimes f^{-1-m}u\) only \(k=j+m\) contributes
from the \(j\)-th summand. Terms with \(m<0\) disappear
in the quotient and \(m>s\) gives zero. Thus each remaining
coefficient is \((-1)^m C(a;r,s)\). By
\eqref{eq:inversepower} the first image in the new basis is
\[
 C(a;r,s)\sum_{m=0}^s
 \frac{v_{r+m}\otimes e^mf^{-1}u}{m!(a+1)^{\overline m}}.
\]
For the inverse of \(E\otimes1+1\otimes e\), the exponent
of \(E\) required to return to \(v_r\) is \(m\).
Using \(E^mv_{r+m}=(r+1)^{\overline m}s^{\underline m}v_r\),
the coefficient at \(v_r\otimes e^{-1}f^{-1}u\) is
\begin{equation}\label{eq:doublecrosscheck}
 \begin{aligned}
 C(a;r,s)\sum_{m=0}^s(-1)^m\binom{s}{m}
          \frac{(r+1)^{\overline m}}{(a+1)^{\overline m}}
 &= C(a;r,s)\frac{(a-r)^{\overline s}}{(a+1)^{\overline s}}\\
 &=\frac{a}{a+s-r}=\frac ab .
 \end{aligned}
\end{equation}
The same finite identity gives the first equality, and
cancelling consecutive factors gives the second. The other
coordinates are determined by the primitive recursion with
unit denominators. For example \(a=1/2,\ r=0,\ s=2\) gives
\(1-4/3+8/15=1/5\), with the last term using \(2!\) in
the change of basis. Thus multiplication
by \(b\) on that primitive agrees with multiplication by \(a\)
on the second tensor factor. These primitives exhaust the tensor
product by their weights and string decomposition. Tensor
compatibility gives compatibility with action maps from finite
adjoint strings tensored with \(M\), proving the inverse equivalence
also over local deformation rings.

Write \(T_\gamma\) for transport on singular operators
\(M(w)\to M(v)\) using these top bases. Return multiplies by
\(a/b\) for even roots, \(a,b\) the coroot values at \(v,w\),
by the double crossing just proved. For odd roots return
multiplies by \((w,\gamma)/(v,\gamma)\) directly.

\subsection*{Rational generators and their signs}
Here \(v,w\) include deformation restricted to the generic point
of the arrow wall. Set \(x_z=(z,\gamma)\) and
\[
 R_\gamma(x)=
 \begin{cases}
  1/\Gamma(x)&\gamma\text{ even},\\
  \Gamma(x)&\gamma\text{ odd},
 \end{cases}
 \qquad
 \widetilde T_\gamma=
 (-1)^{\mathbf1_{\gamma<0}(x_w-x_v)}
 \frac{R_\gamma(x_w)}{R_\gamma(x_v)}\,T_\gamma .
\]
Negativity refers to the initial chamber. Only ratios at integral
differences occur, interpreted by \(\Gamma(x+1)=x\Gamma(x)\),
hence rational. Returns cancel by this recurrence and the preceding
scalars. Where all \(x_z-j\) for \(j\in\Z\) are units, normalization
changes top identifications by vertex units, taking ratios relative
to one vertex in the root coset.

For a real functional \(\tau\) killing \(\beta\) order negative PBW
words by positive, zero, negative \(\tau\)-charge of the vectors
themselves. Write \(P_\tau\) for middle projection on total charge
zero. If \(\tau(\gamma)<0\),
\[
 P_\tau(T_\gamma u)=(-1)^{p(\gamma)p(r\beta)}P_\tau(u). \tag{*}
\]
Indeed \(f_\gamma\) has positive charge. For even \(\gamma\)
put it first in the old order. A word with this first factor dies
under left multiplication by \(f^{-1}\) modulo the original module.
In commuting \(f^{-1}\) past other positive-charge factors,
commutators still have positive charge and are common negative
vectors distinct from \(f\). On neutral words only the
commutator-free term survives. For odd \(\gamma\) compare
\(f_\gamma u\) with \(u'f_\gamma\) on the old highest vector
modulo words starting with common positive-charge vectors.
An initial \(f_\gamma\) on the old side gives zero by its square.
Moving \(f_\gamma\) across neutral factors on the new side gives
just the sign in (*) modulo those words. The identification is
injective on neutral words by PBW. When \(\tau(\gamma)=0\) the
same ordering intertwines projection with transport in the neutral
algebra, since commutators preserve the strict charges.

If the only neutral roots are \(\pm\beta\), projection detects
the arrow. Move to a chamber making \(\beta\) simple using (*)
or its inverse via the nonzero return scalar. There the projection
of \(f_\beta^r\) is itself and the singular line has dimension one.
Such galleries exist inside \(h(\beta)>0\). They differ by returns
and finite rank-two moves by perturbing a polygonal filling in
this convex region transversely to the faces. At each move
\(\beta\) lies outside the span of its two directions, being
strictly positive at the common face. Choose \(\tau\) killing
\(\beta\), negative on both initial directions of the move and
otherwise generic. Formula (*) gives the same projected operator
on both paths, the rational factors agreeing as multisets.
Normalized transport is therefore path independent.

To compare chambers in which \(\beta\) is simple move along
its wall, detouring slightly on its positive side. At each
rank-two face take \(\tau\) zero on \(\beta\) and negative on
crossed directions by orienting the tangent to the wall. The raw
simple generator changes by the sign in (*). Gamma ratios cancel.
For even \(\beta\) the other positive directions of the face are
permuted by \(s_\beta\) and \(w=s_\beta v\). For odd \(\beta\)
the only nonorthogonal possibility is a triangle with one other
mixed and one even direction differing by \(\pm\beta\), including
the triangle with a long root. The two arguments agree at each
vertex and the factors are reciprocal. Orthogonal pairs contribute
one. Thus the total sign is
\[
 (-1)^{p(r\beta)\,\#\{\text{odd crossings}\}
           +\sum_{\gamma<0\ {\rm crossed}}(w-v,\gamma)} . \tag{**}
\]

For each primed wall choose a horizontal point \(z_0\) on it
with coordinates all integral or all half-integral. This is
possible also for long walls. Use \(qz_0\) on the ambient wall.
Take matching generic tangent perturbations then move slightly
to the positive side so \(\beta\) is simple. Transport
\(f_\beta^r\) back to the initial chamber. These are the chosen
rational generators. Comparison is unchanged at other matched
points \(z,qz\) of this kind. Indeed for each horizontal
direction \(g\), up to sign, both endpoint values are integers.
Between perturbed endpoints on the wall the extra number of
levels crossed is \((q-1)|g(z)-g(z_0)|\), endpoint corrections
being identical. Counting only levels crossed with initially
negative orientation also gives even difference by cutting at
zero and using identical initial orientation there. Count
coincident crossings with their root multiplicities. This proves
the assertion by (**).

\subsection*{Primes away from the level direction}
Write \(E\) for the span of all real directions at modes in \(q\Z\) whose linear forms belong to a prime of height
at most two. Assume first that \(\delta\notin E\). Then projection
to horizontal directions is injective on \(E\). The corresponding
affine hyperplanes meet. Outside \(E\), or at a mode outside
\(q\Z\), all shifted pairings minus integers are units, so one
may cross these roots using normalized equivalences.
If two directions are connected, a primed common point with
coordinates all integral or all half-integral exists. Indeed
two edges on three letters give a tree and one solves successively
over the integers. Two edges on the same letters prescribe both
sum and difference, giving like parity modulo \(\Z\). A long
root and an incident edge prescribe twice one coordinate and
a sum or difference. Fill the unused coordinates with the same
fractional part. At \(z,qz\) the arrangements through the points
agree direction by direction. Choose matched small perturbations
along the common face avoiding other hyperplanes, then transversely
so signs in \(E\) agree with the initial positives. The route
to these chambers crosses only external roots, by taking a segment.
The plane subsystem is a standard Levi there.

\smallskip\noindent
\emph{Cartan elements of a finite face.}
We record the comparison of opposite brackets, also for
later use when the two current algebras differ. Work on
each side separately and use the mode units of that side.
Write \(z=\Lambda+\rho_F\) for a deformed shifted label
in the incident chamber, with Weyl vector \(\rho_F\).
Put \(K_z=(z,\delta)\) and \(\ell=(\rho_F,\delta)\).
We include the central action in the coefficient form
\(\kappa_{\rm act}\), writing the scalar operator as \(1\).
If the index \(n\) represents fractional mode \(n/b\),
the forms in Sections~\ref{sec:loop} and~\ref{sec:twists}
give
\[
 \kappa_{\rm act}=K_z B-\frac{1}{2b}\operatorname{Kill}_{\bfg},
 \qquad
 \kappa_{\rm act}(X_g,Y_{-g})
       =(K_z-\ell)B(X_g,Y_{-g})
\]
on opposite real root vectors. Here \(\bfg\) is the
finite algebra before twisting and \(b=1\) for ordinary
untwisted modes. The second equality uses
\(b\ell=h^\vee_B\) on the factor in question. In the
full matrix model the supertrace product vanishes on
these vectors. For a product take the formula separately
on each factor with its own Weyl vector. Changing the
chamber preserves \(\ell\), since the changes of the
Weyl vector are orthogonal to \(\delta\).

The index \(n(g)\) of a root in the face is linear in
its horizontal projection \(g\), by injectivity of that
projection on \(E\). Choose a horizontal Cartan element
\(T\) with \(g(T)=n(g)\) there. One may take the negative
of the horizontal coordinate of the common exposure.
The finite root vectors have the indicated modes, and
the finite Cartan acts through
\[
 X_g\longmapsto X_g[n(g)],\qquad
 h\longmapsto \widehat h=h[0]+\kappa_{\rm act}(T,h)\,1 .
\]
Indeed indices add in a bracket, and for \(h_g=[X_g,Y_{-g}]\)
in the finite algebra, invariance gives
\(\kappa_{\rm act}(T,h_g)=n(g)\kappa_{\rm act}(X_g,Y_{-g})\).
This is precisely the extra term in the bracket of the
opposite modes. It is independent of the extension of
\(n\) to the other coordinates.

Let \(\alpha=g+n(g)\delta\) be simple in the face and
put \(c_\alpha=B(X_g,Y_{-g})\). Since
\(B(h_g,h)=c_\alpha g(h)\), the eigenvalue of this bracket
on the highest line is
\begin{equation*}\tag{FC}\label{eq:facecartan}
\begin{aligned}
 \Lambda(\widehat h_g)
 &=c_\alpha\big((\Lambda,g)+n(g)(K_z-\ell)\big)\\
 &=c_\alpha\big((z,\alpha)-(\alpha,\alpha)/2\big).
\end{aligned}
\end{equation*}
The notation on the left includes the displayed scalar
action. The last equality is the simple Weyl equation
in the incident chamber, including at an isotropic root.
For a finite factor there is only mode zero and the same
last expression applies. Use the transported form and
corresponding finite root vectors on both sides. A change
of scale on the form on weights changes \(c_\alpha\) by
the inverse scale. Thus matching shifted root pairings,
including the level variation, identifies the actions of
the simple brackets. Equality of the two separate central
contributions is unnecessary.

This calculation gives an identification over the local
ring. On each coset of the face lattice retain the weight
spaces and the finite simple generators. A weight slot
at displacement \(\nu\) from a chosen origin is assigned
the corresponding displacement from the other origin,
with the degree determined by the mode map on the face.
Give the full Cartan its prescribed eigenvalues in each
slot. The simple bracket equations hold on the origins
by \eqref{eq:facecartan} and on every slot by subtracting
the same root evaluations. All other finite relations
are those of the identified finite root vectors. This
construction and its inverse preserve the Verma sections,
maps between them and the chosen top bases. On a parallel
family projection to horizontal space need not be injective.
That case requires the separate current comparison below.

\smallskip\noindent
For clarity, induction from the finite Levi with the full Cartan
identifies the local flags. The inverse reads off the slices
in the cosets of its root lattice. Different cosets split by
linkage. Within a coset the non-Levi simple degrees in negative
words cannot cancel, so the slice reads each standard exactly.
The adjunction map is an isomorphism by induction on flags.
To see the face explicitly, take the common point of
the indicated real hyperplanes, avoiding every other
hyperplane off their span. The positive roots vanishing
there are precisely those supported on the vanishing
simple roots of an incident chamber. The sign of every
root in the plane is specified by a small perturbation
toward the original chamber. Here the finite root vectors are
the same horizontal vectors, and the deformed shifted terms
in \eqref{eq:facecartan} agree by
\(qjK_z=jK'_{z'}\) at matched modes \(qj,j\).
Any desired direction can be exposed inside this finite Levi
at its generic wall by further crossings, which now agree on
both sides, including the original sign convention. Applying
(**) at the matched points shows equality on all chosen arrows.

For independent orthogonal directions with no other root in their
plane use any generic common face on each side. The two strings
commute and each arrow is already simple there. Its relative
sign from (**) has form \(\epsilon_i^r\) depending only on
direction \(i\), with \(\epsilon_i=\pm1\). It is absorbed by
the vertex unit \(\prod_i\epsilon_i^{n_i}\) at displacement
\(\sum_i n_i\beta_i\) in each coset. This includes a single
direction. If extra plane roots occur outside \(q\Z\), only
the retained directions have to be kept fixed when crossing.
In the orthogonal case the only such possibility to check is
two long directions giving half sums. Their mode is integral
on one side exactly when it is integral on the other since
\(q\) is odd, and then it belongs to \(q\Z\) on the ambient
side, so the connected argument applies.

\subsection*{Primes containing the level direction}
There remains one horizontal direction \(\alpha\), at all modes.
If it is mixed, each label admits at most one tie among these
translates since \(K\ne0\). The tie is unchanged on its
string. Separate strings by height-one detection of extensions.
Expose the tied translate as simple using matched points.
Other translates are invertible odd crossings on this part
with normalization ratios one since displacements are orthogonal
to them. Here the ratio at equal arguments is the constant rational
function one even when both arguments specialize to integers.
The local category on the exposed line is the one in
\eqref{eq:stringcomplex}, with the same \(l_\beta\) on the
two sides.

Take \(\alpha\) even and a horizontal integral functional
\(\tau\) zero on \(\alpha\), otherwise regular on finite roots,
extended by \(\tau(\delta)=0\). Pass on both sides by matched
finite crossings to chambers with \(\tau\)-positive finite roots
positive, keeping the sign of \(\alpha\). All crossed directions
are external to the prime. Work on one part linked by parallel
arrows. Tops have the same charge, taken as zero. The loop
Levi of the finite simple direction \(\alpha\) contains
\(\widehat{\sll}_2\) and the remaining Cartan currents.

We detail the identification of flags since the parabolic
nilradical need not be abelian. Use the Wakimoto functor and
maps of Section~\ref{sec:loop}. The construction in
Proposition~\ref{prop:directwak} works directly over this
localized deformation ring with its variable form.
The outer maps on standards
are invertible over the local ring. Reduce modulo its maximal
ideal, then deform along an auxiliary generic horizontal line
and use the determinant comparison in that section. Only
parallel factors can vanish there. The shifted Levi level
is nonzero, including on complementary Cartan currents.

Index positive nilradical roots by \(i\) and write \(b_i,c_i\)
for fields of finite weights \(g_i,-g_i\). Their currents have form
\(J_i=b_i+\sum_j :P_{ij}(c)b_j:\).
Indeed the vector field is the differential of translation in
exponential coordinates, with identity constant matrix. In
every correction monomial the \(c\)-indices sum as roots to
\(g_j-g_i\). Put \(h_i=\tau(g_i)>0\) and assign weights
\(h_i^2,-h_i^2\) to \(c_i,b_i\), respectively, for all modes.
Contractions are homogeneous. Every correction has weight
strictly below \(-h_i^2\). Indeed \(h_j=h_i+\sum_k h_k\)
over its nonempty list of \(c\)-indices, counted with
multiplicity. Hence
\[
 -h_j^2+\sum_k h_k^2
    =-h_i^2-2h_i\sum_k h_k-2\sum_{k<l}h_kh_l<-h_i^2 .
\] The ordering is bounded at each
fixed module weight by PBW finiteness.

Consequently the joint kernel in charge zero of
\(J_i(n),\ n\ge0\), on \(W(Z)\) is precisely the vacuum
\(\mathbf1\otimes Z\), also for a wall or fraction quotient
\(Z_D/Z\). In the highest filtration term the contractions
\(b_i(n)\) exclude all \(c\)-creations. Charge zero then
excludes all \(b\)-creations. The vacuum itself is killed, so
subtraction proves the claim. Likewise the charge-zero quotient
by left negative \(J_i\)-multiples is exactly the vacuum.
Replace \(b\)-creations in an ordered oscillator basis
by ordered negative \(J\)-modes on the left, a triangular
change with identity diagonal. Reordering negative \(J\)'s
uses their nilradical brackets and leaves a nonempty word.
Every nonempty charge-zero word contains such a mode.

A map preserves vacuum and quotient. On the vacuum modulo
negative \(J\)-multiples the Levi modes act by ordinary Levi
action. Their extra terms are the linear vector fields
\(:c_i b_j:\) with \(h_i=h_j\), since the Levi acts linearly
in exponential coordinates. A creation pair has filtration
weight zero. In the triangular inverse only lower terms can
occur apart from the word with the \(J\)-creation, and a
vacuum term would have weight zero. Negative Levi modes
preserve the subspace of multiples by the brackets.
For nonnegative Levi modes the normally ordered quadratic
correction kills the vacuum directly, since it cannot have
two creation indices of nonnegative total mode. For
negative Levi modes one first applies the mode and then
passes to the quotient. The quotient map restricts to an
isomorphism on the vacuum. A homomorphism preserves both
the vacuum and the multiples, so this calculation gives
intertwining of the negative modes on the vacuum as well.
All triangular changes have unit diagonal on each weight and
the contractions use only nonzero constant integer divisors.
They apply to torsion coefficient modules without a flatness
assumption. Thus maps restrict to Levi maps, also from a standard into
\(W(Z_D/Z)\). Standards generate from the vacuum by the outer
isomorphism, hence so do flags by induction. Tensoring gives
the converse on maps. Here is the extension step in detail.
Use \(O\) for the local coefficient domain and \(L\) for
its field of fractions. Suppose that the first group of
sections and the remaining quotient have been identified
with \(W(A)\) and \(W(B_1)\), with disjoint label sets.
The extension is a map
\[
 W(B_1)\longrightarrow W(A)_L/W(A)
                       = W(A_L/A)
\]
by \eqref{eq:anifrac}. Freeness of the oscillator space
gives the equality. The vacuum argument identifies this
map with \(W(\phi)\) for a unique Levi map
\(\phi:B_1\to A_L/A\). Tensoring the inverse image of the
graph of \(\phi\) in \(A_L\oplus B_1\) gives exactly the
ambient extension inside its generic splitting. Induction
gives essential surjectivity and the same argument for
maps gives full faithfulness. The inverse is exact since the
oscillator factor is free with vacuum summand. The maps on
standards preserve the vacuum tops. Reduction of a flag
remains exact weight by weight, and reduction of a morphism
of such flags commutes with tensoring and vacuum restriction.
In particular this identifies the reduced lifts of
\(l\,\id\) in Proposition~\ref{prop:flagtest}. Remove spectator
Cartan modules by the joint kernel of positive spectator modes.
Their nonzero shifted form gives perfect pairing in each degree,
also on torsion coefficients. Total degree restricts to active
degree after subtracting the fixed spectator top degree. This
kernel and the same extension argument prove the assertion for
flags. The arrow on the Levi is \(P_\tau u\). Negative PBW
words with positive charge at the left die in the quotient and
neutral words act by Levi currents.

Use the ordinary comparison of Section~\ref{sec:ani} on this
rank-one loop algebra with monic arrows, i.e.\ simple-root
abelianization coefficient one. The ordinary integral directions
correspond by the period map, including for a long root since
\(jK\) can be integral only at multiples of \(q\). Apply the
lattice proof there directly to the lists with the same
forms \(l_\beta\).

\subsection*{Parallel transport on ordinary arrows}
For a parallel simple crossing write
\(a=\langle v,\gamma^\vee\rangle,\ b=\langle w,\gamma^\vee\rangle\).
In standard loop bases raw transport multiplies the monic
coefficient by
\[
             (-1)^r\frac{\Gamma(1+a)}{\Gamma(1+b)} .
\]
To verify this compare with the formal operation
\(f^b u f^{-a}\) of Lemma~\ref{lem:anising}, followed by the
Tits lift \(\exp(e)\exp(-f)\exp(e)\). The formal operation
preserves the abelianized coefficient by binomial expansion.
The lift sends both old simple negatives to minus the new ones
by the two by two matrix calculation in loop \(\sll_2\).
A real root there has odd height so the sign is \((-1)^r\).
For the scalar decompose the enveloping algebra of common
negatives into finite adjoint strings. Temporarily write \(i,j\)
for the string indices previously called \(r,s\),
so \(b=a+j-i\). In the primitive formula with these indices
the coefficient at \(F^jx\) after the formal operation is
\[
 \sum_{k=0}^i c_k \binom{b}{j-i+k}
 =\frac{\Gamma(1+b)}{\Gamma(a)j!}
   \sum_{k=0}^i(-1)^k \binom ik
       \frac{(j+k)^{\underline i}}{a-k}.
\]
Negative lower binomial indices mean zero. The right sum is
\((-1)^i i!(a+j)^{\underline i}/a^{\underline{i+1}}\)
by partial fractions. The lift takes \(F^jx\) to
\((-1)^i j! F^ix/i!\). Thus the coefficient is
\(C(a;i,j)\Gamma(1+b)/\Gamma(1+a)\), whereas raw transport
gave \(C(a;i,j)\). This proves the factor.

\subsection*{The simultaneous vertex units}
Move from the \(\tau\)-adapted finite chamber to a point
exposing \(\beta\) by a straight gallery. On the primed wall
take a point \(z+N\tau\) as above with \(N\) a sufficiently
large integer and matched perturbations on both sides. Every
nonparallel crossed root has \(\tau(\gamma)<0\) and positive
mode. Parallel crossings are the intermediate integer walls
on the rank-one line. Formula (*) on nonparallel steps has
positive sign as \(\beta\) is even. Parallel steps transport
the projected operator in the Levi. The terminal simple generator
has monic coefficient one. Thus the coefficient at the start
is obtained by inverting all the scalar factors of this forward
transport.

Crossed roots at modes divisible by \(q\) match exactly under
dilation, including all their factors. The extra number of
parallel crossings is even, being \(q-1\) times the absolute
primed mode of \(\beta\). Hence the signs \((-1)^r\) cancel.
Call roots at the remaining modes exterior. For a crossed
exterior root the contribution to the ratio of initial monic
coefficients, ambient divided by primed, is
\(D^0_\gamma(v)/D^0_\gamma(w)\), with
\[
 D^0_\gamma(v)=
 \begin{cases}
 R_\gamma((v,\gamma))&\tau(\gamma)<0,\\[2pt]
 [\Gamma(ka)\Gamma(1+a)]^{-1}
  &\gamma\ \text{parallel},\quad
     k=(\gamma,\gamma)/2,\quad a=(v,\gamma)/k .
 \end{cases}
\]
Here and in the inversion product below positivity refers to the
\(\tau\)-adapted chamber. For positive modes the sign is the
same as in the original chamber. These factors are units
in the original complete ring since the exterior pairings
are nonintegral. For a nonparallel root of negative charge
set \(D_\gamma=D^0_\gamma\) and define \(D_{-\gamma}\)
by reciprocity. In the parallel case
the product of the displayed expression at \(a,-a\) is
\(-k\sin(\pi ka)\sin(\pi a)/\pi^2\), a two-periodic even
unit at all arguments used. Set \(D_\gamma=D^0_\gamma/S_\gamma\),
choosing the square root \(S_\gamma\) of this product with
identical constant terms on each orbit under negation and
translation by two and expanding formally. This
does not change the ratios since \(a-b\) is even. Now
\(D_{-\gamma}=D_\gamma^{-1}\) for all exterior roots.

Let \(G_1\) be the group generated by the integral parallel
reflections for this part. It preserves exterior roots, parity
and \(\tau\). We have \(D_{g\gamma}(gv)=D_\gamma(v)\).
For \(g\in G_1\) put
\[
 J(g;v)=\prod_{\gamma>0\ \mathrm{exterior},\ g\gamma<0}
                      D_\gamma(v).
\]
The product is finite and cancellation of opposite roots gives
\(J(gh;v)=J(g;hv)J(h;v)\). On the arrow wall the ratio computed
above is \(J(s_\beta;v)\). Indeed in the terminal chamber
\(s_\beta\) preserves positivity except for \(\beta\) itself.
For \(\gamma,s_\beta\gamma\) both initially positive either
both or neither were crossed, so the ratios cancel by
\(w=s_\beta v\). When \(s_\beta\gamma<0\), exactly one of
\(\gamma,-s_\beta\gamma\) was crossed. Its ratio supplies the
two factors of the product. No exterior root is proportional
to \(\beta\).

\paragraph{Direction of the reciprocal correction.}
Here and below the arrow points from \(v\) to \(w\),
and its singular map goes from \(\Delta_w\) to \(\Delta_v\).
Write \(D^0_\gamma\) for a factor before division by a
square root \(S_\gamma\), and \(D_\gamma=D^0_\gamma/S_\gamma\).
For a crossed root the contribution to the ratio of
the ambient and primed monic coefficients is
\begin{equation*}\tag{R}\label{eq:recoverratio}
 \frac{D^0_\gamma(v)}{D^0_\gamma(w)}
     =\frac{S_\gamma(v)}{S_\gamma(w)}
        \frac{D_\gamma(v)}{D_\gamma(w)} .
\end{equation*}
Here \(S_\gamma(v),S_\gamma(w)\) mean evaluation at the
respective arguments in the same root direction. The
inversion product \(J\) already contains the last quotient
after pairing the crossings. Thus the residual multiplier
of \(J\) uses the first quotient. For the even two-periodic
choice just made it is one. For the short directions in
Section~\ref{sec:oddB} its order in \eqref{eq:recoverratio}
matters.

\smallskip\noindent
\emph{Simultaneous choice of units.}
We give the argument in a form that also applies to the
parallel comparisons below. Let \(v,w\) now denote the
undeformed labels and \(t\) the common variation. Work over
the local coefficient ring, or its completion. Assume that
the inversion factors are units there, satisfy the cocycle
identity above, and that each stabilizer is finite with
\(J(h;v)=1\) whenever \(hv=v\). For an orbit choose any
\(v_0\) in it. Define
\begin{equation}\label{eq:vertexunit}
 U_v(t)=\sum_{g\in G_1:\ gv=v_0}J(g;v+t).
\end{equation}
If \(g_0v=v_0\), all summands at \(t=0\) equal \(J(g_0;v)\)
by writing \(g=g_0h\). Thus the constant term is
\(|\operatorname{Stab}(v)|J(g_0;v)\), a unit in characteristic
zero. In the present rank-one affine action, nonzero shifted
level excludes a nontrivial translation fixing \(v\). The
stabilizer is trivial or generated by a reflection. For a
fixing reflection \(s\), pair its exterior inversions by
\(\gamma\mapsto-s\gamma\). There is no fixed exterior line
in this pairing, since such a line would be proportional
to the reflecting root. Covariance and reciprocity make
the two factors at \(v\) multiply to one.

For \(w=s_\beta v\) and \(l_\beta(t)=0\), one has
\(s_\beta t=t\). Right multiplication by \(s_\beta\)
identifies the index set of \(U_w\) with that of \(U_v\).
Consequently
\[
 U_v(t)=\sum_{gw=v_0}J(gs_\beta;v+t)
       =U_w(t)J(s_\beta;v+t)\qquad\bmod l_\beta .
\]
This uses the full parallel orbit, even if the chosen
interval contains only part of it. For a singular map from
the standard at \(w\) to the one at \(v\), multiplying the
two standard identifications by \(a_w,a_v\) multiplies the
comparison scalar by \(a_v/a_w\). Thus \(a_z=U_z^{-1}\)
removes the ratio on all branches at once. If the comparison
scalar also contains a character \(\chi(v-w)\) of the
displacement lattice, multiply \(a_z\) further by
\(\chi(v_0-z)\). This operation is defined over the same
local ring and works for any multiplicities.
The descent criterion and triangular inversion finish the
comparison in Theorem~\ref{thm:twistD}.\hfill\(\square\)

\subsection*{Even denominators}
The following modification removes the parity condition on \(q\).
In both parity cases horizontal coordinates may alternatively
all lie in \(\tfrac12+\Z\). Indeed the property used above is
integrality of all finite root pairings, preserved by root-lattice
shifts. If \(m=1,\ n\ge2\), use the short reflections on the
\(d\)-letters for the initial sign changes and mode translation.
The opposite mixed letters with the same signed \(d\)-part
are obtained by negation followed by those sign changes.

\begin{cor}\label{cor:evenD}
The comparison of Theorem~\ref{thm:twistD} holds for all
\(q>0\), \(m,n\ge1,\ m+n\ge3\), and either uniform choice
of horizontal congruence class above, with the same tie
hypothesis.
\end{cor}
\begin{proof}
The descent proof is unchanged. Assume \(q\) even and put
\(N_0=m+n\). Multiply each normalized crossing, on both sides,
by \((-1)^{p(w-v)p(\gamma)}\). This is a vertex parity change
and does not affect return or gallery independence. It removes
the first exponent in (**). It has no effect on any even arrow.

For a short or mixed primed arrow write
\(\beta'=A-B+j\delta'\) using signed letters on distinct
coordinates and \(j\ge0\). Choose the reference point with
\(A(z_0)=0,\ B(z_0)=j\), all unused coordinates zero.
For a long root \(2A+j\delta'\) take the previous convention.
In addition multiply the chosen ambient rational generator by
\[
 (-1)^{rj}\quad\text{for a short or mixed root},\qquad
 (-1)^{r(N_0-1)j}\quad\text{for a long root}.
\]
We compute the new relative signs at any matched points
\(z,qz\) with all primed coordinates integral or all half-integral.
Write \([a]_+=\max(a,0)\) and define
\[
 U_A(z)=\sum_{C} [C(z)-A(z)]_+
       \pmod2 ,
\]
where \(C\) runs over both signs of each coordinate other than
that underlying \(A\).

Only extra crossings at exterior modes can contribute to the
difference in (**). For a long root all pairings in its exponent
are even. For \(A-B+j\delta'\) the only odd pairings are with
roots sharing exactly one of its two coordinates and using a
third. On the ambient wall these crossings are grouped in pairs
\[
 A-C+k\delta,\qquad B-C+(k-qj)\delta
\]
with \(C\) a signed third letter. Either both displayed
orientations are crossed or both negatives are crossed. The
number with initially negative orientation in the pair is odd
exactly for \(0<k<qj\). Such an exterior pair is on the positive
side at the reference point. It is crossed exactly if
\(k/q<C(z)-A(z)\). The endpoint values of the difference are
integers, so small perturbations have no effect on this test.
The number of such \(k\) is
\[
 (q-1)\big([C(z)-A(z)]_+-[C(z)-B(z)]_+\big).
\]
Summing modulo two gives \(U_A(z)+U_B(z)+j\), since the omitted
terms from the other endpoint letter contribute
\(|B(z)-A(z)|+2[-A(z)-B(z)]_+\). Thus after the prescribed
generator change the exponent for this arrow is
\(r(U_A(z)+U_B(z))\).

Write \(d=(N_0-1)2A(z)\bmod 2\), independent of the letter.
The identity \([a]_+-[-a]_+=a\) gives
\(U_{-A}(z)+U_A(z)=d\). On the horizontal lattice of vectors
of even coordinate sum define the additive function
\[
 \mathcal L_z\Big(\sum_i n_i X_i\Big)
    =\sum_i n_i U_{X_i}(z)+d\,\frac{\sum_i n_i}{2}
          \pmod2 ,
\]
where \(X_i\) are the unsigned basis letters. It takes \(A-B\)
to \(U_A+U_B\) and \(2A\) to \(d\), which on the long wall is
\((N_0-1)j\). Hence all relative signs at a common face are
absorbed by the single vertex character
\((-1)^{\mathcal L_z}\) on horizontal displacements.

There is one incidence issue for a prime away from the level
direction. Two long directions of opposite primed mode parity
admit an ambient half sum at an exterior mode. Since \(p\) is
odd and \(2(v,d_i)\) has the same parity throughout the list
and for every \(i\), at most one of these two long directions
supports arrows. The other is an inactive, nonintegral-coroot
crossing with normalization ratio one on the active string by
orthogonality. The half sums have nonintegral shifted pairings.
Expose the active root alone using the single-direction argument.
All connected common faces used above still admit matching
points because every finite root takes integral values at a
point with the prescribed uniform coordinates.

It remains to check the parallel prime for an even root.
Use \(z=z_0+M\tau\) on its primed wall, with \(M\) a large
positive integer. For \(A-B+j\delta'\) the sign just computed
is
\[
 rj(1+s_\tau)\pmod2,\qquad
 s_\tau=\#\{\,i\text{ outside the two letters}:
                  |\tau(X_i)|>|\tau(A)|\,\}.
\]
Indeed in the two positive-part sums for each outside coordinate
exactly one sign contributes a difference of \(j\) under this
inequality. Otherwise both signs contribute or neither does.
Equality is excluded by regularity off the parallel direction.
For a long root the sign is \(rj(N_0-1)\). The additional
parallel raw signs contribute \(rj(q-1)\) in both cases.
The resulting exponents are \(rj s_\tau\) and \(rjN_0\),
respectively. Each is additive on the primed null displacement
in this part, so is absorbed by a vertex sign on that degree.
The exterior products and their units are unchanged. For a
mixed parallel prime each string has only one direction as
before. This finishes the comparison.
\end{proof}

\subsection*{Moving a common residue to integral or half-integral coordinates}

\begin{cor}\label{cor:recut}
Let \(\g=\widehat{\osp}(2m|2n)\) be untwisted with \(m,n\ge1\),
\(m+n\ge3\), and \(K=(v,\delta)=p/q\ne0\) in lowest terms,
\(q>0\). Suppose all \(a_u=(v,u)\), \(u=e_i,d_j\), lie in
one class \(c+q^{-1}\Z\) satisfying \(2c\in q^{-1}\Z\).
Assume there is a tie
\[
         (v,\sigma e_i+\sigma' d_j+k\delta)=0
          \qquad(\sigma,\sigma'\in\{1,-1\},\ k\in\Z).
\]
Then the comparison follows from Corollary~\ref{cor:evenD}.
\end{cor}
\begin{proof}
Write \(a_u=b_u+K\lambda_u\). We can take the \(b_u\)
all integral or all in \(\tfrac12+\Z\), and the \(\lambda_u\)
all integral or all in \(\tfrac12+\Z\). Indeed if \(qc\)
is integral take both sets integral, using invertibility of
\(p\) modulo \(q\). Otherwise \(qc\in\tfrac12+\Z\). For
odd \(q\) subtract \(1/2\) from every \(a_u\) before solving,
giving half-integral \(b_u\) and integral \(\lambda_u\).
For even \(q\), \(p\) is odd, so subtract \(K/2\) instead,
giving integral \(b_u\) and half-integral \(\lambda_u\).

Represent the initial chamber by a small horizontal point \(h_0\)
with all coordinate values nonzero, evaluating \(\delta\) at
one. Change each \(\lambda_u\) by multiples of \(q\) so that
\(|\lambda_u|\le q/2\), choosing the sign of \(u(h_0)\) at
equality. This changes \(b_u\) only by integers. Define \(H\)
in the horizontal Cartan by \(u(H)=\lambda_u\).
For every finite root \(g\), \(g(H)\in\Z\) and
\(|g(H)|\le q\). Equality with \(q\) implies \(g(h_0)>0\),
since each signed letter contributing to the extreme value
has positive evaluation at \(h_0\).

The integral system lies among
\[
              g+\bigl(-g(H)+qj\bigr)\delta,\qquad j\in\Z.
\]
Indeed \((b,g)\) is integral for each finite root, where
\((b,u)=b_u\), so all initial roots satisfy this congruence.
It is preserved by the integral-root operations by additivity
and the integral reflection coefficients. Move the chamber
from \(h_0\) to \(H+\varepsilon(h_0-H)\) for sufficiently
small positive \(\varepsilon\). No displayed wall is crossed.
For \(j=0\) the endpoint value is \(\varepsilon\) times the
initial one. For \(j>0\) the initial and limiting values are
positive, including the boundary case \(j=1,\ g(H)=q\)
just checked. Negation handles \(j<0\). Perturb the segment
to make crossings simple. Every crossed direction has
nonintegral shifted pairing, also at labels displaced by
the root lattice.

These changes preserve normalized characters in the common
root variables. At an odd crossing the same simple module and
Verma module acquire new highest lines. At an even crossing
\(\gamma\) the double localization proof above applies also to
subquotients of a Verma. Their nonintegral strings split by
the same unit divisions, so localization is exact, with the
same inverse, and preserves the simple quotient. Each primitive
of weight \(\mu\) contributes a string of top \(\mu+\gamma\)
in the new direction. Thus after removing the simple string
factor, both characters acquire the same factor \(e^\gamma\).
This calculation is coefficientwise finite on fixing the other
simple degrees. In PBW the common negative roots then give only
finitely many words, by their finite simple-root strings and the
bounded other degrees. The same finiteness holds for quotients
by exactness on primitive spaces. The shifted label stays \(v\)
throughout and the positive integral system is unchanged.

Finally reindex the loops. Use the full central extension with
central element \(C\), degree operator \(d\) and form \(B\)
of Section~\ref{sec:loop}. The isometric automorphism is
\[
\begin{aligned}
 X_g(s)&\longmapsto X_g(s+g(H)),&
 h(s)&\longmapsto h(s)+\mathbf1_{s=0} B(H,h)C,\\
 C&\longmapsto C,&
 d&\longmapsto d-H-\tfrac12 B(H,H)C .
\end{aligned}
\]
For opposite root vectors the extra central term is
\(g(H)B(X_g,X_{-g})C=B(H,[X_g,X_{-g}])C\).
Other current brackets use additivity of the shifts, and
the change of \(d\) preserves degrees under the map.
The inverse uses \(-H\). Transport the Weyl vector as well.
The shifted horizontal pairings become \(b_u\), since the
central shift on the inverse Cartan map is evaluated at the
shifted level \(K\). The new Borel has all strictly positive
modes positive and a finite order given by \(h_0-H\).
The tied root goes to a tie at a mode divisible by \(q\).
Corollary~\ref{cor:evenD} now applies. Undoing the reindexing
sends \(g+j\delta'\) to \(g+(qj-g(H))\delta\), preserving
all the matched positives, as required.
\end{proof}

\section{Separating two orthosymplectic factors}
\label{sec:splitD}

\begin{theorem}\label{thm:splitD}
In untwisted type \(D\) partition the horizontal letters into
two lists \(I_1,I_2\). Assume \(K\ne0\) and
\[
 (v,X\pm Y)\notin\Z+K\Z
       \qquad(X\in I_1,\ Y\in I_2).
\]
Then at every loop degree
\[
                   F_{\rm amb}=F_{I_1} F_{I_2},
\]
with untwisted orthosymplectic factors on the two lists,
inherited positive roots, shifted horizontal pairings and
shifted level \(K\). Both null roots map to \(\delta\).
Pure lists use ordinary algebras, including a toral factor
when appropriate.
\end{theorem}
\begin{proof}
Call a root exterior if it uses both lists. All exterior
pairings stay nonintegral under root-lattice displacement.
The internal union is closed under the integral-root operations
since roots on different lists are orthogonal and their sums
and differences are never real roots. All steps are internal.

On the product side work with one degree operator for both
sets of currents. Use separate central actions, given on each
list by the formula of Section~\ref{sec:loop} for common shifted
level \(K\), and the same level variation on both. Each Verma
is a tensor product with total degree. The tensor product of
two simple quotients is simple. Its vectors killed by both
positive parts form just the tensor product of their highest
lines, by taking the two kernels successively. Every nonzero
submodule contains such a vector by the highest weight bound.
At each fixed displacement there are only finitely many
decompositions among the factors by positive ambient simple
height. Thus its normalized character is the required product.

Proposition~\ref{prop:flagtest} applies with identical horizontal
and level variation on the two sides. Indeed its ordered labels
use the common degree, so steps, endpoints and directed
intervals agree. Even the individual degrees of a reachable
label can be recovered. At horizontal displacement \(\mu_i\)
from the initial label \(v_i\) of the \(i\)-th factor, its
degree displacement \(n_i\) satisfies
\[
           2K n_i=(\mu_i,\mu_i)-2(v_i,\mu_i)
\]
by preservation of shifted square at each step. The determinant
and height-one calculations on the product hold by tensor
decomposition, grouping the finer degrees afterwards. At a
real divisor only one list can be active since the horizontal
parameters are independent. The other list has perfect forms.
The ordered flag and intersection arguments use only these
divisors and the common regular ring. The truncated projective
argument uses the same height bound and PBW with full
horizontal Cartan and common degree.

Use the normalized transport of Section~\ref{sec:twistD}
including the additional \((-1)^{p(w-v)p(\gamma)}\) in the
even-denominator proof. For internal crossings retain the
initial orientation on both sides. For an exterior crossing
\(\gamma=A_1+A_2+k\delta\) with signed letters \(A_i\)
from \(I_i\), replace \(\mathbf1_{\gamma<0}(w-v,\gamma)\)
in the sign exponent by
\[
 \mathbf1_{A_2\ {\rm negative}}(w-v,A_1)
       +\mathbf1_{A_1\ {\rm negative}}(w-v,A_2).
\]
Here negative means a minus sign on the unsigned letter.
This is additive in displacements so changes top identifications
by vertex signs. Reversing orientation changes its parity by
\((w-v,\gamma)\), as required for the return identity.
The rank-two gallery check uses the same multiset of oriented
roots and is unchanged.

Expose each internal arrow at any simple position and use the
projected position on its own list on the product side. The
relative normalization is unchanged on moving these positions
together. Indeed apply (**) without its first term. Internal
packets on both sides agree. For an arrow on \(I_1\) an
exterior packet with possibly nonzero sign must share one
letter with the arrow. Long arrows pair evenly with it. For a
two-letter arrow the two crossed roots of the packet have the
same signed \(I_2\)-letter and their pairings with the
displacement have equal parity. Their sign therefore cancels.
Interchange the lists for the other case. These assertions
require no integrality of horizontal coordinates.

Away from the level direction consider the real roots whose
linear deformation forms belong to the prime. If their
internal part spans just one direction, expose it as simple
crossing only exterior roots or roots with linear form outside
the prime. If the internal directions span a plane in one
list, use the identical finite Levi face there as in
Section~\ref{sec:twistD}, moving unused coordinates generically.
For two directions on different lists their plane contains
no exterior root unless both directions are long and an
integral half sum or half difference exists. Indeed an exterior
root needs one letter on each list. Except in that case the
face is a commuting pair. In the exception the two long
directions cannot both be active, since a half sum of two
even pairings would be integral. Parity of a long pairing is
unchanged on the list of labels. Expose the active long
direction alone, retaining the signs of both long directions.
In the plane of the two long walls approach the active wall
from inside their prescribed quadrant, keeping the other
coordinate off its wall. The additional plane crossings are
exterior. This gives the single-root comparison. The exposure
independence above identifies the chosen generators in all
cases.

At primes containing the level direction the mixed case still
consists of single strings. For an even direction in \(I_1\)
choose the adapted \(\tau\) of Section~\ref{sec:twistD} on all
letters and use its restriction on \(I_1\). The finite
changes on the product side are the internal projection of
the ambient changes. Apply the same Wakimoto comparison of
flags on the ambient side and on the active factor, keeping
the other factor as spectator. The latter has perfect forms
over the localization, since all its real linear forms are
outside the prime. Its joint positive kernel is just its
highest line even on torsion coefficients, by the inverse
Shapovalov matrices in each weight. The spectator removal
argument for the Cartan currents therefore applies to this
factor as well.

From the adapted finite chamber approach an exposing position
for the arrow far along \(\tau\) as before, using its projection
on the product side. All internal scalar factors agree. For
the other list the displacement pairs to zero. The only
remaining factors are from exterior crossings, all of which
have \(\tau(\gamma)<0\). Use
\[
 D_\gamma(v)=R_\gamma((v,\gamma))\,
       \exp\!\big(\pi\mathrm i\,
           \mathbf1_{A_2\ {\rm negative}}(v,\gamma)\big)
       \qquad (\tau(\gamma)<0)
\]
and set \(D_{-\gamma}=D_\gamma^{-1}\). The exponential
implements precisely the new sign in the ratio at \(v,w\)
since \((v-w,A_2+k\delta)=0\). These are units in the original
complete ring by exterior nonintegrality. Parallel reflections
on \(I_1\) preserve the signed \(I_2\)-letter, \(\tau\), and
the full pairing, so \(D_{g\gamma}(gv)=D_\gamma(v)\). Thus
the product \(J\) and vertex sum of Section~\ref{sec:twistD}
apply verbatim to the exterior roots. No exterior direction
is parallel here. These vertex units identify all incident
arrows simultaneously. The case of a direction on \(I_2\)
interchanges the indices. This finishes the local test and
proves the product identity.
\end{proof}

\begin{cor}\label{cor:twoclassesD}
Let \(K=p/q\ne0\) in lowest terms. Suppose all coordinates
in untwisted type \(D\) belong to classes fixed by negation
modulo \(q^{-1}\Z\). If each nonempty class contains at least
three letters and has a mixed tie, then \eqref{eq:gk} holds
at every degree.
\end{cor}
\begin{proof}
There are at most two classes, represented by zero and
\(1/(2q)\). They satisfy the separation condition of
Theorem~\ref{thm:splitD}. Apply Theorem~\ref{thm:oneclass}
to each factor. The integral systems are disjoint and their
maps add the null degrees, exactly as in the product above.
\end{proof}

\begin{example}[Two mixed affine factors with a common null root]
\label{ex:twoD}
Use \(\widehat{\osp}(8|4)\), \(K=1/3\), in the finite order
\[
           e_1,e_2,d_1,\ e_3,e_4,d_2 .
\]
Set the shifted coordinates on the first three letters equal
to zero and on the last three equal to \(1/6\). The two
classes are distinct modulo \(G=\tfrac13\Z\) and both are
fixed by negation. The mixed differences \(e_2-d_1\) and
\(e_4-d_2\) are tied. The first list has period map
\(g+j\delta'_1\mapsto g+3j\delta\). On the second take
\(u(H)=-1\) for each of the three letters. The new pairings
are \(1/6+1/3=1/2\). Thus
\[
       g+j\delta'_2\longmapsto g+(3j-g(H))\delta .
\]
For example \(e_3+e_4\) in the new finite system maps to
\(e_3+e_4+2\delta\), with pairing one. Each factor is of
untwisted affine type \(\osp(4|2)\), with shifted level one.
The two positive systems are the ones induced by the
respective maps. Both null roots map to \(3\delta\).

Let \(x=X^{e_2-d_1},\ y=X^{e_4-d_2}\). Restricting the
product to the face spanned by these two simple directions
gives
\[
             (1+x)^{-1}(1+y)^{-1}
                   =\sum_{i,j\ge0}(-1)^{i+j}x^iy^j .
\]
In particular the coefficient at the sum of the two ties is
one. In positive degree the substitution of the two null
roots uses the total degree, and the two separate degrees
on the support are recovered by the two norm equations in
the preceding proof.
\end{example}

\section{The type A input by the same local method}\label{sec:matrixflags}

The reduction in Corollary~\ref{cor:arbitrary} uses
the type \(A\) change of period. We prove it here by
the local comparison of Proposition~\ref{prop:flagtest}. We use the full matrix
realization of Section~\ref{sec:loop}. Index the ordered letters
by \(i\), write \(\epsilon_i\) for their weights, and
let \(a_i=(v,\epsilon_i)\) in shifted coordinates. The form on
this finite coordinate space has diagonal entries
\((-1)^{p_i}\).

\begin{theorem}\label{thm:matrixperiod}
For untwisted type \(A\) at nonzero shifted level \(u\),
the character identity \eqref{eq:gk} holds, with the balanced
convention of Lemma~\ref{lem:balanced}. Consequently the input
in Corollary~\ref{cor:arbitrary} is available.
\end{theorem}
\begin{proof}
Group the letters by \(a_i\) modulo \(\Z+u\Z\). Within a class
separate its two parities unless some pair of opposite parities
satisfies \(a_i-a_j+su=0\) for an integer \(s\). No initial
root joins the resulting blocks, and their differences are a
closed union. Move the blocks together using adjacent crossings
between blocks. Every even crossing has nonintegral coroot
label and every odd crossing has nonzero pairing. These changes
preserve the normalized character in the actual Borel convention
of Corollary~\ref{cor:recut}. Use a parabolic on the consecutive
blocks. The two maps in the proof of Theorem~\ref{thm:loop}
give the product of the block characters. In fact the
restricted shifted form is \(u\str\) on each block and the
Weyl shift difference is a block character. The two outer
determinants have order zero since every vanishing real factor
is internal. This applies also to a cut by parity with integral
but nonzero mixed pairings. The balanced calculation there
applies independently to the starting list and to each block.
In particular it supplies the Verma multiplicities and order
series for the full current realization by the perfect oscillator
factor. Proposition~\ref{prop:directwak} applies also to
the full general linear algebra in equal ranks. The supertrace
form on the full algebra is nondegenerate even when its
restriction to the special linear algebra has a radical.

A single letter gives one, and \eqref{eq:cliffone} deals with
a mixed pair alone. Pure blocks have the ordinary comparison.
If \(u\notin\Q\), the possible modes at each pair are unique.
Indeed choose integers \(\lambda_i\) in the block with
\(a_i-u\lambda_i\) all congruent modulo \(\Z\). Then every
initial root and every root in their closure is of the form
\(\epsilon_i-\epsilon_j+(\lambda_j-\lambda_i)\delta\).
The integral system is finite and Theorem~\ref{thm:wholefinite}
applies.

It remains to consider a mixed block of size \(b\ge3\) with a
tie and \(u=p/q\) in lowest terms. Take
\(0\le\lambda_i<q\) as above. Let \(H=\operatorname{diag}(\lambda_i)\).
The same segment as in Corollary~\ref{cor:recut} preserves
all integral positives since
\(|\lambda_i-\lambda_j|<q\). In the full model the reindexing,
with \(D\) the superdimension, is
\[
 \begin{split}
 E_{ij}(s)&\longmapsto E_{ij}(s+\lambda_i-\lambda_j)
       +\mathbf1_{s=0}(u-D)\str(H E_{ij})\,\id,\\
 d_{\rm loop}&\longmapsto d_{\rm loop}-H(0).
 \end{split}
\]
The bracket check uses \(\str([H,X]Y)=\str(H[X,Y])\), and
the trace product part of the central term is unchanged.
Opposite simple brackets give the transported ordinary labels.
Adding the simple Weyl pairings gives shifted differences
\(a_i-a_j-u(\lambda_i-\lambda_j)\), all integral.
There is at least one same-parity pair. Its parallel reflections
move a mixed tie by \(q\delta\) and permutations within each
parity move its endpoints. Thus every direction occurs at precisely
the multiples of \(q\). All step tests match at \(p/q,p\) with
\(\delta'\mapsto q\delta\), and continue to match throughout
each interval.

For clarity we detail the local comparison for this last step.
Use the full diagonal and level deformation in
Proposition~\ref{prop:flagtest}. The proof of that proposition
uses generic simplicity, the one-direction determinant and
the projective evaluation. These hold in the full model by
the preceding oscillator calculation, PBW and contravariance.
The generic sections are distinguished by their full diagonal
and derivation labels also in equal ranks. The real hyperplanes
in the chamber space are now just \(z_i-z_j+k=0\).
The return calculation and neutral projection of
Section~\ref{sec:twistD} apply unchanged. Use \(E_{ji}\)
at the appropriate mode for the negative vector. All connected
finite slides are triangles on three letters. For an even
arrow the other two directions are exchanged. For a mixed
arrow they have equal arguments and reciprocal Gamma factors.
Use the additional parity sign of Corollary~\ref{cor:evenD}
for all \(q\). Thus only the initially negative crossings in
\((**)\) have to be counted.

For \(\beta'=\epsilon_A-\epsilon_B+j\delta'\), take \(z_A=0\),
\(z_B=j\) and all other coordinates zero as reference.
Multiply the ambient generator by \((-1)^{(q-1)rj}\).
At any simultaneous integral exposure set
\[
              U_A(z)=\sum_{C\ne A}[z_C-z_A]_+ .
\]
The paired crossings with the third letter \(C\) have levels
\(k,k-qj\) and initial signs of opposite parity exactly for
\(0<k<qj\). The number of extra crossings contributing modulo
two is \((q-1)([z_C-z_A]_+-[z_C-z_B]_+)\), as in
Corollary~\ref{cor:evenD}. In the sum the two omitted endpoint
terms contribute \(j\), cancelled by the reference sign.
The resulting exponent \((q-1)r(U_A-U_B)\) is additive on
displacements. Every finite intersection here can be placed
at integral coordinates by solving one or two difference
equations. A triangle gives the identical finite Levi on
both sides, and two disjoint pairs give commuting factors.
This proves compatibility off the level direction.

At a parallel prime, mixed strings again have one tie each.
For an even pair use an integral functional \(\tau\) with
\(\tau_A=\tau_B\) and all other values distinct from one
another and from this one. The parabolic has one two-letter
block and otherwise single letters. The filtration with
weights \(h_i^2,-h_i^2\) and the vacuum and quotient arguments
of Section~\ref{sec:twistD} apply literally to the matrix
units. After removing the Cartan oscillators the active
algebra is the ordinary rank-one loop algebra with the sign
of the form on the pair. At a far point \(z_0+N\tau\) the
sign exponent is \((q-1)rj(1+s)\) modulo two, where
\(s=\#\{C:\tau_C>\tau_A\}\). The raw parallel signs add
\((q-1)rj\). The sum is a character of the primed degree.
The other factors are the same \(D_\gamma\) and \(J(g;v)\)
as in Section~\ref{sec:twistD}, now with parallel
\(\gamma^2/2=\pm1\). Exterior modes are preserved by the
integral parallel reflections, their pairings are nonintegral
and no exterior root is proportional to the reflecting root.
Thus the same reciprocal normalization and stabilizer sum
give simultaneous vertex units. This verifies the last local
condition. Descent proves the block comparison. Undo the
reindexing and multiply the characters, adding loop degrees.
\end{proof}

\begin{cor}\label{cor:scopeD}
At arbitrary nonzero shifted level the reduction of
Corollary~\ref{cor:arbitrary} is unconditional within this
argument. In untwisted type \(D\), the only residual lists
that still require a comparison at this stage are classes fixed by
negation containing letters of both parities, of size at
least three, with no mixed tie.
\end{cor}
\begin{proof}
Use Theorem~\ref{thm:matrixperiod} for the general linear lists.
If \(K\notin\Q\), an initial root on a given horizontal
direction has at most one mode, but this alone does not prove
finiteness after closure. To see it, the initial pairings are
integers. A rational linear dependence of their horizontal
projections would give a rational multiple of \(K\) equal to
a rational number when evaluated on the shifted weight.
Thus the same dependence holds between the modes. Projection
is injective on their rational span, which contains the
closure. The horizontal projections form a finite set, so
Theorem~\ref{thm:wholefinite} applies.

For rational \(K\) use Theorem~\ref{thm:splitD} on the
residual lists. Pure ones give ordinary factors. A mixed
two-letter list uses \(\osp(2|2)\simeq\sll(2|1)\).
Indeed the type \(A\) differences
\(\epsilon_1-\epsilon_2,\epsilon_1-\epsilon_3,
\epsilon_2-\epsilon_3\) correspond to \(2d,d+e,e-d\).
These give the same contragredient matrix after rescaling
the isotropic row. The form on the dual Cartan is multiplied
by \(-2\), so the shifted level in the matrix convention is
\(-K/2\). All root tests and comparisons transfer.
For every larger mixed list with a tie use
Theorem~\ref{thm:oneclass}.
\end{proof}

\begin{prop}[Removing the denominator in the absence of a tie]
\label{prop:notie}
Suppose \(m,n\ge1,\ m+n\ge3\) and the shifted coordinates in
untwisted type \(D\) are either all integers or all in
\(\tfrac12+\Z\). Without any tie assumption we have
\[
          F_{p/q}(V;z)=F_p(V;z^q),\qquad z=e^{-\delta},
\]
where the two sides use the same horizontal highest weight
and the same orthosymplectic algebra.
\end{prop}
\begin{proof}
It suffices to consider the case with no mixed tie. Every
finite root pairing on the deformed list at the central point
is integral. Hence every step has mode divisible by \(q\) and
its test is identical at the two levels. The absence of a tie
persists under the steps, since even reflections permute the
mixed roots. Thus every arrow under consideration is even.
The proof of Proposition~\ref{prop:flagtest} uses bijection on
steps and intervals, which we have just verified. Its conclusion
here is comparison between the two full current systems.

Use the proof of Theorem~\ref{thm:twistD} and
Corollary~\ref{cor:evenD} on the retained arrows. In forming
the plane \(E\), include the mixed directions at multiples of
\(q\) whose linear forms belong to the prime, even though they
carry no arrows. The identical finite Levi comparison on the
two sides then crosses no such root before reaching the
face. Outside this plane all the required normalizing ratios
are units. The parallel tests use only the even direction
case. Thus the same identifications prove the asserted period
identity. The tie was needed to identify the full target with
the integral-root algebra. That identification is not made in
this proposition.
\end{proof}

In particular, after the reindexing in Corollary~\ref{cor:recut}
the remaining problem of Corollary~\ref{cor:scopeD} reduces to
integral shifted level. The integral systems themselves match
under this change of period, since their initial roots and
the subsequent closure operations do. Consequently their
primed character problems agree by the same substitution.
At the integral level one still has to compare with the
system consisting of the retained even roots.

\section{Signed classes in twisted affine types}\label{sec:twists}

We extend the separation argument to finite-order twists.
In integer loop degrees write \(x[j]=xt^j\) for
\(\sigma x=\exp(2\pi i j/r)x\), with \(r\) the order of the twist.
Take modes \(j>0\) positive and choose a finite base at mode zero.
Use the normalization \(B=\tfrac12\str\) on the defining space
and \(K=(\xi,\delta)\ne0\), where \(\delta\) has degree one.
The following table specifies the representatives. The last
column gives the spacing of two-symbol roots.
\[
\begin{array}{c|c|c|c}
 \text{type}& r& \text{fixed algebra}&s\\\hline
 D(m|n)^{(2)} &2&\osp(2m-1|2n)&2\\
 A(M-1|2n-1)^{(2)} &2&\osp(M|2n)&1\\
 A(2m-2|2n)^{(4)} &4&\osp(2m-1|2n)&2
\end{array}
\]
We take the ranks and exclusions of \cite[(3.2), \S4.2.2]{GK}.
Use one symbol \(z\) per pair of opposite nonzero weights
of the defining module for the indicated fixed algebra.
Thus \(z^2=1\) or \(-1\) according to parity. Set
\[
    G_s=\Z+sK\Z,\qquad
    H=\{z:2a_z\in G_s\},\qquad a_z=(\xi,z).
\]
Outside \(H\) sign the symbols and form lists \(T_c\) as
in Section~\ref{sec:loop}, now using \(G_s\).

\begin{theorem}[Twisted separation]\label{thm:twists}
If \(H=\varnothing\), then, after external changes at mode zero,
\begin{equation}\label{eq:twsep}
          F_{\rm amb}=\prod_c F_{\gl(T_c),sK}
                              \big|_{\delta_c=s\delta}.
\end{equation}
Each factor has the transported horizontal shifted pairings.
In particular \eqref{eq:gk} holds when \(sK\in\Z\setminus\{0\}\).
For arbitrary \(K\ne0\) it follows by
Theorem~\ref{thm:matrixperiod}.

More generally retain a nonempty \(H\) if the residual
twisted algebra on \(H\) and the unpaired directions is again
a member of the indicated row with the stated rank restrictions.
Then the right side of \eqref{eq:twsep} acquires one further
factor \(F_H\) at shifted level \(K\). In the two assertions
about \eqref{eq:gk} one must also assume the residual comparison.
\end{theorem}

\subsection{Equivariance and the vacuum weight}

We use a finite algebra \(\mathfrak a\) with a finite-order
form-preserving automorphism \(\sigma\), and a parabolic
decomposition \(\mathfrak u^-\oplus\mathfrak l\oplus\mathfrak u^+\)
given by the eigenspaces of an integral grading element fixed
by \(\sigma\). In the two \(A\) rows we use full general
linear currents temporarily. Take
\[
   \kappa_{\mathfrak a}
      =rK B-\tfrac12\operatorname{Kill}_{\mathfrak a},
   \qquad
   \kappa_{\mathfrak l}
      =rK B|_{\mathfrak l}-\tfrac12\operatorname{Kill}_{\mathfrak l}.
\]
These are the coefficient forms in \emph{fractional} modes
\(j/r\). In integer modes the central term for opposite
degrees is \((j/r)\kappa_{\mathfrak a}(x,y)\).
The factor \(r\) follows from
\(r(\rho,\delta)=h^\vee_B\) in \cite[Proposition~3.4]{GK}.
Proposition~\ref{prop:directwak} gives the displayed
Levi form by \eqref{eq:Wlevel}, with any level variation
included. It is equivariant for \(\sigma\) on the finite
currents and the oscillator pair. Indeed the finite action
commutes with \(\sigma\) in exponential coordinates, and
the unique solution of \eqref{eq:Wframe} then intertwines
\(\sigma\) as well. This holds before passing to the
twisted module. For the ordinary Lie algebra setting
compare \cite[Proposition~2]{FP}.

Use the twisted fields of Kac and Wakimoto
\cite[Proposition~1.1, (1.13)--(1.14)]{KWtw} on the
oscillator Fock space tensored with a restricted twisted
Levi module. A basis vector of \(\mathfrak u^+\) of horizontal
weight \(\gamma\) and eigenvalue \(\exp(2\pi i b/r)\) gives
creation operators with the displacements shown here.
\[
 \begin{array}{c|c|c}
    &\text{displacement}&\text{condition}\\\hline
   a &j\delta-\gamma & j>0,\quad j\equiv-b\pmod r\\
   a^*&j\delta+\gamma& j\ge0,\quad j\equiv b\pmod r .
 \end{array}
\]
This is exactly the ratio \(P/P_{\mathfrak l}\) of the two
Verma series, with the oscillator vacuum weight removed.
The twisted Cartan current may give the vacuum a constant
shift. It is important to allow for this. On the fixed
Levi the oscillator term is bilinear, so (1.14) of
\cite{KWtw} adds at most a scalar multiple of \(z^{-1}\)
to its usual normal ordering. At mode zero the normally
ordered term kills the vacuum, with \(a(0)\) chosen as an
annihilator. Thus the oscillator vacuum line carries a
character \(\chi\) of \(\mathfrak l^\sigma\). Indeed the
oscillator zero modes satisfy the finite bracket by the
current relations and commutation with the Levi factor.
One can compute it directly. Put
\(\mathfrak u^+_b=(\mathfrak u^+)_{\exp(2\pi i b/r)}\)
for \(0\le b<r\). Then
\begin{equation}\label{eq:vaccharacter}
 \chi(h)=\sum_{b=0}^{r-1}\frac{b}{r}
           \str_{\mathfrak u^+_b}(\operatorname{ad}h)
             \qquad(h\in\mathfrak l^\sigma).
\end{equation}
In fact the coordinate field of the dual eigenvector has
splitting index \(-b/r\) in the vertex mode convention of
\cite[(1.10), (1.14)]{KWtw}. The correction to the
twisted normal product of \(c^i,b_i\) in the image of
\(:c^i b_i:\) is
\((b/r)(-1)^{p(e_i)+1}z^{-1}\).
Multiplication by the negative action matrix from \(D_h\)
gives the formula. Each eigenspace is a module over the
fixed Levi, so \(\chi\) vanishes on its derived algebra.
Use Levi highest weight \(\lambda_f-\chi\), where \(\lambda_f\)
is the ambient finite highest weight. The two horizontal Weyl
vectors also differ by a character on the fixed Levi, by
the supertrace of its action on the fixed nilradical.
All horizontal roots used below are roots of the fixed
Levi or lie in its root span. Hence the vacuum correction
and Weyl shift change none of the required root pairings.

\subsection{The three matrix realizations}

In the first row conjugate \(\osp(2m|2n)\) by the reflection
of a single orthogonal unit vector. The negative eigenspace is
the natural module of the fixed algebra. In the second row
use \(\gl(M|2n)\) with \(\sigma(X)=-J^{-1}X^{\rm st}J\),
where \(J\) is the matrix of an orthosymplectic form and
\({\rm st}\) denotes supertranspose. In the third row use
\(\gl(2m-1|2n+1)\) with the same formula, putting the
orthosymplectic form on the first \(2m-1|2n\) directions
and adjoining a \(1\times1\) unit on the last odd line.
Then \(\sigma^2\) acts by minus one on the blocks joining
that line to its complement and by one on the other blocks.
Thus the odd integer degrees arise from the joining blocks,
and the even degrees from the complementary matrix algebra
and the diagonal of that line. These descriptions give the
fixed algebras in the table.

We justify the full matrix convention for the \(A\) rows.
Put \(u=rK/2\), so the full form in fractional modes is
\[
  (u-\operatorname{sdim}V)\str(XY)+\str(X)\str(Y)
\]
for the defining space \(V\). In unequal dimensions the
scalar \(I\) has eigenvalue \(-1\) and nonzero level
\(u\operatorname{sdim}V\). Its oscillators in degrees
\(j\equiv r/2\bmod r\) split off with perfect form.
In equal dimensions \(N|N\) use \(I\) and
\(\operatorname{diag}(1_N,-1_N)/(2N)-I/(2u)\).
Both have eigenvalue \(-1\). Their fractional-mode pairing
has zero diagonal and off-diagonal \(u\). The proof of
Lemma~\ref{lem:balanced} applies with positive oscillator
indices \(j/r\in\tfrac12+\N\). Indeed the positive modes
differentiate in the opposite negative generators with
coefficient \(ju/r\), and the nonzero scalar modes commute
with the supertrace-zero currents. Quotienting their joint
\(I\)-kernel by the negative \(I\)-images gives exactly the
twisted loop subquotient of \cite[\S3.3]{GK}, since neither
extra generator has a zero mode. For the form calculation
one may take a basis with \(J\) symmetric orthogonal on the
symmetric summands and standard symplectic on the skew
summands. The ordinary matrix transpose conjugated by a
diagonal matrix \(D\), equal to \(1\) on symmetric and
\(\sqrt{-1}\) on skew summands, reverses the bracket and
conjugates \(\sigma\) to \(\sigma^{-1}\) since \(DJD=J^{-1}\).
Combined with mode reversal it fixes the diagonal zero-mode
Cartan and pairs opposite oscillator modes. The proof of
\eqref{eq:heissplit} thus removes a perfect form also here.
In both cases removal preserves the normalized simple
character and convolves determinant orders by the removed
oscillator dimensions when passing back to the full algebra.

For two distinct symbols the strings \(\pm z\pm w+j\delta\)
occur exactly at \(j\in s\Z\). In the first row this follows
from the description of the negative eigenspace. In the
two matrix rows each such horizontal weight has two matrix
units exchanged up to scalars by \(\sigma\), with both
eigenvalues \(1,-1\). Roots on a single symbol can only
have projections \(\pm z,\pm2z\), with the doubled ones
at indices in \(s\Z\). For a short initial root
\(2(\pm a_z+jK)\) is integral, and for a doubled initial
root \(\pm2a_z+jK\) is even integral. Since \(s\) divides
two, both tests imply \(z\in H\). A two-symbol initial
root requires equal residue pairs modulo \(G_s\).
Consequently only differences can occur on the signed
lists outside \(H\), and the union of the list differences
and residual roots is closed under the defining operations.

\subsection{The induced levels and the comparison}

\begin{proof}[Proof of Theorem~\ref{thm:twists}]
Choose a fixed diagonal grading element with distinct positive
integral values on the different signed lists and zero on
\(H\) and the unpaired directions. As in Theorem~\ref{thm:loop},
external changes put the horizontal zero set on a standard
face. Use the parabolic defined by that grading in the
\emph{finite algebra before twisting}. Its zero eigenspace
in the first row consists of one general linear factor for
each \(T_c\), acting by \(X,-X^{\rm st}\) on the paired
spaces, together with the residual orthosymplectic factor.
The general linear factors are fixed by \(\sigma\) and occur
in degrees \(2j\), with fractional mode \(j\).
The restricted \(B\) is \(\str_{T_c}\), so their shifted
parameter is \(2K\).

In either matrix row the finite zero eigenspace has a pair
of general linear factors per \(T_c\), exchanged by the twist.
Write \(\tau\) for the isomorphism from the first factor to
the second supplied by the twist. The modes
\[
        X\longmapsto (X,(-1)^j\tau X)[sj],\qquad j\in\Z ,
\]
identify the corresponding twisted loop factor with full
ordinary matrix currents. Indeed the fractional index is
\(j/2\), the signs multiply, and the two equal pairings
at opposite modes add. On one copy the shifted form is
\((rK/2)\str_{T_c}\). Thus the central term becomes
\[
    j\bigl((sK-\operatorname{sdim}T_c)\str_{T_c}(XY)
                 +\str_{T_c}(X)\str_{T_c}(Y)\bigr)
\]
at opposite modes, since \(s=r/2\). This establishes both
the shifted level and the degree substitution. A residual
factor of the indicated rank has the identical original
twist on the remaining defining space. The shifted form
restricts with the same \(K\). Its horizontal root span
is that of its fixed algebra in the listed cases.

When \(H\) is empty the residual factor in the first row
is a torus on two orthogonal directions with the nontrivial
involution. In the second row it is zero or a single
scalar with the negative involution. These give only perfect
oscillators. In the fourth-order row the remaining space has
dimension \(1|1\) with the two unpaired lines. After the
two-oscillator reduction above, its two odd matrix units
supply one eigenline at each odd degree. Opposite modes
are perfectly paired by the central term since their
fractional indices and \(u\) are nonzero. Their other
brackets vanish modulo the deleted scalar modes. Thus the
remaining exterior pairing is perfect as well. The residual
normalized character in all three cases is one.

We can now repeat the two-map argument of
Theorem~\ref{thm:loop}. Use a generic variation of the
finite weight at fixed level. The oscillator weight shift
\(\chi\) is constant along this line. The current and
twisted normal-ordering formulas act over its power series
ring since the modules are restricted and all field
coefficients on a given vector are finite sums.
The preceding description gives the internal determinant
order series \(P_{\mathfrak l}\sum_{\gamma} b_\gamma\),
where the sum is over internal indivisible positive real
roots, by \cite[\S\S3.1--3.4]{G} and the perfect factors
just removed. Divisibility is unchanged on the internal
directions, since the grading vanishes also on any ambient
half of a zero root. All exterior orders vanish. The two
comparison maps around the oscillator extension of the
Levi form are therefore invertible weight by weight.
Taking images and cancelling the Verma ratio proves
\eqref{eq:twsep}, with the extra residual factor when present.
Finally the real roots of each general linear factor have
the stated pairings and positive maps. For integral \(sK\)
apply the list argument of Corollary~\ref{cor:periodone}.
For arbitrary \(sK\) apply Theorem~\ref{thm:matrixperiod}.
\end{proof}

\begin{example}[A fourth-order twist]
In \(A(4|2)^{(4)}\) take the signed order \(e_1,d_1,e_2\),
\(K=1/2\), and shifted pairings
\((\sqrt2,\sqrt2,\sqrt2+1)\). Then \(s=2\), \(G_s=\Z\)
and \(H=\varnothing\). The pair \(e_1-d_1\) is tied.
Reflecting in \(e_1-e_2+2j\delta\) supplies
\(e_2-d_1-2j\delta\), and the mode-zero transposition
returns \(e_1-d_1-2j\delta\). The integral system is
therefore the full untwisted affine \(2|1\) difference
system at shifted level one, with \(\delta'=2\delta\).
This comparison requires no change-of-period theorem for
the matrix currents.
\end{example}

\section{Untied mixed roots in type D}\label{sec:typD}

For a typical shifted weight the odd crossings of the actual
Borel are defined over the entire deformation ring. The
Gamma normalization of Section~\ref{sec:twistD} can nevertheless
have a pole. We construct a different normalization for
\emph{all} these crossings at once. The two signs used below
are necessary in the argument when both lists have residue
classes fixed by negation modulo the shifted level.

\begin{theorem}[Separation without a mixed zero]\label{thm:typD}
Let \(v\) be a shifted weight of untwisted affine
\(\osp(2m|2n)\) at shifted level \(K\ne0\).
Suppose that
\[
 (v,\pm e_i\pm d_j+k\delta)\ne0
             \qquad\text{for all } i,j,\ k\in\Z
             \text{ and all signs}.
\]
Then, for the orders and shifted pairings inherited on the
two even lists,
\[
                 F_{\rm amb}=F_{\mathfrak{so}(2m)}
                              F_{\mathfrak{sp}(2n)} .
\]
The factors are for the ordinary current algebras with
shifted form \(KB\) restricted to the corresponding summands,
with the common degree variable. A toral factor contributes
one.
\end{theorem}

\begin{proof}
The pure cases are immediate, and the mixed two-letter case
also follows from the type \(A\) comparison and the ordinary
comparison as in Corollary~\ref{cor:scopeD}. Assume
\(m,n\ge1\), \(m+n\ge3\). All steps are even reflections.
They preserve the hypothesis, since they permute the mixed
roots. Thus the two systems have identical steps and
reachable labels. We use the common-degree product and the
deformed flag argument of Theorem~\ref{thm:splitD}. The
height-one comparisons involve only even arrows. The
exterior roots here are precisely the mixed roots, whose
shifted pairings are nonzero at every vertex but can be
integers. We provide all changes in the scalar calculation
and the local identifications.

\smallskip\noindent
\emph{Signs on the two sets of residues.}
For each species form the set of values of its signed
letters at the initial shifted label, extended by addition
of \(K\Z\). These two sets are disjoint by hypothesis.
An even reflection permutes signed letters of one species
up to addition of integer multiples of \(\delta\).
Consequently these sets are the same for all vertices.
Order the two sets, denoting them by \(S,T\), so that
there are \(\{\pm1\}\)-valued functions \(s\) on \(S\)
and \(t\) on \(T\), and a common \(\kappa\in\{0,1\}\), with
\begin{equation}\label{eq:typDsigns}
 \begin{aligned}
 s(-a)&=s(a), &s(a+K)&=(-1)^\kappa s(a),\\
 t(-b)&=-t(b),&t(b+K)&=(-1)^\kappa t(b).
 \end{aligned}
\end{equation}
Indeed, if one set avoids both classes \(0,K/2\) modulo
\(K\Z\), take that set as \(T\) and use \(\kappa=0\).
One can take \(s=1\) and give opposite signs to opposite
classes in \(T\). Otherwise the two fixed classes belong
to different sets. Take \(0\in S,\ K/2\in T\) and
\(\kappa=1\). On the two fixed classes use
\[
       s(lK)=(-1)^l,\qquad t((l+1/2)K)=(-1)^l .
\]
On every remaining pair of opposite classes choose a sign
on one representative and extend by \eqref{eq:typDsigns}.
This proves existence, including when the level is negative.

\smallskip\noindent
\emph{Units for a crossing.}
Write \(\gamma=A+B+k\delta\) with \(A,B\) signed letters
from the two lists in that order. Let \(\nu(A)\) be zero for
a plus sign on the unsigned letter and one for a minus
sign, and likewise for \(B\). For an undeformed vertex \(z\)
put \(a=(z,A)\), \(b=(z,B)\). Use \(\theta\) for the common
formal deformation. Define
\begin{equation}\label{eq:typDunit}
 \begin{aligned}
 x_\gamma(z,\theta)&=(z+\theta,\gamma),&
 h_\gamma(z)&=(-1)^{\kappa k}s(a)t(b),\\
 Z_\gamma(z,\theta)&=
      \sqrt{h_\gamma(z)/x_\gamma(z,\theta)},&
 R_\gamma(z,\theta)&=
      Z_\gamma(z,\theta)s(a)^{\nu(B)}t(b)^{\nu(A)} .
 \end{aligned}
\end{equation}
For the square root choose one value for each nonzero
constant term, consistently at equal constant terms, then
use the formal binomial series. Every expression is a unit
in the complete ring. On the mixed roots use transport
\[
       T_\gamma\longmapsto
       \frac{R_\gamma(w,\theta)}{R_\gamma(v,\theta)}T_\gamma
       \qquad(v\to w).
\]
Keep the old normalization at all even crossings on both
sides. Changes of this form are changes of the top bases
by units at the vertices. The signs are evaluated only
on the undeformed labels.

Reversing \(\gamma\) negates both \(h_\gamma\) and
\(x_\gamma\), so the two \(Z\)'s are equal. In particular
\[
       R_\gamma(z,\theta)R_{-\gamma}(z,\theta)
       =\frac{(-1)^{\kappa k+1-\nu(A)}}
                   {x_\gamma(z,\theta)} .
\]
The constant sign is independent of \(z\). The product of
the two ratios therefore cancels the raw return multiplier
\(x_\gamma(w,\theta)/x_\gamma(v,\theta)\).
The rank-two gallery argument using the neutral projection
in Section~\ref{sec:twistD} still works, since the two
galleries in a rank-two move cross the same oriented roots.
Here one works in the fraction field of the completed wall
ring. No rational dependence of an individual square root
on an unrestricted weight is required.

For an even Weyl element \(g\) preserving the orbit in
question one has
\begin{equation}\label{eq:typDcov}
             Z_{g\gamma}(gz,g\theta)=Z_\gamma(z,\theta).
\end{equation}
In fact write \(gA=A'+l\delta,\ gB=B'+l'\delta\).
Then \((gz,A')=a-lK,\ (gz,B')=b-l'K\), and the new mode
is \(k+l+l'\). The signs in \(h_\gamma\) cancel exactly
and the full pairing is invariant. This also proves
\eqref{eq:typDcov} with the stated square-root convention.

\smallskip\noindent
\emph{Changing the exposure of an arrow.}
On the wall of \(v\to w=s_\beta v\) one has
\(s_\beta\theta=\theta\). When the simple occurrence of
\(\beta\) moves along its wall, the mixed roots crossed
in one slide are permuted by \(s_\beta\). For each
two-element orbit \(\gamma,\gamma'=s_\beta\gamma\)
the two \(Z\)-ratios cancel by \eqref{eq:typDcov}.
Suppose first that \(\beta\) acts on the \(S\)-letters.
Then \(B\) is unchanged and the two \(t(b)\) factors
separately have ratio one. If \(s_\beta A=A'+l\delta\),
then \(s_\beta A'=A-l\delta\). The pair of arguments
\(a,a'\) of \(s\) at \(v\) becomes
\(a'+lK,a-lK\) at \(w\). Thus
\[
       s(a'+lK)^{\nu(B)}s(a-lK)^{\nu(B)}
                   =s(a')^{\nu(B)}s(a)^{\nu(B)}.
\]
This includes \(A'=-A\) for a long reflection.
The other species gives the same calculation with \(s,t\)
interchanged. An orthogonal mixed root is fixed and its
letter values do not change, since the even direction
involves neither of its letters. This proves cancellation
on all mixed packets. The raw sign in the neutral projection
is one because the arrow is even.

Expose an even arrow anywhere and choose the corresponding
simple power on both sides, projecting the exposure to the
ordinary lists on the product side. Moving these choices
simultaneously does not alter the identification of lines.
Mixed packets have just been checked and the even packets
are identical. This specifies the branch identifications of
Proposition~\ref{prop:flagtest}.

\smallskip\noindent
\emph{The finite intersections.}
At a prime of height at most two take the span of all
\emph{even} root directions with deformation form in
the prime. First suppose this span misses \(\delta\).
Its horizontal projection is injective. If two independent
directions occur, no mixed root belongs to their span.
Indeed two directions in one species use only those letters.
For directions from distinct species an orthogonal root
uses two orthogonal letters, whereas a mixed root uses just
one. Thus we may expose the identical finite Levi on the two
sides, as in Section~\ref{sec:twistD}. If only one even
direction occurs, expose it alone, taking a point on its
wall off the other hyperplanes. In particular a mixed root
whose linear form also belongs to the prime may be crossed
here. Its actual top maps are invertible because its
shifted pairing has nonzero constant term, and its new
normalization is a unit. All even crossings outside the
specified span have nonintegral residual coroot labels.
The finite Levi equivalences therefore identify the chosen
arrows simultaneously, by exposure independence.

\smallskip\noindent
\emph{Parallel directions.}
For a parallel even family use the adapted functional
\(\tau\) and Wakimoto projection from
Theorem~\ref{thm:splitD}. On either side the determinants
of the two outer maps are units at this prime, since the
vanishing factors all occur on the same active even list.
All mixed factors are units already before localization.
The spectator removal and the comparison of the ordinary
rank-one flags are unchanged. After the finite changes of
chamber and the movement to a far exposure along \(\tau\),
the even factors agree. The additional crossed roots
\(\gamma\) are mixed and have \(\tau(\gamma)<0\).

Suppose first the active family is on \(S\). For
\(\tau(\gamma)<0\) put
\[
 D_\gamma(z,\theta)=Z_\gamma(z,\theta)
                \big((-1)^{\kappa k}s(a)\big)^{\nu(B)} .
\]
If the active family is on \(T\), use instead
\[
 D_\gamma(z,\theta)=Z_\gamma(z,\theta)
                \big((-1)^{\kappa k}t(b)\big)^{\nu(A)} .
\]
Define \(D_{-\gamma}=D_\gamma^{-1}\) for the opposite
directions. Along an active edge the omitted sign in
\eqref{eq:typDunit} has the same value on its two vertices,
and the inserted mode sign is independent of the vertex.
Thus the ratios at the crossed roots are unchanged.
For the group \(G_1\) generated by the active integral
parallel reflections we now have
\[
           D_{g\gamma}(gz,g\theta)=D_\gamma(z,\theta).
\]
Indeed \(g\) preserves \(\tau\). In the first case it
fixes \(B\), and the shift \(a\mapsto a-lK\) cancels
the mode change \(k\mapsto k+l\) in the extra factor.
Use \eqref{eq:typDcov} for the other factor. The second
case follows with the two species exchanged.

Consequently the finite inversion product
\[
       J(g;z,\theta)=
        \prod_{\gamma>0\ {\rm mixed},\ g\gamma<0}
                     D_\gamma(z,\theta)
\]
satisfies the cocycle identity of Section~\ref{sec:twistD}.
On the arrow wall the projected coefficient ratio is
\(J(s_\beta;v,\theta)\), by pairing
\(\gamma,s_\beta\gamma\) or \(\gamma,-s_\beta\gamma\)
in the exposure calculation. Fix \(v_0\) per orbit and
take the vertex unit
\[
              U_z(\theta)=\sum_{g\in G_1:\ gz=v_0}
                                    J(g;z,\theta).
\]
At \(K\ne0\) a nonidentity stabilizer is generated by a
single reflection, whose product at its fixed point has
constant term one by reciprocal pairing of mixed roots.
Thus the sum has nonzero constant term. The cocycle identity
on \(s_\beta\theta=\theta\) gives
\(U_v/U_w=J(s_\beta;v,\theta)\). These units correct the
identifications simultaneously for all the parallel branches.
This completes the descent tests and proves the theorem.
\end{proof}

\begin{cor}\label{cor:fullD}
The character comparison \eqref{eq:gk} holds in untwisted
affine type \(D\) at every nonzero shifted level.
\end{cor}
\begin{proof}
Use Corollary~\ref{cor:scopeD}. On each remaining list
Theorem~\ref{thm:typD} separates the two ordinary factors.
Their respective integral roots are exactly the two parts of
the integral system on this list. The ordinary comparison
therefore gives the assertion after addition of the two
degree variables.
\end{proof}

\begin{example}
At \(K=3\) with all orthogonal coordinates zero and all
symplectic coordinates one, take
\(S=3\Z,\ T=(1+3\Z)\cup(-1+3\Z)\).
Choose \(s=1\), \(t(1+3l)=1,\ t(-1+3l)=-1\).
All mixed pairings are nonzero integers, and the units
\eqref{eq:typDunit} are regular. At \(K=2\) with the same
coordinates, both classes are fixed by negation. Now take
\(s(2l)=t(1+2l)=(-1)^l\). The two changes of sign in
\(s(a-lK)s(a'+lK)\) cancel even when \(l\) is odd.
The product formula holds in both examples.
\end{example}

\section{Multipliable roots and odd denominators in type B}
\label{sec:oddB}

Use the loop order for \(\osp(2m+1|2n)\), \(m,n\ge1\), and the
form of Section~\ref{sec:loop}. A direction will always be
represented by its indivisible root. In particular the two roots
\(d_i+j\delta,2d_i+2j\delta\) account for a single wall, whereas
\(2d_i+(2j+1)\delta\) gives a wall of its own. We use \(p(\gamma)\)
for parity and \(p\) for the numerator of the shifted level.

\begin{theorem}[Odd denominator in type B]\label{thm:oddB}
Let \(K=p/q\ne0\) in lowest terms with \(q>0\) odd. Suppose that
the finite shifted coordinates are either all integral or all
in \(\tfrac12+\Z\). For fixed horizontal simple top \(V\),
\[
                       F_{p/q}(V;z)=F_p(V;z^q).
\]
If \(m+n\ge3\) and there is a mixed tie, this is \eqref{eq:gk}
in all degrees.
\end{theorem}

Indeed the possible steps have modes divisible by \(q\). For a
short axis use \(2(a_i+jK)\in\Z\), with the odd restriction
on a multipliable root. The other roots have integral finite
pairings. These congruences persist at all reached labels.
Oddness of \(q\) preserves divisibility by two of the mode of
a long root. Thus arrows and directed intervals match. With
a mixed tie and \(m+n\ge3\) one obtains the mixed strings at
every multiple of \(q\) by the same-parity reflections, as
in Section~\ref{sec:twistD}. The short \(e\)-strings are initial.
Combining them with the mixed strings by the isotropic rule gives
the short \(d\)-strings, and two mixed roots give each long
string. This is the full period system. In the absence of a tie
we make only the stated comparison of two type \(B\) algebras.

We prove the local tests of Proposition~\ref{prop:flagtest}.
At a multipliable divisor the height-one argument is the same
as at an even divisor, by odd cancellation in the determinant
and the odd exponent in \eqref{eq:oddstring}. We give the extra
local calculations needed in the proof.

\subsection*{Return of the actual Borel change}

Use \(e,f,H,E,F\) from Section~\ref{sec:oddlocalization} on a
multipliable simple root \(\gamma\). Write
\[
       x=(v,\gamma),\qquad a=-x-\tfrac12
\]
for a shifted weight \(v\), so that \(a\) is its unshifted
\(H\)-value. Work where the residual \(a\) is nonintegral.
Pass to \(S_F M=M_F/M\), with top vector \(f^{-1}u=F^{-1}fu\)
for old top \(u\). This vector is killed by \(f\), and by the
other common positives by the finite commutator formula. Indeed
a positive root off the simple string stays positive when a
multiple of \(\gamma\) is subtracted and the result is a root.
On this quotient
\[
 e f^{-2j-1}u=(a+j+1)f^{-2j-2}u\quad(j\ge0),\qquad
 e f^{-2j}u=jf^{-2j-1}u\quad(j\ge1).
\]
Thus PBW with the common negatives on the left gives precisely
the new Verma. Its top parity changes and its shifted weight
is unchanged. Injectivity of \(F\) on flags gives exactness.
The even double localization of Section~\ref{sec:twistD} is
applicable to the even triple, since all its primitive labels
are nonintegral. Its proof of tensor compatibility uses only
local finiteness of the adjoint triple and this nonintegrality.
It sends \(u\) to \((a+1)E^{-1}F^{-1}u\). But in the double
quotient
\[
             e^{-1}f^{-1}u=-E^{-1}e F^{-1}f u
                         =-(a+1)E^{-1}F^{-1}u .
\]
Hence the two changes are inverse equivalences, and raw
return on singular maps has factor one, independent of the
chosen nonzero scalings of the two root vectors.

\subsection*{Normalization and the mixed rank-two calculation}

For the old positive direction \(\gamma\) about to be crossed
use \(x_z=(z,\gamma)\), and multiply raw transport on the map
from \(w\) to \(v\) by
\[
 (-1)^{p(w-v)p(\gamma)+\mathbf1_{\gamma<0}(x_w-x_v)}
                 \frac{R_\gamma(x_w)}{R_\gamma(x_v)},\qquad
 R_\gamma(x)=
 \begin{cases}
    \Gamma(x)^{-1} &\text{even},\\
    \Gamma(x) &\text{isotropic},\\
    \Gamma(x)/\Gamma(2x) &\text{multipliable}.
 \end{cases}
\]
The negative sign test refers to the initial chamber. The last
function is \(2^{1-2x}\sqrt{\pi}/\Gamma(x+1/2)\). In particular
its ratios at integral differences are rational functions, and
\[
                R_\gamma(x)R_\gamma(-x)=4\cos(\pi x)
                \qquad(\gamma\text{ multipliable}).
\]
The sign of this product under integral shifts cancels the
orientation correction. All backtracks therefore cancel, and
the ratios used in local equivalences at external crossings are
units after taking a reference vertex as before.

In the neutral PBW projection of Section~\ref{sec:twistD}, an
odd localization gives the same raw sign as an isotropic
change. In fact for \(\tau(\gamma)<0\) put the powers of \(f\)
first among vectors of positive charge. A word starting with
\(f\) dies after applying \(f^{-1}\) in the quotient. Moving
\(F^{-1}f\) past a common factor of positive charge or charge
zero gives only terms with a common positive-charge factor
on the left apart from the supercommuted term. This follows
by expanding the inverse power of \(F\), since the new brackets
stay off the simple string. Projection leaves the sign
\((-1)^{p(w-v)}\), canceled by the first sign in the normalization.
At charge zero for the crossing itself the projection commutes
with transport in the neutral algebra, by stability of strict
charges. When only the arrow line is neutral its simple-string
word is still detected, including its powers along a double.
Thus the gallery argument of Section~\ref{sec:twistD} applies.

At a slide along a nonisotropic wall the reflection preserves
types of the other directions, so the Gamma ratios cancel in
pairs. Along the mixed wall \(\beta=e-d\), with mode numbers
absorbed into the letters, there is one new calculation. When
both short directions occur, the other indivisible directions
crossed are \(e,d,e+d\), up to simultaneous negation. Their
arguments at each vertex are \(x,x,2x\), giving
\[
         \Gamma(x)^{-1}\,
         \frac{\Gamma(x)}{\Gamma(2x)}\,\Gamma(2x)=1 .
\]
One must not insert the double of \(d\) again. At a common
half-integral position of these letters neither short direction
occurs, and the other two factors are those of \(2d,e+d\),
with product one. All remaining nonorthogonal mixed slides are
the triangles already treated. Only the orientation sign remains.

\subsection*{Finite intersections}

Put \(h=(q-1)/2\). Take reference points on the primed walls
as in Section~\ref{sec:twistD}, using integral coordinates
whenever possible. For a pair \(A-B+j\delta'\), \(j\ge0\),
take \(A(z_0)=0,\ B(z_0)=j\), with all other coordinates zero.
Use \(qz_0\) on the ambient side and transport the simple
power back on each side. For the long indivisible arrow of
multiplicity \(r\) on \(2A+j\delta'\), \(j\) odd, multiply
the ambient generator in addition by \((-1)^{hrj}\).

At a finite intersection the directions at multiples of \(q\)
whose forms belong to the prime give the same finite face.
Indeed a connected pair of equations is solved as in
Section~\ref{sec:twistD}, now allowing a coordinate fixed at
an integer by a short direction. In a connected configuration
one can use coordinates all integral or all half-integral.
At an integral coordinate one has the short direction and,
for a symplectic letter, its double. At a strictly half-integral
coordinate one has just the long direction on a symplectic
letter and none on an orthogonal one. Dilation by \(q\)
preserves these alternatives. If two axes are fixed with
different fractional parts, no pair root through them occurs
on either side. Disjoint configurations with only two independent
directions are commuting faces and their signs can be absorbed
separately as in Section~\ref{sec:twistD}.

For a simultaneous exposure at \(z,qz\), the extra initially
negative crossings on two-letter directions contribute even
parity, since the endpoint values are integral and \(q-1\)
is even. Long directions have even pairing with every
displacement. Short directions also contribute even parity
between integral points. For a pair arrow moving to a
half-integral point, only the two short coordinates in the
arrow remain to be counted. Along its wall \(B=A+j\).
Crossings at levels \(k/q\) for \(A\) and \(k/q+j\) for \(B\)
occur together. Their initial signs differ at extra levels
precisely when \(-j<k/q<0\). From \(A=0\) to \(A=A(z)\)
each full unit interval in this range contributes \(q-1\),
and a terminal half interval contributes \(h\). Thus the
relative sign exponent is
\[
                  hr\,\mathbf1_{A(z)B(z)<0}\pmod 2 .
\]
There is no short arrow based at such a point. A long arrow
has only its prescribed extra sign, of exponent \(hr\).
Both exponents are obtained from the linear character with
exponent
\[
 h\left(\sum_i n_i\mathbf1_{z_i<0}+
                     \tfrac12\sum_i n_i\right)\pmod 2,
          \qquad \sum_i n_i X_i\ \text{of even coordinate sum},
\]
where \(X_i\) are unsigned basis letters. In fact the value
on \(A-B\) is the indicated test for opposite signs, times
\(h\), and on \(2A\) it is \(h\) modulo two. This proves
simultaneous agreement up to vertex units. Restriction and
induction at the exposed face now give the required comparison.

\subsection*{An ordinary or an orthosymplectic line of translates}

At a prime containing the level direction a mixed pair is
handled by single strings. The multipliers on a crossed
parallel untied translate have equal Gamma arguments, so their
rational ratio is one even at integral arguments. Any parity
sign on a string can be absorbed at its successive vertices.
For a nonisotropic direction choose the adapted finite order
and the integral horizontal functional \(\tau\) of
Section~\ref{sec:twistD}. Apply its Wakimoto equivalence
for flags. The proof using the filtration by squared charges
uses only the grading and the four current identities, and
applies also when the neutral algebra is a superalgebra.
Besides spectator Cartan modes, the neutral algebra is an
ordinary rank-one loop algebra for a same-species pair or an
orthogonal axis, and the loop algebra of \(\osp(1|2)\)
for a symplectic axis. In the latter case the two simple
directions consist of a multipliable odd root and a long
even root. Thus the algebra of monomials in
Section~\ref{sec:ani} is commutative as an ordinary algebra
on this face. Its lattice equivalence identifies the monic
arrows directly, since the parameters, arrow labels and
parities agree.

Let \(r\beta\) be an arrow displacement. Along a symplectic
axis write the horizontal part of \(\beta\) as \(\pm Ld\),
where \(L=1\) for a short root and \(L=2\) for a long one.
At an intervening parallel crossing \(\gamma\) the horizontal
direction has the same sign as that of \(\beta\).
Indeed for a positive root \(\epsilon Ld+j\delta\)
the exposing point satisfies \(\epsilon d(z)=-j/L\).
Starting near zero on the initial side, the intervening
walls have equations \(\epsilon d(z)=-k/L'\) with
\(0\le k/L'<j/L\), counting zero only when crossed.
Thus subtracting \(r\beta\) decreases the even-triple
label at each such wall. Set
\[
 a=\begin{cases}
       -(v,\gamma)-1/2 &\gamma\text{ short},\\
       -(v,\gamma)/2   &\gamma\text{ long},
    \end{cases}
          \qquad b=a-rL .
\]
Raw transport of the monic coefficient multiplies it by
\(\Gamma(1+a)/\Gamma(1+b)\) times a sign. Here and below
the calculation is over the fraction field of the arrow wall.

For a long crossing the primitive calculation in
Section~\ref{sec:twistD} gives this Gamma multiplier before
the sign of the lift. For a short crossing, apply that same
even calculation to the image of \(f u_w\), where \(u_w\)
is the lower top. This vector is \(E\)-primitive, and
\(f u_v\) on the upper module is \(E\)-primitive of shifted
even label \(a\). The two procedures to be compared send
these primitive generators to \(F^{-1}f u\) and \(F^a f u\)
on the upper module, with \(b\) in place of \(a\) on the
lower one. The second operation is followed by the even
Tits lift. To justify using this string alone, put the common
negative words on the left and split the second factor into
the two even strings on \(u_v,f u_v\). Projection onto the
second string commutes with the diagonal even action,
localization and the finite adjoint calculation. The first
string contributes nothing to the coefficient on the new
top. This coefficient determines the transported singular
word. Indeed a singular vector with zero top coefficient
would have a least positive lowering exponent on the new
rank-one string. Its raising coefficient is a unit by
\eqref{eq:oddstring}, contradicting singularity at one
lower exponent. Thus the comparison of primitive coefficients
gives exactly the displayed multiplier. The formal operation
preserves the monic coefficient by \eqref{eq:oddword} and
commutativity of the two simple monomials.

Here are the signs of the lifts explicitly. In finite
\(\osp(1|2)\) use the negative vectors \(f,e,f^2,e^2\)
for the oriented roots \(d,-d,2d,-2d\), respectively,
with their loop powers understood. The Tits lift for the
positive direction is \(\exp(E)\exp(-F)\exp(E)\), and for
the other orientation it uses the triple \((-F,-E,-H)\).
Both send \(f\) to \(e\), \(e\) to \(-f\), and interchange
\(f^2,e^2\) without signs, as follows from
\([E,f]=e,\ [F,e]=f\). In the simple monomial the odd
exponent has parity \(rL\). For a short crossing the raw
lift sign is \((-1)^{rL}\) if the crossing points towards
\(-d\) and one otherwise. For a long crossing it is
\((-1)^{rL}\) if the crossing points towards \(2d\) and
one otherwise, since the other simple root is then odd with
negative horizontal sign. The additional parity multiplier
in the normalization for a short crossing is also
\((-1)^{rL}\). When \(L=2\) all these signs are one.
When \(L=1\) and the primed mode of \(\beta\) is \(j\ge0\),
the numbers of extra short and extra long crossings are
both \((q-1)j\). Thus these signs cancel in the comparison.

\subsection*{Reciprocal units for exterior modes}

As in Section~\ref{sec:twistD} expose each arrow far along
\(\tau\), using an integral primed point on a short or
two-letter wall, and a uniformly half-integral point on a
long wall. The finite exposure calculation leaves precisely
the extra long-arrow sign \((-1)^{hrj}\). All matched-mode
factors cancel. On nonparallel exterior directions with
\(\tau(\gamma)<0\) take \(D_\gamma(v)=R_\gamma((v,\gamma))\)
and define the opposite value by reciprocity. The parity
normalization cancels the sign of neutral projection. For
parallel exterior directions put
\[
     D^0_\gamma(v)=\frac{R_\gamma((v,\gamma))}{\Gamma(1+a)} .
\]
The superscript denotes the factor before reciprocal
normalization. For \(w=v-r\beta\) we compare the initial
monic coefficients, ambient divided by primed. Inverting
forward transport as in Section~\ref{sec:twistD} gives
\(D^0_\gamma(v)/D^0_\gamma(w)\) at an extra parallel
crossing, apart from the explicit lift and parity signs.
We suppress the same formal variation at both labels.
For an ordinary line take \(a=(v,\gamma)/k\) with
\(k=\gamma^2/2\). The ordinary raw signs cancel since the
extra count is \((q-1)j\). In every case the factors are
units near the original point. In particular an exterior
short coordinate is neither integral nor half-integral, by
oddness of \(q\).

We seek factors \(D_\gamma\) with
\(D_{-\gamma}=D_\gamma^{-1}\) and keep track of the
quotient needed to recover the initial scalar. For a short
symplectic root, writing \(x=(v,\gamma)\) gives
\[
        D^0_\gamma(v)=2^{1-2x}\cos(\pi x)/\sqrt{\pi}.
\]
The product at \(x,-x\) has period one, so dividing by
an even square root periodic under integral shifts of the
germs leaves the ratios unchanged. For any even crossing
the product is
\[
            P(a)=-k\sin(\pi ka)\sin(\pi a)/\pi^2 .
\]
For a two-letter direction \(k=\pm1\) the argument of
Section~\ref{sec:twistD} applies. The remaining possibilities
are \(k=1/2\) on an orthogonal axis and \(k=-2\) on the
long symplectic lines. Use \(y=a/2\) and \(y=a\),
respectively, as variable. In each case the product as a
function of \(y\) is even and changes sign under \(y\mapsto
y+1\). No exterior value of \(y\) has \(2y\in\Z\).

For each crossing type let \(\sigma(y)\in\{1,-1\}\)
depend only on the residue of the constant term modulo
\(\Z\), with \(\sigma(-y)=-\sigma(y)\) on the residues
that occur. Regard \(P\) as a function of \(y\).
At one representative of each pair of opposite classes
choose a square root of the nonzero constant term of
\(P\). This determines a unique formal square root
\(S\) there. Extend it by
\[
 S(-y)=S(y),\qquad
 S(y+n)=\mathrm i^{-n\sigma(y)}S(y)\qquad(n\in\Z).
\]
Squaring the multiplier gives \((-1)^n\), as required by
\(P(y+n)=(-1)^nP(y)\). Translations add their exponents,
and negation reverses both \(n\) and \(\sigma\). Since
\(2y\notin\Z\) at the closed point, the opposite classes
are distinct. These rules thus define compatible germs on
the entire family, independently of the arrow.

Put \(D_\gamma(z)=D^0_\gamma(z)/S(y_z)\), so that
\(D_\gamma(z)D_{-\gamma}(z)=1\). For \(n=y_w-y_v\in\Z\)
the initial quotient in \eqref{eq:recoverratio} is
\[
 \frac{D^0_\gamma(v)}{D^0_\gamma(w)}
   =\frac{S(y_v)}{S(y_w)}\frac{D_\gamma(v)}{D_\gamma(w)}
   =\mathrm i^{\,n\sigma(y_v)}
                           \frac{D_\gamma(v)}{D_\gamma(w)} .
\]
Thus each such crossing adds \(n\sigma(y_v)\) to the
exponent of \(\mathrm i\) multiplying the reciprocal
product. The equality holds for the germs since the common
variation cancels in \(n\). We use this convention below.

For an orthogonal arrow, the extra indices run in complete
packets \(k'=1,\ldots,q-1\) modulo \(q\), repeated \(j\)
times. The arguments have residues
\(\pm(v,e)+k'p/q\). Pair \(k'\) with \(q-k'\).
The two residues are opposite since \(2(v,e)\in\Z\)
at the central point, and the common difference of arguments
is \(-r\). The correction is therefore one.

For a short symplectic arrow the long exterior indices run
through the odd indices modulo \(2q\) other than \(q\),
repeated \(j\) times. The corresponding residues of \(y\)
are \(\pm(v,d)-k'p/(2q)\). Pairing \(k'\) with \(2q-k'\)
gives the same cancellation. For a long symplectic arrow
of primed mode \(j\) odd there are exactly \(hj\) extra
long crossings, by counting odd integers between \(0\)
and \(qj\) and omitting the multiples of \(q\).
Here \(y_w-y_v=-2r\), so the correction is
\((-1)^{hrj}\). Its product with the reference sign on
that arrow is one. Thus only the reciprocal factors remain.

The parallel reflection group at integral directions
preserves the exterior set, the root types, \(\tau\), and
the arguments under simultaneous transformation. In
particular reflections on a symplectic axis preserve the
parity of the indices of its long roots. The choices of
\(S\) depend only on the type and argument, so the
reciprocal factors are covariant. On the arrow wall
their product of ratios is \(J(s_\beta;v+\theta)\), where
\(\theta\) is the common variation. By \eqref{eq:vertexunit}
this equals \(U_v(\theta)/U_w(\theta)\). More generally, if
the remaining phase on a part is a character \(\chi(v-w)\),
use the standard identifications multiplied by
\[
                 a_z=\chi(v_*-z)U_z(\theta)^{-1}
\]
with one origin \(v_*\) in that part. Then \(a_v/a_w\)
cancels the entire scalar on every incident wall. Each
\(a_z\) is a unit before passage to any wall quotient.
This completes the descent and the proof of
Theorem~\ref{thm:oddB}.\hfill\(\square\)

\begin{cor}\label{cor:oddBclass}
For odd \(q\), the same all-degree GK comparison holds in
type \(B\) when all letters belong to one class fixed by
negation modulo \(q^{-1}\Z\), \(m+n\ge3\), and there is
a mixed tie.
\end{cor}
\begin{proof}
The shifts \(u(H)\) of Corollary~\ref{cor:recut} can all be
taken integral for \(q\) odd, with \(|u(H)|<q/2\). The
transformed coordinates are uniformly integral or uniformly
half-integral. Every possible initial direction after
reindexing has mode divisible by \(q\), also for short
axes by oddness. On the segment of that proof an exterior
short symplectic crossing uses \(S_F\) above. The same
primitive-string decomposition is exact on subquotients,
by the unit coefficients of \eqref{eq:oddstring}. Each
string with top of weight \(\mu\) has new top
\(\mu+\gamma\) and common string ratio
\((1-X^\gamma)^{-1}\) before the change. The normalized
character is thus preserved, just as for the even string.
Apply Theorem~\ref{thm:oddB} and undo the reindexing.
\end{proof}

\section{The typical comparison with short axes}\label{sec:typB}

In untwisted type \(B\), the absence of mixed ties also permits
separation. Two orthogonal directions on different lists may
now belong to a common finite superalgebra. This happens at
a short orthogonal axis and a short symplectic axis. We compute
the two composites in that finite algebra.

\begin{theorem}\label{thm:typB}
For untwisted \(\widehat{\osp}(2m+1|2n)\) let the shifted
level \(K\) be nonzero. Assume
\[
          (v,\pm e_i\pm d_j+k\delta)\ne0
            \qquad(i,j,\ k\in\Z\text{ in their ranges}).
\]
Then
\[
      F_{\rm amb}= F_{\mathfrak{so}(2m+1)}F_{\osp(1|2n)},
\]
with inherited positive roots, common degree and restriction
of the shifted form. In particular \eqref{eq:gk} holds.
\end{theorem}
\begin{proof}
The assertion is immediate for an empty species. Otherwise
every step is a reflection within one of the two species.
The reflections preserve the no-tie hypothesis. This includes
the reflections in multipliable directions, which act on
signed letters by a sign change and a shift by an even
multiple of \(\delta\). The internal systems are closed
under the integral-root operations. Thus the steps on the
product and the ambient system correspond in common degree,
as in Theorem~\ref{thm:splitD}.

Use \eqref{eq:typDsigns}--\eqref{eq:typDunit}. For mixed
crossings multiply the resulting ratio by
\((-1)^{p(w-v)p(\gamma)}\), and at internal crossings use
the same normalizations on both sides as in
Section~\ref{sec:oddB}. The extra parity change comes from
a sign on each vertex. It cancels the raw projection sign.
The argument on slides in Theorem~\ref{thm:typD} applies
also to a short axis. Indeed at such a reflection the signed
letter is negated with a shift by twice the mode, and a
mixed packet is again a pair exchanged by the reflection.
The other directions of the slide are the internal ones,
identical on both sides. Choose the branch identifications
by matching simple powers at a common exposure, as in that
theorem. We specify one additional branch sign below.

\smallskip\noindent
\emph{The finite square.}
Away from the level direction take the span of internal
directions whose deformation forms lie in the local prime,
including also inactive internal directions. If this span
contains a mixed root, then its horizontal projection contains
one axis on each list. For the mixed root to have integral
mode, the symplectic axis through the corresponding face must
have integral position, since the orthogonal one does.
Consequently the two axes have short representatives
\(e,d\), with their modes included in the notation. Otherwise
the finite faces agree as in Theorem~\ref{thm:typD}. If the
internal span is a line, one may expose just that direction.
All mixed crossings are allowed.

On the exceptional plane use positive representatives \(e,d\)
and take \(e>d\) in the exposed finite order, crossing
a mixed direction if necessary. The finite face is
\(\osp(3|2)\), while the product face is
\(\sll_2\oplus\osp(1|2)\). Internal steps change only the
signs of the two shifted coordinates, with no step on an
inactive or fixed axis. If both axes carry steps, write
\(v\) for the highest corner in the local orbit and put
\[
 r=2(v,e)\in\Z_{>0},\qquad s_0=-2(v,d)\in2\Z_{\ge0}+1,
 \quad v_e=s_e v,\quad v_d=s_d v,\quad v_{ed}=s_es_d v .
\]
The two lowercase symbols \(s_0\) and \(s\) denote the
multiplicity and the sign function in \eqref{eq:typDsigns},
respectively. Put \(\gamma=e-d\), \(x_z=(z,\gamma)\).
Thus
\[
 x_v=(r+s_0)/2,\quad x_{v_e}=(-r+s_0)/2,\quad
 x_{v_d}=-x_{v_e},\quad x_{v_{ed}}=-x_v.
\]
All four are nonzero. Here we compute on the intersection of
the two wall equations, so including the common deformation
does not change these values.

Let \(X,Y,F\) be negative vectors for \(e,d,\gamma\)
and \(E\) the opposite of \(F\), with
\([E,F]=H_\gamma\) normalized by
\(\mu(H_\gamma)=(\mu,\gamma)\). The Weyl shift on
\(\gamma\) is zero. The simple \(d\)-map is \(Y^{s_0}\).
The \(e\)-map pulled back from the adjacent order \(d>e\)
by the raw crossing is represented on the top at \(z\) by
\[
               P(z)=x_{s_ez}^{-1} E X^r F ,
                  \qquad z=v,v_d.
\]
Indeed the new upper and lower generators are obtained by
applying \(F\), and \(EF\) on the old lower generator
acts by \(x_{s_ez}\). Interpret \(P(z)\) as the negative
word after moving \(E\) to the right on the indicated top.

We claim
\begin{equation}\label{eq:typBsquare}
       P(v_d)Y^{s_0}
          =\frac{x_{v_e}}{x_v}\,Y^{s_0}P(v)
\end{equation}
as singular words on the upper generator. The two composites
are proportional if nonzero. Indeed the finite typical
comparison of Proposition~\ref{prop:finitetypical} bounds the
multiplicity of the bottom simple by one, using the ordinary
two commuting reflections. Independent highest vectors of
that weight would give at least two copies, by filtering the
submodule generated by them. This finite calculation holds
also over the residual field, since the two finite simple
labels are fixed complex numbers and the Cartan complement
acts by scalars.

For their coefficients denote by \(Z\) the root vector for
\(-e-d\). It is central in the negative algebra by the root
list. In its quotient by \(Z\) the vector \(X\) commutes
with \(Y,F\). Write \([E,X]=cY\). Since \([X,F]=0\), the
super Jacobi identity gives
\(c[Y,F]=[H_\gamma,X]=-X\). Thus \(c\ne0\).
Compute first in the original module and then modulo \(Z\),
obtaining
\[
        x_{s_ez}P(z)\equiv x_z X^r+r c X^{r-1}Y F .
\]
Terms with a second commutator with \(X\) contain \(Z\).
In the quotient \(FY^{s_0}=-Y^{s_0}F-c^{-1}XY^{s_0-1}\),
because \(s_0\) is odd. Order \(F\) last in PBW, keeping
\(Y^2\) as the even long-root generator. The coefficients of
\(X^rY^{s_0}\) in \(P(v_d)Y^{s_0}\) and \(Y^{s_0}P(v)\)
are respectively \((x_{v_d}-r)/x_{v_{ed}}=1\) and
\(x_v/x_{v_e}\). This proves \eqref{eq:typBsquare} and
nonvanishing.

\smallskip\noindent
\emph{Signs of the square.}
The normalized \(e\)-word at \(z\) is
\(R_\gamma(z,\theta)P(z)/R_\gamma(s_ez,\theta)\).
The ratio of the new scalar factors on the two composites
in \eqref{eq:typBsquare} is
\[
 \frac{R_\gamma(v_d,\theta)R_\gamma(v_e,\theta)}
      {R_\gamma(v,\theta)R_\gamma(v_{ed},\theta)} .
\]
The separate \(s(a),t(b)\) powers in \eqref{eq:typDunit}
cancel on the four corners. The signs \(h_\gamma\) are
unchanged by the short reflection on the \(S\)-species
and negated by the one on the \(T\)-species, since the
mode shifts are even. Thus the square-root arguments at
opposite corners agree, including the choices of their
square roots. The displayed ratio is
\(x_v/x_{v_e}\) if the orthogonal letters belong to \(S\),
and \(-x_v/x_{v_e}\) otherwise.

Only in the second case, multiply the ambient generator of
every short orthogonal arrow at \(z\) by
\[
        P_d(z)=(-1)^{\sum_i n_i},\qquad
        z-z_*=\sum_i n_i d_i+\text{orthogonal and null terms},
\]
where \(z_*\) is a fixed vertex of the full interval. The
\(n_i\) are integers. This sign changes under a short
symplectic step, because its multiplicity is odd. It is
unchanged by every other step. Thus the two normalized
composites now coincide, as do their product counterparts.
This modification is harmless at all other local parts.
Indeed on a part involving short orthogonal arrows but no
short symplectic steps, \(P_d\) is constant. If it is
negative use the vertex signs
\(\prod_i t((z,e_i))\). They change under each short
orthogonal reflection, including a reflection of even
multiplicity, by oddness of \(t\) and the even mode shift.
They are invariant under the two-letter orthogonal
reflections, since the two mode signs cancel and the two
coordinate signs are either both reversed or both preserved.
They are unchanged on the symplectic list. Parts without
short orthogonal arrows need no correction.

\smallskip\noindent
\emph{Flags on the square.}
We justify why equality on its closed intersection suffices.
Work over the regular local ring \(O\) of this plane, with
parameters \(l_e,l_d\) given by the two wall forms. Use
the generic direct sum and choose bases on the free
multiplicity modules. For a cover of this four-element
order the height-one lattice extension is given by the
chosen singular word times a matrix divided by the wall
parameter, as in \eqref{eq:anifrac}. The matrix is regular
on that wall over \(O\). Indeed one can isolate either cover
as a two-section subquotient by sorting. Its representing
fraction has only that possible pole, of order one, hence
multiplication by the parameter gives a regular vector.
The singular word is regular on the whole wall and has
a unit coordinate at its closed point by the preceding
calculation. Thus the scalar matrix has no pole there.

Write \(A,B\) for lifts of the matrices from \(v_e,v_d\)
to \(v\), respectively, and \(C,D\) for those from the
bottom to \(v_e,v_d\). Use left multiplication of negative
words and columns for the multiplicity modules. Write
\(U_e,U_d\) for the corresponding top singular words and
\(V_d,V_e\) for the bottom words, with all normalizations
included, choosing any regular negative-word lifts.
The two intermediate generators have upper components
\(U_e A/l_e,\ U_d B/l_d\). Choose the intermediate components
of the bottom generator to be \(V_d C/l_d,\ V_e D/l_e\).
These choices can always be made by subtracting integral
multiples of previous generators and their negative descendants.
At \((l_e)\) the term through \(v_e\) must be subtracted
using the lift of that intermediate generator, since its
coefficient \(V_d C/l_d\) is integral there. The remaining
upper component must be integral by splitting of the two
distinct \(e\)-pairs. Interchanging \(e,d\) gives the second
test. Thus the upper component \(Q\) at the bottom must obey
\[
 \begin{aligned}
 Q&\equiv V_dU_e\,AC/(l_e l_d) &&\pmod{\text{integral at }(l_e)},\\
 Q&\equiv V_eU_d\,BD/(l_e l_d) &&\pmod{\text{integral at }(l_d)} .
 \end{aligned}
\]
It must be integral elsewhere. Equivalently \(l_e l_d Q\)
is integral and has the specified numerator residues modulo
\(l_e,l_d\). Such a vector exists exactly when the residues
agree modulo \((l_e,l_d)\), by the elementary exact sequence
for a pair of ideals. The common nonzero composite proved
above reduces this condition to \(AC=BD\) on the closed
intersection, the identical condition in the product.
Absent vertices are allowed by setting their ranks to zero.

Conversely the PBW spans of the displayed lifts with such
a \(Q\) are free in each weight, with free successive
pieces. Their height-one localizations give the specified
flag lattices, as the same subtractions show. Stability under
the algebra follows by intersection of the free lattices in
each weight. Hence the branch data realized on either side
are realized on the other. Maps are determined by integrality
at height one, and exactness by the free ordered pieces.
This gives the required local comparison. If only one axis
has a step, there are just pairs or singletons and the
two-section argument applies.

\smallskip\noindent
\emph{Parallel families.}
A neutral symplectic axis now contributes the ordinary
\(\osp(1|2)\) current calculation of
Section~\ref{sec:oddB}, identical on the two sides.
For a short active arrow all raw signs from moving past
a mixed root in the neutral projection are cancelled by
the parity factor in the chosen transport. The units
\(D_\gamma\) of Theorem~\ref{thm:typD} work without
further change. In particular a short reflection still
preserves the other species, and its change of mode is
compensated in \eqref{eq:typDcov}. The vertex sum there
applies to all the mixed crossings. The possible extra
short orthogonal sign is a vertex sign on this part as
shown above. This concludes the local tests.
Proposition~\ref{prop:flagtest} gives the product of the
normalized characters. The factors have no isotropic
roots, so Theorem~\ref{thm:ani} gives their comparisons
and thus \eqref{eq:gk}.
\end{proof}

\section{Two residue classes with short axes}\label{sec:twoB}

In comparing two short axes it is possible that the two
directions commute in the integral algebra but belong to a
connected rank-two face in the ambient algebra. We record the
closed-intersection calculation for the meromorphic normalization,
as distinct from the unit normalization of Section~\ref{sec:typB}.

\begin{lem}[Two short directions]\label{lem:shortsquare}
Let the two positive short directions at the face be \(A,B\),
including their modes. Suppose \(A\pm B\) are exterior and
their pairings are nonintegral. Use the transport of
Section~\ref{sec:oddB}, allowing either the original orientation
sign or the signed-letter convention in Theorem~\ref{thm:splitD}
on the exterior pairs. Compare each arrow by exposing its
individual simple power. Then the resulting four-corner
comparison is compatible at the intersection. A fixed change
of either root-vector normalization by a constant is harmless.
\end{lem}
\begin{proof}
Write \(r,s\) for the two positive labels when both axes
are active. Each is a positive integer, odd on a multipliable
axis. The two shifted coordinates must have different
fractional parts, since their sum and difference are
nonintegral. In particular two multipliable axes cannot both
be active. When only one direction has a step we have a
single pair, which can be exposed by external crossings.
Assume both have steps. At the intersection any changes
of the indicated orientation signs give constant factors
on opposite edges of the square, since each change depends
only on the root and the displacement. They do not affect
the ratio of the two composites.

First let \(A=e,\ B=d\), with \(e\) even and \(d\) odd,
and use \(e>d\) as in Section~\ref{sec:typB}. Thus \(r\)
is even and \(s\) is odd. Put \(x=(r+s)/2\) and
\(y=(-r+s)/2\). The raw quotient of the two composites in
\eqref{eq:typBsquare} is \(y/x\). The correction by the
isotropic crossing contributes
\[
 \frac{\Gamma(-y)\Gamma(y)}{\Gamma(x)\Gamma(-x)}
       =\frac{x\sin(\pi x)}{y\sin(\pi y)}
       =\frac{x}{y}.
\]
Here \(x-y=r\) is even. Equivalently the equality follows
by the Gamma recurrence alone. All these factors are
units in the two-dimensional local ring. Thus the normalized
square agrees with the commuting square. Reversing the
invariant form gives the same calculation with all arguments
negated and the same quotient.

Suppose next that both directions are even. This is an
ordinary \(B_2\) face. Work in order \(A>B\) and use
the monic maps of Lemma~\ref{lem:anising} before the changes
of normalization. The two composites of monic maps agree
since they have monic coefficient one and the bottom Hom
space has dimension one. For the latter assertion use the
ordinary comparison in the finite face, whose only integral
reflections here are the two axes. The simple \(B\)-arrow
needs no crossing. To expose \(A\), cross the long root
\(A-B\). With \(a=(r-s)/2,\ b=(-r-s)/2\) the forward
monic multiplier is, up to a fixed coefficient depending
only on the chosen root vectors and \(r\),
\[
             \frac{\Gamma(1+a)}{\Gamma(1+b)}
             \frac{\Gamma(a)}{\Gamma(b)} .
\]
Indeed the first quotient is the primitive-string comparison
in Section~\ref{sec:twistD}. That computation only uses the
adjoint strings for the crossed even root. The Tits lift
contributes a power of its scalar on the single remaining
monomial, independent of the highest label. The second
quotient is the normalization of the even crossing. At
the other edge the arguments are \((-b,-a)\). The ratio
is unchanged, since
\[
 \prod_{j=0}^{r-1}(b+j)(b+1+j)
    =\prod_{j=0}^{r-1}(-a+j)(-a+1+j).
\]
For the negative form use \(\Gamma(-a)/\Gamma(-b)\)
as second quotient instead. The product then equals
\((-1)^r\), by recurrence. This proves equality of the
two normalized composites in every case. The lattice proof
of Section~\ref{sec:typB} on the four vertices now applies.
\end{proof}

\begin{theorem}[Separation in type B]\label{thm:splitB}
In untwisted affine \(\osp(2m+1|2n)\), partition the letters
into two nonempty lists \(I_1,I_2\). If \(K\ne0\) and
\[
       (v,X\pm Y)\notin\Z+K\Z
                   \qquad (X\in I_1,\ Y\in I_2),
\]
then \(F_{\rm amb}=F_{I_1}F_{I_2}\) in common degree.
Each factor uses a single unpaired orthogonal vector,
the shifted form of the original algebra and the induced
positive roots.
\end{theorem}

\begin{proof}
Each factor separately is realized by keeping its own
letters and the unpaired vector. The two copies of this
vector in the product are independent. The two factor
algebras need not commute inside the ambient algebra.
The integral-root operations stay within the two lists.
In particular a sum using both lists and involving an
isotropic root has orthogonal summands. All roots outside
the two lists are two-letter roots with nonintegral
pairing at every label. Thus the steps coincide with
the steps for the product. Use a common degree with
separate central actions, as in Theorem~\ref{thm:splitD}.
The shifted-square computation there recovers both
degrees separately.

Use the normalization of Section~\ref{sec:oddB} with
the signed-letter exponent of Theorem~\ref{thm:splitD}
on the exterior roots. In a slide on an internal wall,
the internal packets agree by projection to the active
list. For a short axis \(A\) the exterior roots of a
packet have horizontal parts \(A+C,-A+C\) with the
same signed letter \(C\) in the other list. They are
interchanged by the short reflection, which is also the
reflection for its double when present. Their signed-letter
exponents add to zero modulo two. The same cancellation
for a two-letter arrow and the even pairing for a long
arrow are the computation in Theorem~\ref{thm:splitD}.
The parity correction cancels the sign in neutral
projection also on an odd arrow. This proves independence
of the simultaneous exposure.

Away from the level direction a plane meeting both lists
can contain an exterior root only when both internal
directions are axes. A short axis has integral wall
position. An indivisible long one has strictly
half-integral position. If the positions differ modulo
one there is no exterior root in the plane. If both are
strictly half-integral, simultaneous active long roots
would give an integral pairing on an exterior half sum.
Thus only a single direction can be active. With two
integral positions use Lemma~\ref{lem:shortsquare}.
In all other cases use the identical finite face, or
expose the only active direction. All movements through
exterior directions use units, also on the intersection.

At a parallel prime the neutral block of a short axis
contains its own weight pair and the unpaired vector.
It is the same block on the two sides. The rank-one
calculation of Section~\ref{sec:oddB} therefore gives
identical internal scalars. The spectator factor of the
product has perfect forms. The extra factors are exactly
the exterior \(D_\gamma\) in Theorem~\ref{thm:splitD}.
In fact a short reflection also fixes the signed letter
in the inactive list, including its sign, and acts on
the other one by negation and a shift by twice the mode.
The inversion product is therefore equivariant on the
entire parallel family. The same vertex units compare
the arrows. Proposition~\ref{prop:flagtest} proves the
theorem.
\end{proof}

\begin{cor}\label{cor:oddlarge}
Let \(K=p/q\ne0\) with \(q>0\) odd and \((p,q)=1\).
In untwisted affine type \(B\), \eqref{eq:gk} holds
if each class fixed by negation modulo \(q^{-1}\Z\)
which contains a mixed tie contains at least three letters.
\end{cor}
\begin{proof}
Use Theorems~\ref{thm:loop} and~\ref{thm:matrixperiod}
for the other classes. Separate the two fixed classes,
if both occur, by Theorem~\ref{thm:splitB}. Apply
Theorem~\ref{thm:typB} on untied lists, the anisotropic
comparison on pure lists and Corollary~\ref{cor:oddBclass}
on tied lists.
\end{proof}

\section{Changing the period in a second-order twist}
\label{sec:twistedperiod}

Consider \(A(2m-1|2n-1)^{(2)}\), \(m,n\ge1,\ m+n\ge3\).
We retain the convention and exclusions of
\cite[(3.2), \S4.2.2]{GK}, using the full matrix model of
Section~\ref{sec:twists}. There are no unpaired letters.
In particular its real roots are
\begin{equation}\label{eq:secondtwist}
 \begin{array}{c|c}
       \text{horizontal part}&\text{degree}\\ \hline
       \pm X\pm Y,\ X\ne Y&\Z\\
       \pm 2d_i&2\Z\\
       \pm 2e_i&2\Z+1 .
 \end{array}
\end{equation}
Here \(X,Y\) are unsigned letters. In fact the matrix units
of weights \(\pm2e_i,\pm2d_i\) are eigenvectors of the
negative adjoint for the defining form. On a symmetric
hyperbolic plane the eigenvalue is \(-1\), on a skew
plane it is \(1\). The two-letter calculation is the one
in Section~\ref{sec:twists}. All long roots are indivisible.
All odd real roots are isotropic.

\begin{theorem}\label{thm:twperiod}
Let \(K=p/q\ne0\) be in lowest terms, \(q>0\).
Suppose the horizontal coordinates all belong to one class
\(c+q^{-1}\Z\) with \(2c\in q^{-1}\Z\), and some mixed
real root has zero shifted pairing. Then \eqref{eq:gk}
holds in all degrees. After recutting, the primed system
is of the same twisted type if \(q\) is odd and of untwisted
orthosymplectic type \(D\) if \(q\) is even, with the
possible interchange of the two species described below.
\end{theorem}

\subsection*{Root data and finite intersections}

First assume uniform integral or uniform half-integral
horizontal coordinates. All real pairings at mode zero are
integral, as are the pairings with the two kinds of long
horizontal projections. Hence only multiples of \(q\) can
enter the initial tests, also after a step. The like-parity
two-letter roots at all these modes are initial.
One species has at least two letters. The parallel short
reflections of that species translate the mixed tie by
\(q\delta\) and change its signed endpoint arbitrarily.
Use also negation and permutations in the other species.
The mixed strings at all multiples of \(q\) follow. Their
sums supply precisely the available long roots there.
Consequently the integral system consists of all the real
roots in \eqref{eq:secondtwist} at modes divisible by \(q\).
The primed degree \(j\) maps to \(qj\), with shifted level
\(p\). For odd \(q\) this preserves the two rows of long
roots. For even \(q\) only \(2d_i\) and its negative remain
as long projections and now occur at every primed mode.
This is untwisted type \(D\).

Use full horizontal and level variation as in
Proposition~\ref{prop:flagtest}. On the twisted side the
determinant and generic simplicity tests for the full currents
follow by the perfect oscillator calculation of
Section~\ref{sec:twists}. PBW, the projective evaluation
and the fraction argument are unchanged. The common grading
on the real steps is supplied by the above period map.
In particular the height-one extension calculation uses the
same linear parameter on either side.

Use the actual changes of Borel, neutral projection and
rational transports of Section~\ref{sec:twistD}. The local
relations involved there are those of an even root or a
square-zero odd root. In a slide along a mixed wall the
only incident nonorthogonal packet is again a triangle.
Indeed if the two mixed projections use the same letters,
the candidate two long modes are the sum and difference of
their modes. These have the same parity, so exactly one
is available. Its argument agrees, up to the orientation
of the packet, with that of the other crossed mixed root
on the wall. With both roots positive before the slide
their arguments are equal and the Gamma factors cancel.
For an even wall the reflection permutes the other
positive directions as before. This gives the same
path independence and slide sign \((**)\).

Choose root vectors at a two-letter direction by fixing
one signed representative \(A-B\) on its line, using the
matrix unit \(E_{AB}\) together with
\((-1)^j\sigma E_{AB}\) at mode \(j\). Use the opposite
unit for the opposite direction and normalize the
bracket on an even pair. For a long root take the single
matrix unit. In any matched finite plane the map from
primed to ambient root vectors uses these same matrices.
For odd \(q\) this holds since the mode parity is unchanged.
For even \(q\) the matrices on the ambient side are
precisely the fixed matrices, which realize the untwisted
horizontal algebra on the primed side. The brackets off the Cartan agree
because the mode map is additive. For the Cartan take the
two lifts in \eqref{eq:facecartan}. The ambient index
\(qj\) and primed index \(j\) give the same shifted
contribution since \(K'_{z'}=qK_z\). Each lift uses its
own actual coefficient form, even when the primed
algebra is untwisted.

At a prime away from the level direction a connected
plane on two supports has a simultaneous exposure at
integer or uniformly half-integer coordinates, by solving
the two signed differences or the long equation and one
incident difference as in Section~\ref{sec:twistD}.
Two long equations at the same mode parity also give
such points. At odd \(q\) long equations of opposite
parity give commuting directions on both sides, since
neither half sum is present. At even \(q\) two primed
long directions of opposite mode parity cannot both
support arrows. Indeed \(p\) is odd and all doubled
coordinate values have common parity. The other long
direction can be left on its original side when exposing
the active one. The extra half sums are at exterior modes.
There are no additional cases since a pair of directions
on disjoint supports involving a two-letter direction
generates no third root.

For both parities use the extra parity factor
\((-1)^{p(w-v)p(\gamma)}\) at each crossing as in
Corollary~\ref{cor:evenD}. Long roots contribute zero
to the remaining sign exponent by even pairings.
For a two-letter direction the count of crossings
involving a third letter is exactly the paired count of
that corollary, since all two-letter modes are present.
Thus for odd \(q\) the relative exponent vanishes. For
even \(q\) use the same reference signs and additive
functional \(\mathcal L_z\) on the lattice of even
coordinate sum. These choices identify all arrows at
a common exposure. On commuting directions absorb the
two independent powers by separate vertex signs.
Restriction to the exposed finite face and induction
give the compatible local equivalence by the face
argument of Section~\ref{sec:twistD}.

\subsection*{Parallel roots in the twisted realization}

A mixed parallel string has just one tied translate and
is handled by single-wall exposure. For an even direction
take \(\tau\) as in Section~\ref{sec:twistD}, generic
apart from the one prescribed zero direction. We describe
the loop Levi obtained from the grading on the finite
algebra before twisting.

For a two-letter direction \(A-B\) of equal parities take
\(\tau(A)=\tau(B)>0\). The active block is a pair of
two-dimensional blocks exchanged by the twist. The
identification in Section~\ref{sec:twists} gives ordinary
two-letter currents with all integer indices. It uses the
matrix units fixed above. For a long direction take the
corresponding letter of \(\tau\)-value zero. The active
block is then a single two-dimensional block with the
negative adjoint involution. After removing its trace,
the \(d\)-plane has the ordinary rank-one currents at even
modes. The \(e\)-plane has the diagonal Cartan at even
modes and its two opposite generators at odd modes.
For the latter, with \(E,F,H\) the standard triple and
\(C\) the central element for the form \(B\) in integer
modes, the assignments
\[
 E(j)\mapsto E[2j+1],\qquad
 F(j)\mapsto F[2j-1],\qquad
 H(j)\mapsto H[2j]+\mathbf1_{j=0}B(E,F)C
\]
give the usual rank-one current brackets with central
coefficient \(2B(E,F)C\) at unit mode on the pair.
Here one can use the central element of the Levi
extension itself, with the scalar level then taken at
the Levi form. This verification follows by bracketing
\(E[2j+1]\) with \(F[2k-1]\). The degree derivation is
changed by a Cartan term and rescaling, since the new
operator \((d_{\rm loop}-H[0]/2)/2\) has eigenvalue
\(j\) on both displayed images. The positive roots in
this convention are the ordinary positive roots. For
the \(d\)-plane divide the even modes by two without
the shift.

One extra check is needed for the long \(e\)-direction.
The fixed rank-one horizontal subalgebra on that plane
is a torus, so a character of the fixed Levi need not
vanish there. Interchange the two vectors of this
symmetric hyperbolic plane. This preserves the parabolic,
the form and the twist, and negates the active Cartan
element. In particular the supertraces on the fixed
nilradical and separately on each twist eigenspace vanish
on that element. The finite Weyl correction and the
vacuum character in Section~\ref{sec:twists} therefore
vanish there too. In the other cases this follows from
the fixed derived algebra. The shifted pairings on the
real directions in the loop Levi consequently agree with
the ambient pairings, including the central shift for
the odd modes of the \(e\)-plane. This last assertion
concerns shifted labels. For actual currents one first
uses \eqref{eq:Wlevel} and then the displayed Cartan
correction on the \(e\)-plane. The vanishing of the
vacuum shift also follows term by term in
\eqref{eq:vaccharacter}.

For use with flags, take the equivariant Wakimoto map
of Section~\ref{sec:twists} over the local base. Its
coefficient dependence is given by \eqref{eq:Wframe}.
The outer maps on standards are isomorphisms at the
localized ring by the determinant test on the residue
field with a further generic transverse deformation.
Every vanishing real factor is internal. In eigenvector
coordinates the nilradical fields have the same triangular
expressions \(b_i+\sum_j :P_{ij}(c)b_j:\) as in the
untwisted calculation, with the modes restricted to their
congruence classes. In fact a twisted normal-ordering
correction in this expression would differentiate
\(P_{ij}\) in \(c_j\), impossible because every index
in the monomial has strictly smaller positive charge than
\(j\). The positive and zero modes of \(b_i\) still
contract all the allowed \(c_i\)-creations. The weights
\(-h_i^2,h_i^2\) of \(b_i,c_i\) therefore give exactly
the same leading contractions in charge zero and the
same triangular basis using negative nilradical currents.
For Levi fields the extra bilinear terms have filtration
weight zero and the scalar term has already been included
in the vacuum. Restricting maps to the vacuum and passing
to the quotient by the negative nilradical multiples
thus identifies the maps of coefficient modules, also
for fractions modulo the lattice. The pullback argument
of Section~\ref{sec:twistD} proves equivalence on flags.
All remaining scalar currents have perfect forms at this
prime and are removed as in that proof.

The projected arrow is now compared by the ordinary
rank-one scalar calculation. The raw multiplier at a
parallel crossing is still
\((-1)^r\Gamma(1+a)/\Gamma(1+b)\), since the above
rank-one presentations use the same root vectors.
For a two-letter direction the crossing count and the
sign at the far exposure are unchanged from
Section~\ref{sec:twistD}. For a long arrow of primed
positive mode \(j\) the excess number of intermediate
parallel walls is
\[
 \begin{array}{c|c}
  q\ {\rm odd},\ \text{either long direction}&(q-1)j/2\\
  q\ {\rm even},\ \text{long }d\text{ direction}&(q/2-1)j .
 \end{array}
\]
Indeed the ambient spacing is two. At odd \(q\) the
primed and ambient strings have the same offset, and
at even \(q\) the primed spacing is one. Mode zero,
when present and crossed, occurs on both sides.
The exponents obtained by multiplying these numbers by
\(r\) are additive on the primed null displacement.
The reference sign for an even denominator on a long
root is itself such a character. Hence all these signs
are vertex signs.

For the other scalar factors use \(D_\gamma\) and
\(J(g;v)\) of Section~\ref{sec:twistD}. The two new
facts to check are that the long \(e\)-direction has
\(k=\gamma^2/2=2\), still giving the reciprocal
normalization by the same sine product, and that a
parallel reflection in an internal direction preserves
the exterior strings. The latter follows since it acts
on real roots and changes the mode by a multiple of \(q\).
Every exterior pairing is nonintegral. The inversion
product and stabilizer sum therefore give the same
simultaneous vertex units. This completes descent for
uniform integral or half-integral coordinates.

\subsection*{Reindexing and separation}

Write \(a_X=b_X+K\lambda_X\) with the choices and boundary
convention of Corollary~\ref{cor:recut}. In particular all
\(\lambda_X\) are integers or all are half-integers, and
the diagonal \(H_0\) with \(X(H_0)=\lambda_X\) acts with
integer eigenvalues on all matrix units. The same segment
avoids the roots at indices \(-g(H_0)+qj\), including
those on the boundary. The lift of the degree shift on
a vector of weight \(g\) by \(g(H_0)\) uses the central
and derivation corrections in the proof of that corollary.
In integer modes let \(C\) denote the central generator for
the \(B\)-term, so its eigenvalue on a highest weight
module is \(K-\ell\), with \(\ell=(\rho,\delta)\).
By \(\str H_0=0\) the supertrace-product term is zero on
\((H_0,h)\). The formulas for the same Cartan correction
before and after specializing the level are respectively
\begin{equation}\label{eq:centraltransport}
 \begin{aligned}
 h[0]&\longmapsto h[0]+B(H_0,h)C,\\
 h[0]&\longmapsto h[0]+\kappa_{\rm act}(H_0,h)\mathbf1,
 \qquad \kappa_{\rm act}(H_0,h)=(K-\ell)B(H_0,h).
 \end{aligned}
\end{equation}
In the second line the level has already been evaluated.
On weights the inverse map subtracts
\((K-\ell)B(H_0,\cdot)\) from \(\lambda\). The Weyl vector
is transported with its own central value \(\ell\), so its
horizontal part changes by \(-\ell B(H_0,\cdot)\). The
total shift on \(\lambda+\rho\) is \(-K B(H_0,\cdot)\).
This also applies over the parameter ring.
The extra change here is that the
new twist is
\[
          \widetilde\sigma=
              \operatorname{Ad}(\exp(\pi\mathrm i H_0))\sigma .
\]
Indeed a mode \(j\) eigenvector acquires the eigenvalue
\((-1)^{j+g(H_0)}\). The form matrix realizing the new
negative adjoint is \(J\exp(-\pi\mathrm i H_0)\).
On the two opposite coordinates for \(X\) the multiplier
has entries \(\exp(\mp\pi\mathrm i\lambda_X)\). These
are equal in the integral case and opposite in the
half-integral case. In the former the forms have the
original symmetry types. In the latter the symmetric
and skew forms exchange roles on every pair. Reversing
the parity of the full defining space restores the
original convention with \(m,n\) interchanged. The
new supertranspose on a homogeneous matrix differs
by the parity sign on odd matrices, absorbed by multiplying
the new form matrix by the parity operator. The supertrace
changes sign, so the shifted level and shifted pairings
change sign together if we normalize again by one half the
new supertrace. This gives identical root tests on both
sides. Equivalently retain the transported invariant form.
The central shift on the inverse Cartan map, with the
Weyl vector transported, gives the coordinates \(b_X\)
before the optional sign change. The tie has moved to
a multiple of \(q\). The uniform case applies. Undoing
the reindexing proves Theorem~\ref{thm:twperiod}.\hfill\(\square\)

\begin{cor}\label{cor:twopackets}
In \(A(2m-1|2n-1)^{(2)}\) at \(K=p/q\ne0\), suppose
each nonempty class fixed by negation modulo \(q^{-1}\Z\)
contains at least three letters and has a mixed tie.
Then \eqref{eq:gk} holds.
\end{cor}
\begin{proof}
Use Theorem~\ref{thm:twists} for the classes not fixed
by negation and Theorem~\ref{thm:twperiod} when only one
fixed class remains. If two remain, separate them by
the proof of Theorem~\ref{thm:splitD}, keeping the same
twist on both lists. We spell out the checks for this use.
The exterior roots are exactly the two-letter roots between
the lists. They occur at every mode and have nonintegral
pairings. The orientation sign using the signed letter in
the other list applies without change. The packets
involving the other list in a slide are pairs with this
same signed letter, or have even pairing with a long arrow.
Internal root vectors use the same matrices on the factors.
No integral half sum of two active long directions from
different lists can occur, as it would have integral pairing.
This gives the finite-face identifications. At parallel
primes use the twisted vacuum and rank-one argument just
proved on both sides. Even the long strings have identical
offset and spacing on the two sides, so all internal
multipliers cancel. Only the cross-list inversion product
of Theorem~\ref{thm:splitD} remains. Its equivariance
follows from preservation of the signed letter on the
other list. Total degree and its recovery on the support
are unchanged. Descent proves the product, and the
one-class theorem applies to both factors.
\end{proof}

\begin{example}\label{ex:twistAhalfperiod}
Take \(A(3|1)^{(2)}\) and zero horizontal shifted
coordinates in order \(e_1,e_2,d_1\). At \(K=1/3\)
the roots \(2e_i+j\delta\) in the integral system have
\(j\in3+6\Z\), and the roots \(2d_1+j\delta\) have
\(j\in6\Z\). The primed algebra has the same twist at
level parameter one. At \(K=1/2\) no \(2e_i\)-projection
remains and \(2d_1\) occurs at every even mode by
isotropic closure. The primed algebra is untwisted
affine \(\osp(4|2)\) at shifted level one, with
\(\delta'\mapsto2\delta\). In both computations the
tie \(e_2-d_1\) suffices.
\end{example}

\section{Odd periods for the twisted orthosymplectic algebra}
\label{sec:twistedD}

In the first row of Section~\ref{sec:twists} write
\(D(m+1|n)^{(2)}\), with \(m,n\ge1\), so there are \(m\)
orthogonal and \(n\) symplectic letters. The
\(\sigma\)-eigenspaces come from the two orthogonal unit
vectors \(u_0,u_1\) of weights zero, with eigenvalues
\(1,-1\) on the defining space. The indivisible real roots
are precisely
\begin{equation}\label{eq:Dtwaxes}
 \pm X\pm Y+2j\delta\quad (X\ne Y),\qquad
 \pm e_i+j\delta,\qquad \pm d_i+j\delta .
\end{equation}
All symplectic short roots are odd and multipliable.
The long roots \(2(\pm d_i+j\delta)\) are all doubles.
Indeed the odd-mode eigenspace is the natural module for
the fixed algebra \(\osp(2m+1|2n)\), and the even-mode
eigenspace is its adjoint module.

\begin{theorem}\label{thm:twDodd}
Let \(2K=p/q\ne0\) in lowest terms with \(q>0\) odd.
For uniform integral or uniform half-integral shifted
coordinates there is a comparison between two twisted
systems of this same type,
\[
                   F_{p/(2q)}(V;z)=F_{p/2}(V;z^q).
\]
More generally, if the coordinates belong to one class
fixed by negation modulo \(q^{-1}\Z\) and a mixed root
has zero shifted pairing, \eqref{eq:gk} holds.
\end{theorem}
\begin{proof}
For uniform coordinates, the two-letter tests require
mode \(2qj\). At a short root the test requires
\(2a_X+jp/q\) integral with the appropriate odd restriction.
Thus all the step tests match under the degree scaling
by \(q\), also after root-lattice displacements. If a pair
is tied, the reflections in \(e_i+qj\delta\) change the
sign on the corresponding orthogonal endpoint and translate
the mixed root by any multiple of \(2q\delta\) after a second
reflection in \(e_i\). Permute like letters and use negation.
This gives all mixed roots at the required modes, even if
\(m=n=1\). The short \(e\)-roots are initial, so all short
\(d\)-roots at modes divisible by \(q\) follow by the isotropic
rule. Their doubles complete the system.

Use the normalized actual Borel changes of
Section~\ref{sec:oddB}. A mixed slide involving two axes
has precisely the three other directions of the
\(\osp(3|2)\) calculation in that section, since the
two axes have the same mode parity. Their three factors
cancel. Other nonorthogonal mixed slides are the
two-letter triangles. The nonisotropic slides and the
projection calculation use only the root string and
reflection. This proves path independence in the required
half-space and leaves just the initial-orientation sign.

A connected finite intersection has defining equations
\(A-B=-2j\) and either another signed difference of this
form or \(A=-k\), including the possibility of two axis
equations. Its letters can be placed at integers of the
same parity. In fact two equations on the same pair
prescribe a sum and difference which are both even, and
two fixed axes with positions of opposite parity have no
pair root in their plane. In the latter case the two
directions commute. Fill the unused coordinates with the
common parity in the connected case. Take reference points
with this same uniformity on each individual wall,
choosing all coordinates even for a two-letter reference.
Between any such reference and any simultaneous exposure,
every short direction takes integral values at the two
endpoints and every two-letter direction takes even
values. Thus the number of extra crossings in each
direction is \(q-1\) times the absolute change divided
by its spacing, also when counted on one side of zero
by splitting the interval there. This is even. Endpoints
are perturbed with matching signs. The commuting case uses
independent vertex signs. The fixed modes and the odd
modes retain their parity, so the chosen matrix units
match. The actions of the opposite brackets agree by
\eqref{eq:facecartan}, as in Section~\ref{sec:twistedperiod}. The finite local tests
of Proposition~\ref{prop:flagtest} follow.

At a parallel prime use the twisted Wakimoto comparison
of Section~\ref{sec:twistedperiod} with the same squared
charge filtration. On every active axis the fixed algebra
contains its horizontal rank-one generators. Hence the
vacuum and Weyl corrections vanish on their coroot.
The two-letter Levi is ordinary, with spacing two. On an
orthogonal axis the finite active block is \(\mathfrak{so}_4\).
Its two \(\sll_2\) factors are interchanged by the reflection
of one orthogonal vector. This follows, for example, on
the two eigenspaces of the Hodge operator on exterior
squares. The twisted loop is ordinary rank one with all
indices, via \(X(j)\mapsto(X,(-1)^j\sigma X)[j]\) on
the two summands. Choose the simple root vectors from this
identification at both levels. The remaining finite Cartan
or two-dimensional orthogonal block when inactive contributes
only perfect Heisenberg factors. On a symplectic axis the
finite block is \(\osp(2|2)\), twisted by reflection of
\(u_1\). Its two simple directions in loop order are
\[
                       d,\qquad \delta-d ,
\]
both odd and multipliable. Their real strings and doubles
are exactly the rank-one part of \eqref{eq:Dtwaxes}.
This is the anisotropic affine system obtained by twisting
\(\sll(2|1)\). The lattice argument of
Section~\ref{sec:ani} applies, but here one must remember
that the two simple monomials anticommute.

Write \(U,W\) for the two simple negative monomials, ordered
by the horizontal signs \(+d,-d\) of the corresponding
positive roots. The period map sends the two primed
monomials to \(U,U^{q-1}W^q\). This preserves the cocycle
on ordered monomials, since \(q-1\) is even and \(q\) odd.
It identifies evaluation of flag extensions in the relative
degree-zero convention used there. Equivalently, on a
coset choose matching origins and use ordered monomials for
all degrees. A displacement \(a'd+b'(\delta'-d)\) has
exponents \((a'+(q-1)b',qb')\) on the ambient side.
The signs from multiplying any two such monomials agree.
Thus it remains to compute only the scalar of the projected
arrow with this ordering.

For each parity \(i=0,1\) take the odd vectors \(f_i,e_i\)
at opposite horizontal weights \(-d,d\) from the two unit
vectors \(u_i\). Here the symbols \(e_i\) denote operators
only in this local computation. Normalize as in
\eqref{eq:oddstring}. The two copies of the natural
\(\sll_2\)-string have identical matrices. In the realization
of the odd space as the tensor product of the orthogonal
and symplectic planes the squares on the same weight use
the scalar \((u_i,u_i)=1\), so the even triples agree
after suppressing mode numbers. The even Tits lifts of
Section~\ref{sec:oddB} send each \(f_i\) to \(e_i\)
and each \(e_i\) to \(-f_i\), with the reflected indices.
The parity of the index is unchanged by this reflection.

Consider a short arrow of multiplicity \(r\) on this axis,
so \(r\) is odd. At a parallel crossing let \(A,B\) be the
exponents of its displacement in the current simple pair
in the order \(+d,-d\). Their difference is \(r\) or \(-r\),
so \(AB\) is even. The primitive-string calculation of
Section~\ref{sec:oddB} gives the multiplier
\(\Gamma(1+a)/\Gamma(1+b)\), where
\(a=-(v,\gamma)-1/2,\ b=a-r\), before lift and monomial
signs. In \eqref{eq:oddword} the odd conjugation contributes
\((-1)^B\) at a \(+d\) crossing and \((-1)^A\) at a
\(-d\) crossing. The power increment on the crossed letter
is \(-2r\). The lift gives \((-1)^B\) in either case and
interchanges the two letters. Reordering contributes one
since the product of the exponents is even. Including the
parity factor \((-1)^r\) in the normalized transport, the
resulting sign depends just on the horizontal sign of the
crossing and \(r\). All the intermediate parallel crossings
from the initial chamber to an exposure of a given arrow
have the same horizontal sign. Their excess number at
primed mode \(j\) is \((q-1)j\), so the signs agree.
The ordinary parallel signs also agree by this count on
the orthogonal axis and by the count in units of two
on a two-letter direction.

For completeness consider the reciprocal units. In this
paragraph exterior means outside the matched real modes,
thus outside \(2q\Z\) for a two-letter direction and
outside \(q\Z\) for an axis. All their two-letter pairings
are nonintegral and their short pairings are outside
\(\tfrac12\Z\). For nonparallel exterior directions use
the \(R_\gamma\) of Section~\ref{sec:oddB} on the side
\(\tau(\gamma)<0\) and reciprocity on the opposite side.
For a symplectic parallel direction the product of
\(D^0_\gamma=R_\gamma((v,\gamma))/\Gamma(1+a)\) at opposite
arguments is proportional to \(\cos^2(\pi(v,\gamma))\).
Use the even, one-periodic square root on germs as in
that section. For a two-letter direction use the ordinary
reciprocal units.

For an orthogonal parallel direction put \(y=(v,\gamma)\).
Use the square root \(S\) of the product at opposite
arguments specified in Section~\ref{sec:oddB}, with
\(S(y+t)=\mathrm i^{-t\sigma(y)}S(y)\) at integral shifts
and \(\sigma(-y)=-\sigma(y)\), constant on each residue.
For an arrow of multiplicity \(r\) and primed mode \(j\)
the extra crossings have indices \(k\) strictly between
\(0\) and \(qj\), \(q\nmid k\). Their arguments have
residues
\[
             \pm(v,e_i)+\frac{kp}{2q}\pmod{\Z}.
\]
Since \(y_w-y_v=-r\), the factor multiplying the
reciprocal quotient at each index is
\(S(y_v)/S(y_w)=\mathrm i^{-r\sigma(y_v)}\).
If \(p\) is even the contributions cancel by pairing
\(k\) with \(q-k\) within each packet modulo \(q\).
For odd \(p\), the first packet \(1,\ldots,q-1\)
has no opposite pair, since \(p\) is prime to \(2q\)
and \(2(v,e_i)\in\Z\). Take \(\sigma=1\) there.
The next packet has precisely the opposite residues
in reverse order. The product in each packet is
\((-1)^{r(q-1)/2}\), independent of the packet parity.
The resulting correction is a character of \(rj\), hence
is absorbed at the vertices. Reflections in the matched
parallel directions preserve all the indicated exterior
sets, including the spacing two on pairs since a short
reflection shifts their mode by an even multiple of \(q\).
The inversion product and vertex sum of
Section~\ref{sec:twistD} now identify all the incident
generators. This proves the uniform comparison.

Finally write \(a_X=b_X+2K\lambda_X\), with the \(b_X\)
uniformly integral or half-integral,
\(\lambda_X\in\Z,\ |\lambda_X|<q/2\), as in
Corollary~\ref{cor:recut}. Shift by the grading of values
\(2\lambda_X\) on the letters. It preserves the twist
since all mode shifts are even. Its values have absolute
value less than \(q\) on the axes and less than \(2q\)
on the pairs. The segment of that corollary therefore
preserves the signs of every possible integral root.
For the crossed short odd roots use the exact
localization on subquotients of Corollary~\ref{cor:oddBclass}.
Reindex and apply the uniform case. This proves the theorem.
\end{proof}

\section{An even denominator in type B}\label{sec:evenB}

The spacing of the short roots can be half the period of
the two-letter directions. In the other fixed class all
short roots are exterior.

\begin{theorem}\label{thm:Beven}
Let \(K=p/q\ne0\) in lowest terms, \(q=2l>0\).
The comparison \eqref{eq:gk} holds in untwisted affine
type \(B\) at this shifted level. For a single class
with a mixed tie the following intermediate presentations
apply after the changes of grading below. Write \(m,n\)
for its two numbers of letters.
\[
\begin{array}{c|c|c|c}
 \text{class modulo }q^{-1}\Z &\text{period algebra}
      &\psi(\delta')&K'\\\hline
 0&D(m+1|n)^{(2)}&l\delta&p/2\\
 1/(2q)&\widehat{\osp}(2m|2n)&q\delta&p
\end{array}
\]
\end{theorem}

\subsection*{The grading and the two lists of roots}
It suffices by Theorems~\ref{thm:loop}, \ref{thm:matrixperiod},
\ref{thm:splitB} and~\ref{thm:typB} to treat a single
fixed class with a tie. For every unsigned letter \(X_i\)
write
\[
       a_i=b_i+K X_i(H),\qquad b_i\in\Z,\qquad
       |X_i(H)|\le l .
\]
In the first row take \(X_i(H)\in\Z\), in the second take
\(X_i(H)\in\tfrac12+\Z\). Indeed \(p\) is odd and invertible
modulo \(q\). In the second row subtract \(K/2\) first.
Use the boundary sign of Corollary~\ref{cor:recut} when
\(|X_i(H)|=l\). Its grading change gives new modes
\(k+g(H)\) at a horizontal weight \(g\). Its formula for
the central shift also applies in the second row, with
the target now a different presentation. The vectors
using the unpaired orthogonal line have half-integer
modes and all others have integer modes. This is the loop
presentation with involution changing the sign of that
line, with indices divided by two. The central term uses
the actual index, including half-integer indices. On
opposite vectors the difference of cocycles is
\(g(H)B(X_g,X_{-g})=B(H,[X_g,X_{-g}])\).
The transported shifted coordinates are the \(b_i\).

In the first row possible two-letter modes in the
new presentation are \(qj\), and possible short modes
are \(lj\), \(j\in\Z\). There is no initial indivisible
long root since its odd mode \(k\) would require
\(q\mid k\). Include doubles of retained short odd roots.
These are exactly the available real roots of the first
target under the indicated map, by \eqref{eq:Dtwaxes}.
In the second row the two-letter and long directions
are available at \(qj\). Indeed \(2d_i+k\delta\) is now
a double precisely at odd \(k\). No short mode \(k+1/2\)
is possible since \(q\) does not divide \((2k+1)p\).
Both descriptions are preserved by root operations.
The step tests agree at every label on the two sides.

The actual movement of the Borel precedes this change
of grading. Use the segment in Corollary~\ref{cor:recut}.
The shift has absolute value at most \(q\) on a retained
pair or long root and \(l\) on a retained short root.
Equality is possible only with the sign prescribed by
the initial chamber. The segment crosses none of these
directions. The argument of that corollary and
Corollary~\ref{cor:oddBclass} applies to all crossings.

In the first row a tie gives all mixed roots at modes
\(qj\). Reflection in \(e_i+lj\delta\) followed by
reflection in \(e_i\) translates the mode by \(2lj\),
and one reflection changes the orthogonal sign. Use
negation and like-species permutations. Subtracting
a short orthogonal root from a mixed one gives every
short symplectic root by isotropic closure. This works
even for one letter of each kind. In the second row we
compare first to the whole indicated period algebra
and then apply Corollary~\ref{cor:fullD}. The integral
operations there are identical to those on its image.
This avoids a generation assumption in small rank.

\subsection*{Finite intersections and simultaneous scalars}
Use the normalization of Section~\ref{sec:oddB}.
In the second presentation the roles of integral and
half-integral positions are interchanged. The slide
calculation uses the three factors on \(e,d,e+d\)
at a short position and the two on \(2d,e+d\) at a
long position. In the first target the short roots of
a mixed slide use the same unpaired unit vector, since
they have the same mode parity. The identities persist.

Measure the horizontal point \(z\) in units of \(\Delta'\),
where \(\Delta'=2\delta'\) in the first row and
\(\Delta'=\delta'\) in the second. The ambient point is
\(qz\). Put \(N=m+n,\ z_i=X_i(z)\) and
\(\nu(A)=\mathbf1_{\epsilon=-1}\) for \(A=\epsilon X_a\).
Put \(h=l-1\) in the first row and \(h=l\) in the second.
For \(A-B+j\Delta'\), \(j\ge0\), take the reference
\(A(z_0)=0,\ B(z_0)=j\), with unused coordinates zero.
Multiply the transported ambient simple power of
multiplicity \(r\) by \((-1)^{rNj}\), where \(r=1\)
in the isotropic case. For a long root \(2A+j\Delta'\)
in the second row multiply it by \((-1)^{rlj}\).

Consider a simultaneous exposure with all
\(z_i\in c+\Z\), \(c\in\{0,1/2\}\), and set
\[
 M_a=\sum_{u\ne a}\big(\max(|z_a|,|z_u|)-c\big),\qquad
 T=\sum_u(z_u-c),\qquad b=2c .
\]
For a pair with letters indexed by \(a,a'\), the extra
two-letter crossings contribute the exponent, per copy,
\[
 U_A+U_B+j\equiv M_a+M_{a'}+Nj\pmod2 .
\]
Indeed the two-letter count of Corollary~\ref{cor:evenD}
uses only the spacing of the pairs, and
\(U_A=M_a+(N-1)(c-A(z))\) by adding both signs of
each third letter. The reference correction removes \(Nj\).
Long crossings pair evenly. Group the remaining short
crossings using \(B(z)=A(z)+j\). Only levels strictly
between \(-j\) and \(0\) in the \(A\)-coordinate have
unequal initial signs in the pair. The first row omits
the retained half-unit grid. There are \(q-2\) extra
levels per unit and \(l-1\) per terminal half unit.
In the second row all \(q\) short levels per unit are
extra, with \(l\) per half unit. The exponent is thus
\begin{equation}\label{eq:evenpair}
    r\big(M_a+M_{a'}+hb\,\mathbf1_{A(z)B(z)<0}\big)\pmod2 .
\end{equation}

For a short axis \(A+j\delta'\) in the first row put
\(z_a=-\epsilon j/2\) and \(c=(j\bmod2)/2\).
Take \(z_{0,u}=c\) on the unused coordinates at the
reference. Multiply the ambient generator by
\begin{equation}\label{eq:evenref}
 \left[(-1)^{z_a-c+(N-1)(c-j/2)+hb}
                           \mathrm i^{hb}\right]^r .
\end{equation}
Pair \(A-X_u+k\delta\) with \(-A-X_u+(k-qj)\delta\).
Opposite initial signs occur for \(0<k<qj\), omitting
multiples of \(q\). These packets count both signs of
\(X_u\) up to simultaneous reversal. The crossing threshold
is \(k/q=z_u+j/2\). Since the threshold at both endpoints
is integral and \(q-1\) is odd, the exponent per copy is
\[
 \begin{aligned}
 H_A&=\sum_{u\ne a}\big([z_u+j/2]_+-[z_u-j/2]_+-(c+j/2)\big)\\
    &\equiv M_a+T-(z_a-c)+(N-1)(c-j/2)\pmod2 .
 \end{aligned}
\]
Split at \(z_u=\pm j/2\). The truncated difference is
congruent to \(z_u+j-\max(|z_u|,j/2)\) in all three intervals.
No other short direction pairs nontrivially with this axis.

All the scalars are now values on horizontal displacements
of a single character, determined by
\begin{equation}\label{eq:evenvertex}
 \phi_z(X_i)=(-1)^{M_i+T+hb\mathbf1_{z_i<0}}\,
                                      \mathrm i^{hb}.
\end{equation}
On \(A-B\) at \(b=1\), the two signs of the signed
coordinates differ precisely when
\(\mathbf1_{z_a<0}+\mathbf1_{z_{a'}<0}+\nu(A)+\nu(B)\)
is odd. This verifies \eqref{eq:evenpair}. On a short
axis with \(b=1\) use
\(\mathbf1_{z_a<0}+\nu(A)=1\) in \eqref{eq:evenref}.
On a long axis \(2A\) in the second row the character
is \((-1)^{lj}\).

For a connected plane the defining pair equations are
signed differences with integral constants. They admit
a solution with all coordinates integral or all strictly
half-integral, by propagation from one letter, or by solving
for a sum and a difference. A fixed axis prescribes the
common fractional part. The finite root vectors agree at
these faces. In the first row all short directions there
use a single unit vector \(u_b\), identified with the
ambient unit vector. In the second row no ambient short
root lies on such a face, and each symplectic long root
there is indivisible. The current bracket adds indices.
For opposite vectors use \eqref{eq:facecartan} with
\(K'=lK\) or \(qK\), respectively, and scale the level
variation by the same factor. Hence the exposed
finite Levi equivalences apply with the character
\eqref{eq:evenvertex}.

For two axes with different fractional parts the pair roots
through the ambient face have nonintegral pairings. In the
first row use Lemma~\ref{lem:shortsquare}. Its comparison
by the individual short powers is unaffected by the fixed
reference factors, which are the same on opposite edges.
In the second row at most one long direction can be active
because \(p\) is odd and their indices have opposite parity.
The one-direction argument applies. For disjoint equations
using more than two letters and admitting no additional
root in their span, use the commuting face. This completes
the finite tests.

On a short axis take \(z_u=c+L_u\) for
\(u\ne a\) with \(L_u\) distinct sufficiently large
positive even integers in the adapted order. Then
\(M_a\equiv0,\ T\equiv z_a-c\pmod2\). For a pair take
the values of \(A,B\) positive integral and larger than
all unused absolute values, differing by \(j\). Then
\(M_a+M_{a'}\equiv(N-2)j\pmod2\).
These are the finite factors at the far exposures.

\subsection*{Parallel primes for the even denominator comparison}
\label{subsec:evenparallel}

Here \(q=2l\) with \(p\) odd. We give the scalar calculation
for Theorem~\ref{thm:Beven}. In the first comparison use the
integer modes of the twisted \(D\) presentation, so a short
root of primed mode \(j\) has ambient mode \(lj\) and a
two-letter root has primed mode \(2j\) and ambient mode
\(2lj\). In the second comparison use the shifted presentation
with half-integral short modes and integral two-letter modes.
A primed two-letter root or long root of mode \(j\) then has
ambient mode \(qj\).

Choose the adapted horizontal functional \(\tau\) for the
parallel line and expose the arrow far in that direction, as
in Section~\ref{sec:oddB}. For a mixed line the single-string
argument there applies. For an ordinary or multipliable
direction we use the neutral Levi. The Wakimoto equivalence
of Section~\ref{sec:twistD} works on the twisted side by using
the equivariant formulas of Section~\ref{sec:twists}. Indeed
the finite grading is fixed under the twist. The nilradical
contractions and creations are paired at the permitted
opposite modes, with the same triangular filtration by the
squares of their charges. Every coordinate correction to
a nilradical translation still lowers this filtration, even
after contractions. The scalar vacuum correction on the
fixed Levi changes no derived pairing. The vacuum projection
therefore calculates the neutral word of a singular map as
before. For a two-letter line the active factor is an
ordinary rank-one loop algebra. In the twisted presentation
this follows by taking the two equal-value letters of
\(\tau\) and their negatives, which give the fixed
general linear block in the first row of
Section~\ref{sec:twists}. Spectator oscillators have perfect
forms. Thus the calculation for two-letter arrows in
Section~\ref{sec:twistD} applies with the indicated spacing,
including the extra ordinary raw sign \((-1)^{(q-1)rj}\).
This and the finite exposure correction are characters on
the horizontal and primed degree displacements on this line.

We now treat a short arrow in the first comparison. Write
\(\beta'=\epsilon X+j\delta'\), with \(\epsilon=\pm1\),
\(j\ge0\), multiplicity \(r\), and \(b=j\bmod2\) in
\(\{0,1\}\). At the far point use the other unsigned
coordinates positive and sufficiently large. The exponent
of \(\mathrm i\) from the finite exposure, in the convention
above with the coordinates measured in units of \(2\delta'\),
is
\begin{equation}\label{eq:evenfar}
       r\big(-\epsilon j-b+3(l-1)b\big)
                           \equiv r(-\epsilon j-lb)\pmod4.
\end{equation}
In particular it is essential to keep the choice of the
simple negative vector at an odd twisted mode.

\smallskip\noindent
\emph{The orthogonal axis.}
Use orthogonal unit vectors \(u_0,u_1\) with twist eigenvalues
\(1,-1\), and a hyperbolic pair \(a,b_0\) for the axis.
The active twisted algebra is the loop of \(\mathfrak{so}(4)\)
with the reflection of \(u_1\). Write
\(A_t=a\wedge u_t,\ B_t=b_0\wedge u_t,\ H=a\wedge b_0\),
where \(x\wedge y\) acts by \(x(y,\cdot)-y(x,\cdot)\).
The map to ordinary rank-one currents, at the original integer
indices, is identity on the fixed triple and on the other
eigenspace uses
\[
 A_1\longmapsto\mathrm i A_0,\qquad
 B_1\longmapsto-\mathrm i B_0,\qquad
 u_0\wedge u_1\longmapsto-\mathrm i H .
\]
Indeed \([A_t,B_s]=-u_t\wedge u_s-\delta_{ts}H\), and
\(u_0\wedge u_1\) sends \(u_0\) to \(-u_1\) and \(u_1\)
to \(u_0\), giving the brackets. This is an isomorphism on
each permitted mode space and identifies opposite pairings
by the indicated scalars. Match the finite triples on the
two sides with \(A_t\) of positive horizontal weight.
Thus the terminal simple negative power on the twisted side
is \(\mathrm i^{-\epsilon rb}\) times the ordinary one.
In the ambient-to-primed ratio this contributes
\(\epsilon rb\) to the exponent. The extra raw Tits signs
from the two ordinary rank-one calculations contribute
\(2(l-1)rj\), since there are \((l-1)j\) extra crossings.

For the reciprocal normalization on the extra parallel roots
use \(y=(v,\gamma)\) as in Section~\ref{sec:oddB}. Its residues
are \(\epsilon(v,X)+kp/(2l)\) for \(0<k<lj\), omitting
multiples of \(l\). There is no self-opposite residue. In each
complete period of length \(2l\) the indices \(k,2l-k\)
give opposite residues, since \(2(v,X)\) is integral.
In the first half \(1\le k<l\) all residues are distinct even
up to sign, as \(p\) is coprime to \(2l\). Choose the sign
\(\sigma\) of the square-root rule there equal to minus one. This
is possible throughout the part since \((v,X)\) changes by
integers and its negative is congruent to it. The shift
\(y_w-y_v=-r\) thus gives \(S(y_v)/S(y_w)=\mathrm i^r\)
at each of the \((l-1)b\) unpaired indices. Together with
\eqref{eq:evenfar} the exponent is
\[
 r\big(-\epsilon j-lb+\epsilon b+2(l-1)j+(l-1)b\big)
                      \equiv (1-2l)rj\pmod4.
\]
This is a vertex character on the primed degree.

For instance take \(K=1/4\), zero horizontal shifted
coordinates and \(\beta'=e+\delta'\). Then \(l=2\),
\(r=j=1\), and the only extra parallel root is
\(\gamma=e+\delta\). Here \(y_v=1/4\), \(y_w=-3/4\) and
\(D^0(y)=[\Gamma(y)\Gamma(1+2y)]^{-1}\). Hence
\[
 \frac{D^0(y_v)}{D^0(y_w)}
 =\frac{\Gamma(-3/4)\Gamma(-1/2)}
        {\Gamma(1/4)\Gamma(3/2)}=\frac{16}{3},\qquad
 \frac{D(y_v)}{D(y_w)}=-\frac{16\mathrm i}{3}.
\]
The other exponents add to \(-1-2+1+2=0\), so the
initial quotient is \(\mathrm i\) times the reciprocal one.

\smallskip\noindent
\emph{The symplectic axis.}
On the twisted side the finite active space has dimension
\(2|2\) with the same two unit vectors \(u_0,u_1\). The
reflection of \(u_1\) on \(\osp(2|2)\) gives the anisotropic
rank-one twisted algebra. More explicitly its odd real roots
are \(\pm d+j\delta'\) at all modes, with even doubles,
and there are no long roots at odd modes. The two simple
directions \(d,-d+\delta'\) are multipliable. This is the
twisted \(2|2\) orthosymplectic realization, equivalently
the order-two twist of \(\sll(2|1)\). Its two odd doublets
are exchanged in the isotropic basis
\(u_0\pm\mathrm i u_1\), its \(\sll_2\) is fixed and its
other even Cartan generator changes sign. In particular
Section~\ref{sec:ani} applies. The short generators at mode
parity \(t\) are the two odd matrices using \(u_t\).
Choose the same finite normalization \(f_t,e_t\) as on the
ordinary side. Their squares \(F,-E\) are independent of
\(t\) since both \(u_t\) have norm one.

The monomial algebra for the twisted line has generators
\(u'_0,u'_1\) of mode parities zero and one, which anticommute.
Use this order. The monomial basis in the lattice comparison
introduces no additional sign on a connected part. In fact
\(r\) is odd and
\[
          r=-2\epsilon(v,d)-jp .
\]
Thus \(j\bmod2\) is fixed on the whole part. The exponents
of a displacement in the two generators are
\(r(\epsilon+j),rj\). If \(j\) is odd the first is even.
If \(j\) is even all second exponents relative to an origin
in the part are even. Multiplication by the ordered arrow
monomial therefore preserves coefficient one in either case.

Consider a short crossing of color \(t\), the parity of its
mode. The opposite simple direction has the other color,
since the consecutive modes in the two directions add to one.
Under reflection each color is preserved. If the exponents
of the monic word are \(n_t,n_{1-t}\), the formal operation
\eqref{eq:oddword} contributes the sign
\((-1)^{n_{1-t}}\) by moving the two odd factors together.
The even Tits lift contributes the sign of the exponent on
the negative horizontal short direction, since
\(f_s\mapsto e_s,\ e_s\mapsto-f_s\) for both \(s\).
Their product is one for a positive horizontal crossing and
\((-1)^r\) for a negative one. The primitive comparison on
the \(f_t\)-string is the same as in Section~\ref{sec:oddB}.
In particular the raw signs and Gamma multipliers agree
with those on the untwisted side at the matched short modes.

Every extra short crossing, after the parity correction,
and every intervening ambient long crossing contributes
\((-1)^r\) for a positive horizontal crossing and one for
a negative one. Their counts are \((l-1)j\) and \(lj\),
respectively. All point towards \(\epsilon d\), so
the extra exponent is \(2rj\mathbf1_{\epsilon>0}\) modulo
four. The short reciprocal units require no correction.
For the long crossings the square-root variable has residues
\(-\epsilon(v,d)-kp/(4l)\) for odd \(0<k<2lj\).
Again \(k,4l-k\) pair off in each complete period and
the first half has distinct values up to sign. Choose
\(\sigma=-1\) there. The \(lb\) unpaired indices each have
\(y_w-y_v=-r\), giving the exponent \((-r)(-1)lb=rlb\).
The resulting exponent is
\[
        r(-\epsilon j-lb+2j\mathbf1_{\epsilon>0}+lb)
                                        \equiv rj\pmod4 .
\]
This too is a vertex character.

\smallskip\noindent
\emph{The second comparison.}
The remaining line has primed root \(2\epsilon d+j\delta'\).
All short symplectic modes are half-integral on the ambient
side, so every even-indexed long root is indivisible. Use the
ordinary rank-one loop basis with negative vectors \(F,-E\)
on the primed side, agreeing with the two odd squares in
the ambient presentation. The lift interchanges these two
vectors without signs. In the ambient calculation \(rL=2r\)
is even, so the short and long raw signs also vanish. The
matched long factors cancel. For the exterior short roots
use the one-periodic square root of the cosine product.
For the exterior long roots \(k=-2\) and \(y=a\). Only
long arrows occur on this family, so all shifts are
\(y_w-y_v=-2r\). Here choose an even, two-periodic square
root of \(P\) directly. Indeed the unmatched even indices
are outside \(q\Z\), so \(2y\notin\Z\) and \(P\) is a unit.
Choose the same square-root constant on each orbit under
negation and translation by two. Uniqueness of the formal
square root with that constant gives \(S(y_w)=S(y_v)\).
The rule for translation by one in Section~\ref{sec:oddB}
would give \((-1)^r\) for this ratio. With the present
choice only the finite sign \((-1)^{ljr}\) remains, a
character on the degree.

In both comparisons the extra nonparallel directions are
treated by the reciprocal prescription for \(\tau(\gamma)<0\).
In the first comparison the exterior long directions include
the odd-indexed long symplectic roots even when other modes
have already matched. In the second they include only the
unmatched indivisible even-indexed long roots. The relevant
groups of parallel reflections preserve each of these sets.
Indeed a short axis reflection of mode \(lj\) shifts the
modes of two-letter roots by multiples of \(2l\), of short
roots by multiples of \(2l\), and of long roots by multiples
of \(4l\). A long axis reflection of mode \(qj\) shifts
the short and two-letter modes by multiples of \(q\).
All shifts from a two-letter reflection are multiples of
\(q\). The exterior factors are units, as their arguments
stay away from the poles of the indicated Gamma factors.
The inversion product and the stabilizer sum of
Section~\ref{sec:twistD} now supply the common units at the
parallel prime. This completes the parallel comparison.

By Proposition~\ref{prop:flagtest} the comparisons at these
primes and at the finite intersections prove the two period
identities. Applying the reduction at the beginning of the
section proves Theorem~\ref{thm:Beven}.\hfill\(\square\)

\section{One orthogonal and one symplectic letter in type B}
\label{sec:smallB}

\begin{theorem}\label{thm:smallB}
The comparison \eqref{eq:gk} holds in untwisted affine
\(\osp(3|2)\) at every nonzero shifted level.
\end{theorem}
\begin{proof}
It remains by the separation and untied results to consider
one class fixed by negation, with a mixed tie. For odd
denominator use the reindexing in Corollary~\ref{cor:oddBclass}
and the period identity of Theorem~\ref{thm:oddB}, which did
not require a third letter. Both the initial root tests and
the closure operations correspond under odd dilation. The
even denominator case uses Theorem~\ref{thm:Beven}. We thus
consider \(K=p\in\Z\setminus\{0\}\) with
\(a_e=(v,e),a_d=(v,d)\in c+\Z\), \(c=0,1/2\).

Every short orthogonal root is initial. From one mixed tie
their reflections and negation give every mixed root of
the same mode parity. The isotropic rule with the short
orthogonal roots gives all short symplectic roots. If
\(2a_d+p\) is even, every long symplectic root of odd
mode is also initial. Its reflection shifts the mixed
modes by an odd integer, filling the entire system.
Hence suppose that
\[
                             2a_d+p\ \text{is odd}.
\]
The mixed ties all have the same mode parity. Otherwise
taking their difference after matching the \(e\)-sign would
give either \(p=0\) or \(2a_d\) an odd multiple of \(p\).
We may take this common parity to be even. Indeed if it
is odd put \(e>d\) in the finite order, crossing an untied
mixed direction if needed. Now apply the signed reindexing
\(e\mapsto-e+\delta,\ d\mapsto d\) of
Corollary~\ref{cor:recut}. It preserves positivity, as is
seen on the two mixed strings with \(e\)-coefficient one
and on the short \(e\)-string, and reverses mixed mode
parity. The comparison for the induced positive system
transports back by the same substitution.

The resulting integral system consists of all short
directions, the symplectic doubles, and the even-mode
mixed roots. This set is closed under the defining
operations, so it is exactly the first twisted system of
Section~\ref{sec:twists} with underlying algebra
\(\osp(4|2)\), namely \(D(2|1)^{(2)}\) in the notation
of \cite[(3.2)]{GK}. The rank exception there concerns
the first \(A\)-row. The two sets of steps agree at all
reachable vertices. Indeed \(2a_d+p\) remains odd under
lattice displacements and there remains a mixed tie at
an even mode. A short reflection preserves the set of
even-mode mixed roots, and a mixed step preserves its
own tie. In particular, for every exterior root
\[
 \gamma=\sigma e+\eta d+k\delta,\qquad
 \lambda=2\eta d+k\delta,\qquad
             k\ \text{odd},\quad \sigma,\eta\in\{1,-1\},
\]
the mixed pairing is nonzero and the long pairing is
odd at every such label. We apply
Proposition~\ref{prop:flagtest}.

\smallskip\noindent
\emph{Regular normalization.}
Use the transport of Section~\ref{sec:oddB} at the common
roots. At the exterior roots use only the parity correction
\((-1)^{p(w-v)p(\gamma)}\) and the ratio \(R(w)/R(v)\),
with the following units. Write \(\nu(+1)=0,\ \nu(-1)=1\)
and, for \(\alpha=\gamma,\lambda\), set
\[
 \begin{aligned}
 x_\alpha(z)&=(z+\theta,\alpha),&
 h_\alpha(z)&=\eta\,(-1)^{(z,d)-c},&
 Z_\alpha(z)&=\sqrt{h_\alpha(z)/x_\alpha(z)},\\
 R_\gamma(z)&=Z_\gamma(z)h_\gamma(z)^{\nu(\sigma)},&
 R_\lambda(z)&=Z_\lambda(z)^{-1}h_\lambda(z)^{\nu(\eta)} .
 \end{aligned}
\]
Here \(z\) is undeformed, \(\theta\) is the common formal
parameter, and square roots are taken consistently at
equal constant terms. All these units exist before
localization. Opposite roots negate both \(h\) and \(x\).
Thus \(R_\gamma R_{-\gamma}\) is a constant sign divided
by \(x_\gamma\), and \(R_\lambda R_{-\lambda}\) is a
constant sign times \(x_\lambda\). These products cancel
the raw return factors. The neutral projection proves
gallery independence as in Section~\ref{sec:typD}.

For a short \(e\)-arrow, the signs \(h\) are unchanged
along the step. For a short \(d\)-arrow the multiplicity
is odd and these signs change. Such an arrow occurs only
for \(p\) even and \(c=1/2\). In either case the \(Z\)'s
are invariant under simultaneous reflection of the root,
vertex and parameter. Indeed a \(d\)-reflection changes
the sign of the \(d\)-letter as well as the sign at the
vertex. Along the short wall the exterior mixed directions
in a slide come in reflected pairs. On an \(e\)-arrow their
extra powers of \(h\) are unchanged. On a \(d\)-arrow they
have equal exponents and the signs cancel. A perpendicular
exterior long root on an \(e\)-wall contributes one.
There are no further exterior factors in these slides.

For a mixed arrow write
\(\beta=\sigma e-\eta d+2j\delta\). Parameterize the wall
by \(t=\sigma e(z)\), so \(\eta d(z)=t+2j\), now using
\(z\) for a geometric exposure point with \(\delta(z)=1\).
At integer \(t\) the common finite face uses the two short
axes of equal mode parity. At a strictly half-integral
\(t\) the ambient face has two additional directions,
which can be written as
\[
 u(\sigma e+\eta d)+(2uj+k)\delta,\qquad
                    2u\eta d+k\delta ,
             \qquad u=\pm1,\quad k\ \text{odd}.
\]
Their difference is \(u\beta\). On the arrow divisor
the \(x\)'s agree at each vertex and so do the \(h\)'s.
Their \(Z\)-factors therefore cancel. The change in \(h\)
under the mixed step gives the remaining sign
\[
          (-1)^{\nu(u\sigma)+\nu(u\eta)}
                         =\mathrm i^{\,\sigma-\eta}.
\]
Take the reference point \(t=0\) for a mixed arrow.
Moving to an integer \(t\) contributes
\(\mathrm i^{\,t(\sigma-\eta)}\). On each short arrow
\(\epsilon X+j\delta\) of multiplicity \(r\), multiply
the ambient reference generator by
\(\mathrm i^{\,\epsilon r b}\), where \(b=j\bmod2\)
is zero or one. Use the same matrix normalizations
as in the parallel calculation of
Theorem~\ref{thm:Beven}.

\smallskip\noindent
\emph{Finite intersections.}
Two independent internal directions away from the level
direction force integral positions of both coordinates.
For two mixed equations this follows by adding and
subtracting their even modes. For equal position parities
the finite faces are identical. In the twisted algebra
both axis vectors use the same orthogonal unit vector
of this parity, so their brackets with the mixed vectors
are the original ones. If the common parity is \(b\),
all relative factors just computed are the single
character
\[
                n_e e+n_d d\longmapsto
                            \mathrm i^{\,b(n_e+n_d)}
\]
on displacements. This gives simultaneous identification.

For opposite position parities the twisted axes commute
and the ambient plane is the square of
Section~\ref{sec:typB}, with exterior mixed roots.
When both axes are active, let \(x,y\) be the values of
the crossed mixed root on the top and its \(e\)-reflection,
as in \eqref{eq:typBsquare}. The other values are
\(-y,-x\). The four signs \(h\) in this order are
\(h,h,-h,-h\). Consequently the ratio correcting the raw
square is
\[
       \frac{R_\gamma(v_d)R_\gamma(v_e)}
            {R_\gamma(v)R_\gamma(v_{ed})}
                  =\frac{h/y}{h/x}=\frac{x}{y}.
\]
This cancels the raw ratio \(y/x\). The reference phases
on opposite short edges coincide. Thus the lattice test
on the square applies also here. With just one active
axis we have separate pairs. In all these cases the
exterior changes are actual equivalences at the prime,
since the mixed pairings are units and the long coroot
values are nonintegral.

\smallskip\noindent
\emph{Parallel families.}
A mixed family uses the single-string test, with the
additional exterior ratios units along the string.
On either short axis apply the twisted and untwisted
Wakimoto comparisons used for
Theorem~\ref{thm:Beven}. Here all short modes agree.
For the nonparallel exterior factors at negative
\(\tau\)-charge use opposite values defined by reciprocity.
On the \(e\)-family take \(D_\gamma=Z_\gamma\) and
\(D_\lambda=R_\lambda\). The omitted power of \(h_\gamma\)
is constant on this family, and the long roots are fixed.
On the \(d\)-family retain \(D_\gamma=R_\gamma\), since
the simultaneous reflection fixes \(\sigma\) and preserves
\(h_\gamma\). These choices are covariant and give
exactly the original ratios. The \(e\)-axis identification
of the twisted \(\mathfrak{so}_4\) currents supplies
the terminal factor \(\mathrm i^{\,\epsilon rb}\) in
the ambient-to-twisted ratio. Its product with the reference
phase is \((-1)^{rj}\), a character on degree.

Only the \(d\)-family for even \(p\) needs further work.
Use the exterior long factors
\[
      D^0_\lambda=\frac{Z_\lambda^{-1}}{\Gamma(1+a)},
                           \qquad a=-x_\lambda/2 .
\]
They are units and their product on opposite roots is
\(-2\sin(\pi a)/(\pi h_\lambda)\). Divide by its square
root to impose reciprocity. The latter is chosen with
the same value at equal constant terms. It is invariant
under simultaneous negation of \(a,h_\lambda\), and on
an arrow under \((a,h_\lambda)\mapsto(a-r,-h_\lambda)\)
since \(r\) is odd. This does not change the ratios. The
omitted \(h_\lambda^{\nu(\eta)}\) gives a sign
\((-1)^{\nu(\eta)}\) per exterior long crossing. By
Section~\ref{sec:oddB} the raw lift sign there is
\((-1)^{1-\nu(\eta)}\). There are exactly \(j\)
intermediate long walls for a short arrow of mode \(j\).
Thus this contribution is \((-1)^j\), again a degree
character. The short primitive multipliers and lift signs
agree by the two-color calculation of
Theorem~\ref{thm:Beven}. The reciprocal factors are
covariant, so the inversion product and vertex sum of
Section~\ref{sec:twistD} remove them simultaneously.

In the remaining phase one must keep the monomial sign
on the twisted side. Fix a vertex \(v_*\) in the part and
write
\[
       v_*-v=m_0(v)d+m_1(v)(\delta-d).
\]
The arrow from \(v\) to \(w\) has exponents
\(n_0=r(\epsilon+j),\ n_1=rj\), with \(n_0n_1\) even.
For the twisted monomials \(U,W\) in that order use the
relative degree-zero basis \(W^{-m_1(v)}U^{-m_0(v)}\)
tensored with the highest vector. Multiplying the lower
basis monomial on the right by \(U^{n_0}W^{n_1}\)
gives the upper one with sign
\((-1)^{m_0(v)n_1}\), since \(UW=-WU\). This is the
evaluation of Proposition~\ref{prop:anilattice}.
The untwisted calculation is commutative. Putting
\(a_*=(v_*,d)\), we have
\[
     \epsilon r=-2(v,d)-2\epsilon jp\equiv-2(v,d)\pmod4,
         \qquad m_0(v)=(v,d)-a_*+m_1(v).
\]
The reference phase times the evaluation sign is therefore
\[
    \mathrm i^{\,\epsilon rb}(-1)^{m_0(v)n_1}
        =\mathrm i^{-2a_*b}(-1)^{b m_1(v)}
        =\frac{\mathrm i^{-2a_*(m_1(w)\bmod2)}}
               {\mathrm i^{-2a_*(m_1(v)\bmod2)}} .
\]
The last equality uses \(2a_*\) odd. This exhibits the
required vertex units also when both parities of the
short mode occur. All local tests are proved.
\end{proof}

\begin{cor}\label{cor:fullB}
For untwisted affinizations of \(\osp(2m+1|2n)\)
with the loop order, \eqref{eq:gk} holds at every
nonzero shifted level.
\end{cor}
\begin{proof}
An irrational shifted level gives a finite integral
system by the rational-dependence argument of
Corollary~\ref{cor:scopeD}. Here start with rational
pairings, allowing halves. Take a rational level in
lowest terms. For an even denominator apply
Theorem~\ref{thm:Beven}. For an odd denominator use
the proof of Corollary~\ref{cor:oddlarge}, applying
Theorem~\ref{thm:smallB} to each remaining tied pair.
\end{proof}

\begin{example}\label{ex:shortB}
Take \(\widehat{\osp}(9|4)\) in the order
\(e_1,e_2,e_3,e_4,d_1,d_2\), with all finite shifted
coordinates zero. At \(K=1/3\), the direction
\(-d_1+3\delta\) has shifted coroot value \(-2\),
so it is not a step. The indivisible long root
\(-2d_1+3\delta\) has value \(-1\). With the opposite
level \(K=-1/3\) the latter is active, and the short
direction still fails its odd test. At either sign,
the short \(d\)-directions belong to the integral system
by the isotropic rule. In both cases
\[
 [X^{u+k\delta}]F_{\pm1/3}
   =\begin{cases}
      [X^{u+(k/3)\delta'}]F_{\pm1},&3\mid k,\\
      0,&3\nmid k .
     \end{cases}
\]
This includes all higher periods. For an active short
odd arrow take all shifted coordinates \(-1/2\) at
\(K=1/3\). Now \(d_2\) is simple of multiplicity one,
\(f_{d_2}^2\ne0\) in the enveloping algebra, and
\([X^{d_2}]F=-1\). The coefficient follows from the
simple string, or by removing its radical. The period
comparison still applies.
\end{example}

\section{The second-order matrix twist with an unpaired letter}
\label{sec:twistedAshort}

Let \(m,n\ge1\). For \(A(2m|2n-1)^{(2)}\) the
indivisible real roots are
\begin{equation}\label{eq:twshortroots}
 \pm X\pm Y+j\delta\ (X\ne Y),\qquad
 \pm e_i+j\delta,\qquad\pm d_i+j\delta,\qquad
 \pm2e_i+(2j+1)\delta .
\end{equation}
Indeed one adjoins a single orthogonal vector at horizontal
weight zero to the model of \eqref{eq:secondtwist}. Its
matrix units with a nonzero letter give the two short rows
at both parities. The \(d\)-axis roots are odd, with doubles
at the even modes of the long \(d\)-projection.

\begin{theorem}\label{thm:twAshort}
Let \(K=p/q\ne0\) in lowest terms with \(q>0\) odd.
For uniform integral or uniform half-integral coordinates,
the comparison between these two twisted systems is
\[
                   F_{p/q}(V;z)=F_p(V;z^q).
\]
If all coordinates lie in one class fixed by negation
modulo \(q^{-1}\Z\), there is a mixed tie and \(m+n\ge3\),
then \eqref{eq:gk} holds. For \(m=n=1\) the same conclusion
holds with a mixed tie and an initially integral long
\(e\)-root.
\end{theorem}
\begin{proof}
All possible steps in the uniform problem have modes
divisible by \(q\), by the tests of Section~\ref{sec:oddB}.
Oddness of \(q\) preserves the mode parities, including
the distinction between doubles and indivisible long
directions. With a tie the same argument as for
Theorem~\ref{thm:oddB} gives all mixed strings under
the stated rank hypothesis. In the last case the short
\(e\)-reflections move the mixed mode by even multiples
of \(q\) and change the sign. Reflection in the initial
long direction changes the parity of the rescaled mode
as well. In either case the initial short \(e\)-roots and
isotropic closure give all remaining roots in
\eqref{eq:twshortroots} at the matched modes and the
required doubles.

At an integral exposure of a mixed slide the three factors
are exactly those of Section~\ref{sec:oddB}. At a half-integral
exposure there are again two factors, from the other mixed
direction and now from the long \(e\)-direction. Both
arguments agree with the same orientation. The remaining
slides and projections are unchanged. Apply the finite
intersection proof there with the correction
\((-1)^{hrj}\) on the long \(e\)-arrows, \(h=(q-1)/2\).
In fact that proof uses the existence of the two short
directions at integer points, the even pairing with long
roots and the value of the sign character on \(2X\),
independently of which species bears the long direction
at a half-integral point. Root vectors on both sides
can be chosen with the same finite matrices by the parity
of \(q\).

At a parallel intersection use the twisted Levi comparison
of Section~\ref{sec:twistedperiod}. All active coroots
here occur in the fixed derived subalgebra. A two-letter
line is treated there. The active traceless part for a
symplectic axis is \(\sll(1|2)\) twisted by the negative
adjoint of the defining form. The two simple roots are
odd, \(d,\delta-d\), and the proof of
Section~\ref{sec:twistedD} applies. To see that its lift
normalizations are available, the two copies of the
two-dimensional odd representation of the even
\(\sll_2\) are the two off-diagonal blocks. The involution
exchanges them, so each eigenline of weight \(-d\)
has a vector
\(c E_{-,0}+c' E_{0,+}\), \(cc'\ne0\), whose square is
\(cc'E_{-,+}\). Rescale each so the squares agree and
use the same raising operator on both copies. This gives
the two strings and their identical even triples used
there. All remaining scalar currents are perfect
spectators.

It remains to compare the orthogonal axis. Its traceless
part is twisted \(\sll_3\) of type \(A_2^{(2)}\), with
one short even and one long even simple root. Use a form
pairing \(+,-\) by one and giving the zero letter square
\(-1\). Take the two short vectors at degree \(k\) to be
\[
       X_k=\sqrt2(E_{+,0}+(-1)^k E_{0,-}),\qquad
       Y_k=\sqrt2(E_{0,+}+(-1)^k E_{-,0}),
\]
and the long ones \(E_{+,-},E_{-,+}\) at odd degrees.
These are eigenvectors of the negative adjoint. Opposite
short vectors give the coroot \(2(E_{+,+}-E_{-,-})\)
horizontally, and opposite long vectors give half this
coroot. Use the monic comparison of Section~\ref{sec:ani}
with these vectors. The two simple monomials commute.

For an arrow \(r\beta\), write its horizontal part as
\(\pm rLe\), \(L=1,2\), and let \(J\) denote the mode
of \(\beta\) on the side under consideration. At an
intermediate parallel wall the primitive calculation
gives \(\Gamma(1+a)/\Gamma(1+b)\), with \(a,b\) the
shifted coroot labels on that wall. We compute the
remaining lift signs. The lift at the short root of
mode \(k\) exchanges \(+,-\) with multiplier \((-1)^k\)
on each and negates the zero vector, suppressing powers
of the loop parameter. This follows by multiplying the
three exponentials on the defining space. It sends its
own negative vector to minus the opposite and exchanges
the long vectors without sign. The short exponent has
parity \(rL\), unchanged by the increment \(b-a=-2rL\).
The lift sign is therefore \((-1)^{rL}\).

At a long crossing of horizontal sign \(t=\pm1\), write
the current two simple roots as
\[
        \gamma=2te+(1-2k)\delta,\qquad
        \eta=-te+k\delta .
\]
Indeed \(\gamma+2\eta=\delta\) and the arrow and the crossing
have the same horizontal sign. In \(r\beta\)
the exponents of the two roots are
\[
               B=r(J+Lk),\qquad A=2B-rL ,
\]
respectively. The formal step changes \(B\) by
\(b-a=-rL\). The lift sends the long negative to minus
the opposite. On the other simple negative, of short
mode parity \(k\), its sign is
\((-1)^{k+\mathbf1_{t=-1}}\). In fact for \(t=1\)
the lift on the plane sends \(+\) to \(-\) with
coefficient \(-1\) and \(-\) to \(+\) with coefficient
one. It conjugates \(X_k\) to \((-1)^kY_{k+1}\)
in the suppressed-mode notation. Its inverse for
\(t=-1\) conjugates \(Y_k\) to \((-1)^{k+1}X_{k+1}\).
The exponent of the total sign is consequently
\[
 B-rL+A(k+\mathbf1_{t=-1})
          \equiv r(J+L+L\mathbf1_{t=-1})\pmod2 .
\]
This is independent of the intervening mode and unchanged
when \(J=j\) is replaced by \(qj\).

For a short arrow at primed mode \(j\ge0\) there are
\((q-1)j\) extra crossings of each kind, so all these
signs agree. For a long arrow, \(j\) is odd and there
are \(hj\) extra crossings of each kind, by counting
the integer and strict half-integer positions up to
\(qj/2\) and \(j/2\). The short lift gives sign one.
The long lifts give \((-1)^{hrj}\), exactly canceling
the finite reference sign.

Finally impose reciprocity on the parallel factors
\(D^0_\gamma\) of Section~\ref{sec:oddB}. For short
crossings put \(y=(v,\gamma)\), for long ones put
\(y=(v,\gamma)/2\). In either case the product at opposite
arguments changes sign under \(y\mapsto y+1\), and
\(2y\notin\Z\) at all exterior modes. Since both shifts
are \(-rL\), the factor recovering the initial quotient
from the reciprocal one is
\(S(y_v)/S(y_w)=\mathrm i^{-rL\sigma(y_v)}\).
For a short arrow the
short exterior residues pair by \(k\mapsto q-k\)
modulo \(q\), and the odd long exterior residues by
\(k\mapsto2q-k\) modulo \(2q\), since \(2(v,e)\) is
integral at the base point. The corrections cancel.
For a long arrow each correction is \((-1)^r\)
and there are \(2hj\) of them altogether. Thus no
correction survives. The inversion product now gives
the simultaneous units as before, proving the uniform
comparison.

Reindex by the integral grading shifts of
Corollary~\ref{cor:oddBclass}. The form after the shift
is the one in Section~\ref{sec:twistedperiod}, with the
zero letter unchanged. Odd localization is used on the
external multipliable walls. The uniform comparison
therefore proves the remaining assertions.
\end{proof}

\section{Odd periods for the fourth-order twist}
\label{sec:twistedfour}

Consider \(A(2m-2|2n)^{(4)}\), with the fourth-order
automorphism in Section~\ref{sec:twists}. Assume both
species occur and retain the rank conventions there.
The indivisible real directions are
\[
       \pm X\pm Y+2k\delta\quad(X\ne Y),\qquad
       \pm X+j\delta .
\]
A short direction has parity \(j\) for an orthogonal
letter and \(j+1\) for a symplectic letter. Each odd
short root has a double and these are all the long roots.
Indeed the short directions of even mode use the unpaired
even line and the ones of odd mode use the unpaired odd
line. The nonzero squares are the opposite matrix units
at twice the short mode. The odd imaginary roots are
retained throughout the Levi calculation.

\begin{theorem}\label{thm:twfour}
Let \(2K=p/q\ne0\) in lowest terms, \(q>0\) odd. For uniform integral or uniform
half-integral coordinates the fourth-order comparison is
\[
                 F_{p/(2q)}(V;z)=F_{p/2}(V;z^q).
\]
If all coordinates belong to one class fixed by negation
modulo \(q^{-1}\Z\) and there is a mixed tie,
\eqref{eq:gk} holds.
\end{theorem}

\begin{proof}
In the uniform problem every two-letter step requires
mode divisible by \(2q\), while a short step requires
mode divisible by \(q\). At those modes the tests, including
the parity of the multiplicities, agree under rescaling.
With a tie, sign and permute the letters to write the
mixed root as \(e-d+2kq\delta\). Reflections in the
initial even directions \(e,e+2q\delta\) translate its
index \(k\) by two. Reflecting in \(d+q\delta\), then in
\(e\), then negating gives the index \(-k-1\), of the
other parity. Thus all indices occur. The reflection in
\(e\), negation and same-species permutations give all
the signed mixed strings. From the initial even short
directions and the mixed strings the isotropic rule gives
all odd short directions at matched modes, and their
doubles complete the integral system.

At finite intersections the spacing and parity of the
positions are as in Section~\ref{sec:twistedD}. At a
mixed slide through the two axes one short direction is
even and the other is odd. The calculation of
Section~\ref{sec:oddB} is symmetric in their arguments
on that wall. No other mixed slide changes. For an odd
short direction of either square, put
\[
           a=(v,\gamma)/\gamma^2-1/2
\]
in the localization calculation. This is exactly the
unshifted label of the even triple of its double.
Use the same \(R_\gamma(x)=\Gamma(x)/\Gamma(2x)\),
\(x=(v,\gamma)\), in both cases. The backtrack formula
is unchanged. Reflections preserve root types, including
the distinction between even and odd short directions.
The exposure counts of Section~\ref{sec:twistedD} apply.
For \(q\equiv1\bmod4\) use identical matrix root vectors
at matched modes. For \(q\equiv3\bmod4\) let \(P\) act
by \(\mathrm i\) on the unpaired odd line and by one
elsewhere. Conjugation by \(P\) carries the eigenspace
at \(j\) to that at \(qj\). Indeed the even-indexed
spaces have no entries joining this line to another
line, and on the odd-indexed spaces the two opposite
blocks through it have their relative sign reversed.
Equivalently the form on this single line has changed
sign, composing the twist with its square. The trace
form and brackets are preserved. Use this one conjugation
for every finite exposure. The correction it induces
on the terminal axial generators is included below.
This proves the finite tests.

For a parallel prime use the equivariant Levi argument
of Section~\ref{sec:twistedperiod}. The active coroots
are in the derived algebra at mode zero. The two-letter
lines use ordinary rank one with spacing two and the
unpaired \(1|1\) factor has perfect form as shown in
Section~\ref{sec:twists}. On an axis the active
traceless algebra is the fourth-order twist on the
paired plane and the two unpaired lines. It has the
two simple directions \(X,\delta-X\), one odd and
one even, with Cartan integers \(-2\) in both off-diagonal
positions. In the symplectic case this is the rank-one
horizontal instance \(A(0|2)^{(4)}\). The other
presentation is obtained by interchanging the two
simple directions as detailed below. Section~\ref{sec:ani}
applies and the two ordered monomials commute. In
particular the full anisotropic comparison on this
axis includes its odd imaginary generators.

We give the lift calculation. First take an orthogonal
letter \(e\), even basis vectors \(+,0,-\), odd vector
\(*\), and form entries \(J_{+,-}=J_{-,+}=1\),
\(J_{00}=-1,\ J_{**}=1\). Use the supertranspose with
minus sign on the transpose of the upper right block.
At mode \(l\), use the following vectors of weights
\(e,-e\), respectively, suppressing the loop variable:
\[
\begin{array}{c|cc}
 &P_l&Q_l\\ \hline
 l\text{ even}&
 \sqrt2(E_{+,0}+\mathrm i^l E_{0,-})&
 \sqrt2(E_{0,+}+\mathrm i^l E_{-,0})\\
 l\text{ odd}&
 E_{+,*}-\mathrm i^l E_{*,-}&
 E_{*,+}+\mathrm i^l E_{-,*}.
\end{array}
\]
Each is an eigenvector of the twist of eigenvalue
\(\mathrm i^l\). The horizontal brackets
\([P_l,Q_{-l}]\) are \(2H,H\) in the two rows,
where \(H=E_{+,+}-E_{-,-}\). For odd \(l\) the
even triple on the positive orientation uses
\(-P_l^2=\mathrm i^l E_{+,-}\) and
\(Q_{-l}^2=-\mathrm i^l E_{-,+}\). The opposite
orientation uses \(-Q_l^2,P_{-l}^2\).

Consider an arrow with horizontal part \(rt e\), mode
\(rJ\), where \(t=\pm1\), \(J\ge0\). The intervening
parallel walls have positive directions
\(\gamma=te+l\delta\), \(0\le l<J\), with zero
included only if \(t=1\). The other current simple
direction is \(\eta=-te+(1-l)\delta\). The exponents
of the arrow on \(\gamma,\eta\) are
\[
                  A=r(J-l+1),\qquad B=r(J-l).
\]
Besides the primitive multiplier of
Section~\ref{sec:oddB}, the formal step adds \(-2r\)
to \(A\), for both kinds of crossings. For the even
crossing this is the coroot difference, and for the
odd crossing it is twice the even-triple label difference
in \eqref{eq:oddword}. There is no commutation sign
since one simple direction is even.

The lift multipliers on the two negative simple vectors
in this order are
\[
\begin{array}{c|cc}
 &\gamma&\eta\\\hline
 l\text{ even}&-1&\mathrm i t\\
 l\text{ odd}&t&-\mathrm i .
\end{array}
\]
In fact the even lift exchanges the two outer vectors
by the multiplier \(\mathrm i^l\), negates \(0\) and
fixes \(*\). The odd crossing uses the even triple
above, whose lift exchanges the two outer vectors by
\(t\mathrm i^l\) and fixes the other two. The negative
simple vector for \(\eta\) is \(P_{l-1}\) if \(t=1\)
and \(Q_{l-1}\) if \(t=-1\). Conjugating by the indicated
matrices gives the opposite horizontal vector at index
\(-l-1\) with the displayed multiplier. For example,
at an odd crossing with \(t=1\), the coefficient on
\(E_{0,+}\) becomes
\(-\sqrt2\,\mathrm i^{l-1}\mathrm i^l=-\sqrt2\,\mathrm i\).
The vector for \(\gamma\) similarly goes to the opposite
at mode \(l\). These calculations give both columns.

Including the parity correction for an odd crossing,
the phase for each \(l\) is therefore
\[
 C(l,J)=
 \begin{cases}
 (-1)^{r(1-J)}(\mathrm i t)^{r(J-l)},&l\text{ even},\\
 (-1)^{rJ}t^{rJ}(-\mathrm i)^{r(J-l)},&l\text{ odd}.
 \end{cases}
\]
The product on any four consecutive indices is
\((-1)^r\). Indeed the two even indices give
\((-1)^{r(J+1)}\) and the odd ones give \((-1)^{rJ}\).
The formula is periodic in \(J\) modulo four.

For a symplectic axis regrade by \(d\mapsto\delta-e\)
and \(\delta\mapsto\delta\). To check this presentation,
add degree \(g(H_0)\) on a vector of weight \(g\),
where \(d(H_0)=1\), then reverse the defining parity
and interchange the names of the opposite vectors.
The new form matrix, before parity reversal, is
\(J\exp(-\pi\mathrm i H_0/2)\). Its entries multiply
the two columns of the paired plane by \(-\mathrm i\)
and \(\mathrm i\), changing the skew plane into a
symmetric one. The unpaired lines exchange their
roles under parity reversal. Absorb the supertranspose
sign as in Section~\ref{sec:twistedperiod} and rescale
basis vectors to the form just used. This identifies the
positive simple roots \(d,\delta-d\) with
\(\delta-e,e\), so no wall is crossed in changing
notation. The overall change of sign of the form
does not change the coroot labels.

For an arrow with horizontal part \(r\epsilon X\) and
primed mode \(rj\), put \(s=X^2=\pm1\) and \(t=s\epsilon\).
In the orthogonal presentation the two indices to compare are
\[
        J=j+\mathbf1_{s=-1}\epsilon,\qquad
        J'=qj+\mathbf1_{s=-1}\epsilon .
\]
Let \(P_t(J)\) be the exponent of \(\mathrm i\) in the
product of \(C(l,J)\) at \(r=1\), with \(l\) ranging
from \(\mathbf1_{t=-1}\) through \(J-1\). The four-index
identity above gives \(P_t(J+4)=P_t(J)+2\bmod4\)
for admissible \(J\). Direct multiplication starts it at
\[
 \begin{array}{c|ccccc}
 J&0&1&2&3&4\\\hline
 P_+(J)&0&1&3&0&2\\
 P_-(J)&\text{--}&0&3&1&0
 \end{array}
\]
since a negative horizontal letter cannot have mode zero.
The monic coefficient at the start uses inverse forward
transport. Thus for \(q=q_0+4h\), \(q_0=1,3\), the exponent
per copy from the lifts is
\[
 P_t(J)-P_t(J')\equiv
       -2hj+\mathbf1_{q_0=3}\,t j\pmod4 .
\]
For \(q_0=3\) this follows by substituting each of the four
residues of \(j\) in the table, with \(J'=J+2j\) before
the \(4hj\) increment.

Put \(b=j\bmod2\), with residues zero or one. The terminal
factor for \(q_0=3\) has exponent \(tb\) per copy.
On the orthogonal axis at odd \(j\), conjugation by \(P\)
sends the negative short vector \(Q_{-j}\) to
\(\mathrm i Q_{-qj}\), and \(P_{-j}\) to
\(-\mathrm i P_{-qj}\). On the regraded symplectic axis
the old unpaired odd line becomes the line labelled \(0\).
For odd \(j\) the index \(J\) is even, and conjugation on
that line gives the same two factors on \(Q_{-J},P_{-J}\)
at index \(-J'\). At even \(j\) the affected line is
absent from the axial matrix. This verifies the terminal
factor with the sign \(t\) of the regraded letter.
We return to the original degrees for the reciprocal units.

Set \(x=(v,\gamma)\). For an odd exterior crossing
\(D^0_\gamma=R_\gamma(x)/\Gamma(1+a)\) has product
\(4\cos^2(\pi x)/\pi\) at opposite arguments for
either square, by the reflection formula. Thus the
period-one choice in Section~\ref{sec:oddB} works.
For an even short crossing use \(y=x\) in the
square-root rule of that section. The product is even
and changes sign on translation by one, also for
\(\gamma^2=-1\). The argument difference is
\(-r\gamma^2\). In the first packet of exterior indices
\(1\le k<q\) the even short roots use one fixed parity
of \(k\). Their arguments
\[
                   \pm(v,X)+kp/(2q)\pmod{\Z}
\]
contain no opposite pair. Indeed opposite arguments
require \(q\mid k+k'\), whereas two positive indices
of this same parity below \(q\) cannot sum to \(q\).
The two choices of horizontal sign give the same
residues at the base point. Give this packet
\(\sigma=1\) and the following packet \(\sigma=-1\),
as required by pairing \(k\) with \(2q-k\). The pattern
repeats every \(2q\). There are \((q-1)/2\) even short
directions per packet. Since \(y_w-y_v=-rs\),
the factor \(S(y_v)/S(y_w)\) has exponent \(-rs\) in
the first packet and \(rs\) in the next. The unpaired
packet therefore contributes \(-rsb(q-1)/2\).
Including both previous factors,
the exponent per copy is
\[
 -2hj+\mathbf1_{q_0=3}t(j+b)-sb(q-1)/2
   \equiv\begin{cases}0&q_0=1,\\ sj&q_0=3\end{cases}
                                                  \pmod4 .
\]
Here \(j+b\) is even and \(j-b\) is even.
In both cases the phase is a vertex character on degree.

For example, in \(A(2|2)^{(4)}\) at \(2K=1/3\) with zero
horizontal shifted coordinates, \(\beta=e+3\delta\) is an
odd short arrow with \(r=j=1\). In comparing the scalar
with \(J\), cancel the nonparallel factors and the factor
at \(k=1\), unchanged by the one-periodic square root. The even
crossing \(\gamma=e+2\delta\) has \(y_v=1/3\),
\(y_w=-2/3\) and \(\sigma=1\). Its initial quotient is
\[
 \frac{\Gamma(-2/3)\Gamma(-1/3)}
      {\Gamma(1/3)\Gamma(5/3)}=\frac{27}{4},
 \qquad
 \frac{D(y_v)}{D(y_w)}=\frac{27\mathrm i}{4}.
\]
The lift and terminal exponent is
\(P_+(1)-P_+(3)+1=2\). Thus the scalar after cancellation
is \(-27/4\), which is \(\mathrm i\) times the reciprocal
quotient, as predicted by \(sj=1\).

The inversion product applies since
a short reflection shifts two-letter modes by even
multiples of \(q\) and preserves mode parity on axes.
This completes the parallel tests and proves the
uniform assertion by descent.

For the last assertion use the same \(2\lambda_X\)
grading shifts and short-wall changes as in
Section~\ref{sec:twistedD}. In the fourth-order
twist the corresponding multiplier on the form is
\((-1)^{\lambda_X}\) on both opposite vectors, so
the symmetry types are preserved. This proves the
comparison after reindexing and hence before it.
\end{proof}

\section{Separation in the twisted families without mixed ties}
\label{sec:typTw}

We use the three realizations of Section~\ref{sec:twists}.
Let \(h\) denote the spacing of the two-letter modes, called
\(s\) there. For \(Q=e,d\) let \(\mathfrak a_Q\) be the
model obtained by retaining the opposite pairs of species
\(Q\) and \emph{all} unpaired lines, with the same twist.
Use the restricted shifted form, positive real roots and
horizontal shifted coordinates, and write \(F_Q\) for the
resulting normalized character. Use \(F_Q=1\) for an empty
list. The two models can share unpaired lines. We make no
assertion that they commute as subalgebras of the ambient
model.

\begin{theorem}\label{thm:typTw}
In each of the three twisted families of
Section~\ref{sec:twists}, suppose \(K\ne0\) and
\[
       (v,\pm e_i\pm d_j+hk\delta)\ne0
                \qquad\text{for all signs and }i,j,k .
\]
Then \(F_{\rm amb}=F_eF_d\) with a common degree variable,
and the comparison \eqref{eq:gk} holds.
\end{theorem}

\begin{proof}
Here is the list of the axis directions. Each short column
records the parity of \(X+j\delta\) modulo two, for all
\(j\in\Z\), and a dash means there is no such root. The
last column gives the long roots which are indivisible.
\[
\begin{array}{c|c|cc|l}
 &h&e&d&\text{indivisible long}\\ \hline
 D(m|n)^{(2)}&2&0&1&\text{none}\\
 A(2m-1|2n-1)^{(2)}&1&-&-&
   \pm2e_i+(2j+1)\delta,\ \pm2d_i+2j\delta\\
 A(2m|2n-1)^{(2)}&1&0&1&\pm2e_i+(2j+1)\delta\\
 A(2m-2|2n)^{(4)}&2&j&j+1&\text{none}
\end{array}
\]
Each odd short root has its double, and these complete
the root list together with the two-letter roots. In the
first row the two zero-weight orthogonal lines give the
two mode parities. In either second-order matrix case
the doubled projections follow from the eigenvalues
on opposite matrix units in \eqref{eq:secondtwist}.
An unpaired orthogonal line gives both eigenspaces for
a short weight by joining it to a pair. In the last row
the even modes arise from that same construction at
half the index, whereas the odd modes join the extra
odd line and reverse the parity of a short weight.
The odd short root vectors have nonzero square. In the
matrix cases each has two nonzero entries through the
unpaired line, with product a nonzero opposite matrix
unit. The first row uses the same calculation through
an orthogonal unit vector.

Both factors have no isotropic real roots. To check their
presentations, the first row gives the ordinary orthogonal
twist and \(D(1|n)^{(2)}\). For four orthogonal dimensions
the twist interchanges the two simple summands and the
loop is ordinary rank one, by taking \(X\) and
\((-1)^j\sigma X\) on the two summands at mode \(j\).
The second row gives pure matrix twists, using the
rank-one reindexing of Section~\ref{sec:twistedperiod}
on a two-dimensional space. The third gives the
ordinary odd-dimensional matrix twist and
\(A(0|2n-1)^{(2)}\). For the fourth, the \(d\)-factor
is \(A(0|2n)^{(4)}\). On the \(e\)-factor shift degrees
by \(g(H)\) on weight \(g\), where \(e_i(H)=1\) on
all positive letters and \(H\) vanishes on both unpaired
lines. Use the central and derivation corrections for the
change of degrees in Section~\ref{sec:twistedperiod}.
The new form matrix is \(J\exp(-\pi\mathrm i H/2)\),
since the new twist multiplies the eigenvalue by
\(\exp(\pi\mathrm i g(H)/2)\). The matrix is now skew
on each paired plane and unchanged on the two lines.
Reversing the parity of the defining space, with the
supertranspose convention of that section, therefore gives
\(A(0|2m-2)^{(4)}\). Here the order and the form are
transported with the algebra. In particular we need no
preservation of the initial positive set under the
degree shift. The pure superalgebra cases use
\cite[(3.2)]{GK}. The scalar removals, including the
empty list with two unpaired lines, are those of
Section~\ref{sec:twists}.

In every row an internal reflection permutes the signed
letters of its species up to multiples of \(h\delta\).
For a short direction the multiple of \(\delta\) is
twice its mode, and indivisible long axes occur only at
\(h=1\). Hence the mixed roots are permuted, and no
mixed step can arise. Internal roots have exactly the
tests of their respective factors. Their union is closed
under the required operations since the internal roots
are nonisotropic and reflections preserve the two lists.
The product and degree argument of Theorem~\ref{thm:splitD}
applies, including recovery of the two individual degrees
from the two horizontal displacements. We verify the local
comparisons of Proposition~\ref{prop:flagtest}.

\smallskip\noindent
\emph{Choice of the mixed units.}
In \eqref{eq:typDsigns} take the two sets of signed values
extended by \(hK\Z\) and use the period \(hK\). They are
disjoint by hypothesis. For \(\gamma=A+B+hk\delta\)
use \eqref{eq:typDunit} with index \(k\) and the actual
pairing \(x_\gamma=(z+\theta,\gamma)\). Multiply the
transport ratio by \((-1)^{p(w-v)p(\gamma)}\), as in
Theorem~\ref{thm:typB}. Parity is well defined on the
displacements, with \(p(e_i)=0,\ p(d_j)=1\) and with
\(p(\delta)=1\) in the fourth row, zero elsewhere.
Use the same simple generators and actual changes of
Borel for internal crossings on both sides. The
multipliable calculation of Section~\ref{sec:oddB}
uses the local triple, rescaling the form to make its
short square \(-1\) when necessary. Identical internal
return scalars cancel in the relative comparison.

The return, gallery and slide calculations of
Theorems~\ref{thm:typD} and \ref{thm:typB} apply here.
In detail, the covariance \eqref{eq:typDcov} uses shifts
\(h l\delta\) and \(h l'\delta\), so the two changes of
sign in the arguments cancel the change \(k\mapsto
k+l+l'\). The parity multiplier cancels the raw projection
sign. In a slide of an internal arrow the crossed mixed
roots are permuted by the internal reflection. Their
two-element packets have opposite mode changes in units of
\(h\), so their sign factors cancel even for a short
reflection at an odd index with \(h=2\). Orthogonal
mixed roots use neither active letter. Thus simple
powers at any common exposure specify the same relative
identifications on the branches. We modify these by
constant signs next.

\smallskip\noindent
\emph{Incidence of the axes.}
At a finite prime consider the internal directions with
linear form in the prime. Their span projects injectively
to the horizontal space. As in Theorem~\ref{thm:typB},
the only plane requiring an additional check has an axis
of each species and a mixed root in its span. In the
second row of the table the two axes would have different
fractional parts of their positions, and in the third row
an indivisible long axis is at a strict half-integer while
the other axis is integral. Thus a mixed incidence requires
two short axes at modes \(j,l\) with \(j\equiv l\bmod h\).
Indeed either signed sum of the modes must be divisible
by \(h\), and \(h\) divides two. All other faces agree
by simultaneous exposure, since all mixed changes are
invertible. A single direction can again be exposed off
the other walls.

At such an incidence let \(u,w\) be the positive short
directions, the even one first. In the fourth row this
interchanges species at odd modes. The roots in the plane
are
\[
                \pm u,\quad\pm w,\quad\pm2w,\quad
                \pm u\pm w .
\]
The simple roots \(u-w,w\) have the finite
\(\osp(3|2)\) matrix after normalizing the form to make
\(u^2=1\). Indeed their opposite brackets give the Cartan
elements by invariance, their differences are not roots,
and the finite face they generate has the displayed
one-dimensional root spaces. Equivalently one obtains the
brackets using the two paired planes and the common
unpaired line at the specified mode parity. Thus the
calculation \eqref{eq:typBsquare} applies with \(e,d\)
replaced by \(u,w\). A simultaneous change of sign of all
the pairings leaves its ratio unchanged.

For a short axis on species \(Q\) at mode \(j\), define
\[
   D_Q(j)=\mathbf1_{Q\text{ corresponds to }T}
                         +\kappa\,2j/h \pmod 2 .
\]
The factor \(h_\gamma\) of a mixed root on these letters
changes under this reflection by \((-1)^{D_Q(j)}\),
by the signed value rule with period \(hK\). At a mixed
incidence the two exponents sum to one modulo two.
Consequently the opposite square-root arguments in the
four-corner calculation still agree. With
\(\gamma=u-w\) and \(Q\) the species of \(u\), the
ratio of the four \(R_\gamma\)'s in
Theorem~\ref{thm:typB} is now
\[
                 (-1)^{D_Q(j)} x_v/x_{s_uv}.
\]
The raw composite ratio is \(x_{s_uv}/x_v\).
Only the displayed sign remains.

\smallskip\noindent
\emph{Separating the two mode parities.}
Fix a base vertex. Write the displacement from it on
species \(Q\) as \(\sum_i n_i Q_i+n_\delta\delta\)
using its individual degree, and work modulo two.
For \(h=1\) put \(N_{Q,0}=\sum_i n_i\). For \(h=2\) put
\[
           N_{Q,1}=n_\delta,\qquad
           N_{Q,0}=\sum_i n_i-n_\delta .
\]
For each residue \(b\bmod h\) and species \(Q\) whose
short axis at that residue is even and has \(D_Q(b)=1\),
multiply the ambient generator of every such short arrow
by
\[
                   (-1)^{N_{Q',b}(z)}
\]
at its upper vertex \(z\), with \(Q'\) the other species.
Here the table guarantees an odd axis on \(Q'\) at
residue \(b\). The exponent changes by one along this
opposite arrow because its multiplicity is odd.
Two-letter steps do not change it, by the even
coordinate sum and the mode spacing. Indivisible long
steps, possible only for \(h=1\), do not change it
either. At \(h=2\) the formula distinguishes the two
short residues exactly. This restores equality of
composites on every exceptional square. The
two-parameter lattice calculation in
Theorem~\ref{thm:typB} therefore gives the same flag
conditions there, including the cases with missing
vertices or just one active direction.

On every other local component where a modified
arrow occurs, the corresponding exponent is constant.
Indeed a step changing it would be an opposite axis
in the same residue, hence an exceptional square.
For a negative constant sign we give an explicit
vertex change. On signed \(Q\)-values choose a sign
function \(\varphi\) antiperiodic under \(hK\) and
odd under negation for \(b=0\), even for \(b=1\).
For \(b=0\) the values avoid the class of zero since
\(Q\) corresponds to \(T\). For \(b=1\), necessarily
\(h=2\), the condition \(D_Q(1)=1\) means either
\(Q=T,\ \kappa=0\) or \(Q=S,\ \kappa=1\), writing
the sets for the corresponding species. In either
case the class of \(hK/2\) is absent. These are exactly
the compatibility checks at the fixed classes, so the
function exists by extension on opposite pairs. The
vertex sign
\[
                   \prod_i\varphi((z,Q_i))
\]
changes on short reflections exactly at the prescribed
residue, by the shift of twice the mode. It is invariant
under two-letter reflections by cancellation of both
mode and coordinate signs. In the third row the long
axis on \(e\) negates its coordinate with an odd mode
shift, so the two signs again cancel. This proves the
claim about other components, including commuting
axes of opposite mode parities. The vertex changes
may be multiplied if several are required.

\smallskip\noindent
\emph{Parallel primes.}
Use the finite grading before twisting and the flag
argument of Section~\ref{sec:twistedperiod}. Take its
restriction on the active species on the product side.
At a pair direction the charged blocks of equal grading
value yield the same ordinary two-letter Levi on both
sides, with spacing \(h\). At an axis the grading-zero
defining space on both sides is precisely the active
pair together with all unpaired lines. Thus the
\emph{actual} rank-one currents, with their mode
indices, opposite generators and central coefficients,
are identical after restriction of the shifted form.
Indeed the neutral finite algebra and its twist on the
active block are the same. Subtracting half its own
Killing form in \eqref{eq:Wlevel} gives equal forms in
fractional modes, and the index conversion is identical.
The vacuum and finite Weyl corrections vanish on the
active Cartan by the fixed derived algebra, except for
the long symmetric plane of the second row, where the
interchange argument of Section~\ref{sec:twistedperiod}
applies. All other blocks have perfect forms here.
In particular the unused \(1|1\) block on a pair
direction in the fourth row has the oscillator pairing
of Section~\ref{sec:twists}. The inactive product
factor is removed as in Theorem~\ref{thm:splitD}.

Every vanishing determinant factor is internal on the
same active line. The twisted oscillator comparison
therefore applies over the localization on both sides.
Its leading contractions and quotient by negative
nilradical multiples use only the integral charges and
the allowed modes, as verified in
Section~\ref{sec:twistedperiod}. No change of period
on the active line is involved. Consequently all its
internal transports and projected coefficients agree,
also when both simple generators on the line are odd.
The raw projection signs at exterior roots are cancelled
by the parity multiplier. For the remaining mixed units
use \(D_\gamma(z,\theta)\) of Theorem~\ref{thm:typD}
with mode index \(k\) for \(hk\delta\). The active
parallel reflections preserve the passive letter and
the chosen grading. Covariance was checked above and
the compensation of a mode change by the signed
argument uses the same period \(hK\). Thus the finite
inversion product and stabilizer sum of that theorem
give the required vertex units. The extra branch signs
are vertex changes on this component by the preceding
paragraph.

This completes the local tests. Descent gives the
product, and Theorem~\ref{thm:ani} applied to its two
factors proves \eqref{eq:gk}.
\end{proof}

\section{A period criterion for exceptional currents}
\label{sec:excperiod}

The finite-intersection sign admits a sufficient arithmetic
condition independent of a classification of the rank-two
faces. This gives some infinite integral systems in the
exceptional series. We use the root lists of
Proposition~\ref{prop:exclist} with the following conventions.
In \(D(2|1;a)\) suppose the form can be normalized so that
the three squares \(s_i=e_i^2\) are nonzero integers with
sum zero. In \(F(4)\) multiply the form on weights in that
proposition by two, so \(e_i^2=2,\ d^2=-6\).
In \(G(3)\) retain \(e_i^2=2,\ d^2=-2\).
All pairings of roots are now integral.

\begin{theorem}\label{thm:excperiod}
Let \(K=p/q\ne0\) in lowest terms, \(q>0\).
Put \(k_g=(g,g)/2\) for an even horizontal root \(g\).
Use the following hypotheses, with \(v\) the shifted
highest weight.
\begin{enumerate}
\item Each \((v,g)\) for a finite root is an integer.
In type \(G(3)\) suppose also that \(p\) is even.
\item The denominator satisfies
\[
 \begin{array}{c|ccc}
  &D(2|1;a)&F(4)&G(3)\\\hline
  q&1\bmod 2&1\bmod 2&1\bmod 12 .
 \end{array}
\]
\end{enumerate}
Then in the untwisted affinization, with the given finite
order and horizontal highest weight,
\[
                F_{p/q}(V;z)=F_p(V;z^q).
\]
Consequently \eqref{eq:gk} reduces to its integral-level
case at \(p\) with the same horizontal shifted weight.
If in addition there is an isotropic tie and every even
finite \(g\) satisfies
\((v,g),p\in k_g\Z\), the period identity itself is
\eqref{eq:gk}.
\end{theorem}

\begin{proof}
The finite even half-squares, up to sign, belong respectively
to \(\{2|s_i|\}\), \(\{1,2,3\}\), and \(\{1,3,4\}\).
At a mode outside \(q\Z\) the full pairing is nonintegral,
also after root-lattice shifts. In \(G(3)\) a multipliable
axis has square \(-2\), so its initial test requires an
odd integral pairing. The integral-root operations preserve
the multiples of \(q\), and oddness of \(q\) preserves the
distinction between a long root and a double. The step
tests agree on all reached labels under dilation.

The operations on the period subsystem are precisely the
operations on its image. Thus the primed integral systems
correspond, proving the reduction once the period identity
is established. For the stronger conclusion assume the
additional hypotheses in the last sentence.
All even finite roots with their \(q\)-spaced translates
are initial when indivisible. In \(G(3)\) for the \(2d\)
direction this assertion refers to odd multiples of \(q\).
To check generation, first take \(D(2|1;a)\) or \(F(4)\).
The even reflections at mode zero are transitive on the
isotropic roots. In each case an isotropic root has coroot
value \(1\) or \(-1\) on an even root, using an axis
\(2e_i\) or \(e_i\), respectively. Applying the two
reflections at modes zero and \(q\) translates it by
\(\pm q\delta\). For \(G(3)\) the \(G_2\) reflections
permute the six signed short roots transitively. Negation
supplies the opposite sign of \(d\). The pairing of
\(d+e_i\) with \(e_j^\vee\), \(i\ne j\), is \(-1\),
so the same translations work. Subtraction of \(e_i\)
from \(d+e_i\) at the translated modes gives every \(d\)
direction by isotropic closure and then every double.
This proves generation of the full
period system under the additional assumptions. For the
rest of the proof we impose only conditions 1 and 2.

\smallskip\noindent
\emph{Transport and slides.}
Use the normalizations of Section~\ref{sec:oddB}, with
the full pairing \(x=(v,\gamma)\) in each Gamma factor.
All ratios have integral shifts. On \(d\) in \(G(3)\)
the even-triple parameter is now \(-x/2-1/2\), so
the actual Borel change is defined at every exterior
value. The return at a nonisotropic odd direction is
one, and the normalization still has opposite product
\(4\cos(\pi x)\). The projection and gallery proof
uses only the finite simple strings, and goes through
with the same parity correction.

For a nonisotropic arrow the crossed roots in a slide
are permuted by its reflection. For an isotropic arrow
in the first two series the nonorthogonal factors in
the packet pair off, one even and one odd. To see this,
in the three-axis model two nonproportional odd lines
have signs differing in exactly one place after choosing
representatives. Their difference is the corresponding
doubled axis. In the four-axis model fix the \(d\)-sign.
Changing one, two or three other signs gives, respectively,
a difference \(e_i\) up to sign, a signed two-letter
difference, or a sum \(d\) up to sign. Precisely one of
the sum and difference is a root in each case. Conversely
an even root pairing nontrivially with the odd root has
coroot value of absolute value one on it, so reflection
gives its partner. On the wall the arguments of the two
factors agree after orienting along the slide.

For \(G(3)\) take the odd projection \(d+e_1\).
The roots \(e_2,e_3,e_1-e_2,e_1-e_3\) have absolute
coroot pairing one, and \(e_2-e_3\) is orthogonal.
They give the ordinary triangles with \(d\pm e_i\)
for \(i=2,3\). On the remaining plane use the
\(e_1,d\) calculation of Section~\ref{sec:oddB}.
At integral positions the three other factors have
product \(\Gamma(x)^{-1}\Gamma(x)\Gamma(2x)^{-1}
\Gamma(2x)=1\). At strictly half-integral positions
the other isotropic direction and the indivisible long
one have reciprocal factors. Affine modes in each relation
are determined by vanishing at the common exposure.
Only the initial-orientation exponent in (**) remains.

\smallskip\noindent
\emph{Denominators of finite exposures.}
Use a basis of the root lattice. In the three cases take
\[
 (2e_1,2e_2,e_1+e_2+e_3),\quad
 (e_1,e_2,e_3,(d+e_1+e_2+e_3)/2),\quad (e_1,e_2,d)
\]
respectively. For two independent horizontal projections
write \(d_2\) for the greatest common divisor of the
absolute two-row minors. By elementary integral row and
column operations every pair of integral equations on
these rows admits a solution in \(d_2^{-1}\Z\) in the
dual coordinates. The following are all exceptions to
\(d_2=1\), up to signs and permutations.
\[
\begin{array}{c|l|c}
 &\text{two projections}&d_2\\\hline
 F(4)&e_i+e_j,\ e_i-e_j&2\\
 G(3)&e_i,\ e_j-e_k\quad(i,j,k\text{ distinct})&2\\
 G(3)&\text{two independent long }G_2\text{ roots}&3\\
 G(3)&2d,\ \text{any independent root}&2\\
 G(3)&d+e_i,\ d-e_i&2
\end{array}
\]
Here is a direct check. For the three-axis system the
even rows are \((1,0,0),(0,1,0),(-1,-1,2)\).
Choose the last sign of each odd row positive. The rows
are then \((u,v,1)\), \(u,v\in\{0,-1\}\).
Two distinct such rows have a unit minor, as does any
one with either of the first two axes. With the third
axis use \(-1-2u=\pm1\). Pairs of even axes have a
unit minor. In the four-axis system the odd rows are
\((u,v,w,1)\) with the same two choices per coordinate,
and the row for \(d\) is \((-1,-1,-1,2)\). The same
tests work, including a minor on the last column with
a signed two-letter row. For two even roots on the first
three axes only two signed pairs with identical support
can fail the unit-minor test. With \(d\) choose one
unused coordinate. In the last system the planar rows
up to sign are
\((1,0),(0,1),(1,1),(1,-1),(1,2),(2,1)\).
Their determinants give the first two \(G(3)\) entries.
Only the first three planar rows also occur with a
\(d\)-component. Subtracting two rows with last entry
one, or taking minors with the row for \(2d\), gives
the remaining entries.

In type \(D(2|1;a)\) all reference and simultaneous
points may therefore be taken integral in dual coordinates.
In \(F(4)\) the same holds except for two signed pairs
on the same support with incompatible mode parity.
In this exception the two coordinates are strictly
half-integral, and the only roots in their wall plane
are the given commuting directions. Indeed the two
single letters have nonintegral indices and neither
\(d\) nor an odd projection belongs to their span.
Odd dilation preserves this fact. Take the common
exposure and absorb the two slide signs independently
on the lattice spanned by the two roots. This is the
commuting-face argument of Section~\ref{sec:twistD}.
Each sign depends only on the root and is raised to
the displacement multiplicity, by (**).

For \(G(3)\) take the points in the dual lattice divided
by six. This also works for a single direction, where
only the row for \(2d\) is nonprimitive. Thus in all
the connected comparisons and at the individual
references the hypotheses imply, for every root \(g\),
\[
                qg(z)-g(z)\in2\Z .
\]
Thus at \(z,qz\) the incident modes agree by dilation.
In \(G(3)\) this also preserves the choice of short
representative at an integral position and long representative
at a strict half-integer. Take matched generic perturbations
inside the face to avoid unrelated hyperplanes. For each
horizontal direction the number of extra levels between
the two exposures is even, since each endpoint moves by
an even number of integers under scaling. The same statement
for the initially negative crossings follows by splitting
at zero. On the \(d\)-axis count short roots at integer
positions and indivisible long roots at half-integer positions
separately. Each grid has spacing one, so the argument
applies to both. This proves the simultaneous sign condition.

The exposed finite algebras use the same finite root
vectors. Indices add and the opposite bracket actions
agree by \eqref{eq:facecartan}. The shifted terms satisfy
\(qj(K+t)=j(p+qt)\) for level variation \(t\). All extra
crossings at the prime are units. The finite local test
of Proposition~\ref{prop:flagtest} follows.

\smallskip\noindent
\emph{Parallel primes.}
Take the same reference shifted by a sufficiently large
integral multiple of an adapted integral functional
\(\tau\) annihilating the active horizontal root and no
other line. The endpoint count still applies. For the
mixed line use the single-string argument. For the other
lines the finite Levi is rank one with a Cartan complement.
Proposition~\ref{prop:directwak} applies to these basic
classical algebras with their nondegenerate invariant forms. The grading, the
filtration by squared charges and the proof on flags in
Section~\ref{sec:twistD} use no matrix realization. In
particular the Weyl correction vanishes on the finite
derived Levi since the nilradical is its module. On a
neutral current algebra with finite part \(\mathfrak l\),
the actual coefficient form is the restricted shifted
form minus \(\tfrac12\operatorname{Kill}_{\mathfrak l}\)
in ordinary modes, on each side separately.
This gives the same vacuum projection of the singular
maps. Nonparallel exterior factors are units and have
the same covariance as there.

For an ordinary line of half-square \(k\) and crossing
\(\gamma\) write \(x=(v,\gamma)\) and \(a=x/k\).
The opposite product for the parallel factor is
\[
       -k\sin(\pi k a)\sin(\pi a)/\pi^2.
\]
This is even and two-periodic because \(k\) is integral.
At exterior indices \(x\) is nonintegral, so both sine
factors are nonzero. The change in \(a\) is \(2r\).
Hence reciprocal normalization introduces no additional
ratio. Raw lift signs cancel because the number of extra
crossings is \((q-1)j\) at primed mode \(j\).

On the exceptional \(d\)-line of \(G(3)\) use the
\(\osp(1|2)\) calculation with the invariant form
rescaled. For the short and indivisible long crossings
the arguments and opposite products are respectively
\[
\begin{array}{c|c|c}
 & a & D_\gamma D_{-\gamma}\\\hline
 \text{short}&-x/2-1/2 &4\cos(\pi x)\cos(\pi x/2)/\pi\\
 \text{long}&-x/4&4\sin(-4\pi a)\sin(\pi a)/\pi^2 .
\end{array}
\]
Here \(D_\gamma=R_\gamma(x)/\Gamma(1+a)\) before
reciprocal normalization. For a short exterior root
\(2x\notin\Z\) by oddness of \(q\). Both products are
units. With \(y=x/2\) on short crossings and \(y=a\)
on long ones, the products are even in \(y\) and change
sign on translation by one. Use the square-root prescription
of Section~\ref{sec:oddB}.

For a short arrow at primed mode \(j\), the argument
differences in \(y\) have absolute value \(r\) and
constant sign for each type of crossing. The extra short
indices occur in packets \(1,\ldots,q-1\) modulo \(q\).
The residues of \(y\) at \(k,q-k\) add to an integer
since \((v,d)\in\Z\) and \(p\) is even. For extra long
indices take the odd members of \(1,\ldots,2q-1\) other
than \(q\). The residues at \(k,2q-k\) again add to an
integer by the same hypotheses. Each correction cancels
with that at the opposite residue. Each type has
\((q-1)j\) extra crossings, so the raw signs cancel too.
For a long arrow of odd primed mode \(j\), both differences
have absolute value \(2r\). The counts of extra short and
extra indivisible long crossings are each \((q-1)j/2\),
even by hypothesis. Their phases cancel, and the raw
lift signs equal one as the horizontal coefficient is even.
The reciprocal factors are now equivariant under all
parallel integral reflections. For a short reflection the
mode change on its own axis is even, and a long reflection
changes a long mode by an even integer. All shifts are
multiples of \(q\). Thus the inversion product and the
vertex sum of Section~\ref{sec:twistD} give the required
units. This proves the last test of
Proposition~\ref{prop:flagtest} and the theorem.
\end{proof}

\begin{example}
Take all horizontal shifted coordinates zero. In the three
series one can take respectively
\[
 (s_1,s_2,s_3)=(1,1,-2),\quad K=4/9,\qquad
 K=6/17,\qquad K=12/25 .
\]
The indicated periods are \(9,17,25\). More generally
one may take \(q=1+12|p|t\), \(t\ge1\) integral, for any
fixed nonzero \(p\) divisible by all the even half-squares.
\end{example}

\section{Even periods and two classes in the orthosymplectic twist}
\label{sec:twosplit}

The finite sign calculation in Section~\ref{sec:evenB}
also applies to a comparison in which both systems have
two unpaired orthogonal lines. The parallel calculation
changes because there are no indivisible long roots on
either side.

\begin{theorem}\label{thm:twDeven}
In \(D(m+1|n)^{(2)}\) let \(2K=p/q\ne0\) in lowest
terms with \(q>0\) even. If all letters belong to a single
class fixed by negation modulo \(q^{-1}\Z\) and there is a
mixed tie, then \eqref{eq:gk} holds with the same twist
after regrading and \(\delta'\mapsto q\delta\).
\end{theorem}
\begin{proof}
Write \(a_X=b_X+2K\lambda_X\) with \(b_X\in\Z\).
In the class of zero the \(\lambda_X\) are integral.
In the other they are half-integral, by first subtracting
\(K\), since \(p\) is odd. Take \(|\lambda_X|\le q/2\)
with the boundary sign of Corollary~\ref{cor:recut}.
The degree shift is determined by \(X(H)=2\lambda_X\).
It preserves even modes on pairs. On the axes all
shifts have the same parity. When they are odd, also
interchange \(u_0,u_1\) by an orthogonal transformation.
The combined change preserves the twist. Indeed the
unpaired rotation generator still has odd modes and
the new index of a vector through \(u_i\) has the
parity of the new unpaired index. The central and
derivation corrections are those of
Corollary~\ref{cor:recut}. The segment there keeps
the indicated directions positive, since the bounds
are \(q\) on axes and \(2q\) on pairs. In the new
coordinates the short tests require modes \(qj\)
and the two-letter tests modes \(2qj\). All remaining
pairings are nonintegral on pairs and outside
\(\tfrac12\Z\) on short directions. As in
Theorem~\ref{thm:twDodd}, the tie generates the full
period system.

Measure positions in units of \(2\delta'\) and
\(2\delta\) respectively. The pair grid is integral
and the axis grid has spacing one half in both systems.
Use the references of Section~\ref{sec:evenB} with
\(h=q-1\). The short grid now contributes \(2q-2\)
extra positions per unit and \(q-1\) per terminal
half unit. The pair count has the same factor \(q-1\)
as in that section. Hence \eqref{eq:evenpair},
\eqref{eq:evenref} and \eqref{eq:evenvertex} hold with
this \(h\), including the chosen pair correction.
At a connected face of primed index parity \(b\)
identify \(u_b\) there with the ambient \(u_0\).
The finite matrix brackets match. For opposite modes
\eqref{eq:facecartan} identifies their actions since
\(\delta'\mapsto q\delta\) gives \(K'_{z'}=qK_z\). At opposite parities the additional
ambient pairs have indices congruent to \(q\) modulo
\(2q\), so their shifted arguments have fractional
part \(1/2\). Lemma~\ref{lem:shortsquare} gives the
comparison of the commuting directions, also when
one is inactive. This proves the finite tests.

At a parallel prime use the same equivariant flag and
vacuum comparison as for Theorem~\ref{thm:twDodd}.
On two-letter lines the ordinary calculation in units
of two gives the extra raw sign \((-1)^{r(q-1)j}\)
at primed index \(2j\). Its product with the far sign
\((-1)^{r(N-2)j}\), \(N=m+n\), is a vertex character
on this line. Mixed translates reduce to single strings.
Consider a short arrow \(\epsilon X+j\delta'\), and put
\(b=j\bmod2\) in \(\{0,1\}\). By
\eqref{eq:evenfar}, now with \(q\) in place of \(l\),
the finite exponent of \(\mathrm i\) is
\(r(-\epsilon j-qb)\) modulo four.

For an orthogonal axis the ambient arrow uses even mode,
and the terminal factor is \(\mathrm i^{\epsilon rb}\)
by the two \(\mathfrak{so}_4\) identifications in
Section~\ref{sec:evenB}. There are \((q-1)j\) extra
parallel crossings. The first \(q-1\) residues
\(\pm(v,X)+kp/(2q)\), \(0<k<q\), are distinct even
up to sign, since \(p\) is prime to \(2q\). The next
packet consists of their negatives, as in
Theorem~\ref{thm:twDodd}. Choose \(\sigma=-1\) on the
first packet. As \(y_w-y_v=-r\), the exponent from
\(S(y_v)/S(y_w)\) is \(r\) per index there and \(-r\)
in the next packet. The sum is \(r(q-1)b\), so the
total exponent is
\[
 r\big(-\epsilon j-qb+\epsilon b+2(q-1)j+(q-1)b\big)
                    \equiv (1-2q)rj\pmod4 .
\]

For a symplectic axis the ambient mode is even. In the
primed algebra the parity of \(j\) is fixed on the active
part by \(-2\epsilon(v,d_i)-jp\) odd. In each of the two
monomial algebras the evaluation sign is trivial on
this part. In fact for fixed odd mode parity the first
exponent \(r(\epsilon+j)\) is even, and for fixed even
parity the second exponent \(rj\) is even. Choose the
origin in the part. This proves directly that the
ordered monomials multiply with the same signs even
though the period map need not preserve signs on the
whole lattice. By the two-odd-generator calculation of
Section~\ref{sec:twistedD}, every extra crossing gives
\((-1)^r\) if \(\epsilon>0\), and one otherwise, after
the parity correction. There are no long crossings.
The opposite product for a short crossing is a constant
times \(\cos^2(\pi x)\), so its reciprocal normalization
introduces no phase. The exponent is
\[
 r\big(-\epsilon j-qb+2(q-1)j\mathbf1_{\epsilon>0}\big)
                           \equiv (1-q)rj\pmod4 .
\]
Both answers are vertex characters on the degree.
The remaining reciprocal factors have the covariance
of Theorem~\ref{thm:twDodd}, since all axial mode
changes under matched short reflections are multiples
of \(2q\). Use the same inversion product and vertex
sum. This completes the comparison.
\end{proof}

\begin{cor}\label{cor:alltwD}
In the orthosymplectic twist of Section~\ref{sec:twists}
the comparison holds whenever the reduction of
Theorem~\ref{thm:twists} has an allowed residual model,
including the case of two classes fixed by negation.
\end{cor}
\begin{proof}
For irrational \(K\) use the rational-dependence proof
of Corollary~\ref{cor:scopeD}. For rational \(K\) it
remains to separate two fixed lists. Apply the proof
of Theorem~\ref{thm:splitB} with two unpaired lines
in each copy. Exterior roots have two letters with
mode in \(2\Z\) and nonintegral shifted pairing.
In a slide at a short axis the two exterior roots
are exchanged by a reflection changing the mode
by twice the axial index. This preserves the even
spacing and the signed letter in the inactive list.
At axes of opposite index parity no pair occurs,
and at equal parity the two axes use the same
unit vector. Thus Lemma~\ref{lem:shortsquare} applies
at every additional finite intersection. At a parallel
prime the active block uses the same two unit vectors
on the two sides. Its monomial signs, mode parities and
lift factors agree identically, and the exterior
product uses the unchanged signed letter as in
Theorem~\ref{thm:splitD}. This proves separation.
Apply Theorems~\ref{thm:twDodd} and~\ref{thm:twDeven}
to tied classes, and Theorem~\ref{thm:typTw} or
Theorem~\ref{thm:ani} to the others.
\end{proof}

\section{Even denominators in the matrix twist with one unpaired line}
\label{sec:maeven}

The period algebra in the class of zero in this case is
again the orthosymplectic twist. The orthogonal axis of
the ambient algebra is now \(A_2^{(2)}\). Its lift at a
long wall has to be included even when no long wall is
integral.

\begin{theorem}\label{thm:maeven}
In the notation of Theorem~\ref{thm:twAshort}, let
\(K=p/q\ne0\) in lowest terms with \(q=2l\).
Suppose all letters belong to one class fixed by
negation modulo \(q^{-1}\Z\), with a mixed tie.
Then \eqref{eq:gk} holds. In the class of zero the
period algebra is \(D(m+1|n)^{(2)}\) with
\(\delta'\mapsto l\delta\). In the other class the
intermediate period algebra after regrading is
\(\widehat{\osp}(2n|2m)\) with \(\delta'\mapsto q\delta\)
and the transported form.
\end{theorem}
\begin{proof}
Apply the grading change in Section~\ref{sec:evenB}.
On the defining space write \(J\) for the matrix of
the form and \(H\) for the diagonal grading operator
with opposite entries on opposite weights and entry
zero on the unpaired line. After the shift the twist
is the negative adjoint for
\(J\exp(-\pi\mathrm i H)\), as follows by composing
with \(\operatorname{Ad}(\exp(\pi\mathrm i H))\).
For integral shifts each plane retains its symmetry
type. For half-integral shifts all paired planes change
symmetry type, and vectors joining a paired plane to
the unpaired line now occur at half-integer modes.
On the paired subspace the fixed matrices give
\(\osp(2n|2m)\) after parity reversal as in
Section~\ref{sec:twistedperiod}. Equivalently use
the negative adjoint of the new form on the entire
space, of order four in the second case, measuring
indices in half units. For the reindexing of a single
current algebra the Cartan correction uses its actual
central coefficient at the indicated indices. For
comparison between two different algebras at a finite
face, use the full bracket action \eqref{eq:facecartan}.
The segment, its endpoint signs
and the current Cartan correction are exactly those
of Theorem~\ref{thm:Beven}.

For integral shifts the pairs occur in the comparison at
\(qj\), short axes at \(lj\). The odd long orthogonal
indices are exterior. The tie generates the first
period system by the short orthogonal reflections and
the isotropic rule. For half-integral shifts the retained
pair modes and the retained long \(e\) modes are \(qj\).
Indeed the indivisible long \(e\) roots now have even
indices, the long \(d\) roots are doubles at odd indices,
and no short direction is retained. Compare with the
indicated untwisted system and apply
Corollary~\ref{cor:fullD} inside it. This verifies the
step and root data, including the possibility of a
proper integral subsystem in the intermediate algebra.

\smallskip\noindent
\emph{The finite comparisons.}
Use the normalizations of Section~\ref{sec:oddB}, retaining
the transported form even when the names of the species
are exchanged. The mixed slide at a long position uses
the indivisible \(2e\) root and the other isotropic
direction. Their arguments agree. At a short position
there are the three factors of that section. The counts
and reference factors \eqref{eq:evenpair}--\eqref{eq:evenvertex}
apply in both rows. The counts use the grid of the
short positions and the grid of the pairs. A long
crossing has even pairing with the arrow displacement
regardless of its species.

In the second row the retained matrices are fixed on
the paired subspace. In the first row every retained
pair has even index. To match short matrices, put
\(P=\operatorname{diag}(1,\ldots,1,\mathrm i)\) with
the last entry on the unpaired line. At short mode
\(k\) use the conjugate by \(P^{k\bmod2}\) of each
fixed short matrix. Conjugation multiplies the two
blocks through this line by mutually inverse factors
\(\mathrm i,-\mathrm i\), thus switching their relative
sign at odd modes. It fixes all pair and double matrices.
At a connected finite exposure the short indices have
one common parity on each side, so a single conjugation
works on the whole face. For opposite parities in the
primed system the extra pair roots are nonintegral.
Use Lemma~\ref{lem:shortsquare}. If the ambient short
modes have different parities, a simultaneous exposure
may involve odd-indexed pair matrices. In the case of
two distinct axes, independently changing the signs
of the forms on their two planes realizes that face.
More explicitly, on the hyperbolic pair of an axis of
odd index conjugate by the scalar \(\mathrm i\), and
on the other pair by one. On a root joining the two
planes this multiplies its two matrix entries by
opposite fourth roots of unity. On an odd-indexed
axis the result differs from the preceding \(P\)
conjugation by a common minus sign. These fixed scalars
have no effect on the ratio of opposite edges in the
square. This proves the finite tests.

\smallskip\noindent
\emph{Parallel primes in the first row.}
The equivariant Levi argument of
Section~\ref{sec:twistedperiod} applies. The fixed
derived Levi contains the active coroot. The
two-letter and mixed families have the comparisons
of Section~\ref{sec:evenB}. Write a short arrow as
\(r(\epsilon X+j\delta')\), put \(b=j\bmod 2\) and
let \(a=l\bmod2\), with residues in \(\{0,1\}\).
The finite phase in units of \(\mathrm i\), per copy,
is \(-\epsilon j-lb\) by \eqref{eq:evenfar}.

On a symplectic axis both rank-one systems have two
odd generators, with equal squares on equal horizontal
weights after suppressing modes. This holds with
the \(P\)-conjugation because the squares are on the
paired plane. The primed active mode parity is fixed
on the part since \(p\) is odd. Hence the ambient
parity \(lj\bmod2\) is also fixed. The evaluation
signs are trivial in the ordered monomials based at
a vertex of the part, as in Theorem~\ref{thm:twDeven}.
The opposite product on short crossings has its
one-periodic square root. The only additional signs
are those of the \( (l-1)j\) extra short crossings
in the two-odd-generator calculation. The resulting
exponent per copy is
\[
  -\epsilon j-lb+2(l-1)j\mathbf1_{\epsilon>0}
  \equiv
    \begin{cases}
      (1-l)j & l\ \text{even},\\
      -j & l\ \text{odd},\ b=0,\\
      -\epsilon-lj & l\ \text{odd},\ b=1
    \end{cases}
                     \pmod4 .
\]
These give characters on the part. In the last row the
exponent including multiplicity is \(-n_d-ln_\delta\)
for horizontal and primed degree displacements
\((n_d,n_\delta)=(r\epsilon,rj)\). The parity \(b\)
is fixed, so the same linear form applies on every arrow
of that part.

For an orthogonal axis use the vectors \(X_k,Y_k\)
of Section~\ref{sec:twistedAshort}. At odd \(k\)
the two vectors obtained by \(P\)-conjugation are
\(-\mathrm iX_k,\mathrm iY_k\). Thus the ambient terminal
power contributes \(\epsilon ab\) per copy. The inverse
twisted terminal change contributes \(\epsilon b\) by
the orthogonal calculation in Section~\ref{sec:evenB}.
The ordinary and short lifts give a net
\(2(l-1)j\). There are \(lj\) intervening ambient long
crossings. In the long lift of
Section~\ref{sec:twistedAshort} substitute
\(J=lj,\ L=1,\ t=\epsilon\). Their contribution is
\(2lj(lj+1+\mathbf1_{\epsilon<0})\).
For the reciprocal normalization take the sign \(-1\)
on the first packets of the residues
\[
 \begin{array}{ll}
 \pm(v,e)+kp/(2l),&0<k<l,\\
 \pm(v,e)+kp/(4l),&0<k<2l,\ k\text{ odd},
 \end{array}
\]
respectively for short and long crossings. No two
residues in the same packet are opposite. The next
packet consists of the negatives in reverse order.
Both shifts in the square-root variable are \(-r\).
Thus \(S(y_v)/S(y_w)=\mathrm i^r\) per crossing in
each first packet. The short and long packets have sizes \(l-1\)
and \(l\), respectively, giving the exponent
\((l-1)b+lb=(2l-1)b\) per copy. Adding all terms gives
\[
 \begin{aligned}
 &-\epsilon j-lb+\epsilon(a+1)b+2(l-1)j\\
 &\qquad {}+2lj(lj+1+\mathbf1_{\epsilon<0})+(2l-1)b
                         \equiv (3l-3+a)j\pmod4 .
 \end{aligned}
\]
For even \(j\) this follows from \(l+a\) even.
For odd \(j\) substitute the two signs and use
\(l\equiv a\bmod2\). Thus this too is a degree character.

\smallskip\noindent
\emph{Parallel primes in the second row.}
The half grading is a finite-order twist with the same
integral horizontal charge filtration, using the allowed
fractional oscillator indices. On the retained long
line the fixed derived algebra is \(\sll_2\). The
finite vacuum correction vanishes on it, and the
two-letter and mixed comparisons proceed as before.
It remains to compare an arrow of primed mode \(j\)
on \(2\epsilon e\). In the ambient axis model short
walls now have positions in \(\tfrac12+\Z\) and
long walls have integral positions. Choose the long
negative vectors to be the two opposite matrix units,
also on the ordinary primed line. Rescaling the two
basis vectors of the plane to put its skew form in
standard form changes these by reciprocal constants,
giving a horizontal character.

The short and long lift signs in
Section~\ref{sec:twistedAshort} can be computed in
the unshifted \(A_2^{(2)}\) presentation. For clarity,
choose the end of the rank-one alcove carrying the
long root as the origin in the new presentation. In
the old presentation it is a half-integer position.
The positive real roots of this alcove can be put in
the order \(e,\delta-2e\) by translation by an integer
and sign reversal on the letter. Translation changes
long indices by even integers, retaining the formula
for their signs. An odd translation changes the
symmetry matrix on the paired plane by a scalar
minus sign, restored by a scalar on that plane.
This leaves the long matrix units unchanged. In the
old coordinates \(L=2\) and \(J\) is odd. Each short
lift therefore has sign one, and each long lift
sign \((-1)^r\), independently of its orientation.
The ordinary long lift also has sign \((-1)^r\).
The excess long count is \((l-1)j\) and the short
count \(lj\), by following the interval from zero
to \(qj/2\) on the two grids. At a crossed endpoint
of mode zero the long directions match.

For both types of crossing use the rule for translation
by one in Section~\ref{sec:oddB}.
The half-integer short indices have \(2x\notin\Z\)
since \(p\) is odd, and the unmatched even long indices
have \(x\notin\Z\). Thus the opposite classes are
distinct for \(y=x\) and \(y=x/2\), respectively.
Both shifts have absolute value \(2r\), so
\(S(y_v)/S(y_w)=(-1)^r\) at each extra crossing,
independently of the sign choice.
With the finite correction of exponent \(ljr\) for
\((-1)\), the total exponent is
\[
             rj\big((l-1)+(2l-1)+l\big)\equiv0\pmod2 .
\]
In both rows the unmatched roots are invariant under
the integral parallel reflections. On an axis these
reflections change pair modes by multiples of \(q\)
and preserve the long-root parity. On a pair all
mode changes are multiples of \(q\). The reciprocal
inversion products and vertex sums thus apply. This
proves the parallel tests and finishes the descent.
\end{proof}

\begin{example}
At \(K=1/2\) with zero horizontal shifted coordinates
in \(A(4|3)^{(2)}\), all short orthogonal modes are
initial and all short symplectic modes follow by
isotropic closure. The two-letter modes retained
are even. There is no initial long orthogonal root
at odd index. The theorem compares this algebra with
\(D(3|2)^{(2)}\) without changing the null variable.
On the orthogonal axis \(l=a=1\), so the character
multiplying the reciprocal product is \(\mathrm i^{rj}\).

To see the quotient explicitly take \(\beta'=e+\delta'\),
with \(\epsilon=r=j=b=1\). The sole extra parallel crossing
is \(\gamma=2e+\delta\), with half-square \(2\).
Writing \(x_z=(z,\gamma)\) and \(y_z=x_z/2\) gives
\[
 (x_v,x_w)=(1/2,-3/2),\qquad
 (y_v,y_w)=(1/4,-3/4),\qquad \sigma(y_v)=-1 .
\]
Here \(D^0(x)=[\Gamma(x)\Gamma(1+x/2)]^{-1}\). At the
closed point the Gamma recurrence gives
\[
 R_0=\frac{D^0(x_v)}{D^0(x_w)}
     =\frac{\Gamma(-3/2)\Gamma(1/4)}
            {\Gamma(1/2)\Gamma(5/4)}
     =\frac{16}{3}.
\]
The signed translation gives \(S(y_w)/S(y_v)=-\mathrm i\).
Hence the parallel part of the inversion product is
\[
 J_{\parallel}=R_0\frac{S(y_w)}{S(y_v)}
       =-\frac{16\mathrm i}{3},\qquad
 \frac{R_0}{J_{\parallel}}=\mathrm i .
\]
The exposure, two terminal factors and two lift terms
have total exponent \(-2+1+1+0+4=4\).
After canceling the nonparallel factors the scalar is
therefore \(\mathrm i J_{\parallel}=16/3\).
\end{example}

\section{The fourth-order twist at even denominator}
\label{sec:fourEven}

\begin{theorem}\label{thm:fourEven}
In the setting of Theorem~\ref{thm:twfour} let
\(2K=p/q\ne0\) in lowest terms with \(q=2l>0\).
Suppose the coordinates lie in one class fixed by
negation modulo \(q^{-1}\Z\) and there is a mixed tie.
Then \eqref{eq:gk} holds. After regrading, the period
algebra is the orthosymplectic twist with
\(\delta'\mapsto q\delta\), allowing an interchange of
species.
\end{theorem}
\begin{proof}
Choose the shifts \(X(H)=2\lambda_X\) of
Theorem~\ref{thm:twDeven}. For the class of zero they are
even and the argument at the end of
Section~\ref{sec:twistedfour} applies. In the other
class they are all odd. Then
\(J\exp(-\pi\mathrm i H/2)\) interchanges the symmetry
types on every paired plane. The two unpaired lines
retain their form entries. Reverse the parity of the
defining space and exchange the names of these two lines.
Absorb the supertranspose sign into the form and rescale
the basis vectors as in the symplectic-axis calculation
of Section~\ref{sec:twistedfour}. This returns a fourth-order
presentation with the numbers of paired planes interchanged.
The new shifted pairings before the optional overall sign
change are integral. The sign of the pairing changes
together with the form under parity reversal. Regrading
respects the central term, and the movement of the Borel
uses the bounds of Theorem~\ref{thm:twDeven}.

In the resulting uniform problem the two-letter directions
have indices \(2qj\) and the short directions \(qj\).
Every retained short direction is through the unpaired
even line. The even short orthogonal strings, a tie and
the same-species reflections generate the claimed period
system as in Theorem~\ref{thm:twDeven}. At a connected
finite face all retained pairs have index divisible by
four. On short matrices the sign of the second term
relative to its mode-zero value is \((-1)^{lj}\) by
the eigenspace formula. Put \(a=l\bmod2,\ b=j\bmod2\)
in \(\{0,1\}\). Conjugate the fixed matrices by the
operator multiplying the unpaired even basis vector by
\(\mathrm i^{ab}\) and fixing the others. This identifies
the single unit vector used at that face on the primed
side with the indicated ambient matrices. It fixes the
pairs and the doubles. The fixed scalar at each individual
reference is included in this choice.

The grids and the counts are precisely those of
Theorem~\ref{thm:twDeven}, including the finite character
with \(h=q-1\). For two axes at opposite primed parities
the ambient mixed or same-species pair matrices may have
index two modulo four. The independent plane scalars in
the proof of Theorem~\ref{thm:maeven} give the finite
identification with the ambient square, since the relative
sign between the two entries is \((-1)^{lj}\) on each
axis and the product of the signs on a pair. Apply
Lemma~\ref{lem:shortsquare}. On each of these finite
faces the conjugations preserve the pairing of opposite
vectors. Formula~\eqref{eq:facecartan} identifies the
Cartan actions with the degree map just described.

For parallel primes use the equivariant vacuum equivalence
of Section~\ref{sec:twistedfour} on the ambient side
and Section~\ref{sec:twistedD} on the primed side.
Two-letter directions have the same ordinary comparison
as in Theorem~\ref{thm:twDeven}. Mixed strings have a
single active translate. We give the remaining phases
explicitly. For \(r(\epsilon X+j\delta')\), let
\(b=j\bmod2\). All exponents below are exponents of
\(\mathrm i\) per copy, so that the full exponent is
their sum multiplied by \(r\). The finite exposure
contributes \(f=-\epsilon j-qb\) by \eqref{eq:evenfar}.
For the ambient lifts write \(P_t(J)\) as in
Section~\ref{sec:twistedfour}.

On the orthogonal axis the terminal factor contributes
\(\epsilon(a+1)b\). The first term comes from the
conjugation of the short matrices and the second is the
inverse factor of the twisted orthogonal terminal vector.
The ordinary primed lifts give
\(2(j-\mathbf1_{\epsilon<0})\), as the wall of mode
zero is crossed only for a positive horizontal letter.
The ambient inverse lifts give \(-P_\epsilon(qj)\).
On a symplectic axis the regraded horizontal sign is
\(-\epsilon\), the ambient index \(qj+\epsilon\).
The primed lifts including the parity factor give
\(2j\mathbf1_{\epsilon>0}\). The active parity of \(j\)
is fixed because \(p\) is odd. The ordered monomial sign
is therefore trivial by Theorem~\ref{thm:twDeven}.

We detail the terminal normalization on this last axis.
Under \(d\mapsto\delta-e\), the unpaired even line of
the original space becomes the line labelled \(*\).
With the notation of Section~\ref{sec:twistedfour}, the
negative generator for \(d\) at mode zero can be taken
to \(P_{-1}\). The opposite generator must then go to
\(-Q_1\). Indeed the horizontal part of
\([P_{-1},Q_1]\) is \(H_e\), whereas the original
even-triple Cartan element goes horizontally to
\(-H_e\). Rescaling the two vectors reciprocally
changes only a horizontal character. At general matched
indices the conjugation through \(*\) contributes
\(-\epsilon ab\). Consequently the full terminal
exponent is \(-\epsilon ab+2\mathbf1_{\epsilon<0}\).
The ambient inverse lift exponent is
\(-P_{-\epsilon}(qj+\epsilon)\). This normalization
keeps the finite identification of the odd squares.

For reciprocity, in the packet \(0<k<q\) give the
even short crossings sign \(+1\) in the square-root
rule, the following packet sign \(-1\). Their residues
are \(\pm(v,X)+kp/(2q)\), distinct up to sign within
the first packet since \(p\) is prime to \(2q\).
At the matched indices the root types and pairings
agree. There are \(l-1\) extra even short crossings
in each packet on the orthogonal axis and \(l\) on
the symplectic axis. The shifts \(y_w-y_v\) are
respectively \(-r,r\). In the first packet
\(S(y_v)/S(y_w)\) therefore has exponents \(-r,r\)
per crossing. Adjacent packets cancel in pairs, leaving
\(-r(l-1)b\) and \(rlb\), respectively. Odd crossings
use the one-periodic square root and contribute no phase.
Thus the two total exponents per copy are
\[
\begin{aligned}
 E_e&= f+\epsilon(a+1)b+2(j-\mathbf1_{\epsilon<0})
              -P_\epsilon(qj)-(l-1)b,\\
 E_d&= f-\epsilon ab+2\mathbf1_{\epsilon<0}
         +2j\mathbf1_{\epsilon>0}-P_{-\epsilon}(qj+\epsilon)+lb .
\end{aligned}
\]
The table for \(P_t\) gives
\[
\begin{array}{c|cc}
 &l\ \text{odd}&l\ \text{even}\\\hline
 E_e\bmod4&2j&-j\\
 E_d\bmod4&2j&j
\end{array}
\]
for both signs. To verify the reduction, increasing \(l\)
by two changes the negative lift term by \(-2j\) and
the last term by \(\pm2b\), with the other changes
divisible by four. Increasing \(j\) by four leaves
both residues fixed. Substitution of \(l=1,2\) and
\(j=1,2,3,4\) gives the table, and \(j=0\) has
\(\epsilon=1\) and both exponents zero.
Thus every remaining phase is a character on degree.
The matched reflections change the axial indices by
even multiples of \(q\). They preserve the unmatched
sets and the parity types, so the inversion product
and vertex sum complete the comparison.
\end{proof}

\begin{example}
At zero shifted finite coordinates in \(A(2|2)^{(4)}\),
the level \(K=1/6\) gives \(2K=1/3\). The period on
short roots is three and Theorem~\ref{thm:twfour} uses
the conjugation on the unpaired odd line. At \(K=1/4\)
we have \(2K=1/2\), and Theorem~\ref{thm:fourEven}
uses the orthosymplectic twist with null root mapping
to \(2\delta\). The two axial exponents are both
\(2rj\) modulo four in the latter example.
\end{example}

\section{The two-letter second-order matrix problem}
\label{sec:matSmall}

\begin{prop}\label{prop:smallA}
For \(A(2|1)^{(2)}\) the assertion of
Theorem~\ref{thm:twAshort} holds also in the tied case
where no indivisible long root is initially integral.
\end{prop}
\begin{proof}
By the uniform period comparison and the integral shifts
in that theorem take \(K=p\in\Z\setminus\{0\}\) and
\(a_e,a_d\in c+\Z\), \(c=0,1/2\). Here \(2a_e+p\)
is odd. Every tie has the same mode parity by the
calculation in Theorem~\ref{thm:smallB}. If necessary
arrange \(d>e\) and use \(d\mapsto-d+\delta\).
The order change crosses only an untied root in this
case. The reindexing preserves positivity on the short
and mixed strings and fixes the long orthogonal roots.
It is realized by a signed permutation and an integral
grading change, with the corresponding scalar change of
form on the paired plane. Thus we can take the tied
parity even. As in Theorem~\ref{thm:smallB}, the integral
system then consists of all short roots and their available
doubles, with the mixed roots of even index. This is
\(D(2|1)^{(2)}\). Each label retains an even-indexed
tie. All odd-indexed mixed pairings are nonzero and
all odd-indexed long pairings are odd integers.

For the extra directions
\(\gamma=\sigma e+\eta d+k\delta\) and
\(\lambda=2\sigma e+k\delta\), \(k\) odd, use
\(x_\alpha=(z+\theta,\alpha)\) and
\(Z_\alpha=\sqrt{h_\alpha/x_\alpha}\) with the consistent
choice of germs used in Section~\ref{sec:smallB}. Take
the parity-corrected transport with the following
additional ratios \(R(w)/R(v)\).
\[
\begin{array}{c|cc|cc}
 c& h_\gamma&h_\lambda&R_\gamma&R_\lambda\\\hline
 0&H((z,\gamma))&H((z,\lambda))&
 Z_\gamma h_\gamma^{\nu(\eta)}&
 Z_\lambda^{-1}h_\lambda^{\nu(\sigma)}\\
 1/2&\eta(-1)^{(z,d)-1/2}&\sigma(-1)^{(z,e)-1/2}&
 Z_\gamma h_\gamma^{\nu(\sigma)}&
 Z_\lambda^{-1}h_\lambda^{\nu(\sigma)}
\end{array}
\]
Here \(H(x)=(-1)^{(x-1)/2}\) for odd integers.
In the first row \(p\) is odd and the two coordinates
have the same parity by the tie, so all arguments of
\(H\) are odd. In both rows \(h_{-\alpha}=-h_\alpha\),
which gives the required return by multiplication.
The \(Z\)'s are invariant under simultaneous active
reflection of argument and root. In the first row
this is immediate, and the only active axis is \(e\).
In the second row a short reflection changes the sign
of its own letter and changes that coordinate by an
odd integer. For the two mixed roots in a packet on
an \(e\)-wall the extra exponents in the first row
agree and the \(H\)'s are interchanged. In the second
row the mixed \(h\) does not change under an \(e\)-step,
and under a \(d\)-step it changes sign in both factors
with equal exponents. Long roots perpendicular to a
\(d\)-arrow give ratio one. These are the short slides.

On a mixed wall \(\beta=\sigma e-\eta d+2j\delta\)
the two extra directions in a half-integer slide can be
taken with horizontal parts \(u(\sigma e+\eta d)\)
and \(2u\sigma e\), \(u=\pm1\), differing by \(u\beta\)
up to order with the corresponding indices. Thus the
arguments agree. The two \(h\)'s also agree. In the
second row this follows from
\(\sigma(z,e)-\eta(z,d)=-2jp\) and
\((-1)^{-a-1/2}=-(-1)^{a-1/2}\) for half-integers \(a\).
In the first row their common sign changes under the
step since the argument changes by two up to sign.
The slide therefore gives \(\mathrm i^{\sigma-\eta}\)
in the first row and one in the second.

Fix the short vectors at mode \(k\) by conjugating the
fixed matrices by \(P^{k\bmod2}\) as in Section~\ref{sec:maeven}.
At integer positions of common parity \(b\), the matrices
through the unpaired line use the same conjugation
\(P^b\), and the even-indexed mixed matrices are fixed by it.
Identify the primed orthogonal unit vector of parity \(b\)
with this line before conjugation. On the finite slice
the map thus sends each simple negative power to its chosen
counterpart, with the opposite bracket given by
\eqref{eq:facecartan} at equal indices. In the first row take the
reference correction \(\mathrm i^{\epsilon rb}\) on
short arrows as in Section~\ref{sec:smallB}. Together
with the mixed slides from initial position zero this
is the same vertex character there. The second row
needs no such change. At opposite position parities
the first row has no active symplectic arrow. In the
second row the signs of the mixed \(h\) around the
square in the order used in Section~\ref{sec:smallB}
are \(h,h,-h,-h\). In the notation of
\eqref{eq:typBsquare} the ratio on the intersection is
\[
  \frac{R_\gamma(v_d)R_\gamma(v_e)}
       {R_\gamma(v)R_\gamma(v_{ed})}
   =\frac{h/y}{h/x}=\frac{x}{y}.
\]
Indeed the powers of \(h\) cancel and the two square roots
at opposite corners coincide. The conjugating scalars
agree on opposite edges. Hence the raw quotient \(y/x\)
becomes one, giving the same condition on the two products
of extension matrices as on the commuting face by
Section~\ref{sec:typB}.

On a parallel \(d\)-line in the second row, the two
negative-weight vectors used above are
\[
 f_0=c_1E_{-,0}+c_2E_{0,+},\qquad
 f_1=-\mathrm i c_1E_{-,0}+\mathrm i c_2E_{0,+}.
\]
Both square to \(c_1c_2E_{-,+}\) with modes suppressed.
Taking their partners by the same even raising operator
identifies the two doublets of Section~\ref{sec:twistedAshort}
with those from the primed unit vectors. Vacuum projection
therefore uses the same terminal vectors and lift matrices.
The indices agree, so the ordered monomials \(U^aW^b\) have
the same multiplication sign \((-1)^{ba'}\) against
\(U^{a'}W^{b'}\) on both sides. This also identifies the
evaluation of the reduced maps. In the first row there is
no such active line. On an \(e\)-line the short raw signs
match and the two terminal contributions are
\(\mathrm i^{\epsilon rb}\) each, by
Section~\ref{sec:maeven}. Their product is a degree
character. The extra reference correction in the first
row is also a degree character since \(r\) is even,
so \(\epsilon rb\equiv rj\bmod4\).

For the extra long crossings put \(a=x_\lambda/2\)
and use \(D_\lambda^0=Z_\lambda^{-1}/\Gamma(1+a)\).
The opposite product is \(2\sin(\pi a)/(\pi h_\lambda)\).
It is invariant under simultaneous negation and under
the arrow change \(a\mapsto a-r\),
\(h_\lambda\mapsto(-1)^r h_\lambda\). In the first
row the latter follows directly from the definition
of \(H\), and in the second from the change of the
orthogonal coordinate. A consistent square root gives
reciprocity. The omitted power of \(h_\lambda\) gives
\((-1)^{r\nu(\epsilon)}\) at each extra long crossing.
The raw lift in Section~\ref{sec:twistedAshort} contributes
\((-1)^{r(j+1+\nu(\epsilon))}\). Over \(j\) such crossings
the product is \((-1)^{rj(j+1)}=1\).
For the nonparallel mixed factors in the first row use
\(R_\gamma\) on negative charge. The sign of the
\(d\)-letter is fixed by the active reflection. In
the second row keep \(R_\gamma\) on a \(d\)-line and
only \(Z_\gamma\) on an \(e\)-line, where the omitted
factor is constant. Long roots are fixed on a \(d\)-line.
All these factors are covariant. Use reciprocity on the
other orientations and apply the inversion product.
The mixed single-string argument and descent finish
the proof.
\end{proof}

\section{Two fixed lists in the matrix twists}
\label{sec:matlists}

\begin{prop}\label{prop:lists}
Let the ambient algebra be a matrix twist of
Section~\ref{sec:twists}, and let \(s\) be its pair
spacing. Partition the letters into two nonempty lists
with \((v,X\pm Y)\notin\Z+sK\Z\) across the lists.
In each model retain all unpaired lines. Provided both
models admit the current presentations used above, the
normalized character factors as the product on the
two lists in common degree.
\end{prop}
\begin{proof}
The exterior directions are precisely the pairs joining
the lists. They occur at all multiples of \(s\).
Their pairings are nonintegral throughout the root coset.
The integral-root operations are internal, and the
product argument with recovered individual degrees in
Theorem~\ref{thm:splitD} applies.

Use identical internal simple vectors on the two sides.
Keep the parity correction also on the exterior crossings
and use the signed-letter orientation of that theorem.
For each exterior pair of crossings in a slide the signed
letter from the inactive list is the same. The two
contributions to the orientation exponent therefore
cancel, both for a short-axis arrow and for an internal
two-letter arrow. Long arrows give even pairings.
On a short-axis reflection the mode shift of the active
letter is twice the mode, divisible by \(s\). Long
indivisible axes occur only at \(s=1\). The mixed slides
within one list have the original packets on both sides.
This gives the common branch identifications.

For a finite intersection involving two directions from
different lists, an exterior root in their plane requires
two axes. With no unpaired line use the long-axis
argument of Corollary~\ref{cor:twopackets}. With one
unpaired line an indivisible long direction is at a
strict half-integer and a short direction is integral.
Two long directions with a pair through their positions
cannot both be active, by nonintegrality of the pair.
The only other possibility is two short positions with
congruent indices modulo \(s\). Their plane is a
\(B_2\) or \(\osp(3|2)\) face, or a face with two odd
short directions. In the last case the two odd steps
cannot coexist as their half-integral coordinates would
give an integral pair. For the first two cases use
Lemma~\ref{lem:shortsquare}, reversing the form if necessary.
The matrix identification at different short indices
for \(s=1\) is the independent conjugation on the planes
from Theorem~\ref{thm:maeven}. For \(s=2\) let \(H\) have the two incident integral
positions on the planes and zero on the unpaired lines.
Then every incident matrix of weight \(g\) has index
\(-g(H)\) and is fixed by
\(\operatorname{Ad}(\exp(\pi\mathrm i H/2))\sigma\).
In the form \(J\exp(-\pi\mathrm i H/2)\) the two planes
retain their symmetry types at even positions and both
change type at odd positions. In the latter case reverse
the defining parity as in Section~\ref{sec:fourEven}.
The two short powers thus use the same unpaired line,
selected by the common parity. Restricting this form
to either plane and that line gives exactly the matrix
on the corresponding list. The comparison of composites
in Lemma~\ref{lem:shortsquare} therefore uses the branch
bases already chosen.

At a parallel prime the neutral matrix block of the
active line is identical on both sides, including every
unpaired line. For a pair, the unpaired block is a
spectator as in Section~\ref{sec:twists}. Thus all
internal lifting factors agree, and the other model
is a spectator with perfect forms. The exterior
inversion product of Theorem~\ref{thm:splitD} is
equivariant since the inactive signed letter is fixed
and the mode shifts preserve \(s\Z\). The scalar
correction and descent give the product.
\end{proof}

\begin{cor}\label{cor:matrixscope}
For the matrix twists assume that the residual
realization of Theorem~\ref{thm:twists} and those of
the two fixed lists, when present, are available.
For the second-order twist without an unpaired line
suppose also that each fixed list containing a mixed
tie has at least three letters. Then \eqref{eq:gk}
holds.
\end{cor}
\begin{proof}
Irrational shifted levels reduce to finite systems as in
Corollary~\ref{cor:scopeD}. Otherwise remove nonfixed
lists by Theorems~\ref{thm:twists} and~\ref{thm:matrixperiod}.
Separate two fixed lists by Proposition~\ref{prop:lists}.
Pure and untied lists use Theorems~\ref{thm:ani}
and~\ref{thm:typTw}, respectively. On a tied list
use Theorem~\ref{thm:twperiod} without unpaired lines.
With one unpaired line use Theorems~\ref{thm:twAshort}
and~\ref{thm:maeven} and Proposition~\ref{prop:smallA}.
With two unpaired lines use Theorems~\ref{thm:twfour}
and~\ref{thm:fourEven}.
\end{proof}

\section{A two-letter fixed class in the second-order matrix twist}
\label{sec:pairdirect}

We treat a short list by comparing its arrows inside the
original ambient algebra. The distinction between the ambient
algebra and a projection of its real roots is essential here.
The real-root set denoted by \(A(1|1)^{(2)}\) in
\cite[\S B.5]{GK} has no Kac--Moody realization of the
required kind. In particular one cannot apply the determinant
formula to an intermediate contragredient algebra with that
real-root set.

\begin{theorem}\label{thm:pairdirect}
In \(A(2m-1|2n-1)^{(2)}\), \(m,n\ge1,\ m+n\ge3\),
with the convention and exclusion of \cite[\S4.2.2]{GK},
the comparison \eqref{eq:gk} holds also in the presence of
two-letter fixed classes. In particular the extra lower bound
on the size of a tied list in Corollary~\ref{cor:matrixscope}
can be dropped for this twist.
\end{theorem}

\subsection*{Which period occurs on two letters?}
It suffices to consider \(K=p/q\ne0\) in lowest terms, \(q>0\),
by the rational-dependence argument of
Corollary~\ref{cor:scopeD}. Let \(G=q^{-1}\Z\).
Use as separate lists the nonempty classes fixed by negation
modulo \(G\). Put all remaining letters together in one additional
list, if present. A two-letter root joining different lists
has nonintegral pairing at every label in the root coset. No
integral-root operation joins the lists. We call such a joining
root a cross-list root.

Consider one fixed class consisting of one orthogonal and one
symplectic letter with a mixed tie. We first determine its
integral system from \eqref{eq:secondtwist}.
For \(p\) even, \(q\) is odd. Integral degree shifts on the
two letters make the pairings \(x,y\) both integers in the
class of zero, both strict half-integers in the other class.
Indeed subtract the common fractional part \(0\) or \(1/2\)
before solving the congruences modulo \(q\). In the integral
case the long \(d\)-roots at every even multiple of \(q\)
and the long \(e\)-roots at every odd multiple of \(q\) are
initial. A tie has mode divisible by \(q\). Reflection in the
\(d\)-strings and negation give both signed mixed projections
at all modes of one parity in units of \(q\). Reflection in
a long \(e\)-root adds the other parity. This is precisely
the excluded component. In the half-integral case neither
long direction is initial. A second nonparallel tie would
require \(2y\in p\Z\), impossible. Thus the integral set
is a single isotropic line. This argument identifies the
unoriented root sets, independently of a choice of cut.

For \(p\) odd set \(Q=2q\). Choose shifts \(H_i\) on the two
letters \(X_i\) by
\[
             a_i=b_i+K H_i,\qquad b_i\in 2\Z,
             \qquad |H_i|\le q .
\]
To see existence, one may instead allow both \(b_i\) to have
the same prescribed integral parity. In the class of zero
solve \(pH_i\equiv qa_i\bmod 2q\) for integral \(H_i\) when
\(b_i\) is even. In the other class put \(H_i=L_i+1/2\)
and solve \(pL_i\equiv qa_i-p/2\bmod 2q\). Invertibility
of \(p\) modulo \(2q\) gives the assertion. Choose the
boundary sign of Corollary~\ref{cor:recut}. Reindex by
\(k\mapsto k+g(H)\) at horizontal weight \(g\).
In the half-integral case the symmetry types on both planes
are reversed. Name the letter with symmetric plane \(e\)
and the one with skew plane \(d\) in the new presentation.
Thus \(d^2=-e^2=\pm1\) according to the original species.
Retain the transported bilinear form.

Now long \(d\)-roots have even modes, long \(e\)-roots odd
modes, and mixed roots arbitrary integer modes. The long
test requires \(k=qu\) and \(2b_i+pu\) even up to sign of
\(b_i\). Thus the long \(d\)-roots are initial exactly
at \(k\in Q\Z\), and no long \(e\)-root is initial.
The tie has mode in \(Q\Z\). Reflecting it in the long
\(d\)-roots, using two successive reflections for translations,
and taking negatives gives the full set
\begin{equation}\label{eq:pairQ}
 \{\,\pm e\pm d+Qj\delta,\quad
                   \pm2d+Qj\delta:j\in\Z\,\}.
\end{equation}
It is closed under all required operations, since a sum
giving a long \(e\)-projection would have even index. This
is the real-root system of \(\widehat{\osp}(2|2)\) with
\(\delta'\mapsto Q\delta\), at shifted level \(2p\) for
the retained form. Equivalently normalize \(e^2=1\) and
multiply the level and all pairings by the same sign.
The realization of this algebra as a matrix algebra of
type \(A\) was explained in Corollary~\ref{cor:scopeD}.

Every displacement in \eqref{eq:pairQ} changes the two
coordinates by integers of equal parity. Thus their parities
still agree at every reached label. The step tests continue
to match. The only omitted directions on this list with
integral pairing are at modes \(q(2j+1)\). Their pairings
are odd integers, nonzero in the mixed case and giving
nonintegral coroot values in the long case. The omitted
long roots at these modes are on \(e\) when \(q\) is odd,
on \(d\) when \(q\) is even.

\subsection*{One ambient grading and the comparison factors}

Perform the shifts on all pairs of the form
\eqref{eq:pairQ} at once. On a two-letter list with a
single isotropic line take integral shifts placing the
tie at mode zero. This applies as well if the list of
nonfixed letters consists of just a mixed pair with a
tie. In that case there is no initial long root, and a
second nonparallel tie would put the letters in fixed
classes. Take zero shifts elsewhere.

Here is the precise ambient change. In the full matrix
presentation take the diagonal \(H\) with the indicated
values and opposite values on opposite vectors. The new
presentation has twist
\[
       \sigma_H=\operatorname{Ad}(\exp(\pi\mathrm i H))\sigma,
       \qquad J_H=J\exp(-\pi\mathrm i H).
\]
The new index \(k+g(H)\) corresponds to the original
fractional-mode convention with the new index divided
by two. It may be a half-integer on a cross-list root.
The equality of eigenspaces follows by multiplying the
old eigenvalue by \(\exp(\pi\mathrm i g(H))\). In
particular \(\sigma_H^4=1\). This is a change of presentation
of the original central extension. In the integer indices
used here, the change in the opposite-mode cocycle is
\[
       g(H)B(X_g,Y_{-g})C=B(H,[X_g,Y_{-g}])C .
\]
The supertrace-product term vanishes since \(\str H=0\).
On a module the same change is
\(g(H)\kappa_{\rm act}(X_g,Y_{-g})\mathbf1\), using
\eqref{eq:centraltransport}. In particular the inverse
map transports \(\lambda\) with coefficient \(K-\ell\)
and \(\rho\) with coefficient \(\ell\). We transport the
degree derivation as in Corollary~\ref{cor:recut}.
The induced map on shifted
variations subtracts \(H_i\theta_K\) on the \(i\)-th
coordinate, an invertible linear change with \(\theta_K\)
fixed. In particular the new half-integer modes do not
introduce a new independent level.

For the movement of the chamber before this reindexing
take a small regular initial point \(h_0\) and an endpoint
\(H+\varepsilon u\), \(\varepsilon>0\) sufficiently small.
On the two-letter period lists every direction in
\eqref{eq:pairQ} has \(|g(H)|\le Q\). At the upper
boundary all contributing signed letters of \(g\) have
positive value at \(h_0\). As a result the positive
nonzero retained modes have the correct initial sign,
including the boundary. At mode zero choose \(u\) with
the signs induced by \(h_0-H\) on the retained roots.
For a singleton tie impose just its initial positive sign,
choosing a finite order in which this root is simple on
that pair. On other lists retain the initial signs.
A small generic perturbation avoids accidental walls.
The segment crosses no integral root, by positivity at
both ends. Every crossed even line has nonintegral
coroot label, and every crossed odd direction has nonzero
pairing. These statements follow from the initial tests,
also at the subsequent changes because the shifted label
is fixed. Hence the argument of Corollary~\ref{cor:recut}
transports the normalized character and the positive
integral data. This is done in the allowed ambient algebra.

Use the following product on the comparison side.
\begin{itemize}
\item On a list of form \eqref{eq:pairQ} take the indicated
untwisted current algebra with mode scale \(Q\).
\item For a single tied line take the finite
\(\gl(1|1)\) factor with its two Cartan coordinates.
\item For a mixed pair with no tie take the two ordinary
long-axis factors of Section~\ref{sec:twistedperiod}.
\item Otherwise take the original matrix twist on that
list. A pure list gives an ordinary algebra after the
perfect scalar modes are removed. A single pure letter
uses the rank-one presentations there.
\end{itemize}
In particular, no full two-letter mixed twisted algebra
is used as a comparison factor. Use the common degree of
Theorem~\ref{thm:splitD} with the stated scale on each
factor, zero on the finite one. Every step and every
directed interval agrees under substitution. The degree
on a list with horizontal displacement \(\mu_i\) is
recovered in ambient units by
\(2K n_i=(\mu_i,\mu_i)-2(v_i,\mu_i)\), now for the new
shifted coordinates. The horizontal displacement on a
finite line gives zero on the right. The parity cosets
agree because the two parities are interchanged together
when both planes change symmetry type. For an untied pair
all steps are long and the reflections preserve absence
of ties. The tensor product, highest-line and deformation
arguments of Theorem~\ref{thm:splitD} and
Remark~\ref{rem:transfer} therefore apply. The determinant
on the ambient side is that of the original algebra in
the changed chamber. The changes of simple strings are
invertible on the relevant deformed flags, as is the
grading isomorphism. Equivalently the chamber is an actual
base of the original real arrangement. All determinant
tests on the product side involve only the indicated
allowed factors.

\subsection*{The odd integral values omitted on a period pair}

We supply the local identifications of
Proposition~\ref{prop:flagtest}. On cross-list roots use
the signed-letter convention of Theorem~\ref{thm:splitD}.
Their arguments before and after reindexing agree, hence
are nonintegral on specialization. Their mode sets can
be half-integral, which leaves that convention unchanged.
On paired internal roots occurring on both sides use
the same transport of Section~\ref{sec:twistD} with its
parity correction. On a list compared with an identical
model use projected exposures as in
Proposition~\ref{prop:lists}. On an untied pair use the
units \eqref{eq:typDunit} of Theorem~\ref{thm:typTw}
with pair spacing one. The proof there uses the return
and slide identities on the two letters and the ordinary
long-axis factors. There is no mixed incidence in the
span of the two long walls, whose positions have different
fractional parts. These local arguments are in the original
ambient algebra and on ordinary rank-one factors. On a
singleton use the simple tie with its fixed projected
chamber. In moving to exposures on other lists keep
these two coordinates in that chamber. One can do so
because the internal equations on different lists have
disjoint supports. Any crossing strictly within an inactive
list has the same two arguments on an arrow of another
list and trivial projection sign after the parity correction.

It remains to specify the extra units on a pair
\eqref{eq:pairQ}. Use the ordinary Gamma prescription for
indices outside \(q\Z\). At odd multiples of \(q\) write
\[
 \gamma=\sigma e+\eta d+k\delta,\qquad
 \lambda=2\zeta X+k\delta,\qquad
 X=\begin{cases}e&q\text{ odd},\\ d&q\text{ even},\end{cases}
\]
with signs \(\sigma,\eta,\zeta=\pm1\). For
\(\alpha=\gamma,\lambda\) let
\[
 x_\alpha=(z+\theta,\alpha),\qquad
 h_\alpha=(-1)^{((z,\alpha)-1)/2},\qquad
 Z_\alpha=\sqrt{h_\alpha/x_\alpha},
\]
where \(z\) is the undeformed vertex and \(\theta\) the
common variation. Fix the same square root for equal
constant terms and extend by formal expansion.
With \(\nu(s)=\mathbf1_{s=-1}\), put
\begin{equation}\label{eq:pairunits}
 R_\gamma=Z_\gamma h_\gamma^{\nu(\sigma)},\qquad
 R_\lambda=Z_\lambda^{-1}h_\lambda^{\nu(\zeta)} .
\end{equation}
Use only the parity-corrected raw transport times the
ratio \(R_\alpha(w)/R_\alpha(v)\) at these roots. All
are units since the constant pairings are odd integers.
Opposite roots negate both \(x\) and \(h\). Consequently
\(R_\gamma R_{-\gamma}=(-1)^{1-\nu(\sigma)}/x_\gamma\)
and \(R_\lambda R_{-\lambda}=(-1)^{1-\nu(\zeta)}x_\lambda\).
These products cancel the raw return factors. The
neutral projection for a rank-two gallery move is unchanged
because the same oriented roots occur on both paths.

In a slide at a long \(d\)-wall the extra mixed directions
of \eqref{eq:pairunits} are paired by the reflection.
Their \(x\)'s and \(h\)'s are exchanged on the arrow wall
and the \(e\)-sign is fixed. Hence their ratios cancel.
A perpendicular \(e\)-axis is unchanged. At a mixed arrow
write \(\beta=\sigma e-\eta d+Qj\delta\) and measure
the exposure point in units of \(Q\), putting
\(t=\sigma e(z_0)\), \(\eta d(z_0)=t+j\).
Use \(t=0\) at the reference. The other mixed direction
at an incidence on this wall has horizontal part
\(u(\sigma e+\eta d)\) with \(u=\pm1\). Its mode is
\(-uQ(2t+j)\). When this is an odd multiple of \(q\)
the other crossed direction is long on \(X\), with
signed projection \(2u\sigma e\) or \(2u\eta d\).
The two crossed roots differ by \(\pm\beta\), up to order.
Their \(x\)'s are equal at both vertices on the divisor
and so are their \(h\)'s. Their common \(h\) changes
sign along the arrow, since the argument changes by
\(2\) up to sign. The two \(Z\)-factors cancel. The
remaining slide factor is
\[
 \begin{cases}
  1 &q\text{ odd},\\
  (-1)^{\nu(u\sigma)+\nu(u\eta)}
             =\mathrm i^{\,\sigma-\eta}&q\text{ even}.
 \end{cases}
\]
At all other internal extra incidences the two Gamma
ratios cancel and the orientation terms are trivial,
since the inner products of the two-letter roots and
the long roots on this pair are even integers. In a
slide involving a third letter outside the list the
two other roots are cross-list roots. Their inactive
signed letter is the same and the two signed-letter
exponents cancel as in Theorem~\ref{thm:splitD}. In
particular one does not have to match a meromorphic
Gamma value to a value in \eqref{eq:pairunits} on such
a slide.

\subsection*{Finite intersections}

In the primed two-letter system any two independent
equations on the pair force integral positions on both
letters or strict half-integer positions on both. Indeed
one solves a signed sum and a signed difference, or a
mixed equation together with a doubled \(d\)-equation.
At the corresponding ambient point the incidence on
that pair is identical. Both coordinates are multiples
of \(q\) with equal parity in units of \(q\). The mixed
and long \(d\) indices are multiples of \(Q\), and no
long \(e\)-direction occurs there. The retained matrices
all belong to the fixed algebra on the two planes,
with its \(\osp(2|2)\) brackets and transported form.
On the two sides use the Cartan lifts of
\eqref{eq:facecartan}. For an ambient level variation
\(t\), the shifted contributions satisfy
\(Qj(K+t)=j(2p+Qt)\). Hence the opposite brackets act
with the same deformed eigenvalues. The two actual
central coefficients can differ, as computed in
Example~\ref{ex:twodirect} below.
In particular the map on the slice sends a negative word
in the incident vectors at indices \(-Qj\) to the same
word at indices \(-j\), keeping the top fixed. For a root
which is not simple in this order, expose it inside the
slice over its branch field. The odd top change is left
multiplication by the corresponding negative vector, and
the even top change uses its inverse in the localization.
Both operations commute with this identification. Only
the slides from the individual references remain to be
compared.

The exceptional slides just calculated occur at
\(t\in 1/4+\tfrac12\Z\). From \(0\) to a common
exposure with \(t\in\tfrac12\Z\) there are \(2|t|\)
of them. For odd \(q\) all relative factors are one.
For even \(q\), multiply the transported ambient reference
generator for a long arrow of primed mode \(j\) and
multiplicity \(r\) by \((-1)^{rj}\). At an integral
position all relative factors are now one. At a strict
half-integer position all are given by the character
\[
           n_e e+n_d d\longmapsto
                          \mathrm i^{\,n_e+n_d}.
\]
Indeed the mixed arrow has value
\(\mathrm i^{\sigma-\eta}\), and the long arrow value
\((-1)^r\), since its primed index is odd. This verifies
simultaneous agreement on the finite face. The untied and
singleton choices were given above.

If two different lists each contribute a direction, the
only possible cross-list incidence in their plane requires
two long axes. If both support steps, the pairing on an
available half sum would be integral, contrary to the
cross-list hypothesis. Long pairing parity is constant
along root displacements on a list. Thus whenever there
is an additional cross-list root in the plane at most
one axis is active, and it may be exposed alone, retaining
the side of the inactive axis. Otherwise the two internal
faces commute. Internal roots with no step but with zero
coroot label can be kept on their prescribed side in the
single-direction exposure, as in the proof of
Theorem~\ref{thm:splitD}. All movements through omitted
directions at the prime use units. This proves the finite
tests.

\subsection*{Parallel intersections and conclusion}

For a parallel mixed part there is at most one tie since
\(K\ne0\). On its string every other parallel root has
equal arguments at both vertices. The unit ratios in
\eqref{eq:pairunits} are then one, and the same is true
of the rational Gamma ratios. The single-string test
applies. For an ordinary family take the adapted finite
grading of Section~\ref{sec:twistedperiod}. We justify
its use after the simultaneous cut. The equivariant
construction of Section~\ref{sec:twists} uses only a
finite-order form-preserving automorphism fixing the
grading. In the reindexed presentation the fractional
indices are \((k+g(H))/2\) with \(k\) the old integer
index. Thus the oscillator creation and contraction
proof uses exactly these indices, and the shifted form
in fractional modes is still \(2KB\). The two scalar
modes of an equal-rank full matrix presentation keep
their eigenvalue \(-1\). The active coroot on a
skew plane is in the fixed derived algebra. On a
symmetric plane fixed just by a torus, interchanging
its isotropic basis vectors preserves the grading
and each twist eigenspace and negates the coroot.
The vacuum and finite Weyl corrections vanish there.
If a symmetric plane is an isolated toral summand
already in the ambient fixed algebra, the same
interchange preserves the full positive system, so
the transported Weyl pairing vanishes there by
uniqueness on the real-root span. The diagonal form
and the fixed positive roots on the remaining planes
are unchanged. Thus the ordinary rank-one calculation
and the spectator removal in that section apply in
the full ambient algebra.

On the pair \eqref{eq:pairQ} the only active ordinary
family is \(2d\). Its ambient spacing is two and its
primed spacing in ambient units is \(2q\). In the unit
modes of the two rank-one Levi currents, with restricted
form \(B_d\), the respective coefficient forms are
\[
  2(K+t)B_d-\tfrac12\operatorname{Kill}_{\sll_2},
  \qquad Q(K+t)B_d-\tfrac12\operatorname{Kill}_{\sll_2}.
\]
Here the Levi construction has already changed the
Killing form on each side. Apply the monic rank-one
comparison of Section~\ref{sec:ani} to modes \(qj,j\).
Their shifted parameters and the linear forms of their
walls correspond since \(2q=Q\). The excess
number of intermediate parallel walls on an arrow of
primed mode \(j\) is \((q-1)j\), so the ordinary lift
sign \((-1)^{r(q-1)j}\) and the possible reference sign
above are degree characters. The cross-list factors
are the units of Theorem~\ref{thm:splitD}. For modes
outside \(q\Z\) within the pair, the ordinary reciprocal
units work by nonintegrality. At odd multiples of \(q\)
the nonparallel mixed factor in \eqref{eq:pairunits}
is covariant under simultaneous reflection of vertex,
variation and root, since its \(e\)-sign is fixed.
The nonparallel long \(e\)-factor when present is
fixed. Use these factors on negative charge and define
the opposite ones by reciprocity.

For even \(q\) the extra parallel roots at odd multiples
of \(q\) are long on \(d\). Put \(k_\lambda=\lambda^2/2\)
and \(a=x_\lambda/k_\lambda\). Before reciprocal
normalization take
\[
 D^0_\lambda=\frac{Z_\lambda^{-1}}{\Gamma(1+a)},\qquad
 D^0_\lambda D^0_{-\lambda}
       =\frac{k_\lambda\sin(\pi a)}{\pi h_\lambda}.
\]
Indeed the forward monic multiplier at this crossing,
apart from the lift sign and the power of \(h_\lambda\), is
\[
 \frac{\Gamma(1+a_v)}{\Gamma(1+a_w)}
 \frac{Z_\lambda(w)^{-1}}{Z_\lambda(v)^{-1}}
       =\frac{D^0_\lambda(w)}{D^0_\lambda(v)} .
\]
Reading the exposed power back gives the inverse ratio.
Here \(a\) has strictly half-integral constant term.
On the active arrow it changes by \(2r\) up to sign,
and \(h_\lambda\) does not change as \(x_\lambda\)
changes by a multiple of four. Hence the omitted
power of \(h_\lambda\) has ratio one. Divide by the
same formal square root of the displayed product at
equal constant terms. This imposes reciprocity without
altering the arrow ratios. The result is covariant
since the integral reflections preserve the pairing
and the mode class modulo \(Q\). All other parallel
parts have the identical internal calculations on the
two sides, or the ordinary untied-axis comparison.
Consequently the inversion product and stabilizer sum
of Section~\ref{sec:twistD} give the simultaneous
vertex units on every part.

Descent proves the comparison with the product. The
nonfixed list when of allowed mixed rank is treated by
Theorem~\ref{thm:twists} with empty fixed set. A larger
fixed list uses Theorem~\ref{thm:twperiod} if tied
and Theorem~\ref{thm:typTw} otherwise. Ordinary factors
use their ordinary comparison, a singleton is already
its integral system, and \eqref{eq:pairQ} is full in
its period algebra. Undoing the simultaneous cut
proves Theorem~\ref{thm:pairdirect}.\hfill\(\square\)

\begin{example}\label{ex:twodirect}
Take \(A(3|3)^{(2)}\) at \(K=1/2\) with
\(a_{e_1}=a_{d_1}=0\) and \(a_{e_2}=a_{d_2}=1/4\).
The first pair needs no shift. On the second take
\(H_{e_2}=H_{d_2}=1/2\), after which the pairings
are zero and the symmetry types interchange. The
two period algebras are both \(\widehat{\osp}(2|2)\)
with null roots mapping to \(4\delta\). In normalized
coordinates their shifted levels are respectively \(2,-2\).
On the second pair a mode \(j\) on a horizontal
weight \(g\) maps back to \(4j-g(H)\), so a long
\(2e_2\)-root at primed mode one maps to
\(2e_2+3\delta\). For the first pair the odd multiples
of \(q=2\) include the mixed wall \(e_1+d_1+2\delta\).
Its shifted pairing is one. The formal units in
\eqref{eq:pairunits} apply there without evaluating
a Gamma function at a pole. Neither comparison requires
a Verma module for \(A(1|1)^{(2)}\).

One can see both terms of \eqref{eq:facecartan} on
the first pair. Use the incident order with simple
roots \(e_1-d_1,\ 2d_1+\delta'\) at the primed point
\(e_1=d_1=-1/2\). The corresponding ambient long
root is \(\alpha=2d_1+4\delta\). On the \(d_1\)-plane
take \(X=E_{+,-},\ Y=E_{-,+}\) and \(H_d=[X,Y]\)
before adjoining modes. Then \(B(X,Y)=-1/2\) and
\(B(H_d,H_d)=-1\). The ambient defining space has
superdimension zero, so its matrix Killing form vanishes
on this pair of root vectors. In \(\osp(2|2)\) the two
even and four odd roots give
\(\operatorname{Kill}(H_d,H_d)=2\cdot4-4=4\), hence
\(h^\vee_B=-2\). The scalar terms in the two brackets
at the indicated opposite modes are therefore
\[
  4\cdot\tfrac12 B(X,Y)=-1,\qquad
  1\cdot(2-(-2))B(X,Y)=-2 .
\]
At the specified shifted label the common simple
bracket value given by \eqref{eq:facecartan} is
\(-\tfrac12(2-(-4)/2)=-2\). Indeed the horizontal
eigenvalues of \(H_d\) in this order are \(-1,0\),
respectively, by the two simple Weyl equations.
Adding the scalar terms gives \(-2\) in both cases.
If \(u\) varies the shifted \(d_1\)-pairing and \(t\)
varies the ambient level, the two scalar terms become
\(-1-2t\) and \(-2-2t\). The horizontal entries become
\(-1-u\) and \(-u\), so the full brackets both act by
\(-2-u-2t\). In particular their equality holds over the
parameter ring before any reduction to a wall.
\end{example}

\section{Residual factors with unpaired lines}
\label{sec:residualmodels}

\begin{prop}\label{prop:residualmodels}
In the orthosymplectic twist, the second-order matrix twist
with one unpaired line and the fourth-order matrix twist,
the residual factor in Theorem~\ref{thm:twists} exists for
every choice of the retained letters. The same holds on
each separate list in Corollary~\ref{cor:alltwD} and
Proposition~\ref{prop:lists}. Here one admits an ordinary
affine algebra, a transported presentation of a listed
superalgebra, or a factor of normalized character one
when the list is empty.
\end{prop}

\begin{proof}
Retain \(a\) orthogonal and \(b\) symplectic pairs, together
with \emph{all} unpaired lines. These numbers count pairs,
not dimensions of weight spaces at zero. The finite blocks
before twisting, and the affine models after removing
the perfect scalar factors of Section~\ref{sec:twists},
are as follows. The last column assumes \(a>0\).
\[
\begin{array}{@{}lcc@{}}
\toprule
\text{finite block}&b>0,\ a\ge0& b=0\\
\midrule
\osp(2a+2|2b)&D(a+1|b)^{(2)}
       &\text{orthogonal involution}\\
\gl(2a+1|2b)&A(2a|2b-1)^{(2)}
       & A_{2a}^{(2)}\\
\gl(2a+1|2b+1)& A(2a|2b)^{(4)}
       & A(0|2a)^{(4)}\ \text{after transport}\\
\bottomrule
\end{array}
\]
In fact the grading element defining the Levi has value
zero on exactly the indicated planes and lines, so the
twist on this block is the restriction of the original
one. When \(b>0\), substitute \(a+1,2a+1,a+1\), respectively,
for the first parameter in the corresponding rows of
\cite[(3.2)]{GK}, and \(b\) for the second. The forbidden
first parameter \(2\) with second parameter \(1\) in the
second-order matrix family cannot occur here. In particular
\(D(1|b)^{(2)}\), \(A(0|2b-1)^{(2)}\) and
\(A(0|2b)^{(4)}\) are allowed. They have no isotropic
real roots, as the only two-letter roots use letters of
one species. The imaginary odd spaces of the fourth-order
twist are still included. When \(a=b=0\), the three
vacuum computations in Section~\ref{sec:twists} apply.

Here are the identifications for \(b=0,\ a>0\), including
the normalizations in the small ranks. The middle row is
the negative transpose on traceless matrices for a
symmetric form in dimension \(2a+1\). In the first row
the involution fixes \(\mathfrak{so}(2a+1)\) and negates
its natural module. This gives \(D_{a+1}^{(2)}\) for
\(a\ge3\). For \(a=2\) it gives \(A_3^{(2)}\).
Indeed the action of \(\sll_4\) on \(\bigwedge^2\mathbb C^4\)
preserves the symmetric wedge pairing and identifies
\(\sll_4\) with \(\mathfrak{so}_6\) by simplicity and
dimension. The stabilizer of a nonisotropic bivector is
\(\mathfrak{sp}_4\). Both involutions fix this algebra
pointwise and negate its orthogonal complement.

For \(a=1\) write the four-dimensional orthogonal space
as the tensor product of two symplectic planes with
the product form. The flip negates the alternating
line, so the involution exchanges the two
\(\sll_2\) summands. Identify an ordinary current \(X(j)\)
with \((X,(-1)^jX)[j]\), identifying the planes.
The restricted \(B=\tfrac12\operatorname{tr}_4\) on each
summand is \(\operatorname{tr}_2\). At opposite modes the
two summands give
\[
 \frac j2\,2(2K-2)\operatorname{tr}_2(XY)
       =j(K-1)\,2\operatorname{tr}_2(XY).
\]
Thus with form \(2\operatorname{tr}_2\) the ordinary
\(A_1^{(1)}\) has shifted level \(K\), real-root square
one and unit degree spacing. There is no doubling of
the degree in this identification.

For the last entry of the table, we detail the transport
from Theorem~\ref{thm:typTw}. Number the positive letters
in the given finite order \(e_1,\ldots,e_a\).
Put \(e_i(H)=1\) on every plane and take \(H=0\) on both
unpaired lines. Reindex a vector of weight \(g\) by
\(j'=j+g(H)\). With the integer-mode central generator
of \eqref{eq:centraltransport}, the map on the extension is
\[
 h[0]\longmapsto h[0]+B(H,h)C,\qquad
 d_{\rm loop}\longmapsto d_{\rm loop}-H[0]
                    \pmod{\C C}.
\]
Indeed \(B(H,[x,y])=g(H)B(x,y)\) for opposite weights
\(g,-g\). The second invariant tensor in the full matrix
realization makes no contribution, since \(H\) is traceless
on each plane and vanishes on the two unpaired lines.
On the module the additive correction to \(h[0]\) is
\(\kappa_{\rm act}(H,h)\mathbf1=(K-\ell)B(H,h)\mathbf1\).
For the Weyl shift we use the first line of
\eqref{eq:centraltransport} with central value \(\ell\).
The new twist has form matrix
\(J'=J\exp(-\pi\mathrm i H/2)\). Each paired block is now
skew, whereas the two unpaired entries are unchanged.
Reverse the parity of the defining space. The new
supertranspose of a homogeneous matrix differs by
\((-1)^{p(X)}\), absorbed by multiplying \(J'\) by the
parity operator. The two unpaired lines exchange roles.
This gives the last entry, retaining the transported form
or reversing the signs of the form and shifted coordinates
together.

For clarity, denote the new letters by \(d_i\).
The positive strings with projections \(e_i,-e_i\)
start at indices \(0,1\) and become strings with
projections \(d_i,-d_i\) starting at \(1,0\), respectively.
The strings with projections \(e_i+e_j,-e_i-e_j\)
start at \(0,2\) and now start at \(2,0\).
Differences keep their indices, doubles follow their
halves, and imaginary degrees are unchanged. Hence the
transported positive set is the ordinary one with finite
order \(-d_a,\ldots,-d_1\). This verification does not
require crossing an integral wall. One can also check the
shift directly. In the old normalization the finite
Weyl coordinates are \(a-i+1/2\) and
\((\rho,\delta)=a\) by \cite[Proposition~3.4]{GK}, since
the superdimension of the defining space is \(2a\).
Subtracting \(a\) gives \(1/2-i\), exactly the finite
Weyl coordinates of \(\osp(1|2a)\) in that order with
the transported form.

For example take \(a=1,\ b=0\) and \(K=\ell=1\).
The actual level on the traceless Cartan is zero. The
unshifted horizontal weight consequently has no correction,
whereas the Weyl coordinate changes from \(1/2\) to
\(1/2-1=-1/2\). This noncritical specialization separates
the two terms in the transport of the shifted weight.

Finally the fixed horizontal algebra on every nonempty
block, before any regrading, is
\(\osp(2a+1|2b)\), with the ordinary orthogonal
interpretation for \(b=0\). It is perfect and its roots
span all retained horizontal directions. Consequently
the vacuum character and the difference of the two
finite Weyl vectors in Section~\ref{sec:twists} vanish
on the entire retained Cartan. The shifted form restricts
as \(rK B\) in fractional modes, including for a balanced
matrix block after the two-oscillator reduction. Thus
the internal real-root determinant factors have the
required pairings. The outer-map proof of
Theorem~\ref{thm:twists} applies also to the last column
of the table. For separate lists these same blocks give
the required current presentations, with the original
unpaired lines in each copy.
\end{proof}

\begin{cor}\label{cor:unpaired}
In the three twisted families with unpaired lines,
\eqref{eq:gk} holds under the standing noncriticality
and order conventions, without any additional residual
rank assumption.
\end{cor}
\begin{proof}
Proposition~\ref{prop:residualmodels} supplies the models
in Corollaries~\ref{cor:alltwD} and~\ref{cor:matrixscope}.
The latter's extra bound on a tied list concerns only
the family without unpaired lines. Every pure factor
in the table is anisotropic and uses Theorem~\ref{thm:ani}.
For a mixed factor both \(a,b\) are positive, including
\(a=b=1\), where Proposition~\ref{prop:smallA} supplies
the remaining odd-denominator case with one unpaired
line. The stated corollaries now apply.
\end{proof}

\section{Untied exceptional currents}\label{sec:untiedexc}
\begin{theorem}\label{thm:typExc}
For an untwisted exceptional affinization let \(K\ne0\)
and assume that no isotropic real root is orthogonal to
\(v\). Then the normalized character is the product for
the two current algebras in the middle column, with the
restricted shifted form and common degree. In particular
\eqref{eq:gk} holds.
\[
\begin{array}{c|c|c|c}
 &\text{finite parts of the factors}&\mathcal A&\mathcal B\\ \hline
 D(2|1;a)& (A_1\oplus A_1),\ A_1&
   \{\pm e_1\pm e_2\}&\{\pm e_3\}\\
 F(4)&B_3,\ A_1&\{(\pm e_1\pm e_2\pm e_3)/2\}&\{\pm d/2\}\\
 G(3)&G_2,\ \osp(1|2)&\{\pm e_i:1\le i\le3\}&\{\pm d\}
\end{array}
\]
There is no rationality condition on the squares in the first row.
\end{theorem}
\begin{proof}
The isotropic roots are exactly \(A+B+k\delta\) with
\(A\in\mathcal A,B\in\mathcal B,k\in\Z\). In the first row
a reflection in \(2e_i+l\delta\) changes the corresponding sign
and shifts the mode by \(\pm l\). In the second, a short
reflection negates a spin coordinate and a long one permutes
two coordinates with compatible signs. Their coroot values on
the spin weights belong to \(\{0,1,-1\}\). In the last row
a short reflection in \(G_2\) negates one letter and exchanges
and negates the other two. A long reflection transposes two
letters. Both reflections on the last axis have integral
coroot values on \(d\). Thus each internal reflection permutes
its set of weights up to integral null shifts.
All steps remain internal. The common-degree calculation of
Theorem~\ref{thm:splitD} identifies the intervals and the
union of the internal systems is closed under the operations
defining the integral roots.

On each weight set choose one weight from each opposite
pair as positive. Apply \eqref{eq:typDsigns} to the disjoint
unions of cosets \((v,A)+K\Z\) and \((v,B)+K\Z\), interchanging
them as required. With \(\nu\) given by these signs use
\eqref{eq:typDunit} on exterior crossings, including the
parity factor of Theorem~\ref{thm:typB}. Use identical
internal transports. In the first row use the coroot
argument at internal crossings, with its integral differences.
No nonrational square is used as a shift in a Gamma recurrence.
On the arrow wall the exchanged weights \(A,A'\) are
permuted with mode corrections \(l,-l\). The extra signs
multiply to \((-1)^{2\kappa l}=1\), and the other weight
stays fixed. Equation~\eqref{eq:typDcov} cancels the two
square roots. The same calculation applies with the roles
reversed. An orthogonal weight stays fixed. This proves
independence of the common exposure.

For a finite internal plane to contain an exterior line it
must use one direction from each factor, parallel to \(A\)
and \(B\), respectively. In the first two rows no root of
the first factor is parallel to \(A\). In the third the
first direction must be short. A mixed incidence then
forces the position on the other axis to be integral.
The face is the square of Section~\ref{sec:typB}.
Indeed on \(e_i,d\) divide the form and pairings by two,
obtaining squares \(1,-1\). For positive short labels \(r,s_0\) in the order
\(e_i>d\), the original pairings on \(e_i-d\) at the
upper corner and its \(e_i\)-reflection are
\(x=r+s_0\) and \(y=s_0-r\). Halving both gives the
arguments in \eqref{eq:typBsquare}, with raw quotient
\(y/x\). In the four factors of \eqref{eq:typDunit} the
same scale cancels, giving \(x/y\) for \(e_i\) in \(S\)
and \(-x/y\) for \(e_i\) in \(T\). In the latter case
multiply each short even generator by \((-1)^{n_d}\),
where \(n_d\) is the \(d\)-coefficient of the vertex
displacement. The opposite even edges then differ by
the compensating sign \((-1)^{s_0}=-1\). On other parts use the vertex function
\(\prod_{i=1}^3 t((z,e_i))\).
A short reflection negates three letters, a long one
negates none, and in either case the three mode shifts sum
to zero since \(\sum e_i=0\). The function changes sign
just on short even steps. The parity of \(n_d\) changes
just on short odd steps. A plane supporting both is the
square just treated. This proves the finite comparison by
the two-parameter calculation following \eqref{eq:typBsquare}.

For a parallel family the neutral rank-one algebras coincide,
including the \(\osp(1|2)\) axis in the third row. The
parabolic construction in Section~\ref{sec:excperiod} has
identical neutral factors. There is no parallel exterior
line. The units \(D_\gamma\) of Theorem~\ref{thm:typD}
use only the unaffected weight, the mode and the two signed
values. Their covariance follows from the null shifts checked
above. The inversion product and stabilizer sum give the
vertex units. Descent and Theorem~\ref{thm:ani} on the factors
conclude the proof.
\end{proof}

\section{A tie in the three-axis exceptional system}\label{sec:d21}

\begin{theorem}\label{thm:d21tie}
For the untwisted affinization of \(D(2|1;a)\), at any
nonzero shifted level and any allowed value of \(a\),
a zero pairing with some real isotropic root implies
\eqref{eq:gk}.
\end{theorem}

Write the horizontal roots as
\[
 A_i=2e_i,\qquad B_\epsilon=\tfrac12\sum_{i=1}^3\epsilon_i A_i,
 \qquad k_i=(A_i,A_i)/2,\quad \sum_i k_i=0 .
\]
Include both signs of the axes and all sign vectors \(\epsilon\).
Use \(B=B_{+++}\) after signing the axes so that
\(\beta=B+m_0\delta\) is tied at \(v\).
The \(k_i\) are arbitrary nonzero complex numbers subject to
the displayed relation. Define
\[
 D_i=\{n\in\Z:(v,A_i)+nK\in k_i\Z\},\qquad K=(v,\delta).
\]
Call \(i\) active if \(D_i\ne\varnothing\).
Two different tied lines can be oriented so that their difference
is an affine axis. Its pairing is zero and its reflection interchanges
the two ties. Thus the integral system is generated by \(\beta\)
and the initial axes alone. It stays fixed along steps.
Indeed an even reflection permutes the initial tests by covariance
and preserves the closed system. A tied step preserves all \(D_i\),
since \((A_i,B_\epsilon)=\epsilon_i k_i\), and retains the tie
used for that step.

With no active axis the system is finite. With one active axis \(i\)
the only horizontal projections are among
\(\pm A_i,\pm B,\pm(B-A_i)\). This is the zero set on the
finite roots of a real grading with \(A_i\) of charge zero
and the other two signed axes of charges \(1,-1\), with
signs chosen so that \(B\) has charge zero.
Order the finite roots by this grading with the old order at zero.
All finite changes are outside the system, so the actual Borel
argument of Corollary~\ref{cor:recut} preserves the normalized
character. Apply the two outer maps of Section~\ref{sec:loop}.
The derived horizontal Levi is of type \(A(1,0)\), with
nondegenerate form since the determinant on \(A_i,B\) is
\(-k_i^2\). The complementary Cartan currents have nonzero
shifted form. The Weyl difference is a Levi character and
the shifted form restricts, as follows also by taking the
supertrace on the parabolic radical. All possible vanishing
determinant factors are internal, hence both outer maps are
invertible by the order comparison there, using
Proposition~\ref{prop:directwak}. This reduces the normalized
character to the type \(A\) factor with the restricted form.
Theorem~\ref{thm:matrixperiod} applies and its integral roots
are exactly the original ones by the generating description.

Assume henceforth that axes 1 and 2 are active. Choose
\(m_i\in D_i\) for \(i=1,2\), and set \(m_3=2m_0-m_1-m_2\).
On the horizontal root lattice with basis \(A_1,A_2,B\)
let \(\omega(A_i)=m_i,\ \omega(B)=m_0\). Define
\[
 q\Z=\sum_{i=1}^3\ \sum_{n\in D_i}\Z(n-m_i),\qquad q\ge0 .
\]
Then the integral system consists precisely of
\begin{equation}\label{eq:d21grid}
 g+(\omega(g)+qj)\delta,\qquad g\text{ any finite root},\quad j\in\Z .
\end{equation}
Indeed reflecting \(\beta\) on the first two chosen axes and
adding the result to \(\beta\) gives \(A_3+m_3\delta\) by
isotropic closure. These three reflections give every signed
odd projection at its prescribed mode. Two reflections in
the same axis at modes \(m_i,n\) translate each odd string
by \(\pm(n-m_i)\delta\). This generates all displayed odd
roots and their pairwise sums give all the displayed axes.
Conversely the set is closed by additivity of \(\omega\)
and integrality of the even reflection coefficients.
For \(q=0\) use Theorem~\ref{thm:wholefinite}.

For \(q>0\) move this grid to the modes \(q\Z\).
Choose \(A_i(H)\equiv-m_i\bmod q\) of absolute value
at most \(q/2\). If \(B(H)+m_0\notin q\Z\), change one
entry of largest absolute value by \(q\) in the direction
of zero, using either sign for zero. This gives the desired
congruence on the basis, and
\(\sum_i|A_i(H)|\le3q/2\). Indeed after the change this sum
is at most \(q\) plus the smallest original magnitude.
Every root takes an integral value of magnitude at most \(q\).
Equality can only occur for a changed axis when all original
entries are zero. In this case choose its sign to agree with
the initial small chamber point. The segment and current
automorphism in Corollary~\ref{cor:recut} now apply verbatim.
The only conditions on an actual crossing are nonintegrality
of the even coroot label or nonvanishing of the odd pairing,
both guaranteed by \eqref{eq:d21grid}.

Use the new order and shifted names from now on. The comparison
is with the full three-axis system at
\(L=qK\), under \(\delta'\mapsto q\delta\), with identical
horizontal labels. All steps and all their tests match,
including at later vertices by invariance of the integral system.
The case \(q=1\) is immediate. For \(q>1\) use the full
deformation of Proposition~\ref{prop:flagtest}, changing the
level variation by the factor \(q\). We give the local data
for that proposition.

\subsection*{Transport at a nonzero residue}

\begin{lem}\label{lem:d21transport}
At modes with residue \(t\ne0\) modulo \(q\) and \(2t\ne0\)
there is a normalization by vertex units which contributes
no relative sign to any slide of the simple generators.
For \(q\) odd the full comparison follows.
\end{lem}

\begin{proof}
Write \(x_\gamma(v)=(v+\theta,\gamma)\) including deformation.
Call a root exterior when its mode is not in \(q\Z\).
At every vertex the exterior \(x_\gamma\) is a unit, and
on an exterior even root \(x_\gamma/k_i\) has nonintegral
constant term. Pick signs \(h_t\) with \(h_{-t}=-h_t\) for
the residues in the lemma. Use
\[
 R_\gamma(v)=
 \left(\sqrt{h_t x_\gamma(v)}\right)^{(-1)^{p(\gamma)}} .
\]
A square root here and below is a formal unit in the complete
deformation ring. Choose identical square roots for identical
constant terms and use binomial expansion. Thus the generators
lie over the fraction fields of the completed wall rings.
Multiply raw transport on the arrow \(v\to w\) by
\[
 (-1)^{p(w-v)p(\gamma)}\,R_\gamma(w)/R_\gamma(v).
\]
The opposite product is
\((h_t x_\gamma(v))^{(-1)^{p(\gamma)}}\), so returns cancel
by Section~\ref{sec:twistD}. For an internal crossing use
the same normalization on both sides. For example take
\(R_\gamma=1\) on an initially positive internal root and
\(R_{-\gamma}=x_\gamma^{(-1)^{p(\gamma)}}\).
This gives the required returns over the generic wall field,
and the ratios are units whenever such a crossing is needed
outside the local face. Use the parity factor throughout.

The neutral projection and gallery argument in
Section~\ref{sec:twistD} applies since the new factors are
ratios of vertex functions and satisfy return. The parity
factor cancels the sign of the neutral projection. On a slide
along an even wall, reflection permutes the other crossed
roots of the face without changing their residues.
Its action interchanges the two deformed labels on the wall.
On an isotropic wall the nonorthogonal roots occur in pairs
differing by the wall root, as verified in
Section~\ref{sec:excperiod}. Their residues and arguments
agree and their parities are opposite. Thus all exterior
ratios under consideration cancel on slides.

The unit-minor check in Section~\ref{sec:excperiod} shows that
any two independent horizontal root rows in the three-axis
system extend to a lattice basis. In particular integral
reference points and simultaneous points in the primed dual
lattice exist, and no exterior direction belongs to the span
of the roots of such a face. Compare at \(z,qz\) with matched
small perturbations. The finite Levi test of
Section~\ref{sec:twistD} applies since all internal changes
are identical and the shifted contributions in
\eqref{eq:facecartan} satisfy \(qjK=jL\), with the
corresponding equality of variations.

For example, on an axis--odd face choose an incident
order with an odd simple root \(\zeta\) whose reflection
exposes the nonsimple positive root \(\alpha\).
For the arrow \(v\to w=v-r\alpha\) let \(u_v,u_w\)
denote the old tops. The raw pullback of the exposed
power takes \(u_w\) to
\[
    \frac{e_\zeta f_\alpha^r f_\zeta u_v}
         {c_\zeta(w+\theta,\zeta)} .
\]
Indeed the exposed generators are \(f_\zeta u_v,f_\zeta u_w\),
and applying \(e_\zeta\) recovers the old lower top times
the denominator by \eqref{eq:facecartan}. This scalar
is nonzero in the branch field by independence of the
two forms. The finite identification carries the numerator
and denominator separately to their counterparts.
The common internal normalization therefore also agrees.
The division is needed only on the branch, while the
slice functor itself is defined over the intersection.
For odd \(q\) this gives every prime away from the level direction.

For clarity we give also the parallel test, in a form used
again below. A mixed line splits into single strings since the
shifted level is nonzero. For an even line use the Wakimoto
equivalence and monic coefficient calculation of
Sections~\ref{sec:twistD} and~\ref{sec:excperiod}.
The integral parallel reflections match since the step tests
agree. Take \(D_\gamma=R_\gamma\) on exterior roots of
negative charge for the adapted functional \(\tau\), extending
by reciprocity on positive charges. On a parallel exterior
axis, writing \(a=x_\gamma/k_i\), start with
\[
 D_\gamma^0=R_\gamma/\Gamma(1+a),\qquad
 D_\gamma^0D_{-\gamma}^0
       =h_t k_i\,\sin(\pi a)/\pi .
\]
This is a unit invariant under \((t,a)\mapsto(-t,-a)\)
and under \(a\mapsto a+2r\). Dividing by its consistently
chosen square root gives reciprocal factors without changing
any arrow ratio. All factors are equivariant under the
integral parallel reflections, which preserve residues and
transport the arguments. Hence the inversion product and
stabilizer sum of Section~\ref{sec:twistD} provide simultaneous
vertex units. On an arrow at primed mode \(j\ge0\)
of multiplicity \(r\) the extra raw lift sign is
\((-1)^{(q-1)rj}\), a character of null displacement.
For odd \(q\) this proves the last local test and the
conclusion follows from Proposition~\ref{prop:flagtest}.
\end{proof}

For even \(q\) the remaining exterior modes in primed units
are \(\Z+1/2\). At these modes let \(h_\gamma(v)=\pm1\)
be a function of the undeformed pairing alone, odd under
negation. In \(R_\gamma\) replace \(h_t\) by \(h_\gamma(v)\)
and multiply \(R_\gamma\) by
\(h_\gamma(v)^{o_\gamma}\), where \(o_\gamma\in\{0,1\}\)
is any fixed orientation with \(o_{-\gamma}=1-o_\gamma\).
The opposite product is now
\((-1)^{1-o_\gamma}x_\gamma^{(-1)^{p(\gamma)}}\).
Thus returns still cancel. The square-root parts cancel
on slides as in Lemma~\ref{lem:d21transport}. Writing
\(h_\gamma(v)=(-1)^{H_\gamma(v)}\), the only residual
exponent for a slide is
\begin{equation}\label{eq:d21res}
 \sum_{\gamma\ {\rm crossed\ at\ half\ modes}}
       o_\gamma\big(H_\gamma(w)+H_\gamma(v)\big)\pmod2 .
\end{equation}
In an even reflection pair or a mixed triangle the two
differences of \(H\) coincide. Thus a reversed slide has
the same sign. We give two constructions for this exponent.

\subsection*{An additive sign on the pairing group}

\begin{lem}\label{lem:d21sign}
Put \(\Lambda=\sum_i\Z k_i+\Z L\). If \(q\) is even and
\(L\notin2\Lambda\), the local tests hold.
\end{lem}

\begin{proof}
Choose an additive character \(\chi:\Lambda\to\Z/2\)
with \(\chi(L)=1\) by linear algebra modulo two.
The horizontal pairings at every vertex belong to \(\Lambda\).
Indeed this holds on \(A_1,A_2,B\) at the initial label
by the reindexing and the tie, and all pairings of roots
belong to \(\Lambda\). At the half modes set
\[
 H_\gamma(v)=\chi\big((v,\gamma)-L/2\big),\qquad
 o_\gamma=\mathbf1_{\gamma<0}
\]
using initial positivity. The orientation reverses the sign
of \(h\) as required, since
\(\chi(-(v,\gamma)-L/2)=H_\gamma(v)+1\).
Write \(c_i=\chi(k_i)\), so \(\sum c_i=0\bmod2\).
For an arrow at \(g+j\delta'\) with displacement multiplicity
\(r\) the difference in \eqref{eq:d21res} is
\(r\chi((g,\gamma))\).

We compute the sign at an integral dual point \(z\)
of \(g(z)=-j\), \(j\ge0\). For \(g=B_\epsilon\)
choose the three representatives \(\eta=\epsilon_i A_i\).
For \(g=sA_i,\ s=\pm1\), choose the two representatives
\[
       \eta_\pm=(sA_i+A_k\pm A_l)/2 ,
       \qquad \{i,k,l\}=\{1,2,3\}.
\]
If \(c_i=1\), take \(k\) to be the other index with \(c_k=1\).
Otherwise keep the same choice of \(k\) for both signs \(s\).
These represent precisely the nonorthogonal packets up to
simultaneous negation, with the other member \(\eta-g\).
Set \(b_\eta=\chi((g,\eta))\), equal to \(c_i\) in the
corresponding packet. For \(u\in\Z+1/2\) the modes of the
two members in primed units are \(u,u-j\). Their initial
orientations differ exactly for \(0<u<j\). On the wall
both have evaluation \(\eta(z)+u\). Thus the relative
exponent between two integral points, divided formally
into \(r\) equal contributions, is the difference of
\[
 S_g(z)=\sum_\eta b_\eta C_j(-\eta(z)),\qquad
 C_j(x)=\min(j,\max(0,x)).
\]
Indeed \(C_j(-\eta(z))\) counts the half-integers in
\((0,j)\) smaller than \(-\eta(z)\). No endpoint correction
occurs in this count.

Put \(f(x)=(|x|-x^2)/2\) on the integers and
\(T(z)=\sum_i c_i A_i(z)\bmod2\). For integer \(x\),
\[
 C_j(x)\equiv f(x)+f(x-j)+f(j)+jx\pmod2
\]
for all \(j\ge0\). Indeed \(2C_j(x)=j+|x|-|x-j|\) gives
the exact difference
\[
 f(x)+f(x-j)+f(j)+jx-C_j(x)=|x-j|-(x-j)^2,
\]
which is even for every integral \(x\).
In each list
\(\sum b_\eta=0\bmod2\). The first two \(f\)-terms
therefore give the contribution of all horizontal lines
weighted by their pairings, with zero weight on omitted lines.
For an odd wall the last term gives \(jT(z)\).
For an even wall with \(c_i=1\) it gives
\(j(sA_i(z)+A_k(z))=jT(z)\bmod2\). If \(c_i=0\)
but the other two values are one, then \(T(z)=A_i(z)\bmod2\)
because \(2B(z)\) is even. Define \(d_g=1\) just for
this last type of even wall and \(d_g=0\) otherwise.
We obtain
\[
 S_g(z)+d_gj =
 \sum_{\ell\ {\rm horizontal\ lines}}
        \chi((g,\ell)) f(\ell(z)) + g(z)T(z)\pmod2 ,
\]
where either representative of each line gives the same
answer. In particular the right hand side is an additive
function of the horizontal displacement \(g\) at fixed \(z\).
At the integral reference point \(z_0\) multiply the ambient
generator by \((-1)^{r(S_g(z_0)+d_gj)}\). At a common
integral exposure all the resulting signs are now absorbed
by one vertex character. This proves the finite tests.

For a parallel even prime take \(z=z_0+M\tau\) as in
Section~\ref{sec:twistD}. Each \(C_j\) in the even list
is either \(0\) or \(j\) for large \(M\), determined by
\(\eta_\pm(\tau)\), independent of \(s\) because \(\tau(A_i)=0\).
Thus the sign exponent is a fixed multiple of \(rj\) on this
line. The raw lift sign has the same property. The proof
with \(D_\gamma\) in Lemma~\ref{lem:d21transport} still
applies. In the far gallery all crossed exterior modes are
initially positive so \(o_\gamma=0\). On the parallel half
modes the opposite product for the square-root part divided
by \(\Gamma(1+a)\) is \(h_\gamma(v)k_i\sin(\pi a)/\pi\).
It is unchanged by \(a\mapsto a+2r\) since \(\chi(2rk_i)=0\),
and is invariant under simultaneous negation. In defining
reciprocal factors use the square-root part on both signs
before dividing by the square root of this product.
The nonparallel factors of negative charge use the same
square-root part, extended by reciprocity as before.
Equivariance holds because the signs are functions of
the pairings. This proves the assertion.
\end{proof}

\subsection*{Three isolated axes}

\begin{lem}\label{lem:d21center}
If \(q\) is even and \(L\in2\Lambda\), the local tests
still hold.
\end{lem}

\begin{proof}
First the \(k_i\) cannot be commensurable. Otherwise rescale
them to relatively prime integers. The hypothesis gives
\(L\in\Q\) with even numerator and odd denominator, since
an odd multiple lies in \(2\Z\). At least two \(k_i\) are
odd and at least two axes are active. For every active
axis with \(K/k_i\in\Q\), its mode period, the denominator
of \(K/k_i\) in lowest terms, is divisible by \(q\).
Consequently \(L/k_i\) has odd numerator since \(q\)
is even. This contradicts the choice of an active odd \(k_i\).

Hence each two \(k_i\) are rationally independent.
If \(L\in\Q k_i\), the other two axes have at most one
initial mode each. Axis \(i\) must then be active, since
otherwise the definition would give \(q=0\) after numbering
the active axes first. An odd multiple of \(L\) lies in
\(2\sum_j\Z k_j\), hence in \(2\Z k_i\) by independence,
again impossible. Thus every axis has at most one initial
mode, all three are active, and the discrepancy of the third
mode from that forced by the first two is \(\pm q\).
This remains true after reindexing, with discrepancy \(\pm1\)
in primed units.

Write \(\alpha_i=A_i+n_i\delta'\) for the unique initial
axes in the new coordinates. Center the real arrangement
at their intersection \(P\), using \(y_i=\alpha_i(z)\)
as coordinates. Set
\[
 C_\epsilon=\tfrac12\sum_i\epsilon_i\alpha_i,\qquad
 \beta_\epsilon=C_\epsilon+\delta'/2,\qquad
 N_i(v)=(v,\alpha_i)/k_i .
\]
Here and below primed vectors are evaluated by their images
when paired with ambient labels. The discrepancy shows that
the primed odd roots are the \(C_\epsilon\) at strictly
half-integral translates and the half-residue exterior odd
roots are at integer translates. An initial tie can be
oriented as some \(\beta_\epsilon\). Fix integers \(b_i\)
given by \(\epsilon_i N_i\) there, so
\(\sum_i b_i k_i=-L\). They are pairwise distinct, since
equality of two would give \(L\in\Q k_i\) for the third.

Every reached label can be written
\[
 N_i(v)=\epsilon_i(t+b_i),\qquad t\in\Z,\qquad
 (v,\beta_\epsilon)=0 .
\]
An axis reflection flips the corresponding sign and a step
in the direction \(\mp\beta_\epsilon\) changes \(t\) by
\(\mp1\). The only other possible tie line comes from a
zero axis label by the difference-of-ties observation at the
start of this section. In particular all the axis modes stay
fixed. The parameter \(t\) is unique, since equality of
all \(|t+b_i|\) at two distinct integers would force all
\(b_i\) equal. The signs are determined except at the one
possible zero coordinate. Equal horizontal labels at a
fixed level give equal full labels here by preservation of
the norm and nonvanishing of the level.

We choose the function \(H_\gamma(v)=H((v,\gamma))\)
on the half residue with \(H(-x)=1+H(x)\) modulo two.
For the four central odd lines, oriented as
\(C_\epsilon,C_{\epsilon^1},C_{\epsilon^2},C_{\epsilon^3}\)
where a superscript flips the indicated sign, the arguments are
\[
 X=-L/2,\qquad Y_i(t)=X-(t+b_i)k_i .
\]
Choose \(H\) so that
\begin{equation}\label{eq:d21four}
 H(X)+\sum_i H(Y_i(t))=1\pmod2
 \qquad(t\in\Z).
\end{equation}
Here is the consistency check. The only equality with
\(X\) occurs at \(t=-b_i\), and equality with \(-X\)
is impossible. For distinct \(i,j\), equality
\(Y_i(t)=Y_j(u)\) forces both sides to be \(X\).
The relation \(Y_i(t)=-Y_j(u)\) forces
\(t=u=-b_l\) for the remaining index \(l\), by writing
\(-L=\sum b_i k_i\) and using independence. On one
line there are no opposite values since \(L\notin\Q k_i\).
Thus at \(t=-b_i\) the condition holds automatically, with
two arguments equal and the other two opposite. Elsewhere
the signs may be chosen independently for each \(t\).
Extend to all other nonzero arguments by negation.
It follows that
\begin{equation}\label{eq:d21tet}
     \sum_{\eta_2=+1} H((v,C_\eta))=0\pmod2 .
\end{equation}
Indeed choosing the indicated representatives reverses
either one or three of those in \eqref{eq:d21four}.

Orient every half-residue root by positive centered mode,
taking \(o_\gamma=0\) for that orientation. At centered
mode zero, which occurs here only for the odd roots,
take \(o_{C_\eta}=\mathbf1_{\eta_1=-1}\).
Choose the reference for an axis at \(P\), perturbed
in its wall. For axis 1 take \(y_2>|y_3|\) there.
Choose the reference for a tied odd line at
\(\epsilon_i y_i=-1/3\) for all \(i\).
Small generic perturbations in these walls are understood.
An unoriented tied edge from \(t\) to \(t-1\) on the
\(\epsilon\) sheet receives the additional generator sign
with exponent
\begin{equation}\label{eq:d21edge}
 \mathbf1_{\epsilon_1=-1}
 \big(H(Y_2(t))+H(Y_2(t-1))\big)\pmod2 .
\end{equation}
The description is independent of whether this or the
opposite orientation is positive in the original system.

We verify the finite tests. Two axis arrows use a common
exposure near \(P\). Sliding on axis 2 or 3 across a central
odd packet gives zero in \eqref{eq:d21res}, because the
two orientations agree under that axis reflection.
For axis 1 the two packets are indexed by the sign of the
third coordinate when the second is positive. One can keep
\(y_2>|y_3|\) for the face of axes 1 and 3. At the face
of axes 1 and 2 this choice need not be possible. We
therefore give the full commuting-square check below.

On axis 1 the packet indexed by \(\eta_3=\pm1\) contributes
\[
 H((v,C_{+,+,\eta_3}))+H((v,C_{-,+,\eta_3})) .
\]
This follows from \eqref{eq:d21res} because the reflection
interchanges the two arguments and their orientations differ.
The two packet contributions are equal by \eqref{eq:d21tet}.
Reflection in axis 2 or 3 permutes them, reversing both
representatives if necessary, so each contribution is
invariant under that reflection. Thus on a commuting square
opposite edges have equal sign. These signs are absorbed
by vertex signs, also when an axis is fixed and its edge
is absent.

For a face with axis \(i\) and \(\beta_\epsilon\), the
other odd line is \(\beta_{\epsilon^i}\). Take \(j=1\)
if \(i\ne1\), and \(j=2\) if \(i=1\). Let \(l\) denote
the remaining index. Use the common point
\[
 y_i=0,\qquad \epsilon_j y_j=-1/2-d,\qquad
 \epsilon_l y_l=-1/2+d,\qquad 0<d<1/6 .
\]
Perturb within the face and then within the relevant walls.
On the axis slide only the central odd packets can contribute,
since the other axes are orthogonal and noncentral odd
exterior modes of this residue are too far away.
For \(i\ne1\) the contributions vanish as above. For \(i=1\)
the second coordinate dominates the third at both endpoints.
Hence both central packets or neither are crossed, and
their total is zero by \eqref{eq:d21tet}.

On the odd wall slide from its reference, the only half-residue
packet crossed is
\[
 \epsilon_j\alpha_j+\delta'/2,\qquad -C_{\epsilon^j}.
\]
Indeed among the three signed axis coordinates only the
\(j\)-th passes \(-1/2\), and the other odd evaluations
on the wall are determined by
\(C_{\epsilon^k}(z)=-1/2-\epsilon_k y_k\).
This packet contributes
\[
   o_{-C_{\epsilon^j}}\,
      \big(H(Y_j(t))+H(Y_j(t-1))\big).
\]
On the reflected sheet the same formula uses
\(\epsilon^i\) in the orientation. For \(i\ne1\) the two
orientations agree and so do the corrections
\eqref{eq:d21edge}. For \(i=1\) the orientations differ
and the difference is cancelled by \eqref{eq:d21edge},
since \(j=2\). Thus the corrected odd edges on the two
sheets have equal signs, and the joining axis edges have
sign one. These signs come from vertex signs obtained by
successively multiplying the common odd signs along the
integer parameter \(t\), using the same value on both
sheets. At \(t=-b_i\) the two sheets meet and the assigned
values agree.

For completeness this accounts for every local component.
A plane of two different odd projections contains an axis,
by taking the sum or difference with suitable signs. If its
mode is inactive, there cannot be two odd ties at a vertex
of that component, and each tie persists along its own
string. If the axis is active and an odd arrow occurs,
reflection gives exactly the pair of odd lines used above.
The two-axis plane has no other directions. In these
statements one may restrict the assignments on the full
strings or squares to the finite interval under study.
At a prime containing the level direction each component
has only one active translate on the remaining horizontal
line, since all axes are isolated and odd ties persist.
The single-wall test suffices. This proves the lemma.
\end{proof}

\begin{proof}[Conclusion of Theorem~\ref{thm:d21tie}]
The finite and one-axis reductions leave precisely the
grids \eqref{eq:d21grid} with positive period. The three
lemmas supply the compatible identifications on every
interval for those grids. Proposition~\ref{prop:flagtest}
and the inverse current reindexing prove \eqref{eq:gk}.
\end{proof}

\begin{example}
Take \(k_1=1,\ k_2=\sqrt2,\ k_3=-1-\sqrt2\), \(K=1+2\sqrt2\),
and \((v,A_1)=2,\ (v,A_2)=4\sqrt2,\ (v,A_3)=-2-4\sqrt2\).
The root \(B\) is tied. The initial modes are \(0,0,2\),
respectively, each unique. Thus \(q=2\), and
\(L=2+4\sqrt2\in2\Lambda\). The central arrangement of
Lemma~\ref{lem:d21center} applies even though no axis has
two initial modes. In particular the period here arises from
the discrepancy of three isolated modes.
\end{example}

\section{Horizontal subsystems of the exceptional four-axis algebra}
\label{sec:fproj}

Use \(e=e_1,f=e_2,g=e_3\) and \(b=(d+e+f+g)/2\).
Thus \(e^2=f^2=g^2=2,\ d^2=-6\). In this section the
ambient algebra is \(F(4)^{(1)}\) with a mixed tie.
If \(K\notin\Q\), the initial projections admit no rational
relation giving a nonzero total mode. Otherwise pairing the
relation with \(v\) would make \(K\) rational. Their modes
extend to a linear functional of the projections, and all
closure operations respect this graph. Thus the integral
system is finite. Henceforth \(K=p/q\) in lowest terms,
\(q>0\). Name the signs so that \(b+t\delta\) is tied. Put
\[
 r_i=q(v,e_i)\pmod{\Z},\qquad
 P=\{a\text{ a finite root}:q(v,a)\in\Z\}.
\]
We first retain \emph{all} modes of \(P\). This avoids
assuming that the integral system itself has a uniform
period. A root outside this list has nonintegral pairing
at every mode after every root displacement. The form is
integral on the whole root lattice, and every even half-square
is integral. Thus all steps and all operations generating the
integral system stay in this list.

\begin{prop}\label{prop:Fproj}
If \(P\) is proper, the normalized character equals the
product for the untwisted currents of the components of
\(P\), with restricted shifted pairings, inherited order
and common degree.
\end{prop}

We give the small linear calculations needed for the proof.
Use the basis \(e,f,g,b\) of the finite root lattice.
Write \(b_I=b-\sum_{i\in I} e_i\), so \(b_\varnothing=b\).
In subscripts use the letters \(e,f,g\) for the indices.
The tests for \(e_i,e_i-e_j,e_i+e_j,d,b_I\) are respectively
\[
 r_i=0,\quad r_i=r_j,\quad r_i=-r_j,\quad
 r_1+r_2+r_3=0,\quad\sum_{i\in I} r_i=0 .
\]
In the next table a triple represents the pattern of these
tests at the indicated numerators over 12. The entries do
not restrict the actual denominators. Write \(A_j\) for
an ordinary factor, \(L_j\) for the roots of
\(\gl(j|1)\), and \(D_*\) for the three-axis system
with doubled axes \(e,f+g,d\). A single odd line uses
the full Cartan realization of \(L_1\).

\begin{center}\small
\begin{tabular}{@{}lll@{}}
\toprule
Pattern & Components & Nonzero values of \(h_x\) in the chosen orientation\\
\midrule
\(0,0,1\)&\(\osp(2|4)\)& \(d:8,\ b_g:11,\ b_{fg}:3,\ b_{eg}:3,\ b_{efg}:11\)\\
\(0,1,1\)&\(L_2+A_1\)& \(b_g:9,\ b_f:9,\ b_{eg}:1,\ b_{ef}:1\)\\
\(0,1,2\)&\(L_2\)& \(b_g:9,\ b_f:9,\ b_{eg}:1,\ b_{ef}:1\)\\
\(0,1,11\)&\(D_*\)& \(g:8,\ b_f:9,\ b_{ef}:1\)\\
\(0,6,6\)&\(D_*+A_1\)& \(g:8,\ b_f:9,\ b_{ef}:1\)\\
\(1,1,1\)&\(L_1+A_2\)& \(b_g:8,\ b_f:8,\ b_e:8\)\\
\(1,1,2\)&\(L_1+A_1\)& \(b_g:8,\ b_f:8,\ b_e:8\)\\
\(1,1,10\)&\(L_2+A_1\)& \(b_g:12,\ b_f:12,\ b_e:12\)\\
\(1,1,11\)&\(L_3\)& \(g:8,\ b_f:14,\ b_e:10,\ b_{efg}:4\)\\
\(1,2,3\)&\(L_1\)& \(b_g:8,\ b_f:8,\ b_e:8\)\\
\(1,2,9\)&\(L_2\)& \(b_g:12,\ b_f:12,\ b_e:12\)\\
\(1,2,10\)&\(L_2\)& \(g:8,\ b_f:8,\ b_e:12,\ b_{efg}:4\)\\
\(1,6,6\)&\(L_2+A_1\)& \(g:8,\ d:8,\ b_f:8,\ b_e:8,\ b_{efg}:8\)\\
\(4,4,4\)&\(L_2+A_2\)& \(b_g:12,\ b_f:10,\ b_e:9\)\\
\(6,6,6\)&\(L_4\)& \(e:6,\ f:2,\ g:4,\ d:8,\ b_g:8,\ b_f:8,\ b_e:8,\ b_{efg}:8\)\\
\bottomrule
\end{tabular}
\end{center}

To see exhaustiveness up to permutation, two zero residues
give the first row. With exactly one zero, the other two
are equal, unrelated, opposite or both of order two, in
the next four rows. With no zero and no opposite pair,
group equal entries. If their sum vanishes there are
three multiplicity patterns \(3,2+1,1+1+1\), represented
by \((4,4,4),(1,1,10),(1,2,9)\). Otherwise the analogous
representatives are \((1,1,1),(1,1,2),(1,2,3)\).
With an opposite pair the sum cannot vanish. A pair of
order two gives \((1,6,6)\) or \((6,6,6)\). Otherwise
the third residue either repeats a member or has no
relation to the pair, giving \((1,1,11)\) or \((1,2,10)\).

For the first row use \((e+f)/2,(e-f)/2\) as symplectic
letters and \((d+g)/2\) as the orthogonal letter, reversing
the form. The doubled axes of \(D_*\) have squares
\(2,4,-6\) with sum zero. For \(L_j\) choose \(j\) signed
odd representatives with all pair differences roots.
For \(j=3,4\) these are respectively
\[
 (b,b_{fg},b_{eg}),\qquad(b,b_{fg},b_{eg},b_{ef}).
\]
In these two tuples all differences have square four. For \(j=2\) choose the
sign giving the unique even difference. Their Gram matrices
are the standard type \(A\) matrices up to scale. The
remaining components in the table are orthogonal to these
lists and independent of them. For a lone isotropic root
retain a dual Cartan coordinate by choosing a second null
vector paired to one with it in the orthogonal complement
of the ordinary components. Unused Cartan currents have
perfect oscillator forms at nonzero shifted level.

Each \(h_x\) is a linear function on the root lattice
modulo two. Its coefficients on \(e,f,g,b\) are the bits
of the indicated integer starting at the units bit. A missing
entry means zero on the representatives
\[
      e,f,g,d,\quad e_i\pm e_j\ (i<j),\quad b_I .
\]
Put \(h_{-x}(u)=h_x(u)+(x,u)\) modulo two. For \(x\) exterior
and \(a\in P\), the identities used below are
\begin{equation}\label{eq:Fsign}
\begin{aligned}
 h_x(a)&=0 &&((x,a)=0),\\
 h_x(a)&=h_{s_a x}(a) &&((a,a)\ne0),\\
 h_x(a)&=h_{x\pm a}(a) &&((a,a)=0,\ x\pm a\text{ a root}).
\end{aligned}
\end{equation}
For instance, in the last row with \(x=e\), \(a=b_{ef}\)
one has \(x+a=b_f\) and both bits are one.
For a vector \(u\) with coordinates \(u_1,\ldots,u_4\) put
\[
 c(u,w)=2\sum_{i\le3}u_iw_i+u_4\sum_{i\le3}w_i+
                                  w_4\sum_{i\le3}u_i .
\]
Let \(R\) be the signed list of 36 vectors above, using
\(d=(-1,-1,-1,2)\). The three counts of tested pairs are
\(988,1016,1472\), respectively. Here is the entire finite
substitution for \eqref{eq:Fsign}.
\begin{quote}\small\ttfamily
for each row with triple r and bit table h\\
\hspace*{1em}P = vectors a in R with sum(r[i]*a[i], i=1..3) divisible by 12\\
\hspace*{1em}for x in R outside P and a in P\\
\hspace*{2em}if c(x,a) = 0 then check h[x](a) = 0\\
\hspace*{2em}else if c(a,a) is nonzero then\\
\hspace*{3em}y = x - (2*c(x,a)/c(a,a))*a\\
\hspace*{3em}check y in R outside P and h[x](a) = h[y](a)\\
\hspace*{2em}else\\
\hspace*{3em}take the unique y among x+a, x-a in R\\
\hspace*{3em}check y outside P and h[x](a) = h[y](a)
\end{quote}

\begin{proof}[Proof of Proposition~\ref{prop:Fproj}]
The finite roots in \(P\) form the list of nonzero root
spaces of the fixed algebra of the diagonal automorphism
acting by \(\exp(2\pi\mathrm i q(v,x))\) on a root \(x\).
This assertion uses no finite-order assumption. In
particular whenever two listed roots add to an ambient
root, the sum is on the list. Their brackets are the
inherited brackets. To identify the finite derived parts,
take simple root vectors in the indicated systems and
normalize their opposites by the invariant form.
The cross brackets of unlike simple and opposite simple
vectors vanish by closure. They therefore give the
contragredient presentation before the maximal ideal
disjoint from the Cartan is factored out. The image has
dimension at most the Cartan dimension plus the number
of roots in the displayed type, by the ambient root
multiplicities. The contragredient quotient already has
that dimension. This proves the identification, using a
full Cartan for the single odd line. It also verifies the
choice of common root vectors on the finite faces.
Their Cartan actions are identified by \eqref{eq:facecartan}
with the restricted shifted form, using the Weyl vector of
each factor in its own incident chamber.

Use Remark~\ref{rem:transfer} and the common-degree proof
of Theorem~\ref{thm:splitD}, with degree recovery in each
orthogonal factor. Keep the internal normalizations the
same. For an exterior crossing \(\gamma=x+k\delta\)
on an arrow \(v_1\to w_1\), use the Gamma ratio of
Section~\ref{sec:excperiod}, with sign
\[
 (-1)^{p(w_1-v_1)p(\gamma)+h_x(\overline{w_1-v_1})},
\]
where the bar takes the horizontal part. This changes
the old normalization by a vertex sign, since \(h_x\)
is linear. It gives the correct return by the rule for
\(h_{-x}\). The parity term cancels the sign from neutral
projection. On a slide along an internal wall the exterior
crossings are paired by its reflection or in the triangles
of Section~\ref{sec:excperiod}. The other member stays
exterior by the residue test. Their Gamma ratios cancel
as there and \eqref{eq:Fsign} cancels their two signs.
A perpendicular singleton contributes one. This proves
that matching simple powers at any common exposure gives
the same branch identification.

Off the level direction every internal plane is saturated
in the ambient real roots through it except possibly a plane
of \(e_i+e_j,e_i-e_j\). Indeed, by the minor calculation
of Section~\ref{sec:excperiod} in every other case the
integer span is saturated in the horizontal root lattice.
Projection from the plane is injective. If an extra short
line occurs in the exceptional plane, both long directions
cannot have integral coroot values. Those values would
make both long pairings even and their half-sums integral.
The short line would be internal. No step on one long
direction changes the other pairing. Therefore each local
part uses at most one direction, which can be exposed on
the required side of the other. This gives the single-line
test. In all other cases apply the identical finite Levi
argument of Section~\ref{sec:twistD}.

At a parallel prime an isotropic family has just the
single-string test. Let \(a\) be an active ordinary
projection and \(\tau\) an adapted functional with kernel
on the root list equal to its line. The neutral current
algebra is unchanged. All exterior roots are nonparallel.
To check the vertex units explicitly, on the projections
\(x\) with \(\tau(x)<0\) choose integers \(m_x\) lifting
\(h_x(a)\) so that \(m_{s_a x}=-m_x\). This is possible
by \eqref{eq:Fsign}, taking zero at fixed points. With
\(y=(z+\theta,\gamma)\) put
\[
 D_\gamma(z,\theta)=R_\gamma(y)
   \exp\!\left(\pi\mathrm i\,m_x\,y/(a,x)\right)
       \qquad(\gamma=x+k\delta,\ \tau(x)<0),
\]
omitting the exponential when \((a,x)=0\). For the
other sign use reciprocity. The exponential denotes its
formal expansion about the constant term. At a displacement
\(r(a+j\delta)\) its ratio is \((-1)^{r h_x(a)}\).
Since both \(m_x\) and \((a,x)\) change sign under
the horizontal reflection, the units are equivariant
under every active affine reflection. Thus they give
the required inversion product of Section~\ref{sec:twistD}.
There are no omitted parallel factors. The neutral
projection and spectator removal there, with the same
restricted shifted form, now give the parallel comparison.
Proposition~\ref{prop:flagtest} proves the assertion.
\end{proof}

\section{All periods of the four-axis system}\label{sec:Fperiod}
\begin{theorem}\label{thm:Fcomplete}
For \(F(4)^{(1)}\) the comparison \eqref{eq:gk} holds at
every nonzero shifted level in the stated order conventions.
\end{theorem}
\begin{proof}
Use Theorem~\ref{thm:typExc} without a tie. With a tie
and proper \(P\) apply Proposition~\ref{prop:Fproj}.
The integral system of the product is exactly the
original one since its components contain the initial
roots and are closed under the generating operations.
Apply Theorems~\ref{thm:matrixperiod}, \ref{thm:ani},
\ref{thm:d21tie} and Corollary~\ref{cor:fullD} as appropriate.
The three-axis component, if present, contains the given
tie. The irrational case was dealt with at the start of
Section~\ref{sec:fproj}.

Suppose now \(q(v,e_i)\in\Z\) for all \(i\). First consider
integral horizontal pairings on the root lattice. The integral
system is the full set of modes in \(q\Z\). Indeed only these
modes can occur. Every short \(e_i\) occurs at every such
mode, and its coroot takes values \(\pm1\) on the odd roots.
Hence the short reflections from a single tie give all odd
roots at these modes, including the single-period translations.
The signed differences and sums in Section~\ref{sec:excperiod}
supply the remaining even projections at all these modes.
For odd \(q\) Theorem~\ref{thm:excperiod} already proves the
period equality. For even \(q\) the matching of steps, the
Gamma recurrence, the gallery construction and the cancellation
of all ratios on slides are unchanged. We give the additional
sign and intersection arguments.

\smallskip\noindent
\emph{Signs at the integral positions.}
Use the parity correction of Corollary~\ref{cor:evenD}.
Modulo the radical of the integral pairing reduced modulo
two, the root lattice is a two-dimensional alternating space.
The three nonzero classes on the roots up to sign are
\[
 \mathcal C=\{e,f,g,d\},\qquad
 \mathcal Y=\{b_I: |I|\text{ even}\},\qquad
 \mathcal Z=\{b_I: |I|\text{ odd}\}.
\]
Indeed \(e,f,g,d\) have equal classes, the classes of
\(e,b\) pair to one, and the long two-letter roots lie
in the radical. For an integral dual point \(z\) put
\(n_U(z)=\tfrac12\sum_{x\in U}|x(z)|\).
These are integers since the three sums of representatives
are \(2b,2d,2d\). Define \(\lambda_z\)
on the zero class by zero and on a nonzero class \(U\)
by \(n_V(z)+n_W(z)\) modulo two, where \(V,W\) are the
remaining classes. This is linear since its three values
sum to zero.

For an arrow with root \(a+j\delta'\), \(j\ge0\), and
multiplicity \(r\), take an integral reference \(a(z_0)=-j\).
Multiply the ambient generator at the reference by
\((-1)^{r\lambda_{z_0}(a)}\).
At every other matched integral point \(z,qz\) of this
wall the relative sign is then
\begin{equation}\label{eq:Fcharacter}
                      (-1)^{r\lambda_z(a)} .
\end{equation}
For a two-letter root all pairings are even. Otherwise
only \(V,W\) pair oddly with \(a\). Orient these lines
in four pairs \(x,x-a\) with \(x\) from \(V\).
For \(a\) an axis the pairs are odd lines exchanged by
reflection. For \(a\) odd take each signed axis matching
the sign in \(a\) and subtract \(a\) to obtain its partner.
Interchanging the two classes replaces \(x\) by \(a-x\).
The modes \(k,k-qj\) contribute to the relative orientation
sign exactly for \(0<k<qj,\ q\nmid k\). The two evaluations
vanish together at \(k/q=-x(z)\). Up to a constant the count
for one pair at \(z\) is
\[
 (q-1)\big([-x(z)]_+-[-(x-a)(z)]_+\big)
       =(q-1)\frac{|x(z)|-|(x-a)(z)|+j}{2}.
\]
Subtract the same expression at \(z_0\). Summing over four
pairs the term \(2j\) drops out modulo two. This proves
\eqref{eq:Fcharacter}, a single vertex character for all
incident generators.

\smallskip\noindent
\emph{Intersections.}
The minor list of Section~\ref{sec:excperiod} gives integral
simultaneous points except possibly for \(e_i+e_j+l\delta'\)
and \(e_i-e_j+m\delta'\) with \(l-m\) odd. The two long
pairings then have opposite parity at every vertex since
their difference is \(2(v,e_j)+(l-m)p\) with \(p\) odd.
The directions are orthogonal and each local part uses at
most one direction. The added ambient short roots at the
half positions have nonintegral pairings. One can expose
the active root alone keeping the other on its prescribed
side. All other faces use the finite Levi test with
\eqref{eq:facecartan} at matched modes \(qj,j\) and the
character \eqref{eq:Fcharacter}.

For a parallel axis take \(z=z_0+M\tau\) far out as in
Section~\ref{sec:twistD}. In the four pairs the count
before multiplication by \(q-1\) is \(j\) when
\(x(\tau)<0\) and zero otherwise. The parity of the number
of negative evaluations is unchanged upon negating all
four representatives. Hence \eqref{eq:Fcharacter} is a
fixed sign to the power \(rj\). For a two-letter root
it is trivial. The extra ordinary lift sign is
\((-1)^{(q-1)rj}\). Both signs are characters of the
degree displacement. The reciprocal factors of
Section~\ref{sec:excperiod} are units with unchanged
ratios, requiring only integral half-squares and
nonintegral exterior pairings. The inversion product
there and the single-string test on isotropic lines
complete the proof for integral horizontal pairings.

\smallskip\noindent
\emph{Moving the origin.}
For the general full projection choose \(H_i=e_i(H)\in\Z\)
with \(pH_i\equiv q(v,e_i)\bmod q\) and \(|H_i|\le q/2\).
At every equality \(|H_i|=q/2\) take the sign of \(e_i(h_0)\)
at the initial small regular point \(h_0\). Only then choose
\(H_d=d(H)\equiv-2t-\sum H_i\pmod{2q}\) with \(|H_d|\le q\).
If \(|H_d|=q\), take the sign of \(d(h_0)\).
Then \(b(H)\in\Z\),
\(b(H)+t\in q\Z\), and all regraded horizontal pairings
\((v,a)-K a(H)\) are integral. In the original order the
integral system is exactly
\[
              a+(-a(H)+qj)\delta .
\]
The generation argument at the beginning of the proof
applies to this unoriented list by adding \(a(H)\) to
indices. Consider the corresponding period algebra in
the order given by \((h_0-H)/q\).

Move to \(H+\varepsilon(h_0-H)\) in the ambient system,
tracking the induced chamber on the period list.
For an even projection \(a\) we have \(|a(H)|\le q\).
If equality holds for a signed two-letter root, both
signed entries attain \(q/2\) in absolute value with
the same sign. By the first boundary choice this is
also the sign of \(a(h_0)\). For \(a=\pm d\) the second
choice gives the same conclusion. Thus
\(|a(h_0)-a(H)|<q\) for sufficiently small \(h_0\).
Along the segment the retained root has value
\[
       qj+s\big(a(h_0)-a(H)\big),\qquad
                         \varepsilon\le s\le1 .
\]
Its sign is fixed for \(j\ne0\), and for \(j=0\) this
follows from regularity of \(h_0\). Hence every even
crossing is external. So are the
odd crossings off the list, since every root displacement
preserves nonintegrality there. At a retained odd crossing
\(\gamma\) use the same odd reflection on both sides.
If the current pairing is nonzero the shifted labels
stay fixed. If it vanishes the highest weights stay fixed
and the shifted labels change by the matching roots.
A tie persists in either case. To see the equivalence of
the two character assertions at a zero pairing, multiply
the old normalized characters by \(1+X^\gamma\) and the
new ones by \(1+X^{-\gamma}\). These give the same series
since the common denominator factors and the simple module
are unchanged. Both products are coefficientwise defined
since the exceptional odd factor has been removed and the
other positive roots are common. Cancel in the appropriate
positive completion. Thus the comparison transports in
both directions. The integral reindexing of
Corollary~\ref{cor:recut} now gives the standard loop
orders, integral horizontal pairings and a tie. The
period equality proved above applies.
\end{proof}

\smallskip\noindent
\emph{Choice of representatives at the boundary.}
Take \(K=1/2\) and let the pairings of \(v\) with
\(e,f,g,d\), in that order, be \((1/2,3/2,0,-2)\).
Then \((v,b)=0\) and the coroot label of \(e+f\) is one.
At \(h_0=(4,3,2,16)/100\) the choice \(H=(-1,-1,0,2)\)
satisfies both congruences and the sign rule for \(H_d\)
but violates the rules for \(H_e,H_f\). Along
\((1-s)h_0+sH\) the retained even root \(e+f\) takes the value
\[
              \frac{7}{100}(1-s)-2s ,
\]
which vanishes at \(s=7/207\). Applying both sign rules
gives \(H=(1,1,0,2)\). This preserves \(b(H)\equiv0\bmod 2\)
and keeps \(e+f\) positive throughout the segment.

\begin{example}
At \(K=1/2\) with zero horizontal pairings, the integral
roots have even modes. On the comparing face of
\(e_1+e_2,e_1-e_2+\delta'\) the first coroot has label
zero and the second has label \(1/2\). The two additional
ambient short pairings are half-integral. After any root
displacement the two long pairings still differ by an odd
integer. Thus this enlarged face never requires a pair of
simultaneous long arrows.
\end{example}

\section{Integral short coordinates in the current algebra of type \texorpdfstring{\(G(3)\)}{G(3)}}
\label{sec:g3allq}

We use the notation of Section~\ref{sec:excperiod}, in particular
\(e_1+e_2+e_3=0\), \(e_i^2=2\), \((e_i,e_j)=-1\) for
\(i\ne j\) and \(d^2=-2\). Write \(L_{ij}=e_i-e_j\).
The denominator can be arbitrary in the following result.

\begin{theorem}\label{thm:gthreeallq}
Let \(K=p/q\ne0\) in lowest terms, \(q>0\), and put
\(u_g=q(v,g)\). Suppose that \(u_{e_i}\in\Z\) for
\(i=1,2,3\) and that there is an isotropic tie. Then
\eqref{eq:gk} holds for \(\widehat{G(3)}\).
The comparing system is a copy of the full affinization
with period \(q\) and an integral change of grading.
\end{theorem}

Two points in the proof concern even denominators. A finite
face may acquire the four missing root lines of \(G_2\).
Also a long wall of the comparing system can correspond
to a double on the ambient side. We treat the finite
ordinary comparison first.

\begin{lem}\label{lem:g3square}
Suppose a finite ordinary \(G_2\) face has just the two
orthogonal integral lines \(A=e_i\), \(B=L_{jk}\),
where \(i,j,k\) are distinct. Modes are suppressed.
Assume the other four lines have nonintegral full pairings
at every vertex. For the normalization of
Section~\ref{sec:twistD}, comparison by exposing the two
individual powers agrees up to simultaneous vertex units
with the commuting comparison.
\end{lem}
\begin{proof}
Orient the two axes in the given chamber. One can reach
each of their facets inside the same quadrant, crossing
only the four other lines. Use the monic comparison of
Section~\ref{sec:ani} on the finite ordinary face. Scalar
evaluation in \eqref{eq:anipair} takes a monic singular
word to one on either side. To compare this basis with
exposure, write \(x_z=(z+\theta,\gamma)\), \(a_z=x_z/k\)
and \(k=\gamma^2/2\) at an exterior crossing. For an
arrow of displacement \(r\alpha\), \(\alpha=A,B\), the
forward multiplier of the monic coefficient is
\[
 \eta_{\gamma,\alpha}^{\,r}
 \frac{\Gamma(1+a_v)}{\Gamma(1+a_w)}
 \frac{\Gamma(x_v)}{\Gamma(x_w)}
       =\eta_{\gamma,\alpha}^{\,r}
         \frac{D^0_\gamma(w)}{D^0_\gamma(v)},\qquad
 D^0_\gamma(z)=\frac{1}{\Gamma(x_z)\Gamma(1+a_z)} .
\]
The first quotient is the primitive-string calculation
of Section~\ref{sec:twistD} and the second is the even
normalization. The lift contributes root-vector scalars
raised to the simple coordinates of the reflected
displacement. These coordinates and the orientation
exponent are linear in \(r\), giving the constant
\(\eta_{\gamma,\alpha}^{\,r}\) on either parallel edge.
Reading back from the exposed simple power inverts this
multiplier. The constants can be absorbed separately
on \(A,B\).

Here \(k=1,3\), so
\(D^0_\gamma D^0_{-\gamma}=-k\sin(\pi ka)\sin(\pi a)/\pi^2\)
is a nonvanishing even germ of period one in \(a=a_z\).
Obtain \(D_\gamma\) by dividing \(D^0_\gamma\) by an even
square root chosen periodically on these germs. This leaves the ratios unchanged since the
shifts of \(a\) are integral. The resulting factors are
reciprocal and covariant under both reflections. The
inversion product of Section~\ref{sec:twistD} for the
four-element group on the axes therefore gives the
quotients for the two arrows. In detail, at a terminal
facet its reflection pairs the other positive directions.
Those of equal initial sign cancel in the quotient and
those of opposite initial signs give the two inversion
factors. At a stabilizing axial reflection the involution
\(\gamma\mapsto-s_A\gamma\), or \(-s_B\gamma\), has no
fixed exterior line in the inversion set and the paired
factors multiply to one. Stabilizers are generated by
such reflections. Hence the vertex sum there applies,
also at singular labels. This identifies the two pairs
of opposite edges with the commuting square.
\end{proof}

\begin{proof}[Proof of Theorem~\ref{thm:gthreeallq}]
A tie implies \(u_d\in\Z\). Choose an integral grading
\(H\) by \(p g(H)\equiv u_g\pmod q\) on the basis
\(e_1,e_2,d\). Use the change of loop indices of
Corollary~\ref{cor:recut}, sending the old mode \(n\) to
\(n+g(H)\). The new horizontal shifted coordinates
\(b_g=(v,g)-K g(H)\) are integral. The comparing mode
\(j\) now maps to \(qj\). The chamber is carried along,
so if its old point was \(h_0\), the new points on the
ambient and comparing sides are \(h_0-H\) and
\((h_0-H)/q\), respectively. We do not require a single
change of the three coordinates putting both points in
standard loop order. For the comparison of flags use the
same variation of the new horizontal labels on both sides
and multiply the new ambient level variation by \(q\)
on the comparing side. The horizontal change in variation
is \(\theta_g\mapsto\theta_g-g(H)\theta_\delta\)
if \(\theta_g\) denotes the old variation of the
pairing with \(g\). Thus this is an invertible change
of parameters and matches all retained hyperplanes.

All initial directions have indices in \(q\Z\).
The short even roots at these indices are initial. Their
reflections act transitively on signed short projections
and the pair of reflections in \(e_j\) at modes \(0,q\)
translates \(d+e_i\), \(i\ne j\), by a single period.
Consequently one tie gives all mixed roots at retained
indices. Isotropic closure with \(e_i\) gives \(d\),
differences of mixed roots give the \(L_{ij}\), and
sums of the two mixed directions on a common letter
give every \(2d\) at the retained indices. Conversely
these indices are closed under the integral-root
operations. This proves the assertion about the system.

At even \(q\), an odd mode \(j\) of \(2d\) maps to the
double of \(d+(qj/2)\delta\). Write \(x\) for the
pairing of this latter root. At every reached label
\(x\in\tfrac12+\Z\), since \(p\) is odd. The short
test fails and the comparing even coroot value \(-x/2\)
is nonintegral. Thus the tests for actual steps agree,
including at these exceptional lines. The normalized
crossings there are compared jointly. The quotient of
the two \(R\)-factors at a vertex is
\[
       \frac{\Gamma(x)/\Gamma(2x)}{1/\Gamma(2x)}
                          =\Gamma(x).
\]
This is a unit. One must cancel before specializing
the separate factors. The raw crossings exist on both
sides since their even parameters \(-x/2-1/2\) and
\(-x/2\) are nonintegral. All remaining exterior
directions have nonintegral pairing, and for a remaining
exterior short odd direction twice the pairing is
nonintegral too.

\smallskip\noindent
\emph{A correction at integral endpoints.}
Use the normalized galleries of Sections~\ref{sec:oddB}
and~\ref{sec:excperiod}. For the sign in \((**)\) fix
standard loop orientation on both regraded lists, even
when the actual starting chamber is different.
This convention preserves the return identity. A change
of convention at a line multiplies each crossing by a
character of the displacement, hence changes transport
between fixed chambers only by vertex factors.
For odd \(q\) only, on exterior directions use
instead an orientation by the nonzero mode residue,
choosing opposite signs on opposite residues. In a slide
at an ordinary root the reflected pair has the same
residue and equal parity of pairing. At a mixed root the
triangles have the same property and the remaining
short and long packet has even pairings. Thus all
relative slide signs vanish at odd \(q\), including
at nonintegral endpoints. The
parity term in \((**)\) cancels the neutral projection
sign, including at a short crossing opposite an even
crossing.

Let \(z=(z_1,z_2,z_d)\) denote the evaluations of
\(e_1,e_2,d\) at a comparing point. Take the following
list with one sign per horizontal line other than the
long \(2d\) family,
\[
 \mathcal R=(e_1,e_2,e_3,L_{12},L_{23},L_{31},d,
                    d+e_i,d-e_i\ (1\le i\le3)).
\]
The omitted family has even pairing with every
displacement. For integral \(z\) and
\(u=a e_1+b e_2+c d\) in the horizontal lattice put,
modulo two,
\[
 P(z,u)=\sum_{g\in\mathcal R}(u,g)\max(0,-g(z)),
 \qquad
 B(z,u)=a z_2+b(z_1+z_2)+c z_d .
\]
We claim that for any \(\alpha\in\mathcal R\)
\begin{equation}\label{eq:g3bilinear}
      \alpha(z)=0\quad\Longrightarrow\quad
      P(z,\alpha)=B(z,\alpha)\pmod 2.
\end{equation}
In fact the left member of the equality is linear on
this kernel. The lines with odd pairing occur in pairs
with equal or opposite restrictions to it. For an
ordinary root use its reflection. For \(d\pm e_i\)
the pairs come from the triangles with \(e_j\) and
\(L_{ij}\), \(j\ne i\), in Section~\ref{sec:excperiod}.
Equal arguments cancel and opposite arguments give
their common residue. For explicit verification the
following are the values on free coordinates after
eliminating the indicated relation,
\[
\begin{array}{c|c@{\qquad}c|c}
 \alpha&P&\alpha&P\\\hline
 e_1& z_2&L_{12}&z_1\ (z_2=z_1)\\
 e_2& z_1&L_{23}&z_2\ (z_1=-2z_2)\\
 e_3& z_1&L_{31}&z_1\ (z_2=-2z_1)\\
 d&0&d\pm e_1&z_1+z_2\\
 d\pm e_2&z_1&d\pm e_3&z_2
\end{array}
\]
where the last three entries use \(z_d=\mp e_i(z)\).

\paragraph{An integral check on the kernels.}
Here is a way of verifying the entire table that will also
be useful in Section~\ref{sec:gproper}. Use the basis
\(e_1,e_2,d\). For \(u=(a,b,c)\) and \(g=(r,s,t)\) we have
\[
       (u,g)=(2a-b)r+(2b-a)s-2ct.
\]
Fix the wall \(\alpha\). Divide its defining equation by
the greatest common divisor of its coefficients, without
changing \(\alpha\) in the pairing. Each resulting equation
has a coefficient \(1\) or \(-1\), so eliminating the
corresponding coordinate parametrizes the \emph{entire}
integer kernel by two free integers. Discard projections with even pairing.
Among the rest, omit the identically zero restrictions.
Group the remaining restricted integral forms as \(v,-v\),
with respective multiplicities \(m,n\), before reducing any
coefficients modulo two. Write \([x]_+=\max(0,x)\). Whenever
\(m+n\) is even,
\begin{equation}\label{eq:kernelpair}
 m[-v]_++n[v]_+\equiv n v\pmod2,
\end{equation}
since \([-v]_++[v]_+=|v|\). Thus, once evenness is
checked, only two coefficients have to be evaluated.

For example take \(\alpha=d+e_1\) and eliminate \(z_d=-z_1\).
The eight surviving forms are two copies each of
\(z_2,-z_1-z_2,-2z_1-z_2\) and one each of
\(z_1-z_2,-z_1+z_2\). Their contribution is
\(z_1+z_2\) modulo two, as required. For the thirteen
wall representatives the grouping gives 45 nonzero
classes up to sign, counted separately on each kernel.
For each \(e_i\) their sizes are \(4,2,2\), for each
\(L_{ij}\) and \(d\pm e_i\) they are \(2,2,2,2\), and
for \(d\) there are none. The resulting linear forms
are those displayed in the table.

We need the following count only at even \(q\).
For a wall with projection \(\alpha\ne 2d,-2d\) take
an integral individual reference \(z_0\) on it.
All these projections are primitive. Expose the power
there and at \(qz_0\), with matching perturbations.
For a displacement with projection \(u=r\alpha\)
adjust the ambient reference power by
\[
       C(z_0,u)=(-1)^{(q-1)(P(z_0,u)+B(z_0,u))}.
\]
At any other integral exposure \(z,qz\) on the wall
the corresponding relative sign is exactly \(C(z,u)\).
Indeed if \(g(z)\) increases, the extra initially
negative crossings in that direction number \(q-1\)
times the decrease of \(\max(0,-g(z))\).
If it decreases one counts the decrease of
\(\max(0,g(z))\) instead. This follows by counting
levels on the two sides of zero. Perturbations at the
endpoints contribute identically at retained levels.
For the short \(d\) the pairing in the sign is even,
so that the choice of representative at the intermediate
half levels has no effect. Thus the relative exponent
in \((**)\) for the slide is
\[
 (q-1)\{P(z,u)+P(z_0,u)+P(z-z_0,u)\}\pmod 2 .
\]
Use \eqref{eq:g3bilinear} on the last argument.
This proves the sign assertion. In particular all
corrections at a common integral point are values of
one character on the displacements. For \(2d\) take
no correction. All its pairings are even and the same
character is trivial on it.

\smallskip\noindent
\emph{Finite intersections.}
Use the plane of retained directions at the prime as in
Section~\ref{sec:twistD}. At integral simultaneous points
all incident roots in the plane correspond. Their
finite brackets match using \eqref{eq:facecartan} for
opposite vectors with the prescribed level variation. The preceding
character and the finite Levi comparison give the
required identification. Unrelated directions are
avoided by matching generic tangent perturbations.
The nonprimitive pairs listed in Section~\ref{sec:excperiod}
exhaust the possible exceptions. At an orthogonal pair
\(e_i,L_{jk}\) with half-integral other coordinates
the lines commute. If \(q\) is even the extra planar
lines appear, all with nonintegral full pairings, so
use Lemma~\ref{lem:g3square}. The two slide signs may
be absorbed separately on the axes since each is a
fixed sign raised to the displacement multiplicity.

For two long planar directions at a nonintegral exposure
write \(z_i=m_i+t\), with \(m_i\in\Z\) and \(3t=\pm1\).
If \(3\mid q\), two active lines would require the
three numbers \(b_{e_i}-p m_i\) to be congruent modulo
three. Their sum is \(3pt\), impossible as \(3\nmid p\).
This argument applies at every label. Reflection in
an active direction preserves the set of integral
lines in this plane. Hence each local part has at most
one such line and an individual exposure suffices.

If \(3\nmid q\), both planes are ordinary \(A_2\).
At odd \(q\) there is no relative sign. Take even
\(q\) for this paragraph.
We check that the sum of the three sign exponents
for the cyclic \(L_{ij}\) is zero. This is precisely
the condition that they be the values of one character.
Set \(z_d=0\), and write \(\bar P(u)\) for the formula
for \(P\) evaluated by substituting the three \(m_i\)
directly for the three short coordinates, including
in differences. For \(L_{ij}\) take an integral
reference with coordinates \(m_i,m_j,m_k+3t\), and
\(z_d=0\). Only the other two long projections contribute
to \(P(z_0,L_{ij})-\bar P(L_{ij})\) since \(e_k\)
and \(d\pm e_k\) pair evenly. In the slide to \(z\)
these two cyclic projections change by \(1,-1\) in
some order. The counting formula for the long
projections therefore replaces \((q-1)P(z_0,L_{ij})\)
by \((q-1)(\bar P(L_{ij})+1)\). The three \(B\)
terms at the respective references are
\(m_1,m_2,m_1+m_2+3t\) modulo two. Their sum cancels
the three extra ones. The \(\bar P\) terms sum to zero
by linearity. For a fixed index \(i\) each of
\(e_i,d+e_i,d-e_i\) contributes to just two slides
with odd pairing, going from exactly the same integral
value to the same nonintegral value both times.
Thus the remaining counts cancel in pairs.

Finally consider a strict half-integer position of
\(d\) with a second independent direction. For odd
\(q\) the incident lists coincide. For even \(q\)
the axis is inactive. If the second projection is
planar, only that line can be active. If it is mixed,
the other mixed line on the same letter is incident
as well. The even planar short and the odd short in
the enlarged face have half-integral pairings.
The two mixed roots cannot both be tied since their
suitably signed sum is the long root with odd integral
pairing. A step on either tie preserves it and the
half-integral residues. Thus again only one line
occurs per part. For odd \(q\) the matched finite
comparison with the residue convention applies directly. At every single
active line one may cross the inactive lines in the
face to expose its simple generator. At an inactive
half position in even period the combined crossing
unit is the one computed at the start. This finishes
the finite tests. More explicitly, whenever a retained
inactive crossing in such a plane has integral pairing,
a Gamma ratio taken separately may have a pole at the
closed intersection. Take the raw equivalences and compare
the two factors first as rational functions on the generic
arrow branch. For identical retained directions the ratio
of these factors is one. For the exceptional line it is
the ratio of the two units \(\Gamma(x)\) computed above.
For the latter crossing write \(\gamma\) for the oriented
ambient short root, \(x_z=(z+\theta,\gamma)\), and set
\[
        C_z=(-1)^{p(z-z_*)}\Gamma(x_z)
\]
with a fixed vertex \(z_*\). The orientation exponents
are even since all displacements pair evenly with \(d\).
Only the short representative contributes the parity
correction. Consequently the ratio of the two forward
normalizations is \(C_w/C_v\). Pulling the exposed
generators back and comparing by the raw equivalences
gives \(C_v/C_w\) from ambient to primed. Rescale the
standard identifications by \(C_z^{-1}\). These are units
on the whole intersection, even when the separate Gamma
expressions have poles there.

\smallskip\noindent
\emph{Parallel intersections and the chamber.}
For a mixed direction use the single-string comparison.
For an ordinary line or the \(d\)-axis choose a further
integral grading \(T\) on the comparing side and \(qT\)
on the ambient side. Choose its value on the primitive
projection so that the comparing chamber lies between
zero and the nearest parallel wall on one side of zero.
This is possible by translation by integers, also for
the half-spacing of the \(d\)-axis. Within this interval
move to the adapted finite chamber of
Section~\ref{sec:twistD}. No retained parallel wall
is crossed. All other actual crossings give local
equivalences and the normalized quotients are vertex
units, taking a joint quotient at the exceptional
positions. In particular we may perform this operation
locally without any uniform bound on \(H\).

Take an adapted integral \(\tau\) killing the active line
and no other horizontal line. For all the finitely many
exposures needed take the endpoint far along \(N\tau\)
with \(N\) even. We detail why the regrading introduces
only characters on the displacements. Replacing the
old reference loop orientation by the new one affects
a finite set of directions. For the parallel members
the relevant pairings are even. For every other member
the final orientation is determined by \(\tau\) alone,
independently of the arrow, so that the correction for
the fixed initial and final orientations is a character.
The residue convention at odd \(q\) is unchanged on
exterior roots. At even \(q\) take integral endpoints
in the old coordinates for the primitive active
projection \(\alpha\), with
\[
              z=-j U+N\tau,\qquad \alpha(U)=1,
\]
for the old mode \(j\), using \(-U\) on \(-\alpha\).
Here \(U\) is integral. For either orientation
\(C(z,r\alpha)\) is a fixed sign to the power \(rj\).
Indeed terms in \(P\) with \(\tau(g)\ne0\) use a
fixed half of the list and those with \(\tau(g)=0\)
have even pairing. The assertion then follows from
evenness of \(N\) and bilinearity of \(B\). Changing
the grading adds a horizontal character to this degree
character. These choices avoid a dependence on the
position of the original chamber within the period.

Use the parallel Levi equivalence of
Section~\ref{sec:excperiod}. On nonparallel exterior
directions of negative charge take \(D_\gamma=R_\gamma\)
with argument \(x=(v,\gamma)\), extended by reciprocity.
At odd \(q\) incorporate the residue orientation by
multiplying by \(\exp(\pi\mathrm i o x)\), where
\(o\) is one for a negative residue orientation and zero
otherwise. This has precisely the indicated sign ratio
and is covariant since the active reflection preserves
the residues. At a short crossing opposite a long one
use the joint factor \(\Gamma(x)\). On ordinary
parallel directions use the reciprocal normalization
in Section~\ref{sec:excperiod}. The extra lift sign
\((-1)^{(q-1)rj}\) in the new modes is a degree
character.

On the \(d\)-axis the number of extra short crossings
and the number of extra indivisible long crossings at
a short arrow of mode \(j\ge0\) are both \((q-1)j\),
counting the two sides separately before cancellation.
Thus the raw lift and parity signs cancel by the
calculation of Section~\ref{sec:oddB}. A long arrow
has even horizontal coefficient and gives no such
sign. At an intermediate position opposite a long
crossing, the projected short and long powers have
primitive-string parameters \(-x/2-1/2\) and \(-x/2\),
respectively. Thus the backward multiplier, with the
signs already counted, is \(D(x_v)/D(x_w)\) for
\[
 \begin{aligned}
 D(x)&=\frac{\Gamma(x)}{\Gamma(2x)\Gamma(1/2-x/2)}
       \bigg/\frac{1}{\Gamma(2x)\Gamma(1-x/2)}
      =\Gamma(x)\frac{\Gamma(1-x/2)}{\Gamma(1/2-x/2)},\\
 D(x)D(-x)&=-\frac{\pi}{4\sin^2(\pi x/2)} .
 \end{aligned}
\]
It is a unit and the opposite product is even of period
two in \(x\), so division by the corresponding square
root preserves every ratio along the axis.

For the remaining short and long crossings use the
opposite products of Section~\ref{sec:excperiod},
with \(y=x/2\) and \(y=-x/4\), respectively, and the
square roots of Section~\ref{sec:oddB}. None of these
arguments satisfies \(2y\in\Z\). For a short arrow
one packet of short indices is \(1\le k<q\), omitting
\(q/2\) if integral. The long packet consists of the
odd indices \(1\le k<2q\), omitting \(q\) if odd.
Both packets have even size. The shifts in \(y\)
are \(\pm r\) with fixed sign per type of crossing.
For even \(p\) opposite residues pair within each
packet by \(k\mapsto q-k\) or \(k\mapsto2q-k\).
For odd \(p\) the corresponding pairs occur in successive
packets by \(k\mapsto2q-k\) and \(k\mapsto4q-k\)
from the first to the second, respectively. In either
case the assertion follows by adding the two arguments,
using integrality of the horizontal \(d\) coordinate.
Thus in the odd case the phase of each packet is
\(\mathrm i^{\pm r\sum\sigma(y)}\), a sign to the
power \(r\) since its size is even. The next packet
gives its inverse, the same sign. All the crossings
for both horizontal orientations start in the same
direction after fixing the rank-one chamber. Hence
the combined correction on short arrows is a fixed
sign to the power \(rj\). If \(p\) is odd there are
no long arrows. If \(p\) is even then \(q\) is odd
and for a long arrow at odd mode \(j\) the two counts
are \((q-1)j/2\) each. The shifts are \(\pm2r\), so
the combined phase is one.

The reciprocal products are equivariant for the
integral parallel reflections. In particular, when
\(q\) is even the short intermediate positions stay
intermediate under short reflections. The inversion
product and vertex sum of Section~\ref{sec:twistD}
now apply. All remaining characters are absorbed by
vertex units. This completes the parallel test and
Proposition~\ref{prop:flagtest} proves the theorem.
\end{proof}

\begin{example}
Take \(K=1/6\) and
\((u_{e_1},u_{e_2},u_{e_3},u_d)=(2,2,-4,3)\).
The root \(d-e_3-7\delta\) is tied. Choosing these
four integers as the values of \(H\) gives zero
horizontal shifted labels. A retained root with
projection \(d-e_3\) and comparing mode one has old
ambient mode \(-1\), so the induced order matters.
The comparing root \(2d+\delta'\) maps after regrading
to the double of \(d+3\delta\), whose pairing is
\(1/2\). Neither supplies an arrow. The identity applies
despite the even denominator and the change of
divisibility on these lines.
\end{example}

\section{The remaining projections in type \texorpdfstring{\(G(3)\)}{G(3)}}
\label{sec:gproper}

\begin{theorem}\label{thm:gproper}
In the same conventions, \eqref{eq:gk} holds for
\(G(3)^{(1)}\) at every nonzero shifted level.
\end{theorem}

\begin{proof}
Apply Theorem~\ref{thm:typExc} if there is no tie.
An irrational shifted level gives a finite system by
the rational relation argument of Section~\ref{sec:fproj}.
Otherwise put \(K=p/q\) as above and choose letters so
that \(d+e_1+t\delta\) is tied. Write
\(r_i=q(v,e_i)\bmod\Z\), so \(\sum r_i=0\) and
\(q(v,d)=-r_1\bmod\Z\). We may interchange \(e_2,e_3\).
Use Theorem~\ref{thm:gthreeallq} if all residues vanish.
The following three lists, with both signs and all modes,
suffice in every other case. Write \(L_{ij}=e_i-e_j\).
\[
\begin{array}{c|l|l}
 &\text{retained finite projections}&\text{finite type}\\ \hline
 U&L_{12},L_{13},L_{23},d+e_1,d+e_2,d+e_3& A(2|0)\\
 V&e_1,L_{23},d,2d,d+e_1,d-e_1& B(1|1)+A_1\\
 W&e_2,L_{13},2d,d\pm e_1,d\pm e_3& D(2|1;a)
\end{array}
\]
Here \(A(2|0)\) denotes the root system of \(\sll(3|1)\).
In \(U\) the three odd vectors have all pair differences
of square six. In \(V\) the extra line is orthogonal to
\(e_1,d\). In \(W\) use the orthogonal doubled axes
\(e_2,L_{13},2d\) of squares \(2,6,-8\).
Each list, with the full Cartan, has the inherited finite
brackets by the root-space argument of
Proposition~\ref{prop:Fproj}. In particular \(2d\) in
\(W\) is an ordinary axis. The associated currents on this
axis have one root at every integer index.

Use \(U\) when the three residues are equal and nonzero.
They then have order three. Use \(V\) if
\[
                r_2,r_3\notin\{0,r_1,-r_1\}.
\]
In the remaining cases \(r_1\ne0\). Indeed \(r_1=0\)
would force \(V\) or the zero triple. If some other
residue vanishes or equals \(-r_1\), name the zero one
\(r_2\). Otherwise name a repeated value \(r_3=r_1\).
Then
\[
       r_1,r_3\ne0,\qquad r_2\ne r_3,\qquad r_2\ne\pm r_1 .
\]
Use \(W\). In every case a projection outside the chosen
list has nonintegral pairing at every mode, also after
any root displacement. This is checked on the respective
omitted lists
\[
\begin{array}{c|l}
 U&e_i,\ d,\ 2d,\ d-e_i\\
 V&e_2,e_3,L_{12},L_{13},d\pm e_2,d\pm e_3\\
 W&e_1,e_3,L_{12},L_{23},d,d\pm e_2 .
\end{array}
\]
The retained list can be larger than the set of projections
of the integral roots.

All step tests agree. The only change of indivisibility
is in \(W\). At \(d+k\delta\) put
\(x=(z,d+k\delta)\) for a shifted vertex \(z\).
Then \(x\notin\Z\). Neither that root nor the ordinary
root \(2d+2k\delta\) of coroot value \(-x/2\) carries
a step. The odd-index long axes agree. The initial lists
also match and the same closure operations are available.
In particular a long root obtained by odd addition does
not require adjoining its half under the stated closure.
Use a common deformation and the flags of
Remark~\ref{rem:transfer}, adding the two degrees in
\(V\). On identical directions take identical root
vectors. The joint normalization at an even-index axis
of \(W\) contributes the unit
\[
      \frac{\Gamma(x)/\Gamma(2x)}{1/\Gamma(2x)}
       =\Gamma(x).
\]
Here and in the factors below the variable includes the
deformation when forming ratios. The actual crossings are
invertible since both even parameters \(-x/2-1/2,-x/2\)
are nonintegral. The ratio is taken before specializing. In particular when
\(x\) is a strict half-integer, use the two raw equivalences
at the local prime. As in Section~\ref{sec:g3allq}, on
pullback the relative multiplier is \(C_v/C_w\) with
\(C_z=(-1)^{p(z-z_*)}\Gamma(x_z)\). The rescaling by
\(C_z^{-1}\) uses only the quotient formed on the generic
branch. It is regular because \(x_z\) has nonintegral
constant term throughout the component.

\smallskip\noindent
\emph{The common branches.}
Use the parity correction of Corollary~\ref{cor:evenD}.
For an ordinary slide the omitted directions are permuted
by reflection. At a mixed slide use the triangles of
Section~\ref{sec:excperiod}. On the special plane of
\(d,e_i\) the three factors at an integral incidence are
\(1/\Gamma(x),\Gamma(x)/\Gamma(2x),\Gamma(2x)\)
after orienting along the slide. Their product is one.
At a strict half position the two other factors are
reciprocal. In \(W\) the internal triangle at an integral
incidence consists of the two mixed lines and the long
even axis. Its product off the chosen mixed line is one
as well. Thus the additional \(1/\Gamma(x)\) of the
planar short and the joint factor \(\Gamma(x)\) cancel.
This establishes the Gamma cancellations including the
changes of representative. We now supply the signs.

In \(U\), orient every omitted projection by its nonzero
residue in the group of order three, taking opposite
orientations on opposite residues. This replaces initial
negativity in \((**)\) by the chosen indicator. The two
members of each ordinary reflection pair or mixed triangle
have the same residue and equal pairing parity. All
pairings relevant to the special mixed plane are even.
Thus the additional signs cancel on slides.

In \(V\), use the linear-sign construction of
Proposition~\ref{prop:Fproj} on the lattice with basis
\(e_1,L_{23},d\). Write \(l\) for the first coordinate
modulo two. Take
\[
\begin{array}{c|rrrrrrrr}
x&e_2&e_3&L_{12}&L_{13}&d+e_2&d-e_2&d+e_3&d-e_3\\ \hline
h_x&0&l&l&0&0&l&l&0 .
\end{array}
\]
Extend by \(h_{-x}=h_x+(x,\cdot)\).
The reflection of \(e_1\) exchanges \(e_2,-e_3\) and
sends \(L_{12}\) to \(-L_{13}\). Its action on mixed
directions exchanges \(d+e_2,d-e_3\) and \(d-e_2,d+e_3\).
The other axes exchange subscripts or reverse the \(d\)
sign and \(l\) vanishes on those axes. For the odd
direction \(d+e_1\) the four pairs can be written
\[
 (e_2,d-e_3),\ (e_3,d-e_2),\
 (L_{12},-d-e_2),\ (L_{13},-d-e_3).
\]
For \(d-e_1\) reverse the \(d\) coordinate in these
pairs and negate the wall. Substitution verifies
\eqref{eq:Fsign}, including zero at orthogonal roots.
This proves independence of the common exposure.

In \(W\) use the point \(T=(1/2,0,1/2)\) on the
coordinates \(e_1,e_2,d\). Every retained projection
takes integral values at \(T\) and every omitted one
takes strict half-integral values. For the omitted
directions take their orientations at \(T\), including
the numerator of a joint crossing. This is a vertex
sign change. On the joint axis all orientation
exponents are even. For \(u=a e_1+b e_2+c d\) put
\[
 P_W(y,u)=\sum_x(u,x)[-x(y)]_+,\qquad
 B_W(y,u)=a(y_2+y_d)+b y_1 ,
\]
summing over the seven omitted representatives as displayed.
At an integral \(y\) with \(\alpha(y)=0\), one has
\(P_W(y,\alpha)=B_W(y,\alpha)\bmod2\) on every retained
projection. For clarity the substitution gives
\[
\begin{array}{c|ccccc}
 \alpha&e_2&L_{13}&2d&d\pm e_1&d\pm e_3\\\hline
 P_W(y,\alpha)\bmod2 &y_1&y_1&0&y_1+y_2&0 .
\end{array}
\]
For instance at \(e_2(y)=0\) the four planar values are
\(y_1,-y_1,y_1,y_1\), all with odd coefficients, giving
\(y_1\) modulo two. The other columns follow by putting
\(y_2=-2y_1,\ y_d=0,\ y_d=\mp y_1,\ y_d=\pm(y_1+y_2)\)
respectively and using \([x]_++[-x]_+\equiv x\bmod2\).

Equivalently, restrict the seven omitted representatives
to each retained kernel and apply \eqref{eq:kernelpair}.
There are eleven nonzero classes up to sign in total.
For \(2d\) one eliminates \(y_d\) using \(d(y)=0\) but
keeps the factor \(2\) in the pairing. For \(d+e_1\)
the four surviving forms are \(-y_1-y_2,\ y_1-y_2,\)
\(y_2-y_1,\ -y_1-y_2\), coming from \(e_3,L_{12},d+e_2,d-e_2\).
The first and last cancel, and the middle two give \(y_1+y_2\)
modulo two. More generally the class sizes in the five columns
of the table are respectively \((4),(2,2),(),(2,2),(2,2)\),
where the empty list means that no term survives and each
mixed column represents two kernels. Thus the linearity
test applies throughout.

Every wall supporting a step admits a point \(T+y_0\)
with \(y_0\) integral. This uses oddness of the active
long \(2d\) indices. Choose its ambient generator with
the additional sign
\[
         (-1)^{P_W(y_0,u)+B_W(y_0,u)}
\]
for horizontal displacement \(u\). At another such point
\(T+y\) the relative sign is the same expression with \(y\)
in place of \(y_0\). Indeed, counting initially negative
crossings on the strict half grid gives the exponent
\[
 P_W(y,u)+P_W(y_0,u)+P_W(y-y_0,u).
\]
For a projection increasing in value the count uses
\([-x(y_0)]_+-[-x(y)]_+\), and for a decreasing one it
uses \([x(y_0)]_+-[x(y)]_+\). The difference of these
conventions accounts for the third term. Since \(y-y_0\)
is tangent to the wall, the last term is \(B_W(y-y_0,u)\)
modulo two. This gives the assertion, and the resulting
function of \(u\) at a common point is a character.

\smallskip\noindent
\emph{Local finite identifications.}
On matching faces we use \eqref{eq:facecartan} for
the Cartan actions, with the transported forms on the
finite factors. The only planar enlargement in \(U\) can occur at the
two-dimensional system of long differences. If all
three short positions are integral, two integral long
coroot values would force the three short pairings there
to be congruent modulo three. Their differences are in
\(3\Z\) and their sum is zero, so each would be integral,
contradicting omission. Here the short pairings include
the incident modes. Integral reflection preserves the
set of integral lines in this plane. Thus at most one
direction has to be exposed in each such part.
Otherwise the long plane agrees. All planes involving
an odd direction in \(U\) agree by the unit-minor
test of Section~\ref{sec:excperiod}.

In \(V\) the plane on \(d,e_1\) agrees at every
position. The plane of \(L_{23}\) and a mixed root
contains no further projection, by writing a candidate
as a linear combination and comparing the \(d\)
coordinate. The same holds for \(L_{23}\) and the
axis \(d\). In \(W\) an incident triple with an odd
wall and \(e_2\) or \(L_{13}\) admits a common
position \(T+y\). Indeed prescribe \(e_1\) as a
strict half-integer, solve for the integer \(e_2\)
using \(L_{13}=2e_1+e_2\) if necessary, and then
solve for \(d\) by the odd wall. With a long \(2d\)
wall of odd index prescribe the half-integral \(d\)
first and solve the mixed equation, choosing \(e_2\)
integral. All incident roots then agree. At even
index the \(2d\) wall cannot carry a step. Two
incident mixed lines meeting it cannot both be tied,
since their signed sum has pairing \(2x\ne0\).
A step along one such tie preserves it and leaves
\(x\) nonintegral. Thus this part uses a single string.
The planes of \(2d\) with one other axis are commuting
at odd index. At even index only the other axis can
carry a step. The short line \(d\) is then inactive
and the enlarged mixed lines, if present, are omitted.
In the single-direction cases an individual exposure
suffices, keeping inactive internal walls on their
original sides whenever their crossings are not units.

For \(V,W\) the two planar axes are orthogonal.
When the other four planar directions are incident
use Lemma~\ref{lem:g3square}. Its nonintegrality
condition holds by the omitted lists. The modifications
of orientation and reference on each of the two axes
are constants raised to the displacement multiplicity
for the route to the chosen facet. The axes are independent,
so these constants are realized by a single character.
If the other directions are absent the same argument
applies to the commuting face directly. This finishes
the finite identifications.

\smallskip\noindent
\emph{Parallel identifications.}
A mixed direction uses the single-string test.
The common neutral algebras on other lines are identical
except for the \(2d\) line of \(W\), treated below.
Use the parabolic flags of Section~\ref{sec:excperiod}.
In \(U\) multiply the nonparallel factors on negative
charge by \(\exp(\pi\mathrm i o x)\) with \(o\) the
residue indicator and \(x\) the deformed pairing, using
positive modes on the far gallery. This gives precisely
the orientation ratio and is invariant under the active
reflections. No planar long reflection alters the residue.
For \(V\) use the integers \(m_x\) of
Proposition~\ref{prop:Fproj}, taking the primitive active
direction \(d\) also for its long translates. The same
formula works for \(2d\) displacements by linearity.
Every skipped axis is nonparallel here.

In \(W\) take far endpoints \(T+y\). For an active
planar axis \(\alpha+j\delta\) choose
\[
 y=-(j+\alpha(T))U+N\tau,\qquad \alpha(U)=1
\]
with \(U,\tau\) integral, \(N\) sufficiently large and
even, and \(U\) negated when the axis is negated.
The set of negative nonparallel evaluations is fixed.
The final character above therefore gives a sign raised
to \(r(j+\alpha(T))\), a character of displacement. For
\(2d\) the exponent vanishes. Restoring initial loop
orientation from the convention at \(T\) changes finitely
many crossings. Outside the parallel line their final
sign is fixed by \(\tau\), so this gives another character
independent of the arrow. On the parallel line the changed
pairings are even. We may now use the ordinary negative
charge factors of Section~\ref{sec:twistD}, using
\(\Gamma(x)\) on a joint direction.

Finally on the \(2d\) line of \(W\) compare
\(\widehat{\osp}(1|2)\) with the ordinary rank-one
currents on the even axis. Their steps are the same
odd-index long steps as checked above. The monic
comparison of Section~\ref{sec:ani} identifies their
flags with the indicated wall parameters, as in
Section~\ref{sec:oddB}. Along a long arrow the
horizontal coefficient is even. On \emph{both} sides choose
\(f^2,e^2\) as the oriented long vectors with their loop
modes, using the triples and Tits lifts of
Section~\ref{sec:oddB}. On the ordinary side the same
even lift exchanges these squared vectors without signs,
as it is the restriction of that adjoint action to the
even triple. Thus all lift signs are one with these bases.
The odd-index crossings agree. At an even index
the joint factor before reciprocal normalization is
\[
 D(x)=\Gamma(x)\frac{\Gamma(1-x/2)}
                         {\Gamma(1/2-x/2)},\qquad
 D(x)D(-x)=-\frac{\pi}{4\sin^2(\pi x/2)} .
\]
This follows from the reflection formula for \(\Gamma\).
Since \(x\notin\Z\), division by a common square root
on opposite germs and their translates by two preserves
every ratio. The change in \(x\) is a multiple of four.
The integral reflections preserve the even-index set
of joint lines. All reciprocal factors are thus covariant.
The inversion product and the vertex sum of
Section~\ref{sec:twistD} give the simultaneous identification.

Descent proves the comparison with the indicated current
list. Its own integral system agrees with the ambient one.
Apply Theorem~\ref{thm:matrixperiod} to \(U\),
Corollary~\ref{cor:fullB} and Theorem~\ref{thm:ani}
to \(V\), and Theorem~\ref{thm:d21tie} to \(W\).
This proves the theorem.
\end{proof}

\begin{example}
Take \(K=1\) and
\(((v,e_1),(v,e_2),(v,e_3),(v,d))=(1/2,-1,1/2,-1/2)\).
Then \(d+e_1\) is tied, \(e_2\) and \(L_{13}\) are
initial, and the list is \(W\). The root \(2d\) is
obtained by odd addition at zero mode. Its half has
pairing \(-1/2\) and is absent. By contrast the long
root \(2d+\delta\) has pairing zero and is initial.
The joint factor at mode zero uses \(x=-1/2\), for
which \(D(x)D(-x)=-\pi/2\). This affine calculation
also explains the change of divisibility in
Remark~\ref{rem:gthreehalf}.
\end{example}

\section{Examples and the general comparison}\label{sec:last}

\begin{example}\label{ex:residual}
Take \(\widehat{\osp}(8|4)\) at \(K=1/3\), with all six
finite shifted coordinates zero, in order
\(e_1,e_2,e_3,e_4,d_1,d_2\). Like-parity two-letter roots
are initial at modes in \(3\Z\), long roots at modes in
\(6\Z\), and mixed roots at mode zero. Reflection in
\(e_1-e_2+3r\delta\) sends \(e_1-d_1\) to
\(e_2-d_1-3r\delta\). The sum of \(d_i+e_k+3r\delta\)
and \(d_i-e_k\) gives \(2d_i+3r\delta\).
The integral system has full horizontal projection and period
three. Every horizontal functional zero on these roots and on
\(\delta\) is zero.

Put \(\theta=e_1+e_2\), \(V=L_\g(-\rho_f)\).
The simple affine direction gives
\([X^{3\delta-\theta}]F_{1/3}=-1\).
The opposite displacement \(3\delta+\theta\) uses all simple
roots of the integral system. The first-period argument gives
\[
 [X^{3\delta+\theta}]F_{1/3}
   =[X^{\delta'+\theta}]F_1
   =-[X^\theta]\,
     \frac{\ch\ker(D_{\g,V}-1)}{\ch M_\g(-\rho_f)} .
\]
This is a finite horizontal coefficient extraction. The
full equality in Theorem~\ref{thm:oneclass} goes further,
giving for all \(u\) in the finite root lattice and \(j\ge0\)
\[
       [X^{u+3j\delta}]F_{1/3}=[X^{u+j\delta'}]F_1 .
\]
For instance \(u=2e_1,j=2\) satisfies the norm condition
\(u^2=2j\). The two steps in \(3\delta+e_1+e_2\) and
\(3\delta+e_1-e_2\) are both active, since they are orthogonal
and each has shifted coroot value one. The comparison therefore
includes a linked position in degree six that lies beyond
\eqref{eq:firstperiod}. It makes no assertion that every
linked position has a nonzero coefficient.
\end{example}

\begin{example}[Two different period algebras at the same level]
\label{ex:bothB}
Take the untwisted algebra \(\widehat{\osp}(9|8)\)
at \(K=1/4\). Set \(a_X=0\) on
\(I_0=\{e_1,e_2,d_1,d_2\}\) and \(a_X=1/8\)
on \(I_1=\{e_3,e_4,d_3,d_4\}\). Both lists have a
tie. Across lists the signed differences and sums lie
outside \(\tfrac14\Z\). On \(I_0\) short modes are even
and pair modes divisible by four. On \(I_1\) take
\(X(H)=1/2\), making the new shifted coordinates zero.
The period algebras are \(D(3|2)^{(2)}\) at \(1/2\) and
\(\widehat{\osp}(4|4)\) at \(1\). The normalized character
is the product of their two normalized characters under
\[
    g+j\delta'_0\mapsto g+2j\delta,\qquad
    g+j\delta'_1\mapsto g+(4j-g(H))\delta .
\]
Use the transported order for the second factor. For
example \(e_3-d_3\) has zero shift, while
\(2d_3+\delta'_1\) maps to \(2d_3+3\delta\).
The two null roots have a relation in the image.
On reachable labels the calculation in
Theorem~\ref{thm:splitD} recovers the individual degrees.
The product is a coefficientwise substitution, with
no assumption that substitution is injective.

In fact \(X^{2\delta'_0}-X^{\delta'_1}\) is in its kernel.
For a reachable displacement let its two images be
\(u_i+n_i\delta\), with \(u_i\) horizontal. The total
horizontal displacement determines the \(u_i\) separately.
Preservation of the shifted square at each step on list
\(i\) gives
\[
 n_i=\frac{(u_i,u_i)-2(\xi,u_i)}{2K},\qquad
 j_0=\frac{n_0}{2},\qquad j_1=\frac{n_1+u_1(H)}4 .
\]
Here \(j_i\) is the original coefficient of \(\delta'_i\).
The correction \(u_1(H)\) is essential even though the
image of \(\delta'_1\) itself has no horizontal part.
For
\(u_1=2d_3\), taking \(n_1=3\) gives \(j_1=1\)
by reindexing. This displacement is unreachable. In fact
\(u_1^2=-4\) and \((\xi,u_1)=1/4\), so the norm equation
would give \(n_1=-9\).

\smallskip\noindent
\emph{A coefficient involving both components.}
Choose the horizontal order
\[
             e_1,e_2,d_1,d_2,d_3,d_4,e_3,e_4
\]
with earlier minus later positive. Consider
\[
       A=2\delta-e_1,\qquad B=3\delta+e_3+e_4 .
\]
These even roots are orthogonal and have squares \(1,2\).
Their shifted pairings are \(1/2,1\), respectively.
Hence each has coroot label one and remains active after
the other reflection. The two primed modes are
\(j_0=2/2=1\) and \(j_1=(3+1)/4=1\). We claim that
\begin{equation*}\tag{M}\label{eq:mixedcoefficient}
       [X^{\,5\delta-e_1+e_3+e_4}]F_\Sigma(\lambda)=1 .
\end{equation*}
We compute this coefficient using only finite faces.

Take a real functional \(h\) with \(h(\delta)=1\) and
with the following horizontal values in the order just given,
\[
  \big(100h(X)\big)_{X\ {\rm in\ order}}
         =(200,174,129,61,-81,-117,-141,-159).
\]
For each retained horizontal projection it suffices to
test the first positive root in its mode progression.
On \(I_0\) the short modes have spacing two, the
pair and double modes spacing four, all starting at
zero before imposing positivity. The values of the
four letters are positive and strictly decreasing, with
maximum two. Sums of two distinct values and twice the
value of either \(d\)-letter are strictly below four.
Thus \(A\) is the only positive zero on this list.

On \(I_1\) there are no short roots. Difference modes
are \(0\bmod4\). The four values are strictly decreasing
and their range has length less than four. The first
positive modes for sums and their negatives are \(3\)
and \(1\), respectively, also for doubles of the
\(d\)-letters. All four values are negative. The least
sum of two distinct values is \(-3\), attained only by
\(e_3,e_4\), and the two doubled \(d\)-values are
strictly greater than \(-3\). Hence \(B\) is the only
positive zero on this list. In particular \(h\) is
nonnegative on all positive integral roots.

There are no additional zero roots even in the ambient
system. Indeed the residues of \(100h(X)\) modulo \(100\)
in the chosen order are
\[
                0,74,29,61,19,83,59,41 .
\]
They are distinct, only the last two form a pair
summing to zero modulo \(100\), and none of the four
\(d\)-residues doubles to zero. The single zero residue
comes from \(e_1\). Also \(h(\delta)>0\) excludes
imaginary roots on this face.

Use the external changes of Theorem~\ref{thm:finiteface}
as in Theorem~\ref{thm:allfaces}, transporting the roots and
the functional together. They preserve the coefficient in
question. In the final chamber the zero Levi has type
\(A_1\oplus A_1\). Both simple shifted coroot values are
one, so the simple quotient on the face is trivial on
the two derived rank-one factors. In the original coordinates
the normalized series on the face is
\[
       (1-X^A)(1-X^B)=1-X^A-X^B+X^{A+B}.
\]
This proves \eqref{eq:mixedcoefficient}. In particular the
coefficient comes from a displacement of positive degree
in each factor even though the two null roots have
proportional images.
\end{example}

\subsection*{The compatibility required on an interval}
\pdfbookmark[2]{Compatibility on an interval}{comparison.interval}
\label{sec:compatindex}
For clarity, we collect the data used in applying
Proposition~\ref{prop:flagtest}. Work with just one
comparison at a time. In a composition, the intermediate
coordinates, chamber and period are those of the current
comparison. In particular the integers \(p,q,j\) in the
following tables refer to the locally specified level and
mode convention. The starting choice on a branch must be
fixed independently of all height-two primes containing it.

At a height-two prime take the span of the real directions
whose linear parameters belong to the prime, including
directions without an edge in the interval. Independent
linear forms have height equal to their number, so this
span has dimension at most two in the ambient realization.
With no such direction, extensions between distinct labels
split by height-one detection. If there is just one
direction, the pair or string construction is available
after exposure, since every other direction has a unit parameter
at this prime. For a two-dimensional span there are two
possibilities. Horizontal projection is injective unless
the span contains the null root. In the latter case the
horizontal image is one-dimensional and the walls are
parallel. For a product we make this test after identifying
the degree as in Theorem~\ref{thm:splitD}.

In the finite case one uses the Levi comparison with
\eqref{eq:facecartan}, or the two-path calculation for an
enlarged plane. In the parallel case the neutral projection
identifies a loop problem, with the one remaining family
of scalar ratios handled by \eqref{eq:vertexunit} or by
successive choices on a string. For either construction,
the equalities of branch scalars are interpreted in the
respective residual fraction fields. The change of basis
at a vertex must be a unit of the whole local ring. This
last condition is what permits arbitrary ranks of the
multiplicity modules.

\subsection*{Local identifications for untwisted classical currents}
\pdfbookmark[2]{Untwisted classical currents}{comparison.classical}
For an arrow \(v\to w=v-r\beta\) the singular map goes from the
standard at \(w\) to the one at \(v\). Fix the generators at height
one by transporting the exposed simple powers back from their
individual reference positions, with the factors in the table below.
For an isotropic arrow \(r=1\), and for a multipliable arrow use
the odd power on the indivisible line. The same wall parameter
is used in the fraction construction on both sides.

Here is our convention for the scalar comparison. If the maps
on the standards send the chosen singular map to \(c_{vw}\)
times its counterpart, multiplying the standard identifications
by \(a_z\) replaces this factor by \(a_v c_{vw}/a_w\). Thus on a
component with origin \(v_*\) a factor \(\chi(v-w)\) for a character
\(\chi\) is removed by \(a_z=\chi(v_*-z)\), and a factor
\(U_v/U_w\) from \eqref{eq:vertexunit} by \(a_z=U_z^{-1}\).
Products of such choices are allowed. The scalar equalities are
required on the respective branches. The units \(a_z\) themselves
must be defined over the common local ring. Changing the origin in
the character formula multiplies all the units by the same constant.

\begin{center}\small
\renewcommand{\arraystretch}{1.18}
\setlength{\tabcolsep}{4pt}\begin{tabular}{@{}>{\raggedright\arraybackslash}p{.185\linewidth}>{\raggedright\arraybackslash}p{.38\linewidth}>{\raggedright\arraybackslash}p{.37\linewidth}@{}}
\toprule
Comparison & Height-one choice & Finite intersection and parallel correction\\
\midrule
Type \(A\), Theorem~\ref{thm:matrixperiod}
 & Use the matrix unit and the parity correction, with ambient sign
 \((-1)^{(q-1)rj}\) at primed mode \(j\).
 & The exponent at a face is \((q-1)r(U_A-U_B)\).
 On an even line the degree exponent is \((q-1)rjs\),
 with \(s=\#\{C:\tau_C>\tau_A\}\).\\
Type \(D\), Section~\ref{sec:twistD}
 & Use the matched points \(z_0,qz_0\). For even \(q\)
 include the parity change and signs of Corollary~\ref{cor:evenD}.
 & On connected faces the character is trivial for odd \(q\)
 and \((-1)^{\mathcal L_z}\) for even \(q\). The even-\(q\)
 parallel signs have exponents \(rjs_\tau\) or \(rj(m+n)\)
 on pairs or long roots.\\
Two lists, Theorems \ref{thm:splitD} and \ref{thm:splitB}
 & Project the exposure to the active list. Use the signed-letter
 exponent on exterior pairs.
 & Exterior slide signs cancel in pairs. Use
 Lemma~\ref{lem:shortsquare} at two short axes. In the parallel
 product the inactive signed letter is fixed.\\
Untied species, Theorems \ref{thm:typD} and \ref{thm:typB}
 & Use \eqref{eq:typDsigns}--\eqref{eq:typDunit}, with the
 extra parity and, when prescribed, \(P_d\) in type \(B\).
 & Use \eqref{eq:typDcov} on reflected pairs and
 \eqref{eq:typBsquare} on the exceptional square. For parallel
 arrows use the mixed-root inversion product.\\
\bottomrule
\end{tabular}
\end{center}

In the first two rows the displayed parallel signs multiply the
reciprocal inversion factors of Section~\ref{sec:twistD}.
The integer counts \(s,s_\tau\) are fixed on each line.
In the last two rows, holding the inactive letter fixed makes
the exterior factors covariant under the active reflection
group, with the mode correction in the untied case.
In particular the latter construction uses only nonvanishing
of the exterior mixed pairings. Nonintegrality of these pairings
is required in the two-list construction.

\smallskip\noindent
\emph{Short axes in the period comparison.}
Use the three crossing functions of Section~\ref{sec:oddB} on
the even, isotropic and multipliable lines, respectively, counting
a short symplectic line together with its double just once.
There are three further choices of reference powers.

\begin{itemize}
\item For odd \(q\) in Theorem~\ref{thm:oddB} put \(h=(q-1)/2\).
The long indivisible power has ambient correction
\((-1)^{hrj}\). At an integral common exposure the relative
sign is one. At a strictly half-integral exposure its exponent
on \(\sum n_iX_i\) is
\(h(\sum n_i\mathbf1_{z_i<0}+\frac12\sum n_i)\).
There are no short arrows there, hence the coordinate sum is
even. At a parallel prime the reciprocal square roots on the
long exterior lines supply the same long-arrow sign, leaving
the inversion factor alone.

\item For \(q=2l\) use Theorem~\ref{thm:Beven}, writing
\(N=m+n\). The pair sign is \((-1)^{rNj}\), the short power
in the first comparison uses \eqref{eq:evenref} and the long
power in the second uses \((-1)^{rlj}\). At a common fractional
part all three values after transport are restrictions of
\eqref{eq:evenvertex} in the applicable presentation. On a
parallel short axis the phases after \eqref{eq:evenfar} and
the lift and reciprocal corrections are
\(\mathrm i^{(1-2l)rj}\) on \(e\) and \(\mathrm i^{rj}\) on \(d\).
For a long axis in the second comparison the sign is
\((-1)^{lrj}\). For an even pair the far sign and raw sign
give \((-1)^{(N-2+q-1)rj}\). In this last formula \(j\)
counts units of \(\Delta'\), so in the first comparison the
character is on the subgroup of even primed degrees.

\item In the proper two-letter case of Theorem~\ref{thm:smallB}
use its regular \(R_\gamma,R_\lambda\) on omitted roots. The
mixed reference has \(t=0\), and the short reference phase is
\(\mathrm i^{\epsilon r b}\), \(b=j\bmod2\). For axes of equal
position parity \(b\) use \(\mathrm i^{b(n_e+n_d)}\).
On the parallel \(e\)-axis the outstanding sign is
\((-1)^{rj}\). On an active \(d\)-axis multiply the degree
sign \((-1)^j\) by the ratio of
\(\mathrm i^{-2a_*(m_1(z)\bmod2)}\) at \(w\) and \(v\),
in that order. The latter ratio incorporates the sign of
the ordered odd monomials.
\end{itemize}

On the \(d\)-axis of the last case \(r\) is odd, hence
\((-1)^j=(-1)^{rj}\) too. All these parallel characters
combine with \eqref{eq:vertexunit} on the same component.
For an isotropic family the nonzero shifted level leaves
only one tied translate per string. Successive unit ratios
there determine the units recursively, with the matrix
condition \eqref{eq:stringcomplex} unchanged.

Finally, commuting directions with no further incident roots
allow the character to be prescribed on the two directions
independently. When two short axes commute only on the
comparison side, the lattice calculation of
Section~\ref{sec:typB} is needed instead. This includes
the unequal position parities in Theorem~\ref{thm:smallB}
and the two short axes at different fractional parts in
Theorem~\ref{thm:Beven}. In the mixed square the raw
ratio \(y/x\) of \eqref{eq:typBsquare} is cancelled by
\(x/y\), including \(P_d\) when necessary. The ordinary
square uses Lemma~\ref{lem:shortsquare}. To see exactly
which comparison this gives, let \(O\) denote the local
ring at the intersection, with independent parameters
\(l_1,l_2\). The sequence
\[
 0\longrightarrow O/(l_1l_2)
 \longrightarrow O/(l_1)\oplus O/(l_2)
 \xrightarrow{\ \mathrm{difference}\ } O/(l_1,l_2)
 \longrightarrow0
\]
is exact since \((l_1)\cap(l_2)=(l_1l_2)\). Tensoring with
each free weight space and the free matrix module shows that
the two residues of the numerator of the bottom lift glue
precisely when their composites agree on the intersection.
The common nonzero singular word then leaves \(AC=BD\)
on both sides, also for arbitrary multiplicities. The
prescribed branch maps are therefore realized with the same
generic identifications. No choice of a lift of each edge
scalar independently at the intersection is needed.

\subsection*{Local identifications for twisted currents}
\pdfbookmark[2]{Twisted currents}{comparison.twisted}
Here \(s\) is the two-letter spacing in Section~\ref{sec:twists}
and, in a period comparison, \(sK=p/q\) in lowest terms.
On a wall
for \(v\to w\), take the negative simple power of exponent \(r\)
at the individual reference and transport it back to the chosen
chamber. The exponent is one for an isotropic arrow. Use the
parity and orientation factors of Section~\ref{sec:oddB} with
the three functions \(1/\Gamma(x),\Gamma(x),\Gamma(x)/\Gamma(2x)\)
for even, isotropic and multipliable roots. The special
substitutions below replace the indicated factors. All simple
vectors are in the mode bases of the respective comparisons.
On a multipliable line the double has no separate generator.
Theorem~\ref{thm:twists} first removes the nonfixed lists
when the remaining algebra is available. The two-letter
case of Theorem~\ref{thm:pairdirect} instead makes these
choices in the original algebra.

In the table, \(j\) is the primed index of the root, before
multiplication by \(r\). For a pair in the even grid formulas
use \(j\) in units of \(\Delta'\) as in
Section~\ref{sec:evenB}. Write \(N\) for the number of letters.
The middle column records the extra reference factor or
basis choice, and the last gives the common finite-face
character. For the even grid with parameter \(h\) use the pair
correction \((-1)^{rNj}\), the short correction
\eqref{eq:evenref} when present, and \(\phi_z\) of
\eqref{eq:evenvertex}. For odd \(q\) put \(u=(q-1)/2\).

\begin{center}
\begingroup
\small
\setlength{\tabcolsep}{4pt}
\renewcommand{\arraystretch}{1.16}
\setlength{\tabcolsep}{4pt}\begin{tabular}{@{}>{\raggedright\arraybackslash}p{.29\linewidth}>{\raggedright\arraybackslash}p{.34\linewidth}>{\raggedright\arraybackslash}p{.30\linewidth}@{}}
\toprule
Comparison & Reference on the branch & Connected finite face\\
\midrule
\(A^{(2)}\), no unpaired line,
\S\ref{sec:twistedperiod}
& Even \(q\), pair \((-1)^{rj}\), long \((-1)^{r(N-1)j}\)
& \(1\) for odd \(q\), \((-1)^{\mathcal L_z}\) of
Corollary~\ref{cor:evenD} for even \(q\)\\
\(D^{(2)}\), \S\S\ref{sec:twistedD}, \ref{sec:twosplit}
& Same mode parity for odd \(q\), even grid for even \(q\)
& \(1\) for odd \(q\), \(\phi_z\) with \(h=q-1\) otherwise\\
\(A^{(2)}\), one unpaired line,
\S\ref{sec:twistedAshort}
& Odd \(q\), long \(e\)-power multiplied by \((-1)^{urj}\)
& \(1\) at integral points, the half-integral character of
Section~\ref{sec:oddB} otherwise\\
Same type, \S\ref{sec:maeven}
& \(q=2l\), even grid, long correction \((-1)^{rlj}\) in the second row
& \(\phi_z\) with \(h=l-1,l\) in the two rows respectively\\
\(A^{(4)}\), \S\S\ref{sec:twistedfour}, \ref{sec:fourEven}
& Use \(P\) if \(q\equiv3\bmod4\).
For even \(q\) use the even grid
& \(1\) for odd \(q\), \(\phi_z\) with \(h=q-1\) otherwise\\
\bottomrule
\end{tabular}
\endgroup
\end{center}

At a matched face the simple Cartan action is
\eqref{eq:facecartan}. A character \(\chi\) in the last
column gives the ratio \(\chi(v-w)\) on every incident
arrow, using just the horizontal displacement. Thus
the units \(c_v=\chi(v-v_*)\), with one origin \(v_*\)
per part, realize all ratios \(c_v/c_w\) at once. The maps
on standards are multiplied by \(c_v^{-1}\). At opposite grid
parities the additional square uses
Lemma~\ref{lem:shortsquare} when its hypotheses hold.
In particular the plane conjugations of
Theorems~\ref{thm:maeven} and~\ref{thm:fourEven} rescale
opposite edges alike. Their scalars cancel in the quotient
of the two paths. If there is only one active line, its
powers suffice.

\smallskip\noindent
\emph{Simultaneous units on a parallel family.}
The same reference powers are used before projection to
the twisted Levi. For a short arrow \(r(\epsilon X+j\delta')\)
write the remaining phase after the terminal, lift and
reciprocity corrections as \(\mathrm i^{rE_X}\).
Here are the exponents from the axial calculations, modulo
four. Put \(b=j\bmod2\) and, when \(q=2l\), \(a=l\bmod2\),
both in \(\{0,1\}\).
\[
\begin{array}{@{}lcc@{}}
\toprule
 &E_e&E_d\\
\midrule
\text{\S\ref{sec:twistedD}, odd }q
    &\mathbf1_{p\ {\rm odd}}(q-1)j&0\\
\text{\S\ref{sec:twosplit}, even }q
    &(1-2q)j&(1-q)j\\
\text{\S\ref{sec:twistedAshort}, odd }q
    &0&0\\
\text{\S\ref{sec:maeven}, first row}
    &(3l-3+a)j&
 \begin{cases}
 (1-l)j &a=0,\\
 -j&a=1,\ b=0,\\
 -\epsilon-lj&a=b=1
 \end{cases}\\
\text{\S\ref{sec:twistedfour}, odd }q
    &\mathbf1_{q\equiv3\bmod4}j&-\mathbf1_{q\equiv3\bmod4}j\\
\text{\S\ref{sec:fourEven}, even }q
    &\begin{cases}2j&a=1\\-j&a=0\end{cases}
    &\begin{cases}2j&a=1\\j&a=0\end{cases}\\
\bottomrule
\end{array}
\]
For clarity we isolate the part of this table that depends
on the choice of square roots. It also accounts for the first
comparison of Section~\ref{sec:evenB}. For the factors whose
opposite product changes sign on translation by one, put
\[
   rC_X=\sum_{\gamma}(y_{\gamma,w}-y_{\gamma,v})
                    \sigma_\gamma(y_{\gamma,v}) .
\]
The sum runs over the extra parallel crossings in the gallery,
with one representative for each crossing. It is computed
before taking the inversion set. The following entries are
the exponents per copy contributed to the original scalar
in \eqref{eq:recoverratio}, modulo four. A zero also covers
a periodic choice with no phase.
\[
\begin{array}{@{}lcc@{}}
\toprule
 & C_e & C_d\\\midrule
 \text{\S\ref{sec:evenB}, first row}&(l-1)b&lb\\
 \text{\S\ref{sec:twistedfour}, odd }q&-(q-1)b/2&(q-1)b/2\\
 \text{\S\ref{sec:twosplit}, even }q&(q-1)b&0\\
 \text{\S\ref{sec:maeven}, first row}&(2l-1)b&0\\
 \text{\S\ref{sec:fourEven}, even }q&-(l-1)b&lb\\
\bottomrule
\end{array}
\]
Indeed the shift per copy is constant on each type of
crossing and the first two packets have opposite \(\sigma\).
Thus the number left with the first sign is the packet
size times \(b\). In the fourth row there are \(l-1\)
short and \(l\) long indices. In the last row the shifts
have opposite signs on the two axes. These contributions
are already included in \(E_X\), or in the two exponents
of Section~\ref{sec:evenB} above.

This calculation also describes the freedom in the convention.
If \(C_X=cb\), reversing the translation exponents in the
square roots changes the residual factor by
\(\mathrm i^{2rcb}=(-1)^{crj}\). This is a character on
the given family. One must change the vertex factors at
the same time. Throughout the tables we use
\(S(y+n)=\mathrm i^{-n\sigma(y)}S(y)\) and recover the
original quotient by \(S(y_v)/S(y_w)\). For the second
row of Section~\ref{sec:evenB} only long steps occur
on the corresponding axes, and the separate even
two-periodic choice there applies.

The \(E_d\) entry involving \(-\epsilon-lj\) needs the fixed
parity condition. Indeed on that \(d\)-part,
\(r=-2\epsilon(v,d)-jp\) is odd with \(p\) odd.
All changes in \((v,d)\) are integral, so \(b\) cannot
vary. Thus \(rE_d\) there is the linear function
\(-n_d-ln_\delta\) on the signed horizontal and primed
degree displacement \((n_d,n_\delta)=(r\epsilon,rj)\).
Every other entry on a fixed part is linear in \(rj\).
In Section~\ref{sec:twistedperiod} the long lift sign
has exponent \(rj(q-1)/2\) for odd \(q\) and
\(rj(q/2-1)\) for even \(q\), to which the reference
exponent is added. In Section~\ref{sec:maeven}, second
row, the excess long lift, reciprocal and finite exponents
sum to \(rj(4l-2)\) for \((-1)\). Ordinary two-letter
lines use their own spacing for the degree character.
A mixed line at nonzero level has at most one tied translate
in the part.

Consequently, writing \(\chi\) for the combined character
on such a parallel part, one may take the individual
vertex factors to be
\[
          \chi(v-v_*)\,U_v,\qquad
          U_v=\sum_{gv=v_0}J(g;v+\theta)
\]
with \(U_v\) as in \eqref{eq:vertexunit} and \(J\) the reciprocal inversion product of
Section~\ref{sec:twistD} for the indicated exterior set.
The quotient at \(v,w\) is
\(\chi(v-w)J(s_\beta;v+\theta)\) on the branch. This
uses the same \(\theta\) on the two vertices, since it is
fixed by \(s_\beta\) modulo the wall parameter.

\smallskip\noindent
\emph{Two letters and separation of lists.}
The following conventions concern the individual lists.
In Proposition~\ref{prop:smallA} use its table of
\(Z_\gamma,Z_\lambda\) and signs at odd modes.
At common short parity \(b\) the finite character is
\(\mathrm i^{b(n_e+n_d)}\) in the integral row and
trivial in the other. At opposite parities the correction
to the nontrivial square is \(x/y\), inverse to its raw
ratio. On an \(e\)-line the two terminal factors give
\(\mathrm i^{2rj}\), with the additional factor
\(\mathrm i^{rj}\) in the integral row since \(r\) is even
there. The extra long signs cancel by \(rj(j+1)\) even.
On a period pair of Theorem~\ref{thm:pairdirect} use
\eqref{eq:pairunits} at the odd multiples of \(q\).
The finite character is \(\mathrm i^{n_e+n_d}\) at a
strict half position for even \(q\), and trivial otherwise.
The parallel long lift and reference signs multiply to
\((-1)^{rj(q-1+\mathbf1_{q\ {\rm even}})}=1\).
In both comparisons the reciprocal products use the
regularized factors specified on these same branches.

Finally, for different residue lists the exterior orientation
is that of the inactive signed letter
(Proposition~\ref{prop:lists} and Corollary~\ref{cor:alltwD}).
For untied species use \eqref{eq:typDunit} with period \(sK\)
and index \(k\) for mode \(sk\). On the exceptional square
of Theorem~\ref{thm:typTw}, the factor \(x_v/x_{s_uv}\)
cancels the raw ratio. The remaining sign
\((-1)^{D_Q(j)}\) is removed on the branch by the prescribed
power of \((-1)^{N_{Q',b}}\), where now \(b=j\bmod s\).
Off such a square a constant negative correction is the
vertex change \(\prod_i\varphi((v,Q_i))\) of that theorem.
The active internal modes on a parallel part of the
separation agree, so only the exterior product and these
vertex signs remain. For example, at \(s=2\) write the individual displacement
as \(\sum n_i Q'_i+n_\delta\delta\). The linear functions
\(n_\delta\) and \(\sum n_i-n_\delta\) modulo two detect,
respectively, odd-index and even-index short steps of odd
multiplicity and vanish on the two-letter steps. Thus
the sign uses the recovered degree on \(Q'\), even when
the factors share their degree variable.

\subsection*{Local identifications for exceptional currents}
\pdfbookmark[2]{Exceptional currents}{comparison.exceptional}
We record the branch maps used in the three exceptional series.
An entry refers to one comparison at a time, before the further
reduction of any proper factor. Use shifted labels \(v,w\) and
write \(v-w=r(\alpha+j\delta')\) in the comparing coordinates,
\(u=r\alpha\). At a reference facet take the two corresponding
negative simple powers, with the loop indices of their own
systems. Transport them back by the indicated crossing factors.
Use the same finite vectors on retained lines, with the opposite
vectors normalized as in \eqref{eq:facecartan}. An additional
reference sign in the table multiplies the ambient power.
In particular it is fixed \emph{before} the prime of height
two is chosen.

For a character \(\chi\) of displacements at a common exposure
the simultaneous units are \(c_v=\chi(v-v_*)\) on each connected
part, with one fixed vertex \(v_*\). Then \(c_v/c_w=\chi(v-w)\).
Throughout this paragraph \(c_v\) gives the quotient
and the rescaling of the standard is \(a_v=c_v^{-1}\).
When a character is given on horizontal displacements it is
pulled back by projection. The table gives the residual
multipliers after cancellation of common transports, with the
parity sign of Section~\ref{sec:oddB} included in the transports.
The notation is local to each of the cited proofs. With one
active axis in Section~\ref{sec:d21} the prior reduction
to the \(A(1,0)\) Levi uses the type \(A\) comparison above.
The three-axis rows concern the positive-period grids after
the change of grading.

\noindent
Here are the vertex assignments in the cases where the
description by one integral exposure needs qualification.
For Lemma~\ref{lem:d21center} let \(\epsilon_t\) be the common
corrected sign of the edges between \(t\) and \(t-1\) in the
two sheets of an axis--odd face. Take \(c_0=1\) and
\(c_t/c_{t-1}=\epsilon_t\) in both directions along \(\Z\).
Use this \emph{same} sequence on both sheets. The axis edges
have quotient one and the coincident vertex at \(t=-b_i\)
receives one value. On an axis square the signs on opposite
edges agree by \eqref{eq:d21tet}, so multiplying signs along
either path from a fixed corner gives the same value.
These assignments restrict to an arbitrary finite interval.

In the cyclic long \(A_2\) of Theorem~\ref{thm:gthreeallq},
write \(A_{ij}\) for the incident affine root projecting to
\(L_{ij}\), oriented cyclically. Then
\(A_{12}+A_{23}+A_{31}=0\), including the modes, by evaluation
at the common point. The three signs there have product one.
Thus for signs \(\sigma_{12},\sigma_{23}\) on the first two
roots, the unit at displacement \(m A_{12}+n A_{23}\) is
\(\sigma_{12}^m\sigma_{23}^n\), also giving the required
third sign. On an orthogonal pair \(A,B\) of
Lemma~\ref{lem:g3square}, the two independent constants to
the powers \(m,n\) at \(mA+nB\) multiply the units of
\eqref{eq:vertexunit} for the four-element group there.
Only the subgroup generated by the incident roots is needed
in either construction. No saturation of that subgroup
is required.

\begin{center}\small
\begingroup
\renewcommand{\arraystretch}{1.17}
\setlength{\tabcolsep}{4pt}\begin{tabular}{@{}>{\raggedright\arraybackslash}p{.19\linewidth}>{\raggedright\arraybackslash}p{.35\linewidth}>{\raggedright\arraybackslash}p{.395\linewidth}@{}}
\toprule
Comparison & Height-one choice & Finite intersection and units\\
\midrule
No tie, Theorem~\ref{thm:typExc}
& Use \eqref{eq:typDunit}. For the \(G(3)\) square with short
even letters in \(T\), insert \((-1)^{n_d}\) on short even arrows.
& Paired factors cancel by \eqref{eq:typDcov}. On the square use
\eqref{eq:typBsquare} and the flag calculation of
Section~\ref{sec:typB}. Off the square a constant minus sign
on short even arrows is removed by \(\prod_i t((v,e_i))\).\\[3pt]
Three axes, Lemmas \ref{lem:d21transport} and \ref{lem:d21sign}
& Use the signed square roots at nonzero residues. In the
additive half-residue case include
\((-1)^{r(S_g(z_0)+d_gj)}\) at the reference.
& Non-half residues give \(1\). In the additive case the exponent
at \(z\) is
\(\sum_\ell\chi((u,\ell)) f(\ell(z))+u(z)T(z)\), linear in \(u\)
modulo two.\\[3pt]
Three isolated axes, Lemma~\ref{lem:d21center}
& Use the centered orientations and \eqref{eq:d21edge} on
the odd edges.
& Use \eqref{eq:d21tet} on the commuting square and the
common successive products on the two sheets described above.\\[3pt]
\(F(4)\), proper \(P\), Proposition~\ref{prop:Fproj}
& Gamma ratios with additional exponent \(h_x(u)\) on each
omitted projection \(x\).
& Equation~\eqref{eq:Fsign} gives multiplier \(1\) on
each packet. An enlarged plane requires only one active
line per part.\\[3pt]
\(F(4)\), full \(P\), Theorem~\ref{thm:Fcomplete}
& Use Section~\ref{sec:excperiod} for odd \(q\).
For even \(q\) include \((-1)^{\lambda_{z_0}(u)}\).
& The multiplier is \(1\) for odd \(q\), or
\((-1)^{\lambda_z(u)}\) by \eqref{eq:Fcharacter} at integral
positions for even \(q\). The incompatible long pair then
has at most one active direction.\\[3pt]
\(G(3)\), full, Theorem~\ref{thm:gthreeallq}
& Orient by nonzero residue for odd \(q\).
For even \(q\) use \(C(z_0,u)\), trivial on \(2d\).
& The sign is \(1\) for odd \(q\), or \(C(z,u)\) at
integral positions for even \(q\). For the two enlarged or
nonintegral planar comparisons use the preceding assignments.\\[3pt]
\(G(3)\), proper, Theorem~\ref{thm:gproper}
& For \(U\) orient by residue modulo three. For \(V\) use
\(h_x(u)\). For \(W\) include
\((-1)^{P_W(y_0,u)+B_W(y_0,u)}\).
& On matching faces \(U,V\) give \(1\). At \(T+y\) the
\(W\) sign is \((-1)^{P_W(y,u)+B_W(y,u)}\).
Use Lemma~\ref{lem:g3square} on enlarged orthogonal
planar pairs.\\
\bottomrule
\end{tabular}
\endgroup
\end{center}

\paragraph{Parallel exceptional lines.}
At nonzero shifted level an isotropic line uses the string
comparison of Section~\ref{sec:walltest}. For the other
lines use the neutral projection of Section~\ref{sec:excperiod}
and compare monic arrows. Write \(J\) for the inversion product
formed from reciprocal \(D_\gamma\) as in
Section~\ref{sec:twistD}. When the residual multiplier is
\(\chi(v-w)J(s_\beta;v+\theta)\), the units are
\[
                 c_v=\chi(v-v_*)\,U_v(\theta)
\]
with \(U_v\) from \eqref{eq:vertexunit}. In fact the quotient
of these units on the branch \(s_\beta\theta=\theta\)
is the stated multiplier. The standard is again rescaled by \(c_v^{-1}\). The following list specifies the
factors and any additional characters. On a nonparallel
omitted root use the negative-charge convention and extend
to the opposite by reciprocity.

\begin{itemize}
\item For Theorem~\ref{thm:typExc} use the two choices of
\(D_\gamma\) in Theorem~\ref{thm:typD} according to the active
species. The unaffected letter is fixed. Its mode sign
cancels the change of the signed factor on the moving
species by \eqref{eq:typDsigns}. There is no omitted
parallel root. The extra short-even correction, if needed,
uses the same product of \(t\)'s as in the table.

\item On the grid \eqref{eq:d21grid} with \(q>1\) use the exterior
square-root factors of Lemma~\ref{lem:d21transport} and
divide on the parallel axis by \(\Gamma(1+a)\) before the
reciprocal normalization. At the additive half residue
use Lemma~\ref{lem:d21sign}. The raw lifts give
\((-1)^{(q-1)rj}\). Each term \(C_j\) at a far point is
zero or \(j\) with the choice independent of the sign
of the active axis. Hence all remaining signs combine
to \((-1)^{c rj}\) for a fixed \(c\) on that line.
In Lemma~\ref{lem:d21center} only a single translate
is active on each such part.

\item For proper \(F(4)\) and list \(V\) of \(G(3)\), use
the exponential modification of Proposition~\ref{prop:Fproj}.
For an active primitive direction \(a\) the exponential at
a nonorthogonal projection \(x\) has quotient
\(\exp(\pi\mathrm i r m_x)=(-1)^{r h_x(a)}\).
Simultaneously negating \(m_x\) and \((a,x)\) under
reflection preserves its coefficient. For \(V\) use \(a=d\)
even at long steps, taking twice the multiplicity there.
For list \(U\) the exponential instead uses the residue
indicator of Section~\ref{sec:gproper}.

\item For full \(F(4)\) and the ordinary directions of
full \(G(3)\) use the reciprocal Gamma factors of
Section~\ref{sec:excperiod}, with the residue modification
of Section~\ref{sec:g3allq} where prescribed. The signs
at far endpoints, including the raw lifts, are degree
characters up to the change of grading. In \(W\) the
corresponding exponent on a planar line is a fixed
multiple of \(r(j+\alpha(T))\). This is evaluation
of the additive function \(u+n\delta'\mapsto n+u(T)\)
on the displacement. It is integral on the retained
lattice. An orientation change common to the whole
gallery contributes a further horizontal character.

\item On the \(G(3)\) axis an odd short crossing opposite
an even long crossing uses the joint unit \(\Gamma(x)\)
on a finite face. In the parallel calculation its monic
factor is
\[
 D(x)=\Gamma(x)\frac{\Gamma(1-x/2)}{\Gamma(1/2-x/2)} .
\]
For both the full system and \(W\) the opposite product
is \(-\pi/(4\sin^2(\pi x/2))\). At these crossings
\(x\notin\Z\), and the shifts in \(x\) are even,
so the reciprocal square root can be chosen on the
orbits of \(x\mapsto-x,\ x\mapsto x+2\).
Use \(f^2,e^2\) on the common long roots.
For \(W\) only odd-index long steps occur on this axis.
For the full system the remaining packets of
Section~\ref{sec:g3allq} give a fixed sign to the
power \(rj\) on short arrows when \(p\) is odd.
When \(p\) is even the paired corrections cancel,
including those on long arrows.
\end{itemize}

\subsection*{Agreement on a shared branch}
\pdfbookmark[2]{Agreement on a shared branch}{comparison.shared}
We apply Lemma~\ref{lem:branchaction} to the comparisons
in the tables. Fix \(l=l_\beta\) and write \(s_{vw}\)
and \(s'_{vw}\) for the singular maps obtained from the
individual reference positions. The common parameter is
the linear variation of the shifted pairing, in the
units of the current comparison. Under a change of degree
by a factor \(q\) the variation of the shifted level is
multiplied by \(q\) as well. Thus a degree \(qj\) on
the first side contributes \(qj\theta_K\), exactly the
contribution at degree \(j\) on the second. When identifying
an interval by the individual degrees of two lists we use
this calculation on each summand. No derivative of a
change of parameter is inserted in the reduced lift.

Fix an incident height-two prime. Let \(O,A,k\) be as
in Lemma~\ref{lem:branchaction}. For a subquotient with
two adjacent labels, write the reduction of its lift
\(j\) of \(l\,\id\) as \(s_{vw}\otimes C\).
Here are the operations on \(j\) for the local constructions.

\paragraph{Changes of chamber and matching finite slices.}
At an invertible isotropic crossing the new top is obtained
by applying the negative simple vector. Its inverse on the top divides
by the nonzero simple bracket. An even change is computed
in the localization on the corresponding primitive strings.
For a multipliable root we take the specified odd string
inside the localization at its even square. In each case
one applies the change to the map on the two generators.
The coefficients inverted at a change over \(O\) are units
there. Thus the change of the reduced map is computed by
the same formulas over \(k\). If a further change is used
only to expose the arrow inside the slice, its denominators
need be units only over \(A\). The return calculation in
\eqref{eq:doublecrosscheck} and its odd counterparts give
the inverse transport in the chosen top bases.

In a matching slice, restriction is projection onto a
direct sum of weight spaces. This commutes with reduction,
as does induction by the complementary PBW monomials.
The map takes a word in the incident negative generators
on one top to the identical word in the matched generators
on the other. By \eqref{eq:facecartan} this respects the
opposite brackets before reduction, so it also applies
to words in which a positive generator must be moved
through a negative one. At a simple arrow the singular
word is the fixed power on the branch. Conjugations of
the finite matrices act on that power by the indicated
terminal factor. Pulling back to the individual references
on the two sides gives the slide quotients in the tables.
If only the ratio of two normalizations extends at the
intersection, the raw functors are used there and the
ratio is first formed over \(k\). In particular the joint
short and long crossing on the \(G(3)\) axis uses the
single unit \(\Gamma(x)\) and its parity factor.

\paragraph{Enlarged faces.}
In a square compared by lattices, the two lifts are
specified by fractions in their generic components.
After localization at \((l_1)\) the parameter \(l_2\)
is invertible. The two-branch numerator construction
above consequently gives exactly the prescribed
\(l_1\)-fraction, including its scalar. Localizing at
\((l_2)\) gives the other fraction. The equality of the
two normalized composites at the closed intersection
is what permits this simultaneous realization.
On an enlarged ordinary plane compared by scalar evaluation,
\eqref{eq:anipair} records the image of the numerator
divided by the same wall element. Evaluation of a monic
word is one. The change from the chosen reference power
to that word is precisely the multiplier calculated in
Lemma~\ref{lem:g3square}. Both constructions therefore
compare the reduced lifts with the same sign \(-l\phi\).

\paragraph{Parallel families.}
On a tied isotropic line exposure gives the string
calculation \eqref{eq:stringcomplex}. For the other
directions take first the adapted chamber. Write
\(W(Z)\) for the oscillator construction there.
If the extension fraction is \(W(\phi)\), its value on
the vacuum is \(\mathbf1\otimes\phi\). Multiplying by
\(l\) and reducing the numerator commutes with insertion
of the vacuum, since the oscillator space has a free
basis containing that vector. Conversely the vacuum and
negative-mode quotient calculations of
Sections~\ref{sec:twistD} and~\ref{sec:twistedperiod}
identify the fraction map uniquely by this restriction,
also after localization. The oscillator contractions
used to remove spectators have unit coefficients.
The projected singular word is therefore the neutral
projection \(P_\tau\) of the transported word.

On a monic comparison of the active currents, scalar
evaluation now reads its coefficient in the chosen
ordered monomials. Where the active currents are identical
one uses the same word on both sides. The factor remaining
after the matched crossings cancel is the product of the
terminal and lift factors and the initial quotients in
\eqref{eq:recoverratio}. Pairing the exterior inversions
gives \(J(s_\beta;v+\theta)\), and the residual phase is
the indicated displacement character. By
\eqref{eq:vertexunit} their product is
\[
           \chi(v-w)J(s_\beta;v+\theta)
           =\overline{c_v/c_w},\qquad
           c_z=\chi(z-v_*)U_z(\theta).
\]
The same argument with only the successive vertex ratios
applies when the component is a single string.

\paragraph{Conclusion of the branch test.}
In all these calculations the matrix \(C\) occurs only
in the multiplicity spaces. Under the indicated maps on
standards the reduced lift is
\[
           s'_{vw}\otimes\big(\overline{c_v/c_w}\,C\big).
\]
The \(c_z\) used for a given local part are units of \(O\).
Replacing the top identifications by \(c_z^{-1}i_z\)
leaves exactly \(s'_{vw}\otimes C\) on every incident
branch. Lemma~\ref{lem:branchaction} identifies the entire
lattice and its maps there. At another height-two prime
containing \(l\) one obtains the same result with the
same initial \(s_{vw},s'_{vw}\). Thus the fractions in
Proposition~\ref{prop:flagtest} have compatible local
realizations. There is no need to identify the auxiliary
units chosen at different primes.

\clearpage
\subsection*{Passage from the lists to the character identity}
\pdfbookmark[2]{Theorem 43.3 and its proof}{comparison.assembly}

\begin{theorem}[Proposed general comparison]\label{thm:assembly}
Let \(\g\) be a symmetrizable Kac--Moody superalgebra of
finite ambient rank, \(\lambda\) a noncritical highest
weight, and \(\psi\) the real-root realization of
\cite[\S4.2.2]{GK}. As in that convention, exclude an
\(A(2m-1|2n-1)^{(2)}\) ambient factor whose integral
system contains a component of type \(A(1|1)^{(2)}\).
In the notation of \eqref{eq:normal}, the proposed identity is
\[
         F_\Sigma(\lambda)=\psi_*F_{\Sigma'}(\lambda').
\]
\end{theorem}

\begin{proof}[Assembly of the argument]
First take an indecomposable ambient algebra. The
classification recalled in \cite[\S3 and Appendix~B]{GK}
leaves the anisotropic, finite-dimensional and affine
cases. Here is the complete list of reductions used in
this argument. The character comparisons in the right
column use the shifted level of each factor. For each
application of Proposition~\ref{prop:flagtest}, the branch
choices and the common changes of standard generators are
specified above. Each application is made before
composition with the next comparison.
\begin{center}\small
\begin{tabular}{@{}p{.42\linewidth}p{.53\linewidth}@{}}
\toprule
Ambient case or reduction & Comparison used\\
\midrule
Anisotropic, including indefinite type & Theorem~\ref{thm:ani}\\
Finite integral system & Theorem~\ref{thm:wholefinite}\\
Untwisted \(A\), including the balanced realization &
Lemma~\ref{lem:balanced} and Theorem~\ref{thm:matrixperiod}\\
Untwisted orthosymplectic currents &
Corollaries~\ref{cor:fullD} and~\ref{cor:fullB}\\
Second-order matrix twist without unpaired lines &
Theorem~\ref{thm:pairdirect}\\
The three twists with unpaired lines & Corollary~\ref{cor:unpaired}\\
Untwisted \(D(2|1;a)\) &
Theorems~\ref{thm:typExc} and~\ref{thm:d21tie}\\
Untwisted \(F(4)\) & Theorem~\ref{thm:Fcomplete}\\
Untwisted \(G(3)\) & Theorems~\ref{thm:gthreeallq}
and~\ref{thm:gproper}\\
\bottomrule
\end{tabular}
\end{center}

\paragraph{From intervals to characters.}
In a comparison using Proposition~\ref{prop:flagtest},
use unshifted highest weights and fix the upper label
\(a\). Write \(N\) for the unitriangular
matrix of ordinary Verma multiplicities. At any reachable
\(b\) the coefficient in the inverse expansion is
\[
 (N^{-1})(a,b)=
 \sum_{k\ge0}(-1)^k
 \sum_{a=z_0\succ z_1\succ\cdots\succ z_k=b}
         \prod_{i=1}^k N(z_{i-1},z_i).
\]
The empty chain contributes only on the diagonal.
Every step strictly decreases ordinary weight, so the
calculation is finite. At an entry on a directed interval
the projective of Lemma~\ref{lem:aniproj} computes each
factor, using the subinterval with the indicated lower
endpoint. Consequently the interval identifications
transport the whole sum. Outside the reachable set the
inverse coefficient is zero by the same expansion.
Multiplying the resulting expansion of the simple
character by \(D_\Sigma e^{-a}\) replaces the Verma
at \(b\) by \(X^{a-b}\). This proves precisely the
coefficient comparison required here. For a product with
common degree use the separate degree recovery of
Theorem~\ref{thm:splitD}. In the anisotropic case with a
kernel use instead the summation over fibers proved in
Theorem~\ref{thm:ani}.

\paragraph{Composition of comparisons.}
A comparison with an intermediate product of currents can
be composed with the comparisons on its factors. At each
such use, the real roots of the final system are the
closure of the same initial set, the maps preserve the
positive signs, and the shifted pairings are pulled back.
The images of the simple roots are the indecomposables of
the positive integral system by \cite[Lemma~4.2.5]{GK}.
Consequently the resulting Cartan data agree, up to
normalization of generators and unused Cartan directions,
with the prescribed realization. At bounded ambient
height all substitutions have finite fibers on the
positive monoids. Thus their composite is the prescribed
substitution, including when different null roots have
the same image.

\paragraph{Changes of order.}
Changing an order by an isomorphism transports
all the data at once. A change along the spine is a
sequence of odd reflections. By
\cite[Corollary~4.1.8 and \S4.2.6]{GK} an ambient odd
reflection either leaves the comparing base fixed or
induces its matching odd reflection. In the first case
the root is external and the argument of Section~1
applies. In the second the two shifted pairings agree.
For a nonzero pairing, both highest lines move and the
normalized characters are unchanged. For zero pairing,
cancel the reflected denominator factor on both sides
as in Section~\ref{sec:Fperiod}. This transports the
identity in both directions without an assumption on
integrability. A nonisotropic reflection used to rename
a base is implemented by the even root triple, using
the double for a multipliable root. Here the module and
its weight are transported by that automorphism. This
step does not assert invariance of a fixed simple
module under localization at an integral root.

\paragraph{Direct sums.}
For a sum of components use the tensor product
of the highest weight modules with the prescribed
Cartan action. The highest-line argument of
Theorem~\ref{thm:splitD} proves simplicity of the
product of the simple quotients. The Verma denominator
also factors. Multiplying the component identities
therefore gives the asserted formula.
\end{proof}

\subsection*{Scope of the argument}

In the anisotropic case the passage from lattices to
multiplicities uses the projective of Lemma~\ref{lem:aniproj}.
Its proof needs noncriticality only on the selected orbit.
In the affine case the comparison passes through
Proposition~\ref{prop:flagtest}. The calculation
\eqref{eq:stringcomplex} explains why consecutive extensions
are constrained. At a finite intersection the identification
of the full bracket actions in \eqref{eq:facecartan} is used
together with the simultaneous choices of arrow generators.
At a parallel intersection Proposition~\ref{prop:directwak}
constructs the fields, and the separate vacuum and fraction
arguments in Sections~\ref{sec:twistD} and~\ref{sec:twistedperiod}
are needed to identify the flag categories. Neither a
current homomorphism by itself nor an equivalence of
ordinary blocks as in \cite{Fiebig} gives this conclusion.

In particular, for a generic one-parameter Verma
deformation one has
\[
 D_\Sigma e^{-\lambda}\sum_{r\ge2}\ch J^r M(\lambda)
      =F_\Sigma(\lambda)-1+\sum_\gamma b_\gamma(\xi).
\]
Once the root terms agree this equality makes comparison
of the higher sums equivalent to the character problem.
It supplies no independent justification for descent.
The finite tables in Sections~\ref{sec:fproj}
and~\ref{sec:gproper} verify the indicated arithmetic
and scalar identities only. The local comparisons in
this section depend on the preceding constructions of
equivalences on flags. A list of numerical multipliers by
itself cannot replace those constructions. The proposed proof concerns the substitution
in \eqref{eq:gk} under the exclusion in \cite[\S4.2.2]{GK}.
It makes no assertion of a character formula for a component
without the prescribed contragredient realization.

\paragraph{Reproducible computations.}
The file \texttt{GK\_Verification.py} runs with Python 3.9
or later using the standard library. The optional argument
\texttt{--tex} followed by the path of this source also
compares the printed \(F(4)\) masks with the lists in the
program. The tests use integer and rational arithmetic,
recording powers of \(\mathrm i\) modulo four.

The program enumerates the signed representatives in
Remark~\ref{rem:adjbounds}, computes the raising matrices
in the critical example of Section~\ref{sec:ani}, and tests
the lift in Example~\ref{ex:secondosp}. It expands the two
inverse operators in \eqref{eq:doublecrosscheck} and
checks the string relations in ranks \(1,2,1\).
The parallel tests compute the two sides of
\eqref{eq:recoverratio} separately. In particular they
include the three Gamma quotients \(16/3,27/4,16/3\)
in Sections~\ref{sec:evenB}, \ref{sec:twistedfour}
and~\ref{sec:maeven}. As a check on the direction of the
quotient, reversing the square-root recursion while keeping
the vertex phases fixed changes \(720\) of \(2400\) formal
test values. The convention of Section~\ref{sec:oddB}
gives agreement in all these tests.

The exceptional calculations include the integer kernels
of \eqref{eq:kernelpair} and the cyclic signs on the long
\(A_2\) for \(3t=\pm1\), \(-5\le m_1,m_2\le5\) and
\(q=2,4,8,10,14,16\). Finally the program checks the
positive zeros of the functional in Example~\ref{ex:bothB}
and multiplies the two rank-one factors in
\eqref{eq:mixedcoefficient}. The finite parameter tests
verify particular computations. The category comparisons
and the passage to all weights use the proofs above.

\section*{Statements and Declarations}

\noindent\textbf{Funding}\quad
This work was supported by the National Natural Science Foundation
of China (Grant No.~12671036, 12601056, 12471027).

\medskip
\noindent\textbf{Competing interests}\quad
The authors declare that they have no competing financial or
non-financial interests relevant to this work.

\medskip
\noindent\textbf{Use of generative AI}\quad
During the preparation of this manuscript, the authors used ChatGPT
(OpenAI) to discuss mathematical arguments and to assist with the
drafting and editing of the text, including the presentation of
proofs. All mathematical statements, arguments, calculations and
references were independently checked by the authors, who take full
responsibility for the final manuscript.

\end{document}